\documentclass[pdflatex,sn-mathphys-num]{sn-jnl}
\usepackage{amsmath,amssymb,mathrsfs,graphicx,booktabs,array}
\usepackage{microtype}
\usepackage{xcolor,placeins}
\usepackage{aliascnt}
\usepackage[capitalise,nameinlink,noabbrev]{cleveref}
\numberwithin{equation}{section}
\crefname{Theorem}{Theorem}{Theorems}
\crefname{Proposition}{Proposition}{Propositions}
\crefname{Lemma}{Lemma}{Lemmas}
\crefname{Corollary}{Corollary}{Corollaries}
\crefname{Remark}{Remark}{Remarks}
\crefname{Definition}{Definition}{Definitions}
\DeclareFontFamily{U}{rsfs}{\skewchar\font127}
\DeclareFontShape{U}{rsfs}{m}{n}{<-6.5>rsfs5<6.5-8.5>rsfs7<8.5->rsfs10}{}
\definecolor{deepblue}{RGB}{20,63,94}
\hypersetup{pdftitle={Universality of the critical two-dimensional KPZ field for non-quadratic growth equations},colorlinks=true,linkcolor=deepblue,citecolor=deepblue,urlcolor=deepblue}
\makeatletter
\g@addto@macro\UrlBreaks{\do\/\do\-\do\.\do\_}
\def\ps@kpzpaper{%
  \def\@oddhead{\small\itshape Universality of the critical two-dimensional KPZ field\hfil\upshape\thepage}%
  \def\@evenhead{\small\thepage\hfil\itshape Universality of the critical two-dimensional KPZ field}%
  \let\@oddfoot\@empty\let\@evenfoot\@empty}
\def\ps@kpztitle{%
  \let\@oddhead\@empty\let\@evenhead\@empty
  \def\@oddfoot{\hfil\thepage\hfil}\let\@evenfoot\@oddfoot}
\makeatother
\newcounter{numresult}[section]
\renewcommand{\thenumresult}{\thesection.\arabic{numresult}}
\newaliascnt{Theorem}{numresult}
\newaliascnt{Proposition}{numresult}
\newaliascnt{Lemma}{numresult}
\newaliascnt{Corollary}{numresult}
\newaliascnt{Remark}{numresult}
\newaliascnt{Definition}{numresult}
\newcommand{\numresult}[3]{\par\addvspace{6pt}\noindent\refstepcounter{#1}\label{#2}%
  \textbf{#1~\thenumresult\ (#3).}\enspace\ignorespaces}
\newcommand{\step}[1]{\par\addvspace{3pt}\noindent\textbf{#1}\enspace\ignorespaces}
\begin{document}
\title[Universality of the critical two-dimensional KPZ field]{Universality of the critical two-dimensional KPZ~field for non-quadratic growth equations}
\author[1]{\fnm{My Ha} \sur{Le}}
\author[2]{\fnm{Luong Minh} \sur{Doan}}
\author*[3]{\fnm{Tuan Ngoc} \sur{Do}}\email{tuan.dongoc@phenikaa-uni.edu.vn}
\affil[1]{\orgname{VNU Hanoi University of Science}, \orgaddress{\city{Ha Noi}, \country{Vietnam}}}
\affil[2]{\orgname{B0Labs}, \orgaddress{\city{Ha Noi}, \country{Vietnam}}}
\affil*[3]{\orgname{Phenikaa University}, \orgaddress{\city{Ha Noi}, \country{Vietnam}}}
\abstract{In two dimensions the Kardar--Parisi--Zhang equation has a critical window of noise strengths, where the height converges to a one-parameter family of non-Gaussian fields. Earlier theorems concern quadratic growth, where the exponential of the height solves a linear equation. We prove universality of these fields for a class of non-quadratic growth laws. The laws are smooth, even and uniformly convex with bounded Hessian, and the Hessian of their quartic part, averaged over the normalized stationary Gaussian slope, is $\kappa_*$ times the identity. In the limit the quartic part only shifts the critical parameter by $8\pi\kappa_*$. For radially mollified noise this covers every such law with fourfold symmetry. At each fixed point we construct the random endpoint law of the associated polymer, which determines the response of the limiting height to the initial surface. The proof controls transport along backward paths with an error smaller than the critical window.}
\maketitle
\pagestyle{kpzpaper}\thispagestyle{kpztitle}\raggedbottom

\section{Introduction}\label{sec:1}

\subsection{Universality at criticality}

A surface that grows at a speed depending on its slope is described by the equation
\begin{equation}
\partial_t h=\tfrac12\Delta h+F(\nabla h)+\text{noise}
\end{equation}
of Kardar, Parisi and Zhang~\cite{KPZ}. The function $F$ encodes the microscopic growth rule. For the quadratic law $F(p)=|p|^2/2$ the exponential $e^h$ solves a linear equation with multiplicative noise. Universality is the assertion that the large-scale field is the same for other laws $F$, which enter through a few parameters. In one space dimension and for weak asymmetry it is a theorem for general even laws~\cite{HQuniversality,HXuniversality}.

Two dimensions are critical. If the noise is mollified at scale $\varepsilon$, the linear equation changes its behavior when the noise variance $\beta^2$ crosses $2\pi/\log(1/\varepsilon)$~\cite{BC,CSZmarginal}. In a window of relative width $1/\log(1/\varepsilon)$ around this value the solution converges to a random measure, the critical stochastic heat flow of Caravenna, Sun and Zygouras~\cite{CSZflow}. The corresponding height was constructed by Berger et al.~\cite{BergerKPZ}. It is a non-Gaussian field $\mathscr H^\theta$ indexed by the position $\theta\in\mathbb R$ inside the window. The limit theorems in this window concern linear evolutions, whose kernels compose exactly over successive time intervals. The exponential of the height loses this property as soon as $F$ has a quartic term. This leaves open the basic question of universality at criticality.
\begin{quote}
\emph{Which growth laws $F$ lead to the critical two-dimensional KPZ field, and at which parameter $\theta$?}
\end{quote}

Two scales coincide here. Microscopic slopes have size $\beta$, so a quartic term in $F$ changes the equation by a relative amount $\beta^2\sim2\pi/\log(1/\varepsilon)$, which is the width of the critical window. The change acts at each of the $\log(1/\varepsilon)$ logarithmic scales between $\varepsilon$ and one, and its effects add up to a finite displacement inside the window, which a proof has to identify exactly.

We answer the question for even, uniformly convex laws with bounded Hessian that satisfy an isotropy condition on the quartic part. Let $h_\varepsilon$ start from a flat surface and solve
\begin{equation}
\partial_t h_\varepsilon=\tfrac12\Delta h_\varepsilon+\varepsilon^{-2}F(\varepsilon\nabla h_\varepsilon)+\beta\,\chi_\varepsilon*\xi,
 \qquad F(p)=\tfrac12|p|^2+P_4(p)+O(|p|^6),
\end{equation}
where $P_4$ is a homogeneous quartic polynomial, $\xi$ is space-time white noise and $\chi_\varepsilon(x)=\varepsilon^{-2}\chi(x/\varepsilon)$ for a fixed function $\chi$, the \emph{filter} of the noise. Choose $\beta$ so that quadratic growth would converge to the parameter $\vartheta$. Let $\Sigma$ be the covariance of the stationary slope of the linear equation with unit noise at $\varepsilon=1$, and let $D^4F(0):\Sigma$ be the matrix obtained by contracting two indices of the fourth derivative with $\Sigma$. If $\tfrac12D^4F(0):\Sigma=\kappa_*I$, then
\begin{equation}
h_\varepsilon(t,\cdot)-\mathbb E[h_\varepsilon(t,\cdot)]\ \Longrightarrow\ \mathscr H_t^{\theta'}(0)\quad(t>0),
 \qquad \theta'=\vartheta+8\pi\kappa_* .
 \label{eq:M2}
\end{equation}
For a radial filter the condition holds for every $F$ with fourfold symmetry. For instance, if $F(p)=\frac12|p|^2+c_4|p|^4$ near zero, the shift is $64\pi c_4\|\chi\|_{L^2}^2$. The limiting field is universal, and the growth law enters through the single number $\kappa_*$.

The paper has three main results.
\begin{enumerate}
\item \textbf{Nonlinear growth.} \cref{thm:mass} proves~\eqref{eq:M2} in a stronger form. The normalized exponentials and the heights converge jointly, for finitely many times and for measurable initial profiles that vary with $\varepsilon$.
\item \textbf{Endpoint law.} The critical field is too rough to have values at points. \cref{thm:endpoint} shows that differences of heights started from two profiles do have values, and expresses them through a random probability $\Pi_x$ attached to each fixed point $x$. \cref{thm:response} identifies $\Pi_x$ as the limiting response of the nonlinear equation to its initial surface.
\item \textbf{Signed and slowly decaying noise.} For the linear equation \cref{cor:signed} proves convergence for every integrable covariance of mass one, of either sign. \cref{cor:quadratic} gives the heights under one logarithmic moment, with an explicit tuning. This covers the spatially mollified equation discussed in~\cite[Remark~1.3]{BergerKPZ} and, for mollified Gaussian noise, the signed covariances of~\cite[Conjecture~1.17]{DHP}.
\end{enumerate}

\subsection{Origin of the shift}

A short calculation explains both the isotropy condition and the number $8\pi\kappa_*$. Work at the microscopic scale $\varepsilon=1$ and put $u=e^{\lambda h}$ with $\lambda$ close to one. By Itô's formula, up to a deterministic factor exponential in time,
\begin{equation}
du=\Big(\tfrac12\Delta u+\lambda u\big[F(p)-\tfrac\lambda2|p|^2\big]\Big)dt
 +\lambda\beta\,u\,dW^\chi,\qquad p=\nabla h .
 \label{eq:heur}
\end{equation}
Here $dW^\chi$ is the noise filtered by $\chi$. For $F(p)=|p|^2/2$ and $\lambda=1$ the bracket vanishes. In general, split the slope into a microscopic part and a small large-scale part, average over the first and expand the bracket in the second. The constant term changes the normalization only. The linear term vanishes since $F$ is even. The quadratic term is given by the mean Hessian. To leading order the microscopic slope is $\beta X$ with $X$ centered Gaussian of covariance $\Sigma$, so that
\begin{equation}
\mathbb E[D^2F(\beta X)]=I+\tfrac12\beta^2 D^4F(0):\Sigma+O(\beta^4).
\end{equation}
When $\tfrac12D^4F(0):\Sigma=\kappa_*I$, the choice $\lambda=1+\kappa_*\beta^2$ cancels the mean Hessian of the bracket to order $\beta^2$. The remaining equation is linear with noise variance
\begin{equation}
(\lambda\beta)^2=\beta^2+2\kappa_*\beta^4+O(\beta^6),\qquad
 2\kappa_*\beta^4\sim\frac{\pi}{\log^2(1/\varepsilon)}\cdot8\pi\kappa_* .
\end{equation}
In the critical window a change of $\beta^2$ by $\pi a/\log^2(1/\varepsilon)$ moves the parameter by $a$, which gives~\eqref{eq:M2}.

\begin{figure}[tbp]
\centering
\includegraphics{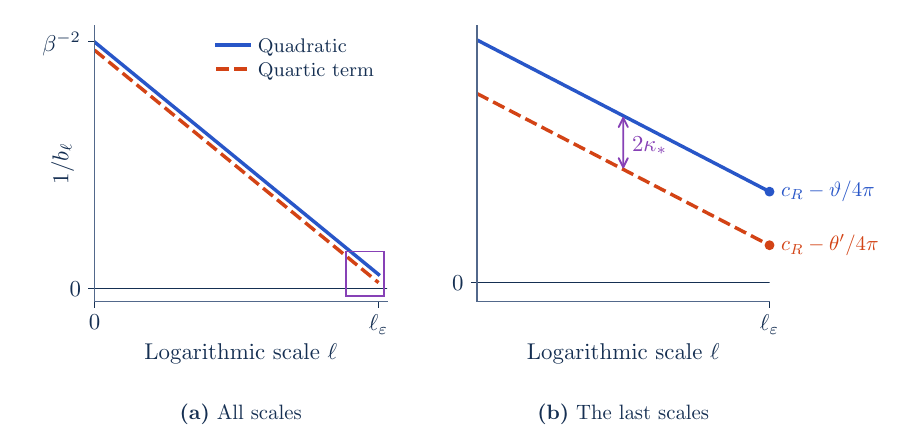}
\caption{A quartic term of relative size $\beta^2$ has an effect of order one at the macroscopic scale. Both panels show the leading-order inverse variance~\eqref{eq:running} for quadratic growth and for growth with a balanced quartic term, here with $\kappa_*>0$. In (a) the two lines are nearly equal compared with $\beta^{-2}$. Panel (b) enlarges the box in (a). The distance $2\kappa_*$ is now comparable to the values themselves, and the end points determine the parameters $\vartheta$ and $\theta'$. The constant $c_R=(\gamma-c_\chi)/(4\pi)$, with $c_\chi$ as in~\eqref{eq:M1}, depends only on the noise covariance.}\label{fig:shift}
\end{figure}

\cref{fig:shift} shows the same computation scale by scale. Two independent planar paths started at the same point meet after time $r\ge1$ with density close to $1/(4\pi r)$. In the second moment of the linear equation with noise variance $b$, each unit of logarithmic time therefore multiplies the interaction by $b/4\pi$. Summing the geometric series over repeated meetings up to time $e^\ell$ gives, to leading order, the effective variance $b_\ell$ with
\begin{equation}
\frac1{b_\ell}=\frac1b-\frac\ell{4\pi},\qquad 0\le\ell\le\ell_\varepsilon=2\log(1/\varepsilon).
 \label{eq:running}
\end{equation}
The quartic term replaces $\beta^2$ by $(\lambda\beta)^2$ and lowers $1/b$ by $2\kappa_*+O(\beta^2)$. This is negligible compared with $\beta^{-2}$ at the microscopic scale. The difference is the same at every $\ell$, and at $\ell_\varepsilon$, where $1/b_\ell$ is of order one, it moves the parameter by $4\pi\cdot2\kappa_*=8\pi\kappa_*$.

This calculation averages over a stationary Gaussian slope. The equation samples the slope along backward paths that depend on the surface and carry its random mass, over microscopic times of order $\varepsilon^{-2}$, which is exponential in $\beta^{-2}$. The main part of the proof shows that the average has the same value along these paths, with an error smaller than the width of the window.

\subsection{Equation and hypotheses}

Write $p_t$ for the Gaussian density of covariance $tI$ on $\mathbb R^2$ and $P_t$ for the heat semigroup. Our Fourier transform has phase $-ik\cdot x$. The noise is white in time. Its spatial covariance before rescaling satisfies
\begin{equation}
\begin{gathered} R\text{ real, even, positive definite},\quad \int R=1,\\
 \int |R(x)|\log(2+|x|)\,dx<\infty,\quad
 \int (1+|k|^{20})\widehat R(k)\,dk<\infty .\end{gathered}
 \label{eq:U0}
\end{equation}

The covariance may take negative values. Use its continuous representative. All constants below may depend on it. Positive definiteness implies $|R|\le S=R(0)$ and $\widehat R\ge0$, and the mass hypothesis gives $\widehat R(0)=1$. Fix a real filter $\chi\in L^2(\mathbb R^2)$ with $R=\chi*\check\chi$, $\check\chi(x)=\chi(-x)$. One choice is $\widehat\chi=\sqrt{\widehat R}$, and every choice lies in $H^{10}$ by the last condition in~\eqref{eq:U0}. All choices give the same Gaussian forcing law by the isometry for stochastic integrals, and this law is invariant under inversion.

Put $K_R=\|R\|_1$ and $\chi_\varepsilon(x)=\varepsilon^{-2}\chi(x/\varepsilon)$. Let $\xi$ be white noise in space and time. Fix $\vartheta\in\mathbb R$. With $L=\log(1/\varepsilon)$ and Euler's constant $\gamma$, take positive $\beta=\beta_\varepsilon$ satisfying, as $\varepsilon\downarrow0$,
\begin{equation}
\begin{aligned}
 c_\chi&=-2\log 2+2\gamma+2\iint R(x)R(y)\log|x-y|\,dx\,dy,\\
 \beta^2&=\frac{2\pi}L+\frac{\pi(\vartheta-\gamma+c_\chi)}{L^2}+o(L^{-2}).
 \end{aligned}\label{eq:M1}
\end{equation}

Let $F\colon\mathbb R^2\to\mathbb R$ be smooth and even, with bounded derivatives of all orders at least two. Assume the global Hessian bounds and the expansion at zero
\begin{equation}
0<\mu I\le D^2F\le\Lambda I,\qquad
 F(p)=|p|^2/2+P_4(p)+O(|p|^6).
 \label{eq:growth}
\end{equation}
Fix both bounds. For the homogeneous quartic $P_4$ impose the balance condition
\begin{equation}
\Sigma=\int\frac{k\otimes k}{|k|^2}|\widehat\chi(k)|^2\frac{dk}{(2\pi)^2},
 \qquad \tfrac12 D^4F(0):\Sigma=\kappa_* I,\label{eq:M1a}
\end{equation}
contracting the last two indices of the fourth derivative. For deterministic initial height $f$ we consider
\begin{equation}
\begin{aligned}
 \partial_t h_\varepsilon&=\tfrac12\Delta h_\varepsilon+
 \varepsilon^{-2}F(\varepsilon\nabla h_\varepsilon)
 +\beta\chi_\varepsilon*\xi-C_\varepsilon,\\
 h_\varepsilon(0,x)&=f(x),\qquad x\in\mathbb R^2 .
\end{aligned}
\label{eq:kpz}
\end{equation}

Here $C_\varepsilon$ is a deterministic velocity. It cancels when heights are centered by the mean of the flat solution, and we take it to be zero from now on. Throughout,
\begin{equation}
\lambda=1+\kappa_*\beta^2,\qquad \alpha=\lambda\beta,\qquad
 \theta'=\vartheta+8\pi\kappa_* .
\end{equation}

For $P_4=c_4|p|^4$ the contraction in~\eqref{eq:M1a} is $4c_4 S I+8c_4\Sigma$, giving $\kappa_*=8c_4S$ and the shift $64\pi c_4 S$ when $\Sigma=SI/2$. For diagonal $\Sigma$ any $P_4=\kappa_*\sum_i p_i^4/(12\Sigma_{ii})$ satisfies~\eqref{eq:M1a}.

We write $\mathscr Z_{s,t}^{\theta}(dy,dx)$ for the critical stochastic heat flow in the convention of~\cite[Remark~1.1]{BergerKPZ}. The first coordinate is the input. We abbreviate integration against $f(y)$ at $s=0$ by $\mathscr Z_t^{\theta}(f,dx)$. Sobolev spaces are based on $L^2$ and localized by smooth compact cutoffs.

\subsection{Convergence of masses and heights}

Let $g_\varepsilon,g$ be real deterministic Borel heights, taken up to null sets. Assume $g_\varepsilon\to g$ locally in measure. Write $J_f=e^{\Lambda f^+}+(f^-)^2$, $f^\pm=\max(\pm f,0)$. Require local uniform integrability of $J_{g_\varepsilon}$ and common constants $C,D<\infty$, $D\ge0$, such that
\begin{equation}
\int_{B(z,1)}J_{g_\varepsilon}(x)dx\le C(1+|z|)^D\qquad(z\in\mathbb R^2).
 \label{eq:ID1}
\end{equation}
These bounds hold for $g$ by local convergence and Fatou. They allow uniformly bounded profiles converging locally in measure and, for example, the fixed height $a_0\log(2+|x|)-b_0|x|^s$ with $b_0\ge0$, $s>0$. For measurable data the solution is the limit of those with truncated and mollified data, see \cref{sec:approximation}.

In macroscopic coordinates write $h^f$ for the solution of~\eqref{eq:kpz}, $m(t)=\mathbb E[e^{\lambda h^0(t,0)}]$, $U^f=e^{\lambda h^f}/m(t)$, and $Z^f$ for the linear Itô solution at amplitude $\alpha$ started from $e^{\lambda f}$. At each cutoff all profiles and both equations use the same noise. For $Y=U,Z$ let $Y_d^f(t)=P_dY^f(t-d)$, $0\le d<t$. Set
\begin{equation}
\mathsf h_d^f(t)=\lambda^{-1}\left(\log U_d^f(t)-\mathbb E[\log U_d^0(t,0)]\right).
\end{equation}
Thus $\mathsf h_0^f(t,x)=h^f(t,x)-\mathbb E[h^0(t,0)]$. For the quadratic law $F(p)=|p|^2/2$ we have $\lambda=1$. Itô's formula gives $m(t)=\exp(\beta^2 S t/(2\varepsilon^2))$ and $U^f=Z^f$ at every cutoff.

The limiting height is defined on the flow itself. For a Borel height $g$ with $J_g$ satisfying~\eqref{eq:ID1} and $t>0$, set
\begin{equation}
\mathscr H_t^{\theta'}(g)=\lim_{d\downarrow0}
 \left(\log P_d\mathscr Z_{t-d}^{\theta'}(e^g,\cdot)
 -\mathbb E\big[\log P_d\mathscr Z_{t-d}^{\theta'}(1,\cdot)\big]\right),
 \label{eq:Hdef}
\end{equation}
where the heat semigroup $P_d$ acts on the output coordinate and the limit is taken in probability in $H^{-a}_{\rm loc}(\mathbb R^2)$ for every $a>0$. It exists by \cref{sec:logflow} for bounded $g$ and by \cref{sec:identification} in general. For bounded continuous $g$ it is the process of~\cite[Theorem~1.2]{BergerKPZ}.

\numresult{Theorem}{thm:mass}{Mass and height}Assume~\eqref{eq:U0},~\eqref{eq:M1},~\eqref{eq:growth} and~\eqref{eq:M1a}. Let $g_\varepsilon\to g$ locally in measure, with $J_{g_\varepsilon}$ locally uniformly integrable and satisfying~\eqref{eq:ID1}. Jointly over every finite list of such profiles and strictly positive times, we have
\begin{equation}
\left(U^{g_\varepsilon}(t,x)dx,\ \mathsf h_0^{g_\varepsilon}(t)\right)
 \ \Longrightarrow \left(\mathscr Z_t^{\theta'}(e^g,dx),\ \mathscr H_t^{\theta'}(g)\right),
 \label{eq:ID2}
\end{equation}
where the mass measures carry the vague topology and the heights take values in $H^{-a}_{\rm loc}(\mathbb R^2)$ for every $a>0$. If each height is centered by its own expectation, the limit is $\mathscr H_t^{\theta'}(g)-\mathbb E[\mathscr H_t^{\theta'}(g)]$. For every $\psi\in C_c^\infty$,
\begin{equation}
\lim_{d\downarrow0}\limsup_{\varepsilon\downarrow0}
 \mathbb E[\|\psi(\mathsf h_0^{g_\varepsilon}(t)-\mathsf h_d^{g_\varepsilon}(t))\|_{H^{-a}}^2]=0 .
 \label{eq:ID3}
\end{equation}
The limit~\eqref{eq:ID3} also holds after centering each term individually.

\medskip
For $g_\varepsilon=g=0$ the second component is~\eqref{eq:M2}. The estimate~\eqref{eq:ID3} says that the height is determined by its averages over small macroscopic scales, uniformly in the cutoff.

\numresult{Remark}{rem:scope}{Scope of the hypotheses}(i) The balance condition~\eqref{eq:M1a} consists of two scalar equations for the quartic coefficients. \cref{prop:balance} describes all its solutions as the filter varies.

(ii) For a radial filter $\Sigma=SI/2$. With $\mathsf T=D^4F(0)$, condition~\eqref{eq:M1a} is then equivalent to
\begin{equation}
\mathsf T_{1111}=\mathsf T_{2222},\qquad \mathsf T_{1112}=-\mathsf T_{1222},
 \qquad\text{with}\quad \kappa_*=\tfrac S4(\mathsf T_{1111}+\mathsf T_{1122}).
 \label{eq:radial-balance}
\end{equation}
Both equations hold whenever $F$ is invariant under rotation by a right angle. Thus every even law with fourfold symmetry that satisfies~\eqref{eq:growth} is covered for every radial filter.

(iii) The law $|p|^2/2+c|p|^4$ satisfies~\eqref{eq:growth} after its quartic term is cut off at a fixed small slope, as in \cref{sec:balance}. The parameter $\theta'$ depends on $P_4$ alone, since microscopic slopes are of order $\beta$.

\subsection{The endpoint law}

Raising the initial surface everywhere by $a$ raises the final height by $a$. To measure where this response comes from, raise only a Borel set $A$. With the last $d$ units of evolution replaced by free diffusion, the limiting relative height is $\log(1+(e^a-1)\Pi_{d,x}(A))$, where
\begin{equation}
\Pi_{d,x}(dy)=
 \frac{\int p_d(x-z)\mathscr Z_{0,t-d}^{\theta'}(dy,dz)}
 {\iint p_d(x-z)\mathscr Z_{0,t-d}^{\theta'}(dy',dz)},
 \qquad 0<d<t .
\end{equation}
Its derivative at $a=0$ is the probability assigned to $A$. This is the law of the starting point of a polymer, a Brownian path weighted by the exponential of the noise along it, whose final point is averaged over a heat kernel of duration $d$ around $x$. As $d$ decreases, the numerator and the denominator both fluctuate on arbitrarily small scales. These fluctuations are common to the two masses and cancel in the ratio.

\numresult{Theorem}{thm:endpoint}{Endpoint probability}Fix $t>0$ and $\theta'\in\mathbb R$. There is a probability kernel $\Pi_x(dy)$, measurable in the limiting flow and $x$, such that $\Pi_{d,x}$ converges weakly in probability to $\Pi_x$ as $d\downarrow0$ at each deterministic $x$. For some $c_t>0$ the mean of $\int e^{c_t|y-x|^2}\Pi_x(dy)$ is finite and independent of $x$. For every $g$ as in~\eqref{eq:Hdef},
\begin{equation}
\mathscr H_t^{\theta'}(g)-\mathscr H_t^{\theta'}(0)
 =\log\int e^{g(y)}\Pi_{\cdot}(dy)
 \quad\text{in }L^2_{\rm loc}(\mathbb R^2)\text{ almost surely}.
 \label{eq:Pid}
\end{equation}

\numresult{Theorem}{thm:response}{Response to the initial height}Assume the hypotheses of \cref{thm:mass} and fix $t>0$.

(i) Jointly with~\eqref{eq:ID2},
\begin{equation}
h^{g_\varepsilon}(t,\cdot)-h^0(t,\cdot)
 \Longrightarrow \log\int e^{g(y)}\Pi_{\cdot}(dy)
 \quad\text{in strong }L^2_{\rm loc}.
\end{equation}

(ii) Let $f$ be a fixed smooth bounded profile with bounded derivatives. For $g_\varepsilon=f$ the convergence in (i) also holds at finite lists of fixed points. The derivative of $h^f(t,x)$ in the initial height is integration against a random probability, the law of the initial point of a diffusion that runs backward from $(t,x)$. Jointly at such a list these probabilities converge in distribution to $e^f\Pi_x/\Pi_x e^f$, in every finite Wasserstein order $p\ge1$. Here $\Pi_x\phi=\int\phi\,d\Pi_x$.

\medskip
The flat height in~\eqref{eq:Pid} is a distribution, and all dependence on the initial surface is contained in the kernel $\Pi_x$.

\subsection{Two consequences for the linear equation}

For $F(p)=|p|^2/2$ the height is the logarithm of a linear equation, and the hypotheses on the covariance can be relaxed. \cref{thm:linear} requires only
\begin{equation}
\chi\in L^2(\mathbb R^2;\mathbb R),\qquad
 R=\chi*\check\chi\in L^1(\mathbb R^2),\qquad \int R=1.
 \label{eq:F1}
\end{equation}

\numresult{Corollary}{cor:quadratic}{Quadratic growth with mollified noise}Let $F(p)=|p|^2/2$. Assume~\eqref{eq:F1}, $\int|R(x)|\log(2+|x|)\,dx<\infty$ and~\eqref{eq:M1}. Interpret~\eqref{eq:kpz} through the logarithm of the linear Itô solution. If $g_\varepsilon\to g$ locally in measure with a common bound on $\|g_\varepsilon\|_\infty$, then at finite lists of positive times
\begin{equation}
h^{g_\varepsilon}(t,\cdot)-\mathbb E[h^0(t,0)]
 \Longrightarrow\mathscr H_t^{\vartheta}(g)
 \quad\text{in }H^{-a}_{\rm loc}(\mathbb R^2),\ a>0.
\end{equation}

\noindent\textit{Proof.} Here $\lambda=1$. Apply \cref{thm:linear}, in particular~\eqref{eq:F3}, with noise variance $b=\beta^2$ and parameter $\eta=\vartheta-\gamma$. Its condition~\eqref{eq:F2} is then~\eqref{eq:M1}. \hfill\(\square\)

Berger et al.~\cite[Theorem~1.2]{BergerKPZ} obtain the critical height from Gaussian directed polymers on the lattice, and their Remark~1.3 describes the mollified equation as an expected extension. Like their proof, \cref{prop:logs} below compares normalized endpoint distributions at successive scales. It applies to every positive field that solves the linear equation up to a small adapted error, which includes nonlinear growth.

\numresult{Corollary}{cor:signed}{Integrable covariances}Let $Z^\varepsilon_{s,t}(dy,dx)$ be the kernel measures of the linear equation with generator $\Delta/2$ and noise $\sqrt b\,\chi_\varepsilon*\xi$. Assume~\eqref{eq:F1}, and let $b=b_\varepsilon>0$ satisfy the scalar condition~\eqref{eq:F4} with a parameter $\eta\in\mathbb R$. Then these measures converge to $\mathscr Z^{\theta'}$, $\theta'=\eta+\gamma$, jointly in law over finite lists of time intervals.

\noindent\textit{Proof.} This is the first assertion of \cref{thm:linear}. \hfill\(\square\)

Drillick, Hou and Parekh~\cite[Theorems~1.9 and 1.15]{DHP} prove convergence for a wide class of linear flows whose covariances are nonnegative with uniformly compact support. Their Conjecture~1.17 predicts the same conclusion for signed covariances of exponential decay. \cref{cor:signed} proves this for spatially mollified Gaussian noise, with integrability of $R$ in place of exponential decay.

\subsection{Relation to earlier work}

\cref{tab:compare} compares our results with the known limit theorems in the critical window. Two features are new. The noise covariance may change sign, and in \cref{thm:mass} the evolution before the limit is nonlinear, so its kernels do not compose over successive time intervals. In all other rows of the table the kernels before the limit satisfy the Chapman--Kolmogorov identity.

\begin{table}[!htbp]
\caption{Limit theorems inside the critical window in two dimensions. The last three rows are proved here.}\label{tab:compare}
\centering
\renewcommand{\arraystretch}{1.2}
\small
\begin{tabular*}{\linewidth}{@{\extracolsep{\fill}}>{\raggedright\arraybackslash}p{0.22\linewidth}>{\raggedright\arraybackslash}p{0.24\linewidth}>{\raggedright\arraybackslash}p{0.30\linewidth}>{\raggedright\arraybackslash}p{0.14\linewidth}@{}}
\toprule
Source & Evolution & Spatial covariance & Limit\\
\midrule
Caravenna et al.~\cite{CSZflow} & Directed polymers & Independent sites & Flow\\
Tsai~\cite{Tsaiflow} & Linear heat equation & Mollified white noise & Flow\\
Drillick et al.~\cite{DHP} & Linear stochastic flows & Nonnegative, compact support & Flow\\
Surendranath~\cite{Sur} & Lattice polymers & Nonnegative, finite $\log^2$ moment & Flow\\
Berger et al.~\cite{BergerKPZ} & Directed polymers & Independent sites & Height\\
\midrule
\cref{thm:mass} & Nonlinear growth $F$ & Signed, \eqref{eq:U0} & Flow and height\\
\cref{cor:quadratic} & Quadratic growth & Signed, log moment & Height\\
\cref{cor:signed} & Linear heat equation & Signed, integrable & Flow\\
\bottomrule
\end{tabular*}
\end{table}

\textbf{Inside the critical window.} The limiting covariance was computed in~\cite{BC,CSZDickman}, and the third and higher moments were obtained in~\cite{CSZthird,GQT}. The flow was constructed in~\cite{CSZflow} and characterized by moments and independence in~\cite{Tsaiflow}. It is singular with respect to Lebesgue measure and differs from Gaussian multiplicative chaos~\cite{CSZsing,CSZGMC}. Moments on shrinking balls are studied in~\cite{LZ}, and lattice polymers in a spatially correlated Brownian environment in~\cite{Sur}. Models without the Chapman--Kolmogorov identity are listed among the open problems in~\cite[Section~1.6]{DHP}. The exponential of a height with a quartic growth term is one, and \cref{thm:mass} proves its convergence.

\textbf{Outside the window.} Below the critical value the fluctuations are Gaussian. Tightness, Edwards--Wilkinson limits~\cite{EW}, general initial data and logarithmic limits are treated in~\cite{CSZmarginal,CDKPZ,GuKPZ,CSZEW,NN,CDCLT}, nonlinear multiplicative noise in~\cite{DGnonlinear,DGEW}, and the approach to the transition in~\cite{CCR}. The anisotropic equation with an indefinite quadratic part and the stochastic Burgers equation have Gaussian limits at weak coupling~\cite{CET,CGT}. In one dimension the equation is subcritical, and regularity structures or renormalization reduce universality to finitely many local quantities~\cite{HQuniversality,HXuniversality,Kup}. At criticality all scales contribute equally. Surveys are~\cite{Zygreview,CSZicm}.

\textbf{The endpoint law.} Clark and Mian~\cite[Theorems~2.10 and 2.13]{CM} construct a measure on polymer paths whose endpoint projection gives the flow. Its disintegration determines a conditional law at almost every point of the random marginal, while a point $x$ fixed before the noise has zero mass almost surely. Berger et al.~\cite[(9.2)--(9.3)]{BergerKPZ} consider the same normalized laws at positive smoothing and use their averages over $x$ to show that the critical height is non-Gaussian~\cite[Lemmas~9.4--9.7]{BergerKPZ}. \cref{thm:endpoint} removes the smoothing at each fixed $x$, through a quantitative cancellation~\eqref{eq:Q1} of the local factor common to all inputs found in~\cite[Remark~4.7, Lemma~5.3 and (5.12)]{BergerKPZ}.

\textbf{Point interactions.} The linear part uses the characterization in~\cite{Tsaiflow} and a reference semigroup from~\cite{STdelta}. For planar point interactions see~\cite{DRdelta,GHdelta}. Norm resolvent convergence for signed potentials with a positive spatial power moment is proved in~\cite[Theorem~1.1]{GHdelta}. \cref{sec:resolvents} proves strong resolvent convergence for integrable $R$ under the scalar tuning~\eqref{eq:F4}.

\subsection{Ideas of the proof}

\textbf{Reduction to a first variation.} Let $U$ be the exponential $e^{\lambda h}$ divided by its mean, in microscopic coordinates. Its derivative in the noise is transported by the backward diffusion with drift $DF(\nabla h)$, whose transition kernel we denote by $K_{s,t}$. The error in the linear equation for $U$ is a stochastic integral. Its second moment is the integral over $s$ of the squared distance, smoothed by the filter, between the conditional kernel $\mathbb E[U_tK_{s,t}\mid\mathcal F_s]$ and $U_s$ times the heat kernel, see~\eqref{eq:M7}. It remains to show that a backward path, weighted by its mass, is close to Brownian motion.

\textbf{Slopes along the path.} The weight and the path favor atypical noise. We show in \cref{sec:2} that the slope along the path nevertheless has size $\beta$ at every time. A finite expansion in Wick diagrams describes the slope after a flat start, and resampling the noise of a recent interval transfers this description to the position of the path.

\textbf{Cutting the path.} \cref{sec:3} cuts a path of duration $r$ at an intermediate time and compares the two parts with independent pieces. The error per cut is $\beta^{2+1/15}$. The balance condition enters here, through the average of the fluctuating Hessian over a recent time interval.

\textbf{The variance at critical precision.} By~\eqref{eq:running} each doubling of the time contributes equally, and there are of order $\beta^{-2}$ doublings. The critical window therefore requires the variance of the path displacement with a relative error smaller than $\beta^2$, while the errors of single cuts add up to $\beta^{1/15}$ over all doublings. \cref{prop:variance} obtains this precision in two steps. Entropy telescopes over the doublings and bounds the total deviation of the drift from its linear part. A change of frame that removes a constant initial slope turns this into a bound on the variance.

\textbf{Signed collisions.} The covariance enters the limit through its mass $\int R=1$. Replacing $R$ by $|R|$ would enlarge this coefficient and leave the critical window. \cref{sec:collisions} smooths the conditional kernels at the scale of the noise and compares each signed collision with exact coincidence before any absolute value is taken. This bounds the third moment of $U$ up to macroscopic times.

\textbf{The linear flow, the logarithm and the initial data.} \cref{sec:5} identifies the linear limit and passes to logarithms by comparing endpoint distributions at successive smoothing scales. Fluctuations near the observation point enter all solutions through the same factor. After centering it averages out in space, which gives convergence of the heights. Between two solutions on the same noise it cancels, which gives \cref{thm:endpoint}.

\subsection{Open problems}

\numresult{Remark}{rem:extensions}{Trace-free contractions}For a general even law write
\begin{equation}
\tfrac12D^4F(0):\Sigma=\kappa_*I+A_0,\qquad \operatorname{tr}A_0=0 .
\end{equation}
\cref{thm:mass} treats $A_0=0$, where a scalar change of the exponential rate absorbs the second-order correction. For $A_0\ne0$ the mean Hessian has a trace-free part of order $\beta^2$ at each of the order $\beta^{-2}$ logarithmic scales between $\varepsilon$ and one, so its formal total effect is of order one.

\emph{Problem 1.} Let $F$ satisfy~\eqref{eq:growth} with $A_0\ne0$ and let $\beta$ satisfy~\eqref{eq:M1}. Determine whether the centered flat heights $h_\varepsilon-\mathbb E[h_\varepsilon]$ converge, and whether the limit is $\mathscr H^{\theta''}(0)$ for some $\theta''=\theta''(\vartheta,\kappa_*,A_0)$.

\emph{Problem 2.} Prove \cref{thm:mass} for laws with unbounded Hessian, such as $F(p)=\frac12|p|^2+c|p|^4$ with $c>0$, and for laws that are convex only near zero. The parameter $\theta'$ depends on $F$ through $P_4$, which is defined in both cases.

\emph{Problem 3.} Identify the limit in the critical window of the equation $\partial_tu=\frac12\Delta u+\beta\sigma(u)\xi$ with nonlinear $\sigma$, a question raised in~\cite[Section~1.6]{DHP}.

\subsection{Organization}

\cref{sec:prelim} fixes the notation and solves the balance condition. \crefrange{sec:2}{sec:4} treat flat data: the slopes along the path in \cref{sec:2}, the cut in \cref{sec:3}, and the variance and the collisions in \cref{sec:4}. \cref{sec:5} treats the linear equation, \cref{sec:6} proves \cref{thm:mass}, and \cref{sec:7} proves \cref{thm:endpoint,thm:response}.

\section{Preliminaries}\label{sec:prelim}

\subsection{Order of the estimates and notation}

\textbf{Terminology.} We write $A\lesssim B$ if $A\le CB$, and say that a step \emph{costs} $B$ if the error it makes is $O(B)$. Constants $C,c$ may change from line to line. For a random variable $\|\cdot\|_q$ is the norm of $L^q(\Omega)$, and for a function of space it is the norm of $L^q(\mathbb R^2)$. Put $L_0=1+|\log\beta|$. A quantity is \emph{polynomial} if it is bounded by a fixed power of $\beta^{-1}$, and an event is \emph{negligible} if its probability is $O_j(\beta^j)$ for every fixed $j$.

A \emph{flat restart} at time $a$ is the solution started from height zero at time $a$ in the same noise, and $t-a$ is its \emph{age} at time $t$. Noise is \emph{fresh} if it is independent of the past up to the time under consideration, and a fresh slope is a slope computed from fresh noise by a flat restart. A \emph{tilt} is a change of measure with density proportional to the exponential $e^{bH_t(x)}$ of the height $H$ at a point $(t,x)$. The \emph{selected point} at an earlier time $s$ is the position at time $s$ of the backward path from $(t,x)$ under the tilted law. To \emph{resample} the noise on a time interval is to replace it by an independent copy.

\textbf{Logical order.} In \crefrange{sec:2}{sec:4} each statement uses only earlier ones in the following order.
\begin{enumerate}
\item \cref{prop:fresh,prop:tilt} describe the slope, with no moment assumption.
\item From here on assume the provisional second-moment bound~\eqref{eq:A1}. \cref{prop:cylinder} and \cref{lem:delayed,lem:local} yield \cref{prop:late}.
\item \cref{prop:cut}(ii) gives the displacement comparison~\eqref{eq:E2b}, hence \cref{prop:eighth,prop:variance,prop:density}.
\item \cref{prop:density} verifies the density hypothesis of \cref{prop:cut}(i), which enters \cref{lem:interp}, \cref{prop:coincidence} and \cref{cor:third}.
\item \cref{lem:stability}, whose constants do not involve the provisional bound, removes~\eqref{eq:A1} in \cref{prop:removal}.
\end{enumerate}
From \cref{sec:5} on these results are available without assumption.

\textbf{Notation.} \cref{tab:notation} lists the principal symbols, followed by the letters whose meaning depends on their index or on the section. Further local values are declared where they occur.

\begin{table}[!htbp]
\caption{Global symbols, and letters whose meaning depends on the context.}\label{tab:notation}
\centering
\renewcommand{\arraystretch}{1.2}
\begin{tabular*}{\linewidth}{@{\extracolsep{\fill}}lp{0.76\linewidth}@{}}
\toprule
Symbol & Meaning\\
\midrule
$R,S,K_R$ & Spatial covariance, $S=R(0)$ and $K_R=\|R\|_1$\\
$\lambda,\alpha,\kappa_*$ & $\lambda=1+\kappa_*\beta^2$, $\alpha=\lambda\beta$, and $\kappa_*$ from~\eqref{eq:M1a}\\
$L,B$ & $L=\log(1/\varepsilon)$ and $B=2L$\\
$L_0,L_{\rm bl}$ & $L_0=1+|\log\beta|$, and the corrector length $L_{\rm bl}=\beta^{-1/4}$\\
$N,T_0$ & Microscopic horizon $N=T_0\varepsilon^{-2}$, so $\log N=B+\log T_0$\\
$\vartheta,\eta,\theta'$ & Flow parameters, $\theta'=\eta+\gamma$. Under~\eqref{eq:M1}, $\eta=\vartheta-\gamma+8\pi\kappa_*$\\
$p_t,P_t$ & Heat density and heat semigroup\\
$h,\mathsf h_d$ & Macroscopic height, and its centered version at smoothing $d$\\
$H,U,M_t,K_{s,t}$ & Microscopic height, normalized mass, flat mean and backward transition\\
$\Gamma^x_{s,t},q_t$ & Conditional and averaged mass-weighted transitions\\
$\Pi_{d,x},\Pi_x$ & Endpoint probabilities at smoothing $d$ and at smoothing zero\\
$\varrho,\widetilde\varrho$ & Joint densities of noise and selected point before and after resampling\\
$\mathcal R$ & A remainder, specified in each statement\\
\midrule
$p$ & Slope $\nabla H$ when written with a space-time argument, and otherwise a H\"older exponent\\
$P$ & A delay exponent when written $P_*,P_0,P_{\rm dy}$ in \cref{tab:constants}. The flat transition across the initial layer in \cref{sec:layer}, where $Q=q_r^x$. In \crefrange{sec:likelihood}{sec:shear} the letters $P,P_0,Q$ are path laws\\
$\rho$ & The scale of a heat edge in \cref{sec:flat}, a contraction factor in \cref{sec:cylinders}, the law of the fresh noise and the point $z$ in \crefrange{sec:layer}{sec:eighth}, and $(1+r)^{-1/2}$ in \cref{sec:spatial,sec:collisions}\\
$\theta$ & The parameter of the flow in \cref{sec:1,sec:5,sec:6,sec:7}, a time cutoff in \cref{sec:3}, an initial slope in \cref{sec:shear}, and an interpolation exponent in \cref{sec:spatial,sec:collisions}\\
$\gamma,\kappa$ & Euler's constant, and the balance constant when written $\kappa_*$. In \cref{sec:cylinders} $\gamma$ is a contraction factor, and $\kappa$ without a star is an auxiliary constant declared where it occurs\\
$b$ & The drift $DF(\nabla H)$, a tilt exponent in \crefrange{sec:tilt}{sec:extend}, the right end of a time block in \cref{sec:3}, and the noise variance in \cref{sec:stability,sec:5}\\
$q$ & An exponent, the averaged transition when written $q_t$, and the forcing difference~\eqref{eq:A4} in \cref{sec:cylinders}\\
$X$ & A backward path $X_s$. In \crefrange{sec:flat}{sec:remainder} and \cref{lem:local}, the free slope with unit noise\\
$D$ & A polynomial degree in \cref{sec:2,sec:3}, a displacement variance when written $D_t$, and the gap operator~\eqref{eq:F7} in \cref{sec:5}\\
$S$ & The number $R(0)$, and the moment $S_j(n)=\sup_{v\le n}\|U_v(0)\|_j$ when written with an index\\
$M$ & The flat mean when written with a time subscript, the envelope~\eqref{eq:S.2} when written $M_z^*$, and otherwise a truncation level or a moment bound\\
$\delta$ & A margin in~\eqref{eq:A2}, and $1/12$ in \crefrange{sec:likelihood}{sec:shear}. The fixed parameter $\delta_0$ of~\eqref{eq:margins} determines the exponents $a,q,\ell,k,m$ of \cref{sec:layer}\\
\bottomrule
\end{tabular*}
\end{table}

\subsection{Which anisotropies can be balanced?}\label{sec:balance}

Write $\mathsf T=D^4F(0)$ and $(a,b,c,d,e)=(\mathsf T_{1111},\mathsf T_{1112},\mathsf T_{1122},\mathsf T_{1222},\mathsf T_{2222})$.

\numresult{Proposition}{prop:balance}{Balance criterion}For fixed $S>0$ write
\begin{equation}
\Sigma=\frac S2\begin{pmatrix}1+x&y\\ y&1-x\end{pmatrix}.
\end{equation}
There exists a real smooth compactly supported probability filter with this $S$ satisfying~\eqref{eq:M1a} for the prescribed $\mathsf T$ if and only if the system
\begin{equation}
\begin{pmatrix}a-2c+e&2(b-d)\\ b-d&2c\end{pmatrix}
 \binom{x}{y}=-\binom{a-e}{b+d}
 \label{eq:U1}
\end{equation}
is consistent and its minimum Euclidean norm solution has norm strictly less than one. The attainable pairs $(x,y)$ are exactly the solutions in the open unit disk. For each such pair,
\begin{equation}
\kappa_*=\frac S4\big(a+c+(a-c)x+2by\big).
 \label{eq:U2}
\end{equation}
The same description holds for the class of all covariances in~\eqref{eq:U0}.

\noindent\textit{Proof.} To prove necessity, take the trace in the defining integral for $\Sigma$. A nonzero $L^2$ spectrum cannot be supported on a line, so $\Sigma$ is positive definite. The two equations in~\eqref{eq:U1} are respectively equality of the diagonal entries and vanishing of the off-diagonal entry of $\mathsf T:\Sigma$. The formula follows from its first entry and the factor $1/2$.

For sufficiency start with any radial smooth compactly supported probability $\chi_0$ with $S_0=\|\chi_0\|_2^2$. For $A=O\,\operatorname{diag}(s_1,s_2)$, $O$ orthogonal, take $\chi_A(z)=|\det A|^{-1}\chi_0(A^{-1}z)$. Then
\begin{equation}
S=S_0/(s_1s_2),\qquad
 \Sigma=S O\operatorname{diag}\left(\frac{s_2}{s_1+s_2},\frac{s_1}{s_1+s_2}\right)O^\top.
 \label{eq:U3}
\end{equation}
Indeed set $k=A^{-\top}q$ in the slope integral. The mixed term vanishes by reflection, and the first angular fraction is
\begin{equation}
\frac2\pi\int_0^\infty
 \frac{du}{(1+u^2)(1+(s_1/s_2)^2u^2)}=\frac{s_2}{s_1+s_2}
\end{equation}
by partial fractions and continuity at equality. Choose the ratio, product and axes from the prescribed eigenvalues, $S$ and eigenvectors. The same calculation works for radial $L^2$ spectral square roots. This proves sufficiency and includes singular coefficient matrices in~\eqref{eq:U1}. \hfill\(\square\)

At $x=y=0$ the system~\eqref{eq:U1} reads $a=e$, $b=-d$, and~\eqref{eq:U2} gives $\kappa_*=S(a+c)/4$. This is~\eqref{eq:radial-balance}. The rotation $(p_1,p_2)\mapsto(-p_2,p_1)$ exchanges $a$ with $e$ and $b$ with $-d$, so both equations follow from fourfold symmetry.

\begin{figure}[tbp]
\centering
\includegraphics{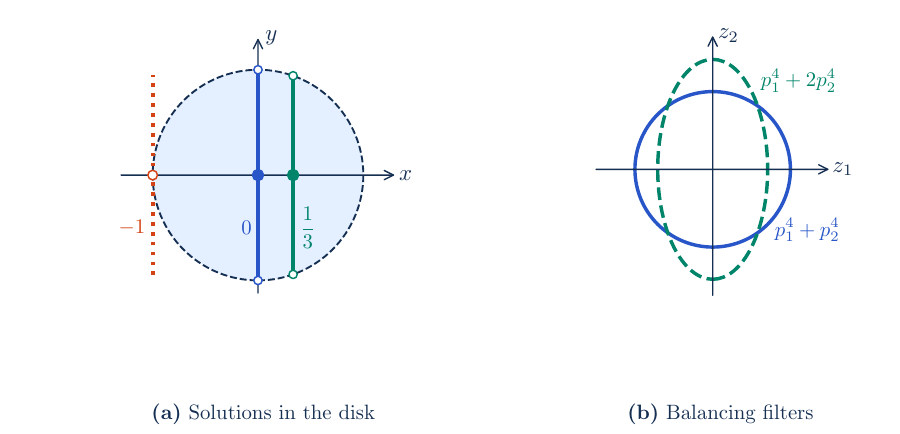}
\caption{An anisotropic quartic is balanced by an anisotropic filter. In (a) the covariances $\Sigma$ with given $S$ form the open disk. The solutions of~\eqref{eq:U1} for $p_1^4+p_2^4$, $p_1^4+2p_2^4$ and $p_1^4$ lie on the lines $x=0$, $x=1/3$ and $x=-1$. The last line touches the disk only at its boundary. Dots mark the diagonal choices. Panel (b) shows a level set of a corresponding filter $\chi_A$ for the first two quartics, with axis ratios $s_2/s_1=1$ and $2$.}\label{fig:balance}
\end{figure}

For $P_4=c_0(p_1^4+\nu p_2^4)$ with $c_0\ne0$ and $\nu\ge0$ the system~\eqref{eq:U1} reduces to $x=(\nu-1)/(\nu+1)$, with $y$ free. \cref{fig:balance} shows three cases. For $\nu=2$ the growth law is stiffer in the second direction. The diagonal choice $\Sigma=S\,\operatorname{diag}(2/3,1/3)$ compensates by making slopes in this direction smaller, which by~\eqref{eq:U3} means a filter stretched along the second axis. Then~\eqref{eq:U2} gives $\kappa_*=8Sc_0$. Multiplying the quartic by $\varphi(p/r)$, with $\varphi\in C_c^\infty$ even and equal to one near zero, changes the Hessian of the quadratic law by $O_\varphi(|c_0|r^2)$. Thus~\eqref{eq:growth} holds for sufficiently small fixed $r>0$. For $\nu=0$ the solutions $x=-1$ miss the open disk. A pure $p_1^4$ term cannot be balanced by any filter, since this would require $\Sigma_{11}=0$.

\subsection{Signed examples}\label{sec:examples}

\textbf{A Gaussian family.} For $a\ge0$ let $R^{[a]}=p_1-a\Delta p_1$. Its spectral density is $(1+a|k|^2)e^{-|k|^2/2}$, and $S=(1+2a)/(2\pi)$. For $a>0$ the covariance is negative outside the circle of radius $\sqrt{2+1/a}$. If $X,Y$ are independent centered Gaussians of covariances $sI,uI$, then $|X-Y|^2/(2(s+u))$ is exponential of mean one, so $\mathbb E[\log|X-Y|]=\frac12\{\log(2(s+u))-\gamma\}$. Applying $(1-2a\partial_s)(1-2a\partial_u)$ at $s=u=1$ gives
\begin{equation}
c_\chi=\gamma-2a-a^2 .
 \label{eq:N1}
\end{equation}
With the radial quartic $P_4=c_4|p|^4$ the nonlinear shift is $64\pi c_4S=32c_4(1+2a)$. For the step profile $g=b_0\mathbf1_{\{y_1>0\}}$ the relative height in~\eqref{eq:Pid} is $\log(1+(e^{b_0}-1)\Pi_x\{y_1>0\})$.

\begin{figure}[tbp]
\centering
\includegraphics{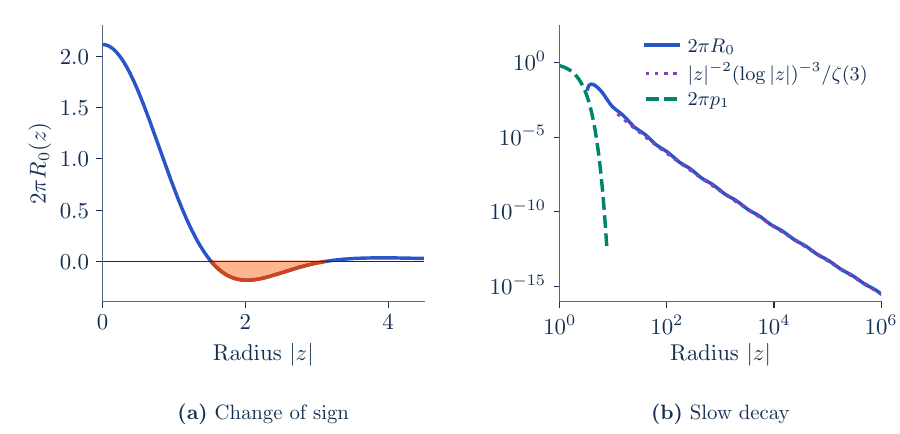}
\caption{The covariance $R_0$ changes sign and decays slowly. Panel (a) shows it near the origin, with the negative part shaded. Panel (b) shows its tail for $|z|\ge3.3$, where $R_0$ is positive, together with the order of decay and a Gaussian covariance. This covariance satisfies~\eqref{eq:U0}.}\label{fig:covariance}
\end{figure}

\textbf{Slow decay.} Let $w_n=n^{-3}/\sum_{j\ge1}j^{-3}$, and set
\begin{equation}
R_0=\sum_{n\ge1}w_n p_{\exp(2n)}-\Delta p_1 .
\end{equation}
It has mass one. Its spectrum is a positive mixture of Gaussians plus $|k|^2e^{-|k|^2/2}$, so the spectral condition holds. At $|z|=2$ the mixture is at most $e^{-2}/(2\pi)$ while $-\Delta p_1=-2e^{-2}/(2\pi)$, so $R_0$ changes sign, as \cref{fig:covariance}(a) shows. For large $|z|$ the terms with $e^n$ comparable to $|z|$ dominate, and $R_0(z)$ is of order $|z|^{-2}(\log|z|)^{-3}$. Since $\int_2^\infty(\log r)^{-2}\,dr/r<\infty$, the logarithmic moment of $R_0$ is finite, while every positive power moment diverges.

\subsection{Inverse moments}

We use the stochastic integral convention of~\cite{Walsh} and Gaussian chaos estimates as in~\cite{Janson}. Convexity in the noise bounds negative moments of a mass by its second moment. A \emph{Gaussian slice} of a functional of the noise is its restriction to finitely many Gaussian coordinates, with the others held fixed. At a fixed cutoff the height is convex on every Gaussian slice, since the proof of \cref{lem:wellposed} represents it as a supremum of affine functionals of the noise. By Hölder, the logarithm of an integral of the masses $e^{\lambda h}$ against a positive deterministic measure is then convex as well. The linear solution has this property by its Brownian representation.

\numresult{Lemma}{lem:inverse}{Inverse moments}Let $G$ be a standard Gaussian vector in $\mathbb R^n$ and let $F_0\colon\mathbb R^n\to\mathbb R$ be convex with $\mathbb E[e^{F_0(G)}]=1$ and $\mathbb E[e^{2F_0(G)}]<\infty$. Then $\mathbb E[e^{-pF_0(G)}]\le(\mathbb E[e^{2F_0(G)}])^{p(p+1)/2}$ for every $p>0$. Consequently, if $M$ is a positive functional of the Gaussian noise with $\mathbb E[M]=1$ and $\mathbb E[M^2]<\infty$, and $\log M$ is convex on Gaussian slices, then
\begin{equation}
\mathbb E[M^{-p}]\le(\mathbb E[M^2])^{p(p+1)/2},\qquad p>0. \label{eq:I1}
\end{equation}

The convexity of $q\mapsto q^{-1}\log\mathbb E[e^{qF_0(G)}]$ is due to Chen~\cite[Theorem~1]{Chen}. Under exponential moments of every order the finite-dimensional bound is~\cite[Lemma~3.2]{BergerKPZ}. The proof below, by a control representation, needs only a second moment of $M$.

\noindent\textit{Proof.} Steps~1--3 assume that $F_0$ is convex and Lipschitz with $\mathbb E[e^{F_0(G)}]=1$. Put $\Phi_0(q)=q^{-1}\log\mathbb E[e^{qF_0(G)}]$ for $q\ne0$.

\step{Step 1. Control representation.}For $q\ne0$ let
\begin{equation}
u_q(t,x)=q^{-1}\log\mathbb E[e^{qF_0(x+\sqrt tG)}] .
\end{equation}
Then $\partial_tu_q=\frac12\Delta u_q+\frac q2|\nabla u_q|^2$, $u_q(0,\cdot)=F_0$ and $|\nabla u_q|\le\operatorname{Lip}(F_0)$. Let $B$ be a Brownian motion in $\mathbb R^n$ started at zero, $v$ a bounded adapted control and $Y_s=B_s+\int_0^sv_r\,dr$. Itô's formula for $u_q(1-s,Y_s)$ gives
\begin{equation}
\mathbb E[F_0(Y_1)]-\Phi_0(q)
 =\mathbb E\int_0^1\Big(v_s\cdot\nabla u_q-\frac q2|\nabla u_q|^2\Big)(1-s,Y_s)\,ds .
\end{equation}
The integrand is at most $|v_s|^2/(2q)$ for $q>0$ and at least $-|v_s|^2/(2|q|)$ for $q<0$, with equality when $v_s=q\nabla u_q(1-s,Y_s)$. This feedback is bounded, and it is Lipschitz in space with constant $O((1-s)^{-1/2})$, which is integrable. Hence the corresponding $Y$ exists and
\begin{equation}
\begin{aligned}
 \Phi_0(q)&=\sup_v\mathbb E\Big[F_0\Big(B_1+\int_0^1v_s\,ds\Big)-\frac1{2q}\int_0^1|v_s|^2ds\Big]&&(q>0),\\
 \Phi_0(q)&=\inf_v\mathbb E\Big[F_0\Big(B_1+\int_0^1v_s\,ds\Big)+\frac1{2|q|}\int_0^1|v_s|^2ds\Big]&&(q<0).
 \end{aligned}\label{eq:I2}
\end{equation}

\step{Step 2. Convexity on each half-line.}For $q>0$ substitute $v=qw$ in~\eqref{eq:I2}. For each fixed $w$ the expectation of $F_0(B_1+q\int_0^1w_s\,ds)-\frac q2\int_0^1|w_s|^2ds$ is convex in $q$, so $\Phi_0$ is a supremum of convex functions on $(0,\infty)$. For $q<0$ the function $(q,v)\mapsto|v|^2/(2|q|)$ is jointly convex, as a perspective of the square. The functional in the second line of~\eqref{eq:I2} is therefore jointly convex in $(q,v)$, and its infimum over $v$ is convex on $(-\infty,0)$.

\step{Step 3. The bound for Lipschitz $F_0$.}Expansion at $q=0$ extends $\Phi_0$ by $\Phi_0(0)=\mathbb E[F_0]$ to a differentiable function with $\Phi_0'(0)=\frac12\operatorname{Var}[F_0]$. Convexity on each closed half-line gives
\begin{equation}
\Phi_0(q)\ge\mathbb E[F_0]+\tfrac q2\operatorname{Var}[F_0]\quad(q\in\mathbb R),\qquad
 \Phi_0(1)\le\tfrac12\big(\Phi_0(0)+\Phi_0(2)\big).
\end{equation}
Since $\Phi_0(1)=0$, the first bound at $q=1$ gives $\operatorname{Var}[F_0]\le-2\mathbb E[F_0]$, and the second gives $-\mathbb E[F_0]\le\frac12\log\mathbb E[e^{2F_0}]$. At $q=-p$ the first bound yields
\begin{equation}
\begin{aligned}
 \log\mathbb E[e^{-pF_0}]&\le-p\,\mathbb E[F_0]+\tfrac{p^2}2\operatorname{Var}[F_0]\\
 &\le-p(p+1)\mathbb E[F_0]\le\tfrac{p(p+1)}2\log\mathbb E[e^{2F_0}] .
 \end{aligned}
\end{equation}

\step{Step 4. Reduction to Lipschitz functions.}Take jointly measurable continuous slice versions by limits of local averages in the finite coordinates, using Fubini for spatial parameters. Condition on increasing finite sets of coordinates generating the noise. Hölder preserves log convexity on integrating over the others or averaging in space. The finite domain is convex of full measure, hence the whole space.

Approximate the logarithm from below by increasing finite maxima of supporting affine functions, normalizing each exponential by its mean. These maxima are convex and Lipschitz, so Step~3 applies to them. The same approximation proves the first assertion. Monotone convergence for the first two moments and Fatou for the inverse moment give~\eqref{eq:I1} for each projection. Conditional Jensen bounds the projected second moment by $\mathbb E[M^2]$. Martingale convergence and Fatou remove the projection. \hfill\(\square\)

In particular, if $\mathbb E[M^2]\le A$, then $\|\log M\|_p\le C_p(1+\log A)$ by integrating the tail bound $\min(1,(1+A)e^{-u})$ from \cref{lem:inverse} at exponent one.

\subsection{Analytic inputs for the filter}\label{sec:filter}

Let $W$ be a cylindrical Brownian motion on $L^2(\mathbb R^2)$, so that $\xi=\partial_tW$, and put $W^\chi=\chi*W$. This is the filtered noise integrated in time. We call $\partial_iW^\chi$ a derivative noise.

For $f=\chi*g$ we have $\|f\|_2\le\|\widehat R\|_\infty^{1/2}\|g\|_2\le K_R^{1/2}\|g\|_2$ and $\|\partial^j f\|_\infty\le\|\partial^j\chi\|_2\|g\|_2$ for $0\le j\le10$. On a unit square and over a time increment of length $h$, the suprema of $W^\chi$ and of its spatial derivatives through order eight have $L^q(\Omega)$ norm at most $C\sqrt{qh}$ for $q\ge4$, and the same holds for a derivative noise. Indeed, apply the embedding $W^{1,4}\subset L^\infty$ in space, the Brownian maximum inequality at each spatial point for the derivatives of order up to ten, and Minkowski's inequality.

The free slope started at time zero has at time $u$ the spectral density $\frac{k\otimes k}{|k|^2}(1-e^{-u|k|^2})\widehat R(k)$, which is bounded by $\widehat R\in L^1\cap L^\infty$. Moreover $\|P_u\chi\|_2^2\le\min(S,\|\widehat R\|_\infty/(4\pi u))$. Write $Q_i=i+[0,1)^2$, $i\in\mathbb Z^2$, for spatial cells.

\subsection{The comparison at the original cutoff}\label{sec:original}

For flat data and $C_\varepsilon=0$, white noise scaling identifies $h_\varepsilon(t,x)$ in law with $H_{t/\varepsilon^2}(x/\varepsilon)$, where
\begin{equation}
dH=(\tfrac12\Delta H+F(\nabla H))\,dt+\beta\,dW^\chi,\qquad H_0=0 .
\end{equation}
With $\lambda$ and $\alpha$ as above define
\begin{equation}
 M_t=\mathbb E[e^{\lambda H_t(0)}],\qquad U_t=e^{\lambda H_t}/M_t .
\end{equation}
For small $\beta$ we have $\mu\le\lambda\le\Lambda$. Indeed $\mu\le1\le\Lambda$ by the Hessian at zero. If $\Lambda=1$, then $D^2P_4(p)\le0$ by expansion along each ray, hence $\kappa_*\le0$, and the reversed argument applies if $\mu=1$.

The free slope with unit noise,
\begin{equation}
X_t=\int_0^t\nabla P_{t-s}\,dW_s^\chi ,
\end{equation}
has by isometry the covariance $\Sigma_t$ given by~\eqref{eq:M1a} with integrand multiplied by $1-e^{-t|k|^2}$. Hence $\operatorname{tr}(\Sigma-\Sigma_t)=\|P_t\chi\|_2^2=O((1+t)^{-1})$ and $\mathbb E[D^2P_4(X_t)]=\kappa_*I+O((1+t)^{-1})$. Since $F$ and $R$ are even, the law of $H$ is invariant under the inversion $x\mapsto-x$.

For fixed noise consider the diffusion that starts at $x$ at time $t$, runs backward in time with identity covariance, and has drift $DF(\nabla H_s)$ when it reaches time $s$. Let $K_{s,t}(x,dy)$ be its transition kernel from time $t$ to time $s\le t$. We write $K_{s,t}f(x)=\int f(y)K_{s,t}(x,dy)$. Let $\mathcal F_s$ be the $\sigma$-algebra of the noise up to time $s$. Define the conditional and the averaged transitions weighted by the mass,
\begin{equation}
\Gamma^x_{s,t}(dy)=\mathbb E[U_t(x)K_{s,t}(x,dy)\mid\mathcal F_s],
 \qquad q_t(dy)=\mathbb E[U_t(0)K_{0,t}(0,dy)] ,
\end{equation}
and let $q_t^x$ be the translate of $q_t$ by $x$. An increment of the forcing is transported by $K$, so the noise derivative of $U_t(x)$ has norm at most $\alpha U_t(x)\sqrt{tS}$. By the square integrability proved below, the Clark--Ocone representation~\cite{Clark,Ocone,Nualart} applies with integrand $\alpha\check\chi*\Gamma^x_{s,t}$. Thus the remainder in the linear equation
\begin{equation}
\mathcal R(t,x)=U_t(x)-1-\alpha\int_0^t P_{t-s}(U_s\,dW_s^\chi)(x)
\end{equation}
satisfies
\begin{equation}
\|\mathcal R(t,x)\|_2^2=\alpha^2\int_0^t
 \mathbb E[\|\check\chi*(\Gamma^x_{s,t}-U_s p_{t-s}(x-\cdot)\,dy)\|_{L^2(dy)}^2]\,ds .
 \label{eq:M7}
\end{equation}

Estimate~\eqref{eq:M12} gives $\|\mathcal R(t,x)\|_2\le C\beta^{1+1/25}$ through $N=T_0\varepsilon^{-2}$ for fixed $T_0>0$. Its proof first restricts to deterministic $n\le N$ with $S_2(n)\le B_*/\beta$, where $S_j(n)=\sup_{v\le n}\|U_v(0)\|_j$. Constants may depend on fixed laws, exponents, $T_0$ and, until \cref{prop:removal}, on $B_*$.

\section{The microscopic equation and its linear response}\label{sec:2}

A transport argument controls unusually large slopes at arbitrary times. On polynomial time intervals a finite expansion shows that a typical slope has the smaller size $\beta$. To recover this size at arbitrary times, we compare with a recent flat restart along a path of the linearized equation.

\subsection{Solutions on the plane}

Write $p=\nabla H$ and $b=DF(p)$. To distinguish the slope from the heat density $p_t$, we write $p(t,x)$ for its value at a point. At fixed cutoff, solutions on the whole plane exist and grow slowly in space, so backward paths do not explode. Derivatives in the noise and in the initial profile are transported by the backward diffusion, so a bound on the kernel is a bound on the response.

Fix $T<\infty$, $0<\delta\le1/4$ and $\langle x\rangle=(1+|x|^2)^{1/2}$. Through time $T$, the integrated noise $A=\beta W^\chi$ and its spatial derivatives through order eight are bounded by $\Xi_T\langle x\rangle^\delta$, where $\Xi_T=(1+T)\Xi$ and $\mathbb P[\Xi>u]\le Ce^{-cu^2}$. Indeed, the unit-square moment bounds in \cref{sec:filter} give Gaussian tails, summable after weighting. Time increments give local Hölder continuity of orders below $1/2$ in $C^8_{\rm loc}$. The same bounds hold after multiplication of the noise by bounded deterministic functions of time, and for derivative noises. A Cameron--Martin shift $w$ of the noise adds at most $C\beta\sqrt T\|w\|_2$ to $\Xi_T$.

\numresult{Lemma}{lem:wellposed}{Well-posedness and growth}Let the initial profile $h$ be $C^1$ with $|h|+|\nabla h|\le D_0\langle x\rangle^\delta$. The equation has a unique solution on $[0,T]$ with
\begin{equation}
|H|+|p|\le \mathsf P\langle x\rangle^{2\delta}, \label{eq:D1}
\end{equation}
where $\mathsf P$ is a polynomial in $1+T+\Xi_T+D_0$. The solution is adapted, is spatially stationary for flat data, and $H-A$ is a classical solution of its equation at positive times. The associated backward diffusion does not explode and has transition densities over positive durations. More generally, a diffusion from $x$ with identity covariance, driving Brownian motion $B$ and drift bounded by $C\langle\cdot\rangle^{1/2}$ satisfies $\sup_{r\le T}\langle Y_r\rangle\le2\langle x\rangle+2\sup_{r\le T}|B_r|+C^2T^2$.

\noindent\textit{Proof.} We represent $H$ as the value of a control problem, whose nearly optimal controls have bounded energy. Set $\sigma=\nabla A$ and $f=\Delta A/2$. Then $u=H-A$ solves $u_t=\Delta u/2+F(\nabla u+\sigma)+f$. With $F^*$ the convex dual and $Y_r=x+B_r+\int_0^r v_j\,dj$ for an auxiliary Brownian motion $B$,
\begin{equation}
u(t,x)=\sup_v\mathbb E_B\left[h(Y_t)+
 \int_0^t\big(v_r\cdot\sigma(t-r,Y_r)-F^*(v_r)+f(t-r,Y_r)\big)\,dr\right].
\end{equation}
The controls are adapted with finite expected energy $J=\mathbb E_B[\int_0^t|v_r|^2\,dr]$. First truncate the spatial data smoothly and impose $|v|\le M$. The restricted Hamiltonian is Lipschitz, so $\|\nabla p_r\|_1\le Cr^{-1/2}$ gives short-time contraction in bounded $C^1$ and iteration gives existence. Interior heat regularity and Itô's formula with maximizing feedback up to $t-\eta$, followed by $\eta\downarrow0$, give the representation.

Write $\mathsf P$ for polynomials in $1+T+\Xi_T+D_0$ independent of truncations. Put $R_*=\langle x\rangle+C\sqrt T+\sqrt{TJ}$, an upper bound for $\mathbb E_B[\sup_{r\le t}\langle Y_r\rangle]$. Since $F^*(v)\ge |v|^2/(2\Lambda)$, the expectation to be maximized is at most
\begin{equation}
\mathsf P R_*^{2\delta}-cJ\le \mathsf P'\langle x\rangle^{2\delta}-cJ/2 .
\end{equation}
Comparison with zero control gives $J\le \mathsf P\langle x\rangle^{2\delta}$ for near maximizers. Translating a path by $|z|\le1$ at the same control changes this expectation by at most $\mathsf P|z|(1+\sqrt J)R_*^\delta$ by Cauchy--Schwarz. Taking near maximizers in both directions yields~\eqref{eq:D1}. For fixed spatial cutoff the same argument with $\delta=0$ removes the control restriction for large $M$. At fixed $(t,x)$, near maximizers have uniformly bounded $\mathbb E_B[\sup_{r\le t}\langle Y_r\rangle^2]$. Thus the spatial cutoff errors tend uniformly to zero by Cauchy--Schwarz.

For local compactness, the localized heat equation has bounded source by~\eqref{eq:D1}. Spatial and temporal differences of $\nabla p_r$ have first norms bounded respectively by $C|z|^{1/2}r^{-3/4}$ and $Ch^{1/4}r^{-3/4}$ for time increment $h>0$, by interpolation. This gives interior Hölder gradients, hence classical regularity for $u$ by heat estimates. At zero use continuity of the initial gradient and integrability of $r^{-1/2}$.

With drift bounded by $C\langle x\rangle^{1/2}$ the diffusion maximum is at most $2\langle x\rangle+2\sup|B_r|+C^2T^2$. Stopping at ball exit for the averaged drift of two solutions gives comparison and uniqueness under~\eqref{eq:D1}. Thus the limit is adapted and spatially stationary for flat data. Positive-duration transition laws have densities by stopped Girsanov. \hfill\(\square\)

Arbitrarily small $\delta$ are available from a flat start, so earlier profiles are admissible on restarting.

\numresult{Lemma}{lem:variation}{Interior gradient, variations and concentration}The following three assertions hold.

(i) Let $b$ be an arbitrary bounded drift. If $(\partial_t-\Delta/2-b\cdot\nabla)w=g$ on $[0,T]\times B_1(x)$ with zero initial data, then
\begin{equation}
\sup_{s\le T}|\nabla w(s,x)|\le C\big((1+\|b\|_\infty)\|w\|_\infty+\|g\|_\infty\big).
 \label{eq:D1a}
\end{equation}
Lipschitz initial data $w_0$ add $C\|\nabla w_0\|_\infty$ to the right side.

(ii) For smooth increments $g,f_1$ of the initial profile at time $s$ and of the source, and a test $\phi$, all bounded with bounded derivatives, the first variation and the initial-profile derivative of the kernel are
\begin{equation}
\begin{aligned}
 \delta H_t&=K_{s,t}g+\int_s^t K_{r,t} f_1(r)\,dr,\\
 \delta_g K_{s,t}\phi&=\int_s^t K_{r,t}\left[(D^2F(p(r))\nabla K_{s,r}g)\cdot\nabla K_{s,r}\phi\right]dr .
 \end{aligned}\label{eq:D1b}
\end{equation}
On polynomial boxes these variations are bounded by polynomials in $1+T$, $\Xi$ and the data norms. The white noise derivative of $H_t(x)$ is $\beta(\check\chi*K_{r,t}(x,\cdot))(y)$ for $r<t$.

(iii) For $0<l\le t$, conditionally on the noise before $t-l$, the centered height at $(t,x)$ satisfies
\begin{equation}
\mathbb E\big[e^{a(H_t(x)-\mathbb E[H_t(x)\mid\mathcal F_{t-l}])}\mid\mathcal F_{t-l}\big]\le \exp(a^2\beta^2lS/2),\qquad a\in\mathbb R .
 \label{eq:D1c}
\end{equation}

\noindent\textit{Proof.} For (i) let $d$ denote distance to the sides and $J=\sup d|\nabla w|$. At each point cut off at radius $d/2$ and apply the gradient heat formula over the last $r^2$ units with $r=cd/(1+\|b\|_\infty)$, shortened at zero. After multiplication by $d$ the gradient terms cost $Cr(\|b\|_\infty+d^{-1})J$, absorbed by choosing $c$ small. The other terms cost $C(d/r+r/d)\|w\|_\infty+Cdr\|g\|_\infty$. Lipschitz initial data add $C\|\nabla w_0\|_\infty$. For bounded data at ages at least one include the square root of elapsed time in the minimum defining $d$.

For (ii), difference quotients use averaged drifts converging locally by compactness and uniqueness. The diffusion maximum controls the quotient values and the interior estimate controls their gradients, with polynomial growth for polynomially bounded data and first derivatives. Localized heat compactness thus permits the second differentiation for smooth bounded tests with bounded derivatives, including variations induced by earlier smooth noise shifts. On polynomial boxes the resulting bounds are polynomial in $1+T,\Xi$ and the data norms. The formula for the white noise derivative is the case of a forcing increment.

For (iii), a shift $w$ on the last $l$ units changes $H_t(x)$ by at most $\beta\sqrt{lS}\|w\|_2$ by comparison. Conditioning on finitely many smooth Gaussian coordinates preserves this Lipschitz bound. Apply Gaussian concentration and then martingale convergence and Fatou, using~\eqref{eq:D1}. This proves~\eqref{eq:D1c}. \hfill\(\square\)

Time-dependent filters use the integrated squared norm in~\eqref{eq:D1c}. The lemma also justifies Gaussian differentiation of exponential masses at fixed horizons. For each smooth coordinate, integration by parts on Gaussian slices gives the weak derivative, and the derivative bound gives square integrability after multiplication by the exponential.

\subsection{Uniform slope moments}

The first bound on the slope uses convexity alone. If the slope were large for a long time along the backward path, transporting the surface in that direction would raise the height by more than its fluctuations allow. The resulting bound $\sqrt\beta$ is improved to order $\beta$ in later subsections.

\numresult{Lemma}{lem:slope}{Slope tails}For flat data, $q\ge2$, $z=\beta\sqrt q$ and every unit space-time cell $\mathsf C$,
\begin{equation}
\sup_{t,x}\|p(t,x)\|_q\le C(\sqrt z+z),\qquad
 \left\|\sup_{\mathsf C}|p|\right\|_q\le C(\sqrt z+z+z^2). \label{eq:D2}
\end{equation}

\noindent\textit{Proof.} \textbf{Averages of the slope.} Write $m(u)=K_{t-u,t}p(t-u)(x)$. Add transport $a\cdot\nabla H^a$ on $[t-l,t]$ with $a(t-u)=\pm d w(u)e_i$ for piecewise constant $|w|\le1$. If $\int w=0$ or $l=t$, the terminal profile retains its conditional law given the past. Indeed, translate space by a primitive vanishing at $t$ and translate the white-in-time forcing oppositely. The starting translation vanishes unless the input is flat.

Completing the square by uniform convexity gives
\begin{equation}
H^a(t,x)-H(t,x)\ge\pm d\int_0^l w(u)m_i(u)\,du-d^2l/(2\mu).
\end{equation}
The left side has norm at most $Cz\sqrt l$ by conditional centering. Using both signs and optimizing $d$ bounds the weighted average by $C\sqrt z\,l^{-1/4}$. For $t\ge1$ halve lengths from $t$ down to one. Successive average differences use zero-integral weights of modulus at most one on the longer interval. Summing geometrically bounds $\int_0^1 m$ by $C\sqrt z$ in $L^q$.

\step{The instantaneous slope.}It remains to compare $p_i(t,x)$ with the average over the last unit. Let $k$ vanish before $t-1$ and increase linearly from zero to one on $[t-1,t]$, and put $k=1$ if $t<1$. Let $H^\pm$ solve the equation with the additional forcing $\pm\beta k\,\partial_i dW^\chi$ and the same profile at time $(t-1)_+$, and put $D^\pm=H^\pm-H$. Then $D^\pm\ge\pm J$ with
\begin{equation}
J(t,x)=p_i(t,x)-\mathbf1_{t\ge1}\int_0^1m_i(u)\,du .
\end{equation}
Indeed $p_i$ solves the linearized equation with forcing $\beta\,\partial_i dW^\chi$. By the product rule $kp_i$ solves it with forcing $\beta k\,\partial_i dW^\chi$ and the additional source $k'p_i$, and $\int_{(t-1)_+}^tk'(v)K_{v,t}p_i(v)(x)\,dv$ is the subtracted average. Hence $J$ is the linear response to the forcing $\beta k\,\partial_i dW^\chi$. In the equation for $D^\pm\mp J$ the noises cancel. The source left is the Taylor remainder $F(p+\nabla D^\pm)-F(p)-DF(p)\cdot\nabla D^\pm$, which is nonnegative by convexity, and the comparison principle applies.

We next bound the conditional mean of $D^\pm$ given $\mathcal F_{(t-1)_+}$. Since $R$ is even, the two cross covariances between $dW^\chi$ and $\partial_i dW^\chi$ at a pair of points cancel. The forcings $\beta(dW^\chi\pm k\,\partial_idW^\chi)$ therefore have the same law as $\beta(dW^\chi+k\,\partial_idW'^\chi)$ with an independent copy $W'$. So the two conditional means coincide with that of the difference $D'$ between the solution with the latter forcing and $H$. The common value is nonnegative, since $D^++D^-\ge0$. For the upper bound fix the entire noise $W$. The upper Hessian bound gives
\begin{equation}
F(p+\nabla D')-F(p)\le DF(p)\cdot\nabla D'+\tfrac\Lambda2|\nabla D'|^2 ,
\end{equation}
so the exponential of $\Lambda D'$ absorbs the quadratic term. By Itô's formula the process
\begin{equation}
K_{v,t}\exp\left(\Lambda D'_v-\tfrac12\Lambda^2\beta^2\|\partial_i\chi\|_2^2\int_{(t-1)_+}^v k^2\right)(x),\qquad (t-1)_+\le v\le t,
\end{equation}
is a positive local supermartingale in the noise $W'$ with initial value one. To justify this on the plane insert a spatial cutoff. Its commutators contain at most one derivative of the exponential, whose growth is at most $C\exp(C\langle y\rangle^{1/2})$ by~\eqref{eq:D1}, while the backward path leaves $B_M(x)$ with probability at most $Ce^{-cM^2}$ for large $M$ by \cref{lem:wellposed}. Thus $\mathbb E[e^{\Lambda D'_t(x)}\mid W]\le e^{C\beta^2}$, and Jensen's inequality bounds the conditional mean by $C\beta^2$.

On the last unit $H$ and $H^\pm$ are Lipschitz functions of the noise with constant $C\beta$. By conditional Gaussian concentration the centered increments $D^\pm$ have norm at most $C\beta\sqrt q=Cz$. Since $-D^-\le J\le D^+$ and $\beta^2\le Cz$, also $\|J(t,x)\|_q\le Cz$. Together with the bound $C\sqrt z$ for the average this proves the first estimate in~\eqref{eq:D2}.

\step{Unit cells.}Let the cell start at time $t_0$ and use the mild equation from $t_1=(t_0-1)_+$,
\begin{equation}
p(t)=P_{t-t_1}p(t_1)+\int_{t_1}^t\nabla P_{t-v}[F(p(v))]\,dv+\beta\int_{t_1}^t\nabla P_{t-v}\,dW_v^\chi .
\end{equation}
The first term vanishes if $t_1=0$. Otherwise $t-t_1\ge1$, its supremum over the cell is at most the integral of $|p(t_1,\cdot)|$ against a Gaussian envelope, and Minkowski's inequality applies. In the second term $|F(p)|\le\Lambda|p|^2/2$. The spatial integral of $|\nabla p_u|^{8/7}$ is $Cu^{-5/7}$, which is integrable over $0<u<2$. On an input square at distance $\varrho$ from the cell the space-time $L^{8/7}$ norm of the kernel is at most $Ce^{-c\varrho^2}$. By Hölder's inequality the contribution of this square is at most $Ce^{-c\varrho^2}$ times the space-time $L^8$ norm of $|p|^2$ there, uniformly over the cell. For $q\ge8$ Minkowski's inequality bounds the sum over squares in $L^q(\Omega)$ by $C\sup\|p\|_{2q}^2\le C(z+z^2)$.

The third term is Gaussian, with increments of standard deviation at most $C\beta(|\Delta x|+\sqrt{|\Delta t|})$. On nested grids of meshes $2^{-j}$ in space and $2^{-2j}$ in time, the maximum over the $O(2^{4j})$ links of generation $j$ has norm at most $C\beta2^{-j}\sqrt{q+j}$. The sum over $j$ is at most $Cz$. Orders $q<8$ follow from $q=8$. \hfill\(\square\)

At order $q\sim\beta^{-2}$ the bound~\eqref{eq:D2} is of order one. Chebyshev's inequality at this order gives probabilities $e^{-J/\beta^2}$, small enough for a union over $e^{C/\beta^2}$ cells.

\numresult{Corollary}{cor:simul}{Simultaneous control}Let $n$ be a deterministic time. If $\log(2+n)\le C_0/\beta^2$ and $\sup_{t\le n}\|U_t(0)\|_2\le C/\beta$, then for fixed $C_1,J>0$, except with probability $e^{-J/\beta^2}$,
\begin{equation}
\sup_{t\le n,\ |x|\le e^{C_1/\beta^2}}
 \big(|p(t,x)|+\beta^2|\log U_t(x)|\big)\le C_J . \label{eq:D3}
\end{equation}

\noindent\textit{Proof.} Apply~\eqref{eq:D2} at $q=\lceil\beta^{-2}\rceil$ on cells enlarged by two. At grid points~\eqref{eq:I1} bounds both log tails at level $A/\beta^2$ by $C\beta^{-2}e^{-A/\beta^2}$. Choose both thresholds large enough for the union. By Jensen,
\begin{equation}
0\le\log M_t-\lambda\mathbb E[H_t(0)]\le\log\mathbb E[U_t(0)^{-1}].
\end{equation}
Stationarity and~\eqref{eq:D2} bound the change of mean height over a unit. Average the height against a smooth unit-ball probability, moving one Laplacian derivative onto the test. The slope bound controls the drift and spatial oscillations. Brownian maximal tails control the noise increments after the same union, giving~\eqref{eq:D3}. \hfill\(\square\)

\subsection{A flat start on a polynomial interval}\label{sec:flat}

On a polynomial time interval the bound $\sqrt\beta$ of \cref{lem:slope} can be improved to the true size $\beta$. Let $X$ be the free slope of \cref{sec:original}, and let
\begin{equation}
\Phi_t(x)=K_{0,t}\mathrm{id}(x)=\int y\,K_{0,t}(x,dy)
\end{equation}
be the mean initial position of the backward path from $(t,x)$. This subsection and the next prove \cref{prop:fresh}. From a flat start $p=\beta X$ up to $O(\beta^2)$ and $\nabla\Phi$ is close to $I$, up to powers of $|\log\beta|$. \cref{lem:coeff} bounds each coefficient of the formal expansion in $\beta$, with only logarithmic growth in time. The truncation error in \cref{lem:remainder} grows polynomially in time, which a high power of $\beta$ absorbs.

The free slope already shows how the influence of the starting time decays. For $a\le t$, isometry and the Fourier bound from \cref{sec:filter} give
\begin{equation}
\mathbb E\left[\left|\int_0^a \nabla P_{t-v}\,dW_v^\chi(x)\right|^2\right]
 =\int_{t-a}^t\|\nabla P_s\chi\|_2^2\,ds\le C/(1+t-a).
\end{equation}
Indeed the integrand is bounded near zero and at most $Cs^{-2}$ thereafter. To retain this gain through the nonlinear interactions, up to logarithms, we keep track of the longest heat scale in each term.

\textbf{Finite expansion.} Let $\mathcal P f(t)=\int_0^tP_{t-s}f(s)\,ds$ and $\zeta=\partial_t W^\chi$. For one coordinate $i$ put $V=\Phi_i-x_i$. Then $H$ and $V$ solve
\begin{equation}
\begin{aligned}
 H&=\mathcal P f, & f&=\beta\zeta+F(\nabla\mathcal P f),\\
 V&=\mathcal P g, & g&=DF(\nabla\mathcal P f)\cdot\nabla\mathcal P g+
             \partial_iF(\nabla\mathcal P f).
 \end{aligned}
\end{equation}
Expanding $F$ at zero and solving recursively gives formal power series $H=\sum_{m\ge1}\beta^mH_m$, $V=\sum_{m\ge1}\beta^mV_m$ and $g=\sum_{m\ge1}\beta^mg_m$, whose coefficients are polynomials in the noise. In particular $\nabla H_1=X$. The second moment of a coefficient is a finite sum of Feynman diagrams. Each is bounded by one logarithm per heat edge, unless a subdiagram has a negative power of its largest scale. Such subdiagrams vanish or gain a power, by parity or because a connecting gradient falls on a spatially constant expectation.

\numresult{Lemma}{lem:coeff}{Multiscale bound for the coefficients}Let $m\ge1$ and $T\ge1$. Each of
\begin{equation}
\nabla H_m,\quad H_m-\mathbb E[H_m],\quad \nabla V_m,\quad
 h^{-1/2}\int_{v-h}^v P_{v-s}g_m(s)\,ds
 \label{eq:G4}
\end{equation}
has second norm at most $C_m(1+\log(2T))^{C_m}$, uniformly in position, in the time $t\le T$ of the first three quantities and in $1\le h\le v\le T$. Moreover, when $\mathbb E[|\nabla H_m|^2]$ is expanded in heat scales as below, each assignment of scales whose largest scale is $s$ contributes at most $C_m s^{-2}$. Both statements persist when deterministic restrictions are imposed on the times of the individual noise factors and of the source $\partial_iF$ in $g$, which we call the \emph{marked} source.

The proof, completed after \cref{lem:cutting}, expands a second moment into finitely many diagrams, assigns a dyadic scale to each heat edge, and removes the edges from the longest to the shortest. \cref{lem:vanish,lem:parity} contain the two cancellations.

\textbf{Pairings and scales.} Expand a component square as two trees meeting at a product vertex. Internal children enter through gradient heat kernels. Ordinary vertices have even arity at least two, including a vertex with one $g$ child. Each $g$ tree contains one marked vertex for $\partial_iF$, of odd positive arity. Wick's formula pairs noise leaves by $R(x-y)\delta(t-s)$. Centering the height square retains only pairings crossing between its main branches.

At a fixed degree there are finitely many trees. Each ordinary branching costs at least one extra leaf, and only the marked vertex can have a single child. Each order-$m$ tree has exactly $m$ noise leaves. For the calculation one can first omit lags below $\epsilon>0$ at the leaves, realizing the convolved noises as Gaussian integrals before applying Wick's formula.

At the product vertex use gradient kernels for gradient squares, $p_\tau$ for the centered height, and $\mathbf1_{0<\tau\le h}p_\tau/\sqrt h$ for the last square. Call just the unnormalized $p_\tau$ edges exceptional. Slice each heat lag into $(0,1]$ and $(r^2/4,r^2]$ for dyadic $1<r\le2\sqrt T$. For scale $r>1$ and exceptional indicator $\eta$, spatial derivatives of order $d$ cost
\begin{equation}
C_{d,A} r^{-3+\eta-d}(1+|x|/r)^{-A}
\end{equation}
for every $A$, since $h^{-1/2}\le2/r$ on normalized edges.

\numresult{Definition}{def:piece}{Pieces, counts and admissible tests}Fix a diagram and an assignment of scales.

(i) Cut heat edges successively in decreasing order of scale, retaining all pairings. Each cut creates an output at the child and an open input at the parent. The product vertex is the original output. A \emph{piece} is a connected component of the resulting graph of heat edges and pairings. It is \emph{proper} if at least one cut has been made. Before any cut there is one piece, the \emph{full diagram}.

(ii) For a piece let $k$ be the number of outputs, $n$ the number of open inputs, $j$ the number of marks and $e$ the number of retained exceptional edges. Its heat edges form a forest rooted at the outputs. Its power is
\begin{equation}
a=2k+n+j+e-4.
 \label{eq:power}
\end{equation}

(iii) Fix one output as anchor. The \emph{amplitude} $\mathcal I(\varphi)$ of a piece is the integral of the retained kernels and pairings against a function $\varphi$ of its outputs and open inputs, over all vertices except the anchor, each ranging over $[0,T]\times\mathbb R^2$.

(iv) An \emph{admissible test} at scale $r$, with exponent $A$ and $J$ derivatives, is a function $\varphi$ such that, for spatial multi-indices $|\alpha|\le J$,
\begin{equation}
|\partial_x^\alpha\varphi|\le r^{-|\alpha|}
 \left(1+\sum_{i\text{ open}} d(z_i,z_{\pi(i)})/r\right)^A ,
 \qquad d((s,y),(t,x))=\sqrt{|s-t|}+|x-y| ,
 \label{eq:Ue}
\end{equation}
where $\pi(i)$ is the root of the heat tree carrying input $i$. The dependence on the times is measurable. Mixed spatial derivatives are taken in all boundary arguments, treating coincident slots as independent before evaluation. A test involving a vertex that is both an output and an open input is thus restricted to the diagonal after differentiation.

The weights in~\eqref{eq:Ue} measure displacements along heat paths and leave the separation of distinct roots unweighted. Every polynomial factor is then absorbed by Gaussian decay, and integrability of the pairings at infinity suffices.

\begin{figure}[tbp]
\centering
\includegraphics{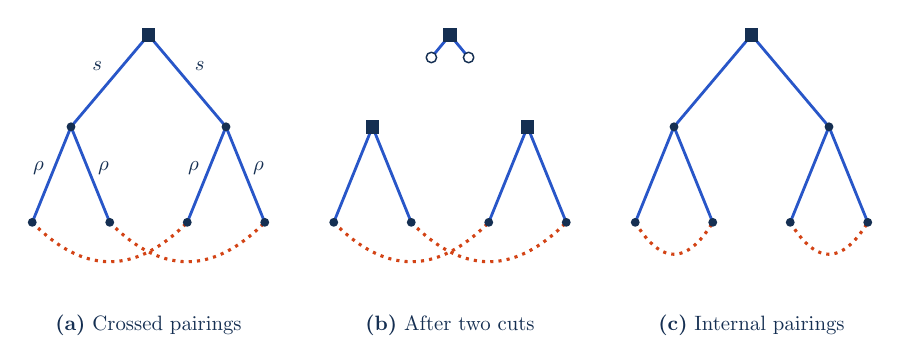}
\caption{Two pairings in the square of $\partial_iH_2$. At fixed scales the crossed pairing contributes $O(s^{-2})$ and the internal pairing contributes zero. Solid lines are gradient heat kernels, labelled by their scales $s\ge\rho$ in (a), and dotted lines are noise pairings. Panel (b) shows the two pieces of (a) left after both upper edges are cut, with outputs marked by squares and open inputs by open circles. In (c) the integral over the position of the branching vertex vanishes.}\label{fig:diagram}
\end{figure}

\textbf{An example.} \cref{fig:diagram}(a) shows a pairing in the square of $\partial_iH_2$, where $H_2=\mathcal P(\frac12|\nabla H_1|^2)$. There are six gradient edges, four leaves and no mark or exceptional edge, so $k=1$, $n=j=e=0$ and $a=-2$. Direct counting agrees. If all edges have scale $s$, the kernels cost $s^{-18}$. The two branching vertices and the two pairs of leaves contribute four space-time volumes $s^4$, and the product is $s^{-2}$.

Let now the two upper edges have scale $s$ and the four lower ones a smaller scale $\rho$. Cutting the first upper edge leaves one piece with $(k,n)=(2,1)$ and $a=1$. Cutting the second separates the product vertex, with $(k,n)=(1,2)$ and $a=0$, from the lower loop, with $(k,n)=(2,0)$ and $a=0$, as in \cref{fig:diagram}(b). The loop has amplitude of order $\rho^0$, so the diagram is $O(s^{-2})$ uniformly in $\rho$, and the sum over scales below $s$ costs logarithms. If the two leaves of one branching vertex are paired with each other, as in \cref{fig:diagram}(c), cutting the edge above this vertex exposes a piece with $(k,n)=(1,0)$. Such a piece has $a=-2$, and the next lemma shows that its contribution vanishes.

\numresult{Lemma}{lem:vanish}{Pieces with one output and no open input}At fixed scales, every diagram for which some proper piece has $k=1$ and $n=0$ contributes zero.

\noindent\textit{Proof.} Let $y$ be the output of the piece. Since no input is open, the piece contains all descendants of $y$, with their leaves paired among themselves. In the original integral fix all times and all variables outside this tree. Integration over the spatial variables below $y$ gives a constant $c$ independent of the position of $y$, by translation invariance. The position of $y$ then enters only the kernel of the edge above it.

If this edge is a gradient edge, the integral over $y$ is $c\int\nabla p_\tau=0$. If it is an unnormalized exceptional edge, the tree is an entire branch of the height square, paired internally. Centering has removed such pairings. If it is a normalized edge, the tree is an entire $g$ tree with one mark. Its number of gradient edges is the sum of the arities of its vertices. One of these is odd and the others are even, so inversion about $y$ reverses the sign of the integrand and $c=0$. \hfill\(\square\)

The fixed times may carry arbitrary indicators, so the lemma holds under the time restrictions of \cref{lem:coeff}. We discard these diagrams. By~\eqref{eq:power} the only proper pieces of negative power are then those with $k=n=1$, $j=e=0$ and $a=-1$.

\numresult{Lemma}{lem:parity}{Pieces with one output and one open input}Let a proper piece have $k=n=1$ and $j=e=0$, with anchor $(s,y)$ and open input $(t,x)$. If $\varphi$ depends on $x$ and $y$ only through $y$, then $\mathcal I(\varphi)=0$. Consequently $\mathcal I(\varphi)=\mathcal I(\varphi-\varphi_0)$ for every admissible $\varphi$, where $\varphi_0$ is $\varphi$ with the open input moved spatially to the anchor at the same time $t$.

\noindent\textit{Proof.} All retained heat edges are gradients. Indeed an exceptional edge is excluded by $e=0$. A normalized edge would be attached to the product vertex of a marked square, and the single missing child leaves at least one of its two marks in the piece, contrary to $j=0$. All vertices have even arity, and one child is replaced by the open input. The number of gradients is therefore odd. Inversion of all spatial variables about $y$ changes the sign of each gradient kernel and leaves the pairings unchanged, since $R$ is even. It preserves the test, so the integral equals its negative. \hfill\(\square\)

The inversion acts at fixed times. The lemma therefore also holds under time restrictions, and the test may be discontinuous in time.

\numresult{Lemma}{lem:cutting}{Induction over cuts}Consider a piece left after \cref{lem:vanish}, with $b$ retained heat edges, largest scale $s$ and power $a$, where $s=1$ if $b=0$. Let $J(b)=3^{b+1}$ and let $\varphi$ be admissible at scale $r\ge s$ with exponent $A$ and $J(b)$ derivatives. If the piece is proper, then
\begin{equation}
|\mathcal I(\varphi)|\le C_{b,A}\,r^a .
 \label{eq:piece-bound}
\end{equation}
For the full diagram $|\mathcal I(1)|\le C_bs^a$.

\noindent\textit{Proof.} We first treat pieces whose scales are all one, and then argue by induction on $b$, simultaneously over all exponents $A$.

\step{Step 1. Unit scales.}We need an integrated derivative bound because~\eqref{eq:U0} imposes no summability of local suprema of derivatives of $R$. Write $\omega(h)=\sup_{|z|\le h}\|R(\cdot+z)-R\|_1$. Boundedness of $\nabla R$ inside the disk of radius $2h^{-1/4}$ gives, for $0<h\le1/2$,
\begin{equation}
\omega(h)\le Ch^{1/2}+2\int_{|x|>h^{-1/4}}|R(x)|\,dx .
\end{equation}
The logarithmic moment and Fubini give $\int_0^1\omega(h)\,dh/h<\infty$. Since $\int\nabla^2p_1=0$,
\begin{equation}
\int_0^2\|\nabla^2 P_sR\|_1\,ds
 \le \int |\nabla^2 p_1(z)|\int_0^2\omega(\sqrt s\,|z|)\frac{ds}{s}\,dz<\infty .
 \label{eq:Ud}
\end{equation}
The inner integral is $O(1+\log(2+|z|))$ using $\omega\le2\|R\|_1$.

First integrate each pair of convolved leaves. Neither carries an open input. At parent times $t,t'$ the spatial kernel at common leaf time $v$ is, up to sign and bounded time factors, a derivative of order at most two of $P_{t+t'-2v}R$. The times differ by at most one. Its spatial $L^1$ norm integrated over admissible $v$ is uniformly bounded by~\eqref{eq:Ud} and the elementary lower-order bounds. Its supremum norm is bounded by the spectral hypothesis.

One raw output paired to a convolved leaf costs $C(1+\tau^{-1/2})$ in $L^1$ at relative time $0<\tau\le1$, with bounded supremum norm. Two paired raw outputs form an isolated component with one time delta. All these integrations can first exclude heat lags below a positive cutoff. The integrated bounds give convergence of the paired expressions. For the uncut expansions, convergence also follows recursively by Gaussian isometry for leaves and Hölder with integrable gradient kernels for products.

Fix the other heat displacements and lags, using root coordinates and edge differences with unit Jacobian. Collapse each heat tree to its root and choose a spanning tree of pairings between the roots. A pairing of two convolved leaves gives a kernel in the root difference translated by the two fixed paths. Its spatial $L^1$ norm after the common time integration is bounded and its relative time support has length at most two.

With a raw leaf the corresponding bound is integrable in the relative time by the preceding $\tau^{-1/2}$ estimate. Integrate roots inward toward the anchor along the spanning tree, taking supremum bounds on remaining pairings. In the isolated raw pair the delta integrates out one time, and integration over the other spatial variable gives $\|R\|_1$. Every weight in~\eqref{eq:Ue} falls on heat displacements alone.

Their $L^1$ norms with all fixed moments cost at most $C\tau^{-1/2}$ at lag $\tau\le1$. This proves the unit-scale bound.

\step{Step 2. A connected cut.}Cut a largest edge of scale $s>1$, first taking test scale $s$. The new counts sum to $(k+1,n+1,j,e-\eta)$. If the piece stays connected, its new power is
\begin{equation}
2(k+1)+(n+1)+j+(e-\eta)-4=a+3-\eta .
\end{equation}
Insert the removed kernel into the test at cost $Cs^{-3+\eta}$. Each weighted path across the cut splits into two internal paths and the cut displacement, whose powers Gaussian decay absorbs. The induction hypothesis gives $Cs^{-3+\eta}\,s^{a+3-\eta}=Cs^a$.

\step{Step 3. A disconnecting cut.}If the cut disconnects the piece, keep the old anchor in the outer component. Let $a_1$ and $a_2$ be the powers of the outer and the inner component. Each of them contains the constant $-4$, so
\begin{equation}
a_1+a_2=(a+4)+3-\eta-8=a-1-\eta .
\end{equation}
Let $y,y'$ be the outer and inner cut arguments and anchor the inner component at the heat root $z'$ of $y'$. Either orientation is possible. If $y'$ is the newly exposed output, then $z'=y'$. Otherwise its distance to $z'$ is one of the allowed input distances in~\eqref{eq:Ue}. Since $d(y,z')\le d(y,y')+d(y',z')$, the new test costs
\begin{equation}
Cs^{-3+\eta}(1+d(y,z')/s)^{-6}
\end{equation}
times separate weights of order $3A+12$ and $s^{-1}$ per spatial derivative. Apply the inner bound at fixed outer arguments, also for derivatives in those arguments. Integrate $z'$ before applying the outer bound. A parabolic ball of radius $u$ has volume at most $Cu^4$, so the displayed decay costs $Cs^4$ uniformly in $y$. The remaining test on the outer component satisfies~\eqref{eq:Ue} with exponent $3A+12$ and prefactor
\begin{equation}
C\,s^{-3+\eta}\cdot s^{a_2}\cdot s^4=Cs^{1+\eta+a_2}.
\end{equation}
The outer bound gives $Cs^{1+\eta+a_1+a_2}=Cs^a$. Spatial differentiation here acts on boundary arguments of the original test and on the cut kernel, so the noise pairings are never differentiated.

The bound at test scale $s$ uses at most $J(b)-1$ derivatives. Indeed the connected case needs $J(b-1)$ and the disconnected case at most $J(b_1)+J(b_2)$ for $b_1+b_2=b-1$. The unit estimate uses only the test itself.

\step{Step 4. Larger test scales.}For $r\ge s$ the result follows immediately when $a\ge0$. When $a=-1$, use \cref{lem:parity}. The subtracted test has size at most $C(s/r)(1+d/s)^{A+1}$ by the mean value theorem, where $d$ is the open input distance to its root. Every positive derivative of order $i\le J(b)-1$ obeys the same bound times $s^{-i}$ since $r^{-i}\le(s/r)s^{-i}$. Thus $Cs^{-1}$ becomes $Cr^{-1}$. This argument includes $s=1$. The full diagram is treated at test scale $s$ by Steps~1--3. \hfill\(\square\)

\noindent\textit{Proof of \cref{lem:coeff}.} Every full diagram has $k=1$ and $n=0$. The slope square has $(j,e)=(0,0)$, the centered height square has $(0,2)$, and both response squares have $(2,0)$. Thus the powers are $-2,0,0,0$ in the order of~\eqref{eq:G4}. In particular, with largest scale $s$, the slope square contributes at most $C_m s^{-2}$ per assignment. With $b$ heat edges the number of assignments is at most $C_b(1+\log(2T))^b$. Summing these bounds over assignments, trees and pairings proves~\eqref{eq:G4}. Time restrictions on leaves and marked sources enter only as bounded time factors and preserve both cancellations, so the same proof applies to them. \hfill\(\square\)

\subsection{From coefficients to the solution}\label{sec:remainder}

The truncation errors of the height and of the displacement solve linear equations without noise, to which the next bound applies.

\numresult{Lemma}{lem:remainder}{Deterministic remainder estimate}Put $T_+=1+T$ and let $M,c,i,j\ge0$, $\mathsf P\ge1$. Suppose that on $[0,T]\times\mathbb R^2$ the drift $a$ and the source $g$ satisfy
\begin{equation}
|a|\le \mathsf P T_+^c\langle x\rangle^{1/2},\qquad
 |g|\le\beta^{M+1}\mathsf P T_+^i\langle x\rangle^j .
\end{equation}
Then the polynomially bounded solution $w$ of $(\partial_t-\Delta/2-a\cdot\nabla)w=g$ with zero initial data satisfies
\begin{equation}
|w|+|\nabla w|\le C_j\beta^{M+1}\mathsf P^{2j+2}
 T_+^{i+1+(2c+2)j+c}\langle x\rangle^{j+1/2},
 \label{eq:G4a}
\end{equation}
where $C_j$ may depend on $c$ but not on $M$, $T$ or $\beta$.

\noindent\textit{Proof.} The $j$th moment of $\sup_{v\le t}\langle Y_v\rangle$ for the associated diffusion $Y$, conditional on the drift, is bounded by $C_j\mathsf P^{2j}T_+^{(2c+2)j}\langle x\rangle^j$ by the maximum bound in \cref{lem:wellposed}. Integrate the source along $Y$, then use the unit-ball gradient bound~\eqref{eq:D1a}. Stopping is justified by polynomial growth and the diffusion maximum. \hfill\(\square\)

\numresult{Proposition}{prop:fresh}{Fresh slope and displacement}Fix $D,Q>0$ and $1\le T\le\beta^{-D}$. For each fixed $q\ge2$ the flat solution satisfies
\begin{equation}
\sup_{t\le T,x}\|p(t,x)\|_q\le C_q\beta,\qquad
 \sup_{t\le T,x}\|p(t,x)-\beta X_t(x)\|_q\le C_q\beta^2 L_0^C .
 \label{eq:G1}
\end{equation}
Outside a negligible event, throughout $[0,T]\times B_{\beta^{-Q}}$,
\begin{equation}
\begin{aligned}
 |p|&\le C\beta L_0, & |p-\beta X|&\le C\beta^2 L_0^C,\\
 |\nabla p|+|H-\mathbb E[H]|&\le C\beta L_0^C,
 & |\nabla\Phi-I|&\le C\beta L_0^C\le\beta^{1/2},
 \end{aligned}
 \label{eq:G2}
\end{equation}
and for $0\le u\le v\le T$,
\begin{equation}
|\Phi_v(x)-\Phi_u(x)|\le C\beta L_0^C\sqrt{1+v-u}.
 \label{eq:G3}
\end{equation}
Under $\sup_{t\le T}\|U_t(0)\|_2\le C/\beta$ we also have $|\lambda H-\log M_t|\le C\beta L_0^C$ there.

\noindent\textit{Proof.} \textbf{Coefficients on the box.} Hypercontractivity bounds the $q$th norms in~\eqref{eq:G4} by $(q-1)^{m/2}$ times the second norms. The forcing coefficients other than raw noise are polynomials in gradients and obey analogous bounds. Heat dissipation gives uniform second moments of $X$ and $\nabla X$.

On unit cells the fields $H_m,V_m$, their gradients and $\nabla X$ have $1/8$-Hölder seminorms of $L^q$ size $C_{m,q}(1+T)^2$ for $q>24$. Use isometry for Gaussian terms and the kernel differences in the proof of \cref{lem:wellposed} for convolutions, adding $C\sqrt h$ times the source moment bound over a new time interval of length $h\le1$. Kolmogorov's criterion gives the assertion.

For fixed truncation order $M$ and every $\delta>0$,
\begin{equation}
\sum_{m\le M}(|\nabla H_m|+|\nabla V_m|)
 \le \Xi_M(1+T)^\delta\langle x\rangle^\delta
\end{equation}
with all fixed moments of $\Xi_M$ uniformly bounded. A grid of mesh $(1+T)^{-24}$ controls interpolation. Summing weighted $q$th powers over cells and grid points costs at most $C_q(1+T)^{73/q}$ times logarithmic powers after taking roots, so choose $q$ sufficiently large.

On the prescribed polynomial box a mesh $\beta^A$ with $A$ sufficiently large makes interpolation errors below one off negligible events by the same seminorm estimates. Use $q=\lceil L_0\rceil$ and a threshold $C L_0$ times the moment bound at grid points. The resulting probabilities are small enough for a union over polynomially many points and pairs of times. Thus~\eqref{eq:G4} costs $CL_0^C$ there, while $X,\nabla X$ cost $CL_0$ by Gaussian tails. For $h=v-u$ use
\begin{equation}
V_m(v)-V_m(u)=(P_h-I)V_m(u)+\int_u^v P_{v-s}g_m(s)\,ds.
\end{equation}
Integrating gradients along segments bounds the first term in second norm by $C\sqrt h(1+\log(2T))^C$. For the second use~\eqref{eq:G4} when $h\ge1$ and source moments otherwise. The grid argument and scalar interpolation give the factor $\sqrt{1+h}$ in~\eqref{eq:G3}.

\step{Truncation error.}Retain $H^{[M]},V^{[M]}$ through order $M$. Taylor's formula bounds both equation residuals by $C_M\beta^{M+1}\Xi'_M(1+T)\langle x\rangle$ with $\Xi'_M$ having all fixed moments. To see this, expand $F,DF$ at zero through order $M$ on the truncated gradient. The coefficients through order $M$ cancel by recursion. Every remaining polynomial product contains at least $M+1$ powers of $\beta$, and the Taylor remainders are bounded by a constant times $|\nabla H^{[M]}|^{M+1}(1+|\nabla V^{[M]}|)$. Thus there are at most $M+2$ gradient factors, so use $\delta=(M+2)^{-2}$ above.

The height error has no noise. Its averaged drift and $DF(p)$ are bounded by $\Xi'_M(1+T)^C\langle x\rangle^{1/2}$ by~\eqref{eq:D1}. Here and below $C$ in a growth exponent is independent of $M$. Take in \cref{lem:remainder} a random $\mathsf P\ge1$ with all fixed moments bounded uniformly in $T,\beta$. Apply~\eqref{eq:G4a} first with $i=j=1$ to the height difference. For the coordinate error use drift $DF(p)$ and the additional source
\begin{equation}
[DF(p)-DF(\nabla H^{[M]})]\cdot(e_i+\nabla V^{[M]}).
\end{equation}
The Lipschitz bound on $DF$ and $|\nabla V^{[M]}|\le \Xi_M T_+\langle x\rangle$ allow the second application with $i=5+3c$, $j=5/2$ after enlarging $\mathsf P$. The required polynomial growth of both errors follows from the heat representations. Two applications suffice, so the growth exponents are independent of $M$.

If the two applications give growth bounded by $T_+^C\langle x\rangle^C$, choose $M+1>5+C(D+Q)+D/2$. Even after multiplication by $\sqrt{1+T}$ the errors are $O(\beta^5)$ in every fixed norm on the enlarged box, hence $O(\beta^4)$ off negligible events by Markov's inequality at arbitrarily large fixed orders. Since $\nabla H_1=X$, stationarity and the coefficient bounds give~\eqref{eq:G1}--\eqref{eq:G3}. For $\nabla p$ apply the interior gradient estimate~\eqref{eq:D1a} to $p_i-\beta X_i$ with drift $DF(p)$ and source $\beta DF(p)\cdot\nabla X_i$.

Finally suppose $\sup_{t\le T}\|U_t(0)\|_2\le C/\beta$. The exceptional contribution to $\mathbb E[U_t(0)]$ is negligible by Cauchy--Schwarz, so unit mean and Jensen give the bound on $\lambda H-\log M_t$ from~\eqref{eq:G2}. \hfill\(\square\)

The slopes of two flat flows in the same noise with different starting times approach each other at a diffusive rate. A long history can therefore be replaced by a recent flat restart.

\numresult{Corollary}{cor:restart}{Other starting times}In the setting of \cref{prop:fresh} let $0\le a\le T$ be deterministic. The bounds for $\Phi-\mathrm{id}$ in~\eqref{eq:G2}--\eqref{eq:G3} hold also for $K_{a,t}\mathrm{id}-\mathrm{id}$ and $\int_a^t K_{s,t}p(s)\,ds$, $a\le t\le T$. Their values cost $C\beta L_0^C\sqrt{1+t-a}$ also in fixed probability norms. If $p^a$ is the slope from a flat start at $a$ in the same noise, then
\begin{equation}
\sup_{a\le t\le T,x}\sqrt{1+t-a}\,\|p(t,x)-p^a(t,x)\|_q
 \le C_q\beta L_0^C . \label{eq:G5}
\end{equation}

\noindent\textit{Proof.} For the first assertion replace the marked source by $\mathbf1_{t\ge a}\partial_iF(p)$ or $\mathbf1_{t\ge a}p_i$. Odd arity persists, so \cref{lem:coeff} and the proof of \cref{prop:fresh} apply. On negligible events use polynomial moment bounds.

For~\eqref{eq:G5}, configurations with every leaf time at least $a$ cancel. Partition the remainder by the first earlier leaf in a fixed enumeration. These time restrictions preserve all cancellations. In each copy of the difference the path to this early leaf spans more than $t-a$, with at most $C_m$ edges of lags at most $r^2$ for largest scale $r$. Hence $r^2\ge c_m(1+t-a)$. The full slope square gains $r^{-2}$ at this scale by \cref{lem:coeff}.

Summing over assignments and taking square roots gives the decay $(1+t-a)^{-1/2}$ at each fixed order in second norm. Hypercontractivity, the finite sum starting at degree one and the weighted remainder just proved give~\eqref{eq:G5}. \hfill\(\square\)

\subsection{Slopes under a terminal tilt}\label{sec:tilt}

The comparison across a time cut samples the slope at the selected point, and both the tilt and the path favor atypical noise. We show that the slope there still has the size $\beta$ of \cref{prop:fresh}, at every time.

From here on $X$ denotes a backward path. For $b=j\lambda$, $j=1,2,3$, weight the noise by $e^{bH_t(x)}/\mathbb E[e^{bH_t(x)}]$ and, given it, sample $y=X_s$ according to $K_{s,t}(x,dy)$. Denote this law by $\mathbb P_{s,t}^b$ and its norms by $\|\cdot\|_{q,*}$. For $u=U_s$, deterministic $z$ and $R\le\beta^{-D}$, set
\begin{equation}
M_z^*=\sup_y\frac{u(y)}{(1+|y-z|)^4},\qquad
 B_z=\left\{\operatorname{osc}_{B_{4R}(z)}\log u+
           \sup_{B_{4R}(z)}|p(s,\cdot)|>\beta^{0.95}\right\}.
\end{equation}

\numresult{Proposition}{prop:tilt}{Slope, displacement and oscillation under a tilt}Uniformly in $s,t,x$, for every fixed $q\ge2$ and some fixed $c>0$,
\begin{equation}
\|p(s,y)\|_{q,*}\le C_q\beta,\qquad
 \mathbb E_{s,t}^b[e^{c|p(s,y)|^2}]\le C,\qquad
 \|X_s-x\|_{q,*}\le C_q(\sqrt{t-s}+\beta(t-s)).
 \label{eq:S.1}
\end{equation}
For every fixed $D,N>0$ we also have
\begin{equation}
\|M_z^*\|_j+\beta^{-N}\|M_z^*\mathbf1_{B_z}\|_j
 \le C_{D,N}\|U_s(0)\|_j,\qquad j=1,2,3.
 \label{eq:S.2}
\end{equation}
Both estimates are independent of~\eqref{eq:A1}.

The proof occupies the rest of the section. \cref{lem:initial} gives the slope bound with $\sqrt\beta$ in place of $\beta$. \cref{lem:resample,lem:transfer} show that resampling recent noise changes the law at the selected point little once the backward kernel is spread out. \cref{lem:extend} uses this to lengthen the restart interval, gaining a factor $\beta^{1/25}$ at each step.

Hold the noise after $s$ fixed. Let $\mathsf H(h)=H_t(x)$ be the terminal height when the solution is started from the profile $h$ at time $s$, and let $K^h=K^h_{s,t}$ be the corresponding backward transition, which is its derivative in $h$. Let $E_I$ average noise on $I=[s-u,s]$ at fixed outside noise and put $\bar h=E_I[h]$ for $h=H_s$. For $s\ge l$ write
\begin{equation}
m(v)=K_{s-v,s}p(s-v)(y),\qquad \bar m_l=l^{-1}\int_0^l m(v)\,dv .
\end{equation}

\numresult{Lemma}{lem:initial}{Comparison of initial profiles and a first slope bound}(i) For profiles $h,h'$ at $s$ and $\Delta=h'-h$,
\begin{equation}
K^h e^{\mu\Delta}\le e^{\mu(\mathsf H(h')-\mathsf H(h))},\qquad
 e^{\Lambda(\mathsf H(h')-\mathsf H(h))}\le K^h e^{\Lambda\Delta}.
 \label{eq:S.0}
\end{equation}
If $h=H_s$ and $h'$ comes from a law-preserving change of the earlier noise, then $\mathbb E_{s,t}^b[e^{\mu\Delta(y)}]\le1$.

(ii) For every nonnegative observable $G(y)$,
\begin{equation}
\frac{E_I[e^{b\mathsf H(h)}K^hG]}{E_I[e^{b\mathsf H(h)}]}
 \le e^{C\beta^2u}\left(\sup_y E_I[G(y)^{2c_0/\mu}]\right)^{\mu/(2c_0)},
 \qquad c_0=\max(b,\Lambda).
 \label{eq:S.3}
\end{equation}

(iii) Let $A=l^{-1}\int_0^l w(v)m_i(v)\,dv$ with $|w|\le1$, where either $\int w=0$ or $l=s$. Then
\begin{equation}
\mathbb E_{s,t}^b[e^{\pm\mu dl A}]\le e^{d^2l/2}\quad(d\ge0),\qquad
 \|\bar m_l\|_{q,*}\le C\sqrt{q/l}\quad(0<l\le s).
 \label{eq:S.3a}
\end{equation}

(iv) The exponential bound in~\eqref{eq:S.1} holds, and $\|p(s,y)\|_{q,*}\le C_q\sqrt\beta$.

\noindent\textit{Proof.} Exponentiating the difference equation for two solutions and using $\mu I\le D^2F\le\Lambda I$ gives~\eqref{eq:S.0}. The remark after it is Hölder's inequality, since $b\ge\mu$.

For (ii), the lower comparison obtained by taking $h'=h+\mu^{-1}\log G$ and Hölder bound the ratio by $(E_I[e^{b\mathsf H(h')}]/E_I[e^{b\mathsf H(h)}])^{\mu/b}$. Jensen and convexity bound the denominator below by $e^{b\mathsf H(\bar h)}$. Compare $h'$ with $\bar h$ using upper curvature $c_0$ and concavity of the power $b/c_0$. It remains to bound
\begin{equation}
\big(K^{\bar h}E_I[e^{c_0(h-\bar h)}G^{c_0/\mu}]\big)^{\mu/c_0},
\end{equation}
which gives~\eqref{eq:S.3} by Cauchy--Schwarz and conditional concentration. Smooth bounded tests bounded away from zero suffice by mollification and truncation, using the endpoint density for $s<t$. At $s=t$ use concentration directly.

For (iii), apply the transport argument in the proof of \cref{lem:slope} to the profile at $s$. With (i) this gives the first bound in~\eqref{eq:S.3a}. Doubling lengths to $s$ gives the second.

For (iv) and $l\le\beta^{-2}$,~\eqref{eq:S.3} transfers the conditional bound $C_q\beta\sqrt l$ on height increments, improving $\|A\|_{q,*}$ to $C_q\sqrt\beta\,l^{-1/4}$ by optimization. Summing both ranges gives $\|\bar m_1\|_{q,*}\le C_q\sqrt\beta$ for $s\ge1$.

The remaining slope component lies between the signed perturbations in the proof of \cref{lem:slope}. Apply~\eqref{eq:S.3} to powers and small squared exponentials of those increments, whose conditional means are $O(\beta^2)$ and whose sub-Gaussian scale is $C\beta$. This proves (iv). \hfill\(\square\)

\subsection{Resampling and spatial shifts}

The tilt and the sampling of $y$ change the law of recent noise. We quantify this change by differentiating roots of densities, which requires no lower bound on the transition density. The change is small when the kernel $K_{v,s}(y,\cdot)$ is spread out, since then the noise at any given place has little influence on the height at $y$.

\numresult{Lemma}{lem:resample}{Effect of resampling}Let $I$ be any deterministic subinterval of $[0,s]$ and $g=D_I H_s$ the white noise derivative. Keep the selected point $y$ and the noise outside $I$, and resample the noise on $I$. Let $\varrho$ and $\widetilde\varrho$ be the joint densities of noise and $y$ before and after resampling, relative to ordinary noise times a fixed positive spatial probability density, or a point mass if $s=t$. Thus $\widetilde\varrho=E_I[\varrho]$. For every $q\ge2$ and bounded tilt parameter $b$,
\begin{equation}
\|\varrho^{1/q}-\widetilde\varrho^{1/q}\|_q
 \le Cq^2\|\,|g(y)|\,\|_{q,*},\qquad
 |g(y)|^2=\beta^2\int_I\|\check\chi*K_{v,s}(y,\cdot)\|_2^2dv .
 \label{eq:S.4}
\end{equation}

\noindent\textit{Proof.} \textbf{Step 1. The derivative along the path.} Write $W_b=e^{bH_t(x)}/\mathbb E[e^{bH_t(x)}]$ for the normalized terminal tilt. For a smooth nonnegative partition of unity $f_i$ on $\mathbb R^2$ put $\varrho_i=W_b K_{s,t}f_i(x)$. The noise on $I\subset[0,s]$ enters $H_t$ only through $H_s$, so $D_IH_t(x)=K_{s,t}g(x)$, where $g$ takes values in the Hilbert space $L^2(I\times\mathbb R^2)$. Let $X$ be the backward path from $(t,x)$ with driving Brownian motion $B$, and put
\begin{equation}
\mathsf M=\int_s^t D^2F(p(v,X_v))\nabla K_{s,v}g(X_v)\,dB ,
\end{equation}
with the integral running in backward time. The covariation of $\mathsf M$ with the martingale $K_{s,v}f_i(X_v)$, which ends at $f_i(X_s)$, is the integrand in the kernel derivative~\eqref{eq:D1b}. Hence $D_I\varrho_i/W_b$ is the conditional path expectation of $f_i(X_s)\,\mathsf G$ with $\mathsf G=bK_{s,t}g(x)+\mathsf M$.

\step{Step 2. Martingale bounds.}The martingale $K_{s,v}g(X_v)$ starts at $K_{s,t}g(x)$ and ends at $g(X_s)$. The trace bracket of $\mathsf M$ is at most $\Lambda^2$ times its bracket. For a continuous Hilbert space valued martingale $M$ started at zero, Itô's formula for $|M|^q$ and Doob's inequality give $\|M\|_q\le Cq\|[M]^{1/2}\|_q$ for the terminal values. Conversely Itô's formula for $[M]^{q/2-1}|M|^2$ gives
\begin{equation}
\tfrac2q\,\mathbb E\big[[M]^{q/2}\big]\le\mathbb E\big[[M]^{q/2-1}|M|^2\big],
\end{equation}
and Hölder's inequality yields $\|[M]^{1/2}\|_q\le\sqrt{q/2}\,\|M\|_q$. Apply the first bound to $\mathsf M$ and the second to $K_{s,v}g(X_v)-K_{s,t}g(x)$. At fixed noise the conditional $L^q$ norm of $|\mathsf G|$ along the path is at most $Cq^{3/2}$ times that of $|g(X_s)|$. By Hölder's inequality with weight $f_i(X_s)$,
\begin{equation}
\varrho_i^{1-q}|D_I\varrho_i|^q
 \le W_b\,\mathbb E_{\rm path}\big[f_i(X_s)|\mathsf G|^q\big].
\end{equation}
Sum over $i$ and take expectations to obtain
\begin{equation}
\sum_i\mathbb E[\varrho_i^{1-q}|D_I\varrho_i|^q]
 \le (Cq^{3/2})^q\mathbb E_{s,t}^b[|g(y)|^q].
 \label{eq:root-derivative}
\end{equation}

\step{Step 3. Interpolation between independent copies.}Let $W,W'$ be independent copies of the noise on $I$ and put $W_u=W\cos u+W'\sin u$ for $0\le u\le\pi/2$. The velocity $-W\sin u+W'\cos u$ is an independent copy of $W_u$. Given $W_u$, the derivative of $\varrho_i^{1/q}$ along the rotation is a centered Gaussian of standard deviation $q^{-1}\varrho_i^{1/q-1}|D_I\varrho_i|$, so its $q$th norm is at most $C\sqrt q$ times this number. Integrate over $u$ and use~\eqref{eq:root-derivative}. With $\varrho_i'$ the copy of $\varrho_i$ computed from $W'$,
\begin{equation}
\Big(\sum_i\|\varrho_i^{1/q}-\varrho_i'^{1/q}\|_q^q\Big)^{1/q}\le Cq\,\|\,|g(y)|\,\|_{q,*} .
\end{equation}
For $\widetilde\varrho_i=E_I[\varrho_i]$ the number $\widetilde\varrho_i^{1/q}$ is the conditional $L^q$ norm of $\varrho_i'^{1/q}$ in $W'$. By the reverse triangle inequality $|\varrho_i^{1/q}-\widetilde\varrho_i^{1/q}|$ is at most the conditional $L^q$ norm of $\varrho_i^{1/q}-\varrho_i'^{1/q}$ in $W'$. Thus the same bound holds with $\widetilde\varrho_i$ in place of $\varrho_i'$.

\step{Step 4. Approximation.}Steps 1--3 apply first to the conditional expectations of $\varrho_i$ given finitely many Gaussian coordinates on $I$, increased by a positive constant. Conditioning preserves~\eqref{eq:root-derivative} since $|v|^q/u^{q-1}$ is jointly convex in $(v,u)$. Martingale convergence and Fatou's lemma remove the projection and the constant. For $s=t$ the path is trivial and one function $f_i=1$ suffices. For $s<t$ let the $f_i$ approximate the indicators of dyadic squares. Dividing $\varrho_i$ by the reference probability of its square gives a density that is constant on squares, and the sum over $i$ is the $q$th power of the norm in~\eqref{eq:S.4}. As the squares shrink these densities converge to $\varrho$ and $\widetilde\varrho$ in $L^1$, and their roots converge in $L^q$ by $|u^{1/q}-v^{1/q}|^q\le|u-v|$. This proves~\eqref{eq:S.4}. \hfill\(\square\)

When $|g(y)|$ is a positive power of $\beta$, the original and the resampled laws agree up to a factor two outside negligible events. Estimates proved for fresh noise then hold at the selected point, and this point may be shifted.

\numresult{Lemma}{lem:transfer}{Transfer under resampling and shifts}Let $\varrho,\widetilde\varrho$ and $g$ be as in \cref{lem:resample}. Suppose that $I=[s-u,s]$ has polynomial length and $\||g(y)|\|_{q,*}\le C_q\epsilon_u$ for every fixed $q$, where $\epsilon_u\le C\beta^\eta$ with $\eta>0$ independent of $q$.

(i) The event $\varrho>2\widetilde\varrho$ is negligible under the original law, and $\widetilde\varrho>2\varrho$ is negligible under the resampled law. Fixed moments transfer between the two laws up to a constant and negligible errors, for every quantity whose higher moments grow polynomially. This includes fresh heights, slopes and marked responses, and $h-\bar h$.

(ii) Up to negligible errors,
\begin{equation}
\|h(y)-\bar h(y)\|_{q,*}\le C_q\epsilon_u .
 \label{eq:S.5}
\end{equation}
This also holds after deterministic time-dependent translations of the noise on $I$, which preserve its law under resampling.

(iii) For deterministic $z$ let $h'=h(\cdot+z)$, $\Delta=h'-h$, and let $\mathbb P'$ be the law defined by $\mathsf H(h'),K^{h'}$ in place of $\mathsf H(h),K^h$. For every event $E$ determined by $y$ and the noise before $s$, every $w>0$ and $\alpha_0=\min(\mu/\Lambda,\mu/b)$,
\begin{equation}
\mathbb P_{s,t}^b[E]
 \le e^{\mu w}\mathbb P'[E]^{\alpha_0}
     +\mathbb P_{s,t}^b[\Delta(y)<-w].
 \label{eq:S.5a}
\end{equation}

(iv) Suppose the hypothesis holds for all $u\le H_*$ with $H_*$ polynomial. Negligible events of the earlier history viewed from $y$ remain negligible when viewed from $y+z$, for $|z|/\sqrt{H_*}\le C\beta^{\eta'}$ with any fixed $\eta'>0$.

\noindent\textit{Proof.} For (i), on $\varrho>2\widetilde\varrho$ the root difference is at least $c\varrho^{1/q}/q$. Hence this event is negligible under the original law by~\eqref{eq:S.4} at large fixed $q$. The reverse event is treated in the same way, and the transfer of moments follows by Hölder.

The growth condition holds for fresh heights, slopes and marked responses. Their ordinary tails are at most $C\exp[-c(w/\mathsf P)^a]$ at level $w$ for polynomial $\mathsf P$ by \cref{lem:wellposed,lem:variation}. Apply~\eqref{eq:S.3} to tail indicators, integrating above a larger polynomial threshold that absorbs $e^{C\beta^2u}$. Conditional concentration gives the same conclusion for $h-\bar h$.

For (ii), since $|g|\le C\beta\sqrt u$, transfer its bound to the resampled law, apply conditional Gaussian $L^q$ Poincaré there and transfer back.

We next prove (iv) assuming (iii). First, $\Delta(y)=h(y+z)-h(y)<-1$ is negligible. For $s\ge H_*$ constant transport $z/H_*$ increases the height by at least $z\cdot\bar m_{H_*}-|z|^2/(2\mu H_*)$. Thus the transported height exceeds $\bar h(y)-1/2$ outside a negligible event.

Under resampling it has the conditional law of $h(y+z)$. Transfer in both directions and use~\eqref{eq:S.5}. If $s<H_*$ resample the full history and use stationarity. Now take $w=1$ in~\eqref{eq:S.5a}. For the translated history event $\mathbb P'[E]$ is the unshifted probability by stationarity, so (iv) follows.

It remains to prove (iii). Set $Y_v=K^h_{s,v}\mathbf1_{E,\Delta\ge-w}$ and $Z_v=H^{h'}_v-H^h_v$. Then $e^{-\Lambda Z}Y^{\Lambda/\mu}$ is a subsolution in the shifted drift. With $J(p)=\Lambda|p|^2/2-F(p)$ and slopes $p,p'$ in the two flows, maximizing over $\nabla\log Y$ bounds its relative source by
\begin{equation}
\Lambda\left[J(p')+DJ(p')\cdot(p-p')-J(p)
 +\frac{|DJ(p)-DJ(p')|^2}{2(\Lambda-\mu)}\right]\le0.
\end{equation}
For $\Lambda>\mu$ apply the quadratic upper bound with curvature $\Lambda-\mu$ to the convex function $J(p)-DJ(p')\cdot p$, minimized at $p'$, at the point $p-(DJ(p)-DJ(p'))/(\Lambda-\mu)$. For $\Lambda=\mu$ the growth law is quadratic, $DJ$ is constant and the relative source is zero directly. Regularizing the initial test gives $Y_t\le e^{\mu(w+Z_t)}(K^{h'}\mathbf1_E)^{\mu/\Lambda}$. Multiply by the original tilt and apply Hölder. This proves~\eqref{eq:S.5a}. \hfill\(\square\)

\subsection{Extending the restart interval}\label{sec:extend}

The induction runs over the length of a flat restart. Suppose that the slope is known to differ from a restarted slope by $\beta^r$. In coordinates moving with the restarted flow the remaining drift has size $\beta^r$. Over a time $\tau$ it moves a path by $\beta^r\tau$, which is less than the diffusive displacement $\sqrt\tau$ when $\tau<\beta^{-2r}$. Over such times the backward kernel therefore spreads out like a heat kernel, the noise of a longer interval can be resampled, and the solution can be compared with a longer restart. The comparison gains $\beta^{1/25}$ and the argument repeats.

Let $r_i=1/2+i/25$ and $l_i=\beta^{-2(r_i-1/3)}$. Write $p^a,K^a$ for the slope and kernel of a flat restart at $a$.

\numresult{Lemma}{lem:extend}{Extension of the restart interval}For every $i\ge0$ and every fixed $q\ge2$, uniformly in $s,t,x$ and for the laws $\mathbb P_{s,t}^b$ of \cref{prop:tilt}, with $r=r_i$ and $l=l_i$,
\begin{equation}
\|p(s,y)-p^{(s-4l)_+}(s,y)\|_{q,*}
 \le C_{q,i}\beta^{r+1/25}
 \label{eq:S.6}
\end{equation}
and
\begin{equation}
\big\|\,\|\check\chi*K_{s-v,s}(y,\cdot)\|_2\,\big\|_{q,*}
 \le C_{q,i}(1+\min(v,l))^{-1/2},\qquad 0\le v\le s .
 \label{eq:S.7}
\end{equation}

We argue by induction on $i$. \cref{lem:coords} states what the estimates below step $i$ give at step $i$, and is used again for~\eqref{eq:S.2}.

\numresult{Lemma}{lem:coords}{Local coordinates along the path}Let $i\ge0$, $r=r_i$, $l=l_i$, $R_1=\beta^{-1/10}$, and suppose that \cref{lem:extend} holds at all steps below $i$.

(i) For every fixed $q\ge2$,
\begin{equation}
\|\bar m_l\|_{q,*}\le C_{q,i}\beta^{r+1/16}\qquad(s\ge l).
 \label{eq:S.8}
\end{equation}

(ii) Let $s\ge4l$, $a=s-4l$, $c=s-2l$, and on $[c,s]$ define
\begin{equation}
\mathsf d=p-p^a,\qquad \Phi_v=K^a_{c,v}\mathrm{id},\qquad
 A_v=\int_{s-l}^v K^a_{u,v}\, p^a(u)\,du\quad(v\ge s-l).
\end{equation}
Outside a negligible event in the joint path law, for every $v\in[c,s]$ on $B_{20R_1\sqrt l}(X_v)$,
\begin{equation}
|\mathsf d|\le\beta^{r-1/100},\qquad
 |\nabla\Phi-I|+|\nabla A|\le\beta^{1/2},
 \label{eq:S.9}
\end{equation}
omitting $A$ before its start.

\noindent\textit{Proof.} \textbf{Step 1. Available lengths and the transport average.} At $i=0$ take $H_*=l/\beta$ and $\epsilon_u=C\beta\sqrt u$ in~\eqref{eq:S.5} by the deterministic derivative bound. Subsequently take $l'=l_{i-1}$ and $H_*=l'/\beta$. The preceding~\eqref{eq:S.7} and Minkowski give
\begin{equation}
\epsilon_u=C\beta\big(\sqrt{\log(2+l')}+\sqrt{u/l'}\big).
\end{equation}
Both choices gain a positive power through $H_*$. Since $4l\le H_*$ for small $\beta$ and $R_1\sqrt{l/H_*}\le C\beta^{0.36}$, we may resample lengths up to $4l$ and shift by $50R_1\sqrt l$.

For the law-preserving transports on lengths $u\le H_*$,~\eqref{eq:S.5} bounds the transported and original heights relative to the same conditional mean. Optimization bounds the weighted average by $C_q(\epsilon_u/u)^{1/2}$. Above $H_*$ use $C_q u^{-1/2}$ from~\eqref{eq:S.3a}. Doubling from $l$ gives~\eqref{eq:S.8}. Indeed the first sum costs $O(\sqrt\beta\,l^{-1/4}+H_*^{-1/2})=O(\beta^{7/12})$. Subsequent sums cost
\begin{equation}
C_q\left[\sqrt\beta\,l^{-1/2}\big((\log(2+l'))^{1/4}+(l/l')^{1/4}\big)+H_*^{-1/2}\right].
\end{equation}
The powers before logarithms are $r+1/6$, $r+1/6-1/50$ and $r+1/6-1/25$.

At any deterministic $v$, a restart of age in $[2l,4l]$ truncated at zero differs from $p(v,X_v)$ by $O_{L^q}(\beta^r)$ at the selected point. Initially use the bound $C_q\sqrt\beta$ of \cref{lem:initial}(iv) and~\eqref{eq:G1} under resampling. Subsequently compare with the previous restart of age $4l'$ by~\eqref{eq:S.6}. For small $\beta$ we have $4l'\le2l$. The two fresh flows agree if $v<4l'$, and otherwise~\eqref{eq:G5} under resampling costs $C\beta L_0^C/\sqrt{1+4l'}=O(\beta^r)$.

\step{Step 2. Deterministic times and offsets.}For deterministic times and offsets~\eqref{eq:S.9} follows by the preceding restart bound at arbitrarily high fixed orders, spatial transfer and~\eqref{eq:G2} for marked sources in the form of \cref{cor:restart}.

\step{Step 3. Moments at small shifts.}It remains to pass from fixed times and offsets to whole cylinders. We first show that shifts $|z|\le4R_1$ transfer all fixed moments at a higher order. Use transport over $\beta^{-1}$ units when available, otherwise zero transport and flat stationarity. At a fixed point the transported height and $h(y+z)$ have the same conditional mean. Their difference has every fixed exponential moment uniformly by conditional concentration and~\eqref{eq:S.3}.

The transport lower bound and sub-Gaussian average estimate then give $\mathbb E_{s,t}^b[e^{-\mu\Delta(y)}]\le C$. The shift inequality~\eqref{eq:S.5a} now costs $e^{\mu w}\mathbb P'[E]^{\alpha_0}+Ce^{-\mu w}$. Optimization gives the asserted transfer by integration of tails.

\step{Step 4. Regularity on unit cylinders.}On two consecutive units the path moves at most $R_1$ outside negligible events by Brownian maxima and the marginal slope moments. Hence on a fixed cylinder about its later endpoint we can bound the space-time $L^{16}$ norm of the slope by integrating over balls about the moving points of radius $4R_1$. Fubini and the small-shift estimate give polynomial bounds in arbitrarily high fixed norms for the latter integrals, with growth exponent independent of the order.

Subtract the gradient noise primitive, whose local Hölder norms through three spatial derivatives have polynomial bounds by~\eqref{eq:S.3}. The localized slope equation then has sources and divergences bounded in space-time $L^8$ by the slope norm, its square and the noise norms, writing $\nabla_x[F(p)]$ in divergence form. The gradient kernel satisfies
\begin{equation}
\|\nabla p_\tau\|_{L^{8/7}(\mathbb R^2)}\le C\tau^{-5/8},\qquad
 \|\nabla p_\tau(\cdot+z)-\nabla p_\tau\|_{L^{8/7}(\mathbb R^2)}
 \le C\tau^{-5/8}\min(1,|z|\tau^{-1/2}).
\end{equation}
Integration of the $8/7$ powers over $0<\tau<2$ gives
\begin{equation}
\|\nabla p(\cdot+z)-\nabla p\|_{L^{8/7}((0,2)\times\mathbb R^2)}\le C|z|^{1/2}.
 \label{eq:kernel-holder}
\end{equation}
A time shift by $|z|^2$ obeys the same bound. By Hölder's inequality the slope minus the noise primitive has spatial $1/2$ and temporal $1/4$ Hölder bounds on the last unit, or from zero.

\step{Step 5. Interpolation.}Transfer these unit estimates to a polynomial grid of translated boxes by the larger-shift result. Use the later endpoint on each unit interval as center. The fresh fields obey the corresponding estimates by resampling there. The resulting polynomial seminorm bounds allow interpolation of $\mathsf d$ from a polynomially fine space-time mesh, using half the threshold at mesh points. At each mesh time center the spatial grid at the current path position and cover radius $40R_1\sqrt l$, which absorbs the intervening displacement.

For $\Phi,A$ the fresh uniform bounds on the whole box apply directly. This proves~\eqref{eq:S.9}. \hfill\(\square\)

\noindent\textit{Proof of \cref{lem:extend}.} Assume both estimates below step $i$. Then~\eqref{eq:S.8} and~\eqref{eq:S.9} hold at step $i$ by \cref{lem:coords}. We use its notation.

\step{Step 1. Coordinates for the transition.}For~\eqref{eq:S.7} consider the final $w=\min(v,l)$ units of the backward transition, ending at physical time $s-v$. Use coordinates initialized there from a fresh flow started at $(s-v-2l)_+$. The proof of~\eqref{eq:S.9} applies over this interval since the fresh ages lie between $2l$ and $3l$ unless both flows agree.

By Itô's formula the transformed covariance is $\nabla\Phi\,\nabla\Phi^\top$ and the drift is $\nabla\Phi(DF(p)-DF(p^a))$ in the corresponding fresh coordinates. Until violation of the bounds, covariance differs from identity by at most $\omega=\beta^{3/10}$ and drift is bounded by $\omega/\sqrt w$, since $\sqrt l\,\beta^{r-1/100}=\beta^{1/3-1/100}$. The coordinates equal the identity at the endpoint.

\step{Step 2. Smoothing of the transition.}For $w\ge1$ take $h=\beta^K$ with fixed $K$ large enough that $h^2(1+l)\le1$. At remaining time $\tau$ put $\tau_h=h^2+\tau$. We claim that
\begin{equation}
\Psi(\tau,z)=C h^{2-20\omega}\tau_h^{-1+10\omega}
 \exp\left(-\frac{|z-z_0|^2}{2\kappa\tau_h}\right),\qquad \kappa=1+4\omega,
\end{equation}
is a supersolution for hitting the endpoint ball $B_h(z_0)$. Let $a'$ be the covariance and $b'$ the drift, so $|a'-I|\le\omega$ and $|b'|\le\omega/\sqrt w$, and put $\rho=|z-z_0|$. Differentiation gives
\begin{equation}
\begin{aligned}
 \frac{(\partial_\tau-\frac12a':D^2-b'\cdot\nabla)\Psi}{\Psi}
 &\ge\frac1{\tau_h}\Big[\frac{1-\omega}{\kappa}-1+10\omega\Big]
 +\frac{(\kappa-1-\omega)\rho^2}{2\kappa^2\tau_h^2}
 -\frac{\omega}{\sqrt w}\,\frac{\rho}{\kappa\tau_h}\\
 &\ge\frac{5\omega}{\tau_h}+\frac{3\omega\rho^2}{2\kappa^2\tau_h^2}
 -\Big(\frac{3\omega\rho^2}{2\kappa^2\tau_h^2}+\frac{\omega}{6w}\Big)
 \ge\frac{5\omega}{2w}-\frac{\omega}{6w}>0 .
 \end{aligned}
\end{equation}
The second line uses $(1-\omega)/(1+4\omega)\ge1-5\omega$, $xy\le\frac32x^2+\frac16y^2$ and $\tau_h\le2w$.

Let $\nu$ be the law of the endpoint restricted to the event that the bounds on covariance and drift hold throughout. Stopping at the first violation gives each ball of radius $h$ mass at most $Ch^2/(1+w)$ under $\nu$, since $\omega\log(1+w/h^2)=o(1)$. The conditional probability of violation is one error common to all balls, with negligible moments by Jensen. For a smooth probability mollifier $\zeta_h$ supported on $B_h$ with supremum $Ch^{-2}$, the convolution $\zeta_h*\nu$ has first norm at most one and supremum $C/(1+w)$. Hence
\begin{equation}
\|\check\chi*\nu\|_2\le
 K_R^{1/2}\|\zeta_h*\nu\|_2+C h\|\nabla\chi\|_2
 \le C(1+w)^{-1/2}.
\end{equation}
The discarded part costs its mass times $\|\chi\|_2$. This proves~\eqref{eq:S.7}, using the trivial bound for $w<1$.

\step{Step 3. Scaled equation.}After scaling, the difference of the two heights solves a heat equation with small coefficients, and its gradient is nearly constant along a path. On $[c,s]$ the transformed path stays within $R_1\sqrt l$ of $\Phi_s(y)$ outside a negligible event by the same drift and covariance estimates. Thus, except for negligible noise-position pairs, there exists a path with this property and~\eqref{eq:S.9}. Its moving balls give inverse maps on the fixed coordinate ball of radius $4R_1\sqrt l$ about $\Phi_s(y)$ by the gradient bound. Their interior margin and continuity of the path identify the inverse branches locally in time.

In these coordinates divide time by $l$, space by $\sqrt l$ and $H-H^a$ by $\beta^{r-1/100}\sqrt l$, moving the endpoint to $(0,0)$. The resulting function $f$ has $|\nabla f|\le2$ and
\begin{equation}
\partial_\tau f=\tfrac12 a:D^2f+g,\qquad
 |a-I|\le C\omega,\qquad |g|\le C\sqrt l\,\beta^{r-1/100}\le C\omega .
\end{equation}
Indeed the coordinate equation cancels the fresh linear drift, leaving the quadratic Taylor remainder. On interior unit balls the barriers $\pm(C+3|z-z_0|^2+C(\tau+2))$ about the central value at time $-2$ bound the oscillation. Their outward derivatives exclude side contact.

\step{Step 4. The $L^8$ estimate.}Let $\zeta_0$ be a smooth cutoff equal to one on a unit box and supported on the concentric box of twice the size, vanishing at its bottom, and let $f_0=\zeta_0(f-c_0)$ with $c_0$ the central value of $f$. Then
\begin{equation}
\big(\partial_\tau-\tfrac12\Delta\big)f_0=\tfrac12(a-I):D^2f_0+g_0,\qquad
 |g_0|\le C(|f-c_0|+|\nabla f|+|g|)\le C .
\end{equation}
The $L^q$ estimate for the heat equation~\cite[Chapter~IV, \S9]{LSU} at $q=8$ bounds $\|D^2f_0\|_{L^8}$ by a constant times the $L^8$ norm of the right side. Hence
\begin{equation}
\|D^2f_0\|_{L^8}\le C_8\omega\|D^2f_0\|_{L^8}+C_8 ,
\end{equation}
and the first term is absorbed for small $\beta$, since $f_0$ is a classical solution and the left side is finite. Thus the right side of the heat equation for $f_0$ is bounded in $L^8$. By~\eqref{eq:kernel-holder} and Hölder's inequality $\nabla f$ is spatially $1/2$-Hölder on each unit box, with a bounded constant.

\step{Step 5. Improving the restart error.}Mollify $\nabla f$ spatially at radius $\delta=\beta^{1/10}$, losing $C\delta^{1/2}$. The heat operator on this field is the differentiated mollifier applied to $(a-I):D^2f/2+g$. Its spatial supremum on $B_{R_1}$ integrated over the last unit costs
\begin{equation}
C\omega\delta^{-1-2/8} R_1^{2/8}
\end{equation}
by Hölder and the unit-box estimates. Apply Itô to the mollified field along a new path stopped in $B_{R_1}$ in scaled coordinates. The drift and covariance errors cost $C\omega(\delta^{-1}+\delta^{-2})$ by the gradient bound. Exit costs probability $O(e^{-c'R_1^2})$.

Since $\delta^{1/2}=\beta^{1/20}$, $\omega\delta^{-1-2/8}R_1^{2/8}=\beta^{3/20}$ and $\omega\delta^{-2}=\beta^{1/10}$, all errors, including the coordinate gradient change, are $O(\beta^{1/20})$ before restoring the slope factor $\beta^{r-1/100}$. Higher marginal moments of $p$ and $p^a$ control the exceptional events by Hölder. We obtain
\begin{equation}
\|\mathsf d(s,y)-K_{s-v,s}\mathsf d(s-v)(y)\|_{q,*}
 \le C_q\beta^{r+1/25},\qquad 0\le v\le l .
\end{equation}
\step{Step 6. Averaging.}Average this estimate over $v$. The averages of $p^a$ along the true and the restarted flow differ by
\begin{equation}
l^{-1}\int_{s-l}^s K_{v,s}[(DF(p(v))-DF(p^a(v)))\cdot\nabla A_v](y)\,dv .
\end{equation}
Its norm is $O(\beta^{r+1/2})$ by the preceding restart bound and~\eqref{eq:S.9}, using polynomial higher moments on the exceptional set. The fresh average itself costs $C_q\beta l^{-1/2}L_0^C$ by the marked source estimate of \cref{cor:restart} under resampling. Now~\eqref{eq:S.8} gives~\eqref{eq:S.6}, which is immediate if $s<4l$. This completes the induction. \hfill\(\square\)

\noindent\textit{Proof of \cref{prop:tilt}.} The exponential bound in~\eqref{eq:S.1} is \cref{lem:initial}(iv). Taking $r_i>1$ in~\eqref{eq:S.6} and using~\eqref{eq:G1} for the restarted slope proves the slope bound. Here~\eqref{eq:S.7} permits the transfer of~\eqref{eq:G1} to the selected point. The displacement estimate follows by Minkowski and $|DF(p)|\le\Lambda|p|$.

We turn to~\eqref{eq:S.2}. At $s=t$, under the tilt $U_s(y)^j/\mathbb E[U_s(y)^j]$, slopes and height oscillations on any fixed polynomial ball around $y$ are bounded by $\beta^{0.96}$ outside negligible events. Choose $i$ in \cref{lem:coords} so that~\eqref{eq:S.9} covers the ball and its diameter times $\beta^{r_i-1/100}$ is at most $\beta^2$. Integrate the slope difference along segments and use~\eqref{eq:G2} on the whole ball by resampling with~\eqref{eq:S.7}. For age below $4l_i$ use the original flat start.

On each unit square apply $W^{1,4}\subset L^\infty$ to $u^{j/4}$ and raise to the fourth power. The expected supremum of $u^j$, with or without $\mathbf1_{B_z}$, is bounded by the integral of $C_j\mathbb E[u^j(1+|p(s,\cdot)|^4)]$ with the same indicator inside. Without the indicator use~\eqref{eq:S.1}. Within distance $\beta^{-D'}$ of $z$, the preceding larger-ball estimate under the tilt at each integration point and Cauchy--Schwarz gain every power on $B_z$.

Sum with weights $(1+\operatorname{dist}(z,\text{square}))^{-4j}$. Beyond that distance drop the indicator, at cost $O(\beta^{(4j-2)D'})$. Choose $(4j-2)D'>jN$ to obtain~\eqref{eq:S.2}. \hfill\(\square\)

\section{Conditional comparison across a time cut}\label{sec:3}

We compare $\Gamma_{s,t}^x$ with $U_s q_{t-s}^x$, first for displacement tests in~\eqref{eq:E2b} and then for spatial tests in~\eqref{eq:E2a}. Throughout, assume
\begin{equation}
\log(2+n)\le C_0/\beta^2,\qquad \sup_{v\le n}\|U_v(0)\|_2\le B_*/\beta .
 \label{eq:A1}
\end{equation}

The local estimates of \cref{sec:cylinders} hold outside events of exponentially small probability, and those of \cref{sec:delayed} outside events determined by recent noise. \cref{sec:late} deduces that the conditional first variation is transported almost exactly by the fresh flat flow, and \crefrange{sec:layer}{sec:eighth} compare the two sides of the cut.

\textbf{Order of choices in \cref{sec:3,sec:4}.} Constants are listed in \cref{tab:constants}. First fix the model, $T_0$, $C_0>4\pi$, the provisional $B_*$ and the moment orders. Constants may depend on these and on the fixed exponents in the first block of the table, uniformly in the cut and in $n$ satisfying~\eqref{eq:A1}. Then choose the delays and lengths in the second block. For a prescribed final error choose next the truncation levels in~\eqref{eq:B3}, the exponential accuracies in~\eqref{eq:C.4} and~\eqref{eq:R.1}, and the third block. All smallness restrictions on $\beta$ come last. The exponent $q=1+\beta^2$ of the relative estimate~\eqref{eq:C.17} depends on $\beta$ and is tracked separately.

\begin{table}[!htbp]
\caption{The constants of \cref{sec:3,sec:4}, with the three blocks in the order of choice. Each entry depends on the fixed model and on the entries named in the last column. Here $\gamma,\rho$ and $\gamma',\rho'$ are the contraction factors for the height and for $\log Y$, and $d_{\rm in}$ is the polynomial delay fixed in the proof of \cref{lem:cancel}.}\label{tab:constants}
\centering
\renewcommand{\arraystretch}{1.25}
\small
\begin{tabular*}{\linewidth}{@{\extracolsep{\fill}}l>{\raggedright\arraybackslash}p{0.38\linewidth}>{\raggedright\arraybackslash}p{0.19\linewidth}>{\raggedright\arraybackslash}p{0.17\linewidth}@{}}
\toprule
Symbol & Constraint & Used in & Depends on\\
\midrule
\multicolumn{4}{@{}l}{\textit{1. Fixed exponents}}\\
$\delta_0$ & $0<\delta_0\le10^{-5}$, with $a,q,\ell,p,k,m$ given by~\eqref{eq:margins} & \cref{lem:layer,prop:cut} & fixed\\
$\theta$ & $1/(200(\binom j2-1))$, so $1/400$ at $j=3$ & \cref{lem:interp} & $j$\\
$\xi,\delta$ & $\xi\in\{1,.01\}$, $\delta=.05$ & \eqref{eq:A2} & chosen at each use\\
\midrule
\multicolumn{4}{@{}l}{\textit{2. Delays and lengths}}\\
$\gamma,\rho,K,\epsilon$ & \eqref{eq:harnack-choice} & \cref{lem:osc} & $\mu,\Lambda$,~\eqref{eq:A7}\\
$m$ in \cref{lem:local} & $m>12+3|\log\gamma'|/|\log\rho'|$ & \eqref{eq:R.3} & $\gamma',\rho'$\\
$P_0$ & $P_0>2m+6+3|\log\gamma|/|\log\rho|$ & \cref{lem:delayed,lem:local} & $m,\gamma,\rho$\\
$d_0,h,R$ & $\beta^{-P_0}$, $\beta^{-P_0-20}$, $h^2$ & \cref{lem:delayed} & $P_0$\\
$P,Q$ & contractions fit in $\beta^{-P}$, $Q\gg P$ & \cref{lem:slab} & $P_0,\gamma,\rho,\gamma',\rho',\xi$\\
$P_*$ & $P_*>P$, \eqref{eq:A3} on cylinders $5h\times10R$ after $\beta^{-P_*}-3h$ & \cref{prop:late} & $P_0,P$\\
$D_R$ & $D_R>2P_*+6$ & \cref{lem:layer} & $P_*$\\
$P_{\rm dy}$ & $\beta^{-P_{\rm dy}}/4>d_{\rm in}+4\beta^{-1}$ & \eqref{eq:P4} & $P_0$\\
\midrule
\multicolumn{4}{@{}l}{\textit{3. Accuracy for a prescribed final error}}\\
$C_1$ & $C_1>C_0+2$ & \cref{lem:delayed} & $C_0$\\
$J$ & prescribed final accuracy & \cref{prop:cylinder} & $P_0$, $A$ in \eqref{eq:R.1}, $D_0$ in \cref{lem:layer}\\
$A_f$ & $A_f^2/2>J+C_0+2C_1+1$ & \cref{lem:slab} & $J,C_0,C_1$\\
\bottomrule
\end{tabular*}
\end{table}

The exponents of the first block are determined by one small parameter $\delta_0>0$. They are used under the following conditions on $\delta_0$:
\begin{equation}
\begin{gathered}
 a=1+\delta_0,\qquad q=\ell=1+2\delta_0,\qquad k=1+4\delta_0,\qquad m=1+10\delta_0,\qquad p=\tfrac12,\\
 a-\tfrac{kq}m>4\delta_0,\qquad \tfrac m{2-k}<1+15\delta_0<1.001,\\
 \tfrac83<\tfrac a{1-5q/8}<\tfrac k{1-5m/8}<\tfrac{29}{10},\qquad
 3-\tfrac{6}{\kappa}<42\delta_0,\quad \kappa=\tfrac{2k}{2-m}.
 \end{gathered}\label{eq:margins}
\end{equation}
All of them hold for $0<\delta_0\le10^{-5}$, and we fix $\delta_0$ in this range.
In \cref{sec:4} the leading constants in~\eqref{eq:V4} and~\eqref{eq:V6} are independent of $B_*$. They determine the exponential discounts in time and the bound $C_{T_0}$ in the final continuity argument, and $B_*$ is any fixed number larger than $2C_{T_0}+1$.

\subsection{Uniform estimates on polynomial cylinders}\label{sec:cylinders}

The estimates of this subsection are later multiplied by weights as large as $e^{K/\beta^2}$. They must therefore hold outside events of probability $e^{-J/\beta^2}$, while the exceptional events of \cref{prop:fresh} are only negligible. We use Gaussian isoperimetry. Outside probability $e^{-J/\beta^2}$ the white noise on each space-time box differs from a realization with the bounds of \cref{prop:fresh} by a Cameron--Martin shift of norm at most $A_f/\beta$. The resulting change in the forcing has space-time $L^2$ norm at most $K_R^{1/2}A_f$. Heat smoothing spreads this field out, so that the exponential of its integral along a path has mean at most an arbitrarily small power of $\beta^{-1}$.

\textbf{Setting.} Fix $C_1,J,D,\xi,d_*>0$, $0<\delta<1$ and $h=\beta^{-D}$. Start $H^u$ at $\lambda^{-1}\log u$ in the same noise and put $W=e^{\lambda(H^u-H)}$, $Y_v=K^u_{0,v}\phi$. Allow smooth positive $u,\phi$ with logarithmic gradients of subpolynomial growth and $|\log u|+|\log\phi|\le C_*\beta^{-2}$. Write $H^i$ for either $H$ or $H^u$.

For each unit lattice cell containing a cylinder's terminal center take a preceding space-time cylinder, called a \emph{slab}, of duration $T=\beta^{-P}$ plus the terminal unit, truncated at zero, and radius $M=\beta^{-Q}$ with $Q\gg P$. Choose $P$ large enough for the contractions in \cref{lem:osc,lem:kernel}. For a flat solution $\widehat H$ on a slab with start $a$ use slab time $v$ and write $\widehat p=\nabla\widehat H$, $\widehat K$ for its kernel, $\widehat{\mathbb E}$ for the expectation along its backward path, and
\begin{equation}
\Phi_v=\widehat K_{0,v}\mathrm{id},\qquad
 \widehat{\mathcal L}=\partial_v-\Delta/2-DF(\widehat p)\cdot\nabla,\qquad
 Z_v=H^i_{a+v}-\widehat H_v-\lambda^{-1}\log M_a,\qquad d=\nabla Z .
\end{equation}

\numresult{Lemma}{lem:slab}{Comparison with a typical flat solution}Let $A_f^2/2>J+C_0+2C_1+1$. With probability at least $1-e^{-J/\beta^2}$ the following holds simultaneously for all slabs of cylinders in $[0,n]\times B_{\exp(C_1/\beta^2)}$.

(i) There is a flat solution $\widehat H$ on the slab such that the actual forcing minus its forcing is
\begin{equation}
q=\chi*f,\qquad \int\|f_v\|_2^2dv\le A_f^2 ,
 \label{eq:A4}
\end{equation}
and $\widehat H$ satisfies~\eqref{eq:G3} for all time increments together with
\begin{equation}
|\widehat p|+|\nabla\widehat p|+|\nabla\Phi-I|\le C\beta^{1/2},\quad
 |\Phi-\mathrm{id}|\le M/100,\quad |\lambda\widehat H_v-\log M_v|\le C.
 \label{eq:A5}
\end{equation}

(ii) The difference $Z$ satisfies
\begin{equation}
\widehat{\mathcal L}Z=q+\mathsf b,\qquad \mu|d|^2/2\le \mathsf b\le\Lambda|d|^2/2 .
 \label{eq:A6}
\end{equation}

(iii) In the coordinates $\Phi$ the backward path of $\widehat H$ is a martingale of covariance $I+O(\beta^{1/2})$. Killed on leaving the ball of radius $M/2$, it has at lag $l\ge2$ a density with upper and integrated lower bounds of the form
\begin{equation}
C l^{-1}e^{-c|\Phi_v(z)-\Phi_{v-l}(y)|^2/l},\qquad
 c l^{-1}e^{-C|\Phi_v(z)-\Phi_{v-l}(y)|^2/l}.
 \label{eq:A7}
\end{equation}
For starts in $B_{M/8}$ and interior tests in $[0,1]$ the lower bound loses $Ce^{-cM^2/(T+2)}$.

(iv) At any stop before exit,
\begin{equation}
e^{\Lambda Z}\le\widehat{\mathbb E}[e^{\Lambda(Z_{\rm stop}+\int q)}],\qquad
 e^{\mu Z}\ge\widehat{\mathbb E}[e^{\mu(Z_{\rm stop}+\int q)}],
 \label{eq:A8}
\end{equation}
and
\begin{equation}
|Z|\le C\beta^{-2}\quad\text{on }B_{M/8}.
 \label{eq:A9}
\end{equation}

(v) Before exit, $\widehat{\mathbb E}[\exp(b\int |q|)]\le C_{b,\nu}\beta^{-\nu}$ for every fixed $b,\nu>0$. On intervals of length $l$,
\begin{equation}
\log\widehat{\mathbb E}[e^{b\int |q|}]\le C_{b,A_f}\log(2+l).
 \label{eq:A10}
\end{equation}

\noindent\textit{Proof.} For each slab, including a truncated one, the set of noises satisfying~\eqref{eq:G2}--\eqref{eq:G3} has probability at least $1/2$ for small $\beta$. Its enlargement by Cameron--Martin radius $A_f/\beta$ misses probability at most $e^{-A_f^2/(2\beta^2)}$ by Gaussian isoperimetry. There are at most $\exp((C_0+2C_1+o(1))/\beta^2)$ cells. The choice of $A_f$ allows a union over them and proves (i). Part (ii) is the difference of the two equations with Taylor's formula for $F$. All comparisons below hold for any choice of $\widehat H$ in (i). The restart in~\eqref{eq:R.3} uses the original noise and requires a separate probability estimate.

For (iii), on the final unit extend the bounded drift. The heat expansion bounds the density by $Cp_2$. Multiplication by the opposite-drift density gives at least $c p_1^2$ by conditional Cauchy--Schwarz on the two Girsanov factors given the Brownian endpoint, hence a lower bound $cp_{1/2}$. Transfer through the bi-Lipschitz coordinates.

For remaining lag $s=l-1$ and coordinate distance $r$, use the barriers
\begin{equation}
u_\pm(s,r)=C_\pm\tau^{-1\pm4\omega}e^{-r^2/(2\kappa_\pm\tau)},\qquad
 \tau=s+c_\pm,\quad \kappa_\pm=1\pm2\omega,\quad \omega=C\beta^{1/2},
 \label{eq:barriers}
\end{equation}
with $c_+$ large and $c_-$ small to bracket the unit bounds. Let $a'$ be the covariance of the path, so that $|a'-I|\le\omega$ in operator norm. Since
\begin{equation}
\frac{D^2u_\pm}{u_\pm}=\frac{z\otimes z}{\kappa_\pm^2\tau^2}-\frac{I}{\kappa_\pm\tau},\qquad |z|=r,
\end{equation}
we obtain
\begin{equation}
\begin{aligned}
 \frac{(\partial_s-\frac12a':D^2)u_+}{u_+}
 &\ge\frac{r^2(\kappa_+-1-\omega)}{2\kappa_+^2\tau^2}
 +\frac1\tau\Big(\frac{1-\omega}{1+2\omega}-1+4\omega\Big)\ge0,\\
 \frac{(\partial_s-\frac12a':D^2)u_-}{u_-}
 &\le\frac{r^2(\kappa_--1+\omega)}{2\kappa_-^2\tau^2}
 +\frac1\tau\Big(\frac{1+\omega}{1-2\omega}-1-4\omega\Big)\le0
 \end{aligned}\label{eq:barrier-check}
\end{equation}
for $0<\omega\le1/8$, since $(1-\omega)/(1+2\omega)\ge1-3\omega$ and $(1+\omega)/(1-2\omega)\le1+4\omega$. Thus $u_+$ is a supersolution and $u_-$ a subsolution. Since $\omega\log(T+2)=o(1)$, the factors $\tau^{\pm4\omega}$ are bounded above and below. Integrate against the test and subtract the exit error for the lower bound.

\step{The first bound in (v).}Let $k_s(z,y)$ be the density at lag $s$ of the path killed on exit, and let
\begin{equation}
\mathsf u(v,z)=\widehat{\mathbb E}_{v,z}\Big[\exp\Big(b\int|q|\Big)\Big]
\end{equation}
with the integral up to exit or the bottom. Then $\mathsf u$ is finite, since $q$ is bounded in space and integrable in time, and it satisfies the Duhamel bound
\begin{equation}
\mathsf u(v,z)\le1+b\int_0^v\!\!\int k_s(z,y)\,|q_{v-s}(y)|\,\mathsf u(v-s,y)\,dy\,ds .
 \label{eq:khas}
\end{equation}
Let $p>4$ and $1/r=1/2+1/p$. The kernel $k_s$ has a Gaussian upper bound at every lag, by~\eqref{eq:A7} for $s\ge2$ and by the heat expansion used for (iii) for $s<2$. Hence $k_s$ maps $L^r(\mathbb R^2)$ to $L^p(\mathbb R^2)$ with norm at most $Cs^{-1/2}$, and fractional integration in time with this kernel maps $L^r$ to $L^p$. Hölder's inequality gives $\||q|\mathsf u\|_r\le\|q\|_2\|\mathsf u\|_p$ in space-time, and $\|q\|_2^2\le K_RA_f^2$. Divide $[0,T+1]$ into $O_{b,p,A_f}(1)$ intervals on which $Cb\|q\|_2\le1/2$. On each of them the contribution of the interval itself to~\eqref{eq:khas} is absorbed in the left side, and the earlier intervals are bounded by induction. Hence $\|\mathsf u\|_p\le C_{b,p,A_f}((T+2)M^2)^{1/p}$.

To pass to a pointwise bound, estimate the spatial integral in~\eqref{eq:khas} for $s\le1$ by
\begin{equation}
\|k_s(z,\cdot)\|_{p/(p-1)}\|q_{v-s}\|_\infty\|\mathsf u_{v-s}\|_p\le Cs^{-1/p}\|f_{v-s}\|_2\|\mathsf u_{v-s}\|_p ,
\end{equation}
and for $s>1$ by
\begin{equation}
\|k_s(z,\cdot)\|_{r/(r-1)}\|q_{v-s}\|_2\|\mathsf u_{v-s}\|_p\le Cs^{-1/r}\|f_{v-s}\|_2\|\mathsf u_{v-s}\|_p .
\end{equation}
Apply Hölder's inequality in time with exponents $r/(r-1),2,p$. Since $r/(r-1)=2p/(p-2)$ is less than $p$ for $p>4$ and greater than $r$, the kernels $s^{-1/p}$ and $s^{-1/r}$ have finite norms on $(0,1)$ and $(1,\infty)$. This gives $\mathsf u\le C_{b,p,A_f}((T+2)M^2)^{1/p}$, which is at most $C_{b,\nu}\beta^{-\nu}$ if $p\nu>P+2Q$.

\step{Proof of (iv).}By~\eqref{eq:A6},
\begin{equation}
\widehat{\mathcal L}e^{\Lambda Z}=\Lambda e^{\Lambda Z}\big(q+\mathsf b-\Lambda|d|^2/2\big)\le\Lambda q\,e^{\Lambda Z},\qquad
 \widehat{\mathcal L}e^{\mu Z}\ge\mu q\,e^{\mu Z},
\end{equation}
and the Feynman--Kac formula gives~\eqref{eq:A8}. For~\eqref{eq:A9} include the event of \cref{cor:simul} with a larger $J$. At the bottom $\widehat H=0$, so~\eqref{eq:D3} gives $|Z_0|\le C\beta^{-2}$ for $H^i=H$. The comparison principle bounds $|H^u-H|$ by $\lambda^{-1}\sup|\log u|$, so the same holds for $H^i=H^u$. By the proof of \cref{cor:simul} and~\eqref{eq:I1}, $|\log M_v-\lambda\mathbb E[H_v(0)]|\le CL_0$, and by~\eqref{eq:D2} the mean height changes by at most $C$ per unit of time. Together with~\eqref{eq:D3} and~\eqref{eq:A5} this gives $|Z|\le C(\beta^{-2}+T)$ throughout the slab.

Start in $B_{M/8}$ and let $E$ be the event that the path reaches the bottom before leaving the ball of radius $M/2$. Its complement has probability at most $Ce^{-cM^2/(T+2)}$. In the first bound of~\eqref{eq:A8} the paths in $E$ contribute at most $e^{C\beta^{-2}}$ by (v). By Cauchy--Schwarz the other paths contribute at most $\exp(C\beta^{-2}+CT-cM^2/(T+2))\beta^{-\nu}$, which is at most one since $Q\gg P$. In the second bound keep only the paths in $E$ and use $\widehat{\mathbb E}[\mathbf1_Ee^{-\mathsf a}]\ge\widehat{\mathbb P}[E]^2/\widehat{\mathbb E}[e^{\mathsf a}]$ with $\mathsf a=\mu\int|q|$, to obtain $e^{\mu Z}\ge ce^{-C\beta^{-2}}\beta^{\nu}$. This proves~\eqref{eq:A9}.

\step{Proof of~\eqref{eq:A10}.}From any start the mean of $|q|$ at lag $s$ is at most $C(1+s)^{-1/2}\|f_{v-s}\|_2$. For $s\le1$ this is the supremum bound for $q$. For $s>1$ use $\|k_s(z,\cdot)\|_2\le Cs^{-1/2}$. Let $\mathcal I$ be a time interval of length at most $l$ on which $\int\|f\|_2^2\le c_0(1+b^2\log(2+l))^{-1}$ with $c_0$ small. By Cauchy--Schwarz in time, the mean of $b\int_{\mathcal I}|q|$ from any start in $\mathcal I$ is at most
\begin{equation}
Cb\big(\log(2+l)\big)^{1/2}\Big(\int_{\mathcal I}\|f_v\|_2^2\,dv\Big)^{1/2}\le\tfrac12 .
\end{equation}
Expand the exponential and order the times. By the Markov property the $j$th moment of $b\int_{\mathcal I}|q|$ is at most $j!\,2^{-j}$, so its exponential has mean at most two from every start. An interval of length $l$ is a union of $1+C(1+b^2\log(2+l))A_f^2$ such pieces. Multiply the bounds by the Markov property to obtain~\eqref{eq:A10}. \hfill\(\square\)

The next lemma is a Harnack type argument for the two power comparisons in~\eqref{eq:A8}. Suppose that $Z$ is still close to its maximum somewhere at the top of a cylinder. By the first comparison $Z$ is then close to its maximum on much of the region at the bottom where the backward path arrives. By the second comparison $Z$ is not far below its maximum anywhere in the interior at the top. Thus the oscillation decreases by a fixed factor each time the cylinder is shortened by a fixed factor, and a polynomial delay reduces it from $O(\beta^{-2})$ to $O(|\log\beta|)$.

\numresult{Lemma}{lem:osc}{Oscillation contraction and times of large slope}The following holds on the event of \cref{lem:slab}.

(i) There are fixed $0<\gamma<\rho<1$ and $K,\epsilon>0$, independent of $A_f$, such that on a coordinate cylinder of length $l\ge4$, radius $K\sqrt{Al}$ and oscillation of $Z$ at most $A$, we can replace $(l,A)$ by $(\gamma l,\rho A)$ whenever $A$ exceeds a fixed threshold and $\log\widehat{\mathbb E}[e^{2\Lambda\int|q|}]\le\epsilon A$ at all starts.

(ii) On every cylinder of duration and radius at most $h$,
\begin{equation}
\operatorname{osc}\log U\le CL_0,\qquad
 \operatorname{osc}\log W\le CL_0\quad\text{after a polynomial delay},\label{eq:A11}
\end{equation}
with the sharper spatial estimate at each time
\begin{equation}
\operatorname{osc}_{\rm space}\log U_v\le\xi|\log\beta| .
 \label{eq:A11s}
\end{equation}
For polynomial $v$ the normalizers satisfy
\begin{equation}
|\log(M_{a+v}/(M_a M_v))|\le CL_0 .
 \label{eq:A11a}
\end{equation}

(iii) On interior units $|d|\le C$. For fixed $d_*>0$ there exist fixed $H_0,\zeta>0$ such that
\begin{equation}
\int_{(v-H_0)_+}^v\|f_r\|_2^2dr\le\zeta^2
 \implies \sup_{\rm interior}|\nabla H^i_{a+v}|\le d_* .
 \label{eq:A12}
\end{equation}
Consequently the slopes are bounded on these cylinders and their spatial supremum exceeds $d_*$ for at most $C(d_*)$ units of time. For $H^i=H^u$ this holds after a polynomial delay.

\noindent\textit{Proof.} For (i) let $S_0$ be the maximum of $Z$ on the cylinder and $w=S_0-Z\in[0,A]$. The inner cylinder consists of the last $\gamma l$ units and the central radius $\kappa\sqrt{Al}$. Write $c_3\le1\le C_3$ for the constants in the exponents of~\eqref{eq:A7}, and let $g_1,g_2$ be the upper and lower Gaussians there, for two starting points of the inner cylinder and the bottom time. Let $\eta\in(0,1/4]$.

\step{The maximum is nearly attained.}Suppose that $w(z_1)\le\eta A$ at some point $z_1$ of the inner cylinder. Use the first inequality in~\eqref{eq:A8} at $z_1$, stopped at the bottom or on exit. Dividing by $e^{\Lambda S_0}$ and applying Cauchy--Schwarz to the forcing factor gives
\begin{equation}
e^{-\Lambda\eta A}\le\widehat{\mathbb E}\big[e^{-\Lambda w_{\rm stop}+\Lambda\int|q|}\big]
 \le\big(\widehat{\mathbb E}[e^{-\Lambda w_{\rm stop}}]\big)^{1/2}e^{\epsilon A/2}.
\end{equation}
Exits and arrivals outside the central half of the bottom have probability at most $Ce^{-c_3'K^2A}$, where $c_3'>0$ depends on $c_3$ only. Hence, if $c_3'K^2\ge2\Lambda\eta+\epsilon+1$ and $A$ exceeds a fixed threshold,
\begin{equation}
\int g_1e^{-\Lambda w}\ge c\,e^{-(2\Lambda\eta+\epsilon)A}
 \label{eq:harnack-1}
\end{equation}
over the central half of the bottom.

\step{Comparison of the two Gaussians.}Let $z_2$ be any other point of the inner cylinder. Fix $\varsigma=1+2C_3/c_3+\Lambda/\mu$. The lags from $z_1,z_2$ lie in $[(1-\gamma)l,l]$, and their distance is at most $2\kappa\sqrt{Al}$. In the exponent of $g_1^{\varsigma/(\varsigma-1)}g_2^{-1/(\varsigma-1)}$ the Gaussian decay dominates, and completing the square gives an integral at most $Ce^{C\kappa^2A}$. By Hölder's inequality and $\varsigma\Lambda\ge\mu$,
\begin{equation}
\int g_2e^{-\mu w}\ge\int g_2e^{-\varsigma\Lambda w}
 \ge ce^{-C\kappa^2A}\Big(\int g_1e^{-\Lambda w}\Big)^{\varsigma}.
 \label{eq:harnack-2}
\end{equation}

\step{The deficit at the second point.}Use the second inequality in~\eqref{eq:A8} at $z_2$. Cauchy--Schwarz and $e^{-\mu w/2}\ge e^{-\mu w}$ give
\begin{equation}
e^{-\mu w(z_2)}\ge\widehat{\mathbb E}[e^{-\mu w_{\rm stop}-\mu\int|q|}]
 \ge e^{-\epsilon A}\big(\widehat{\mathbb E}[e^{-\mu w_{\rm stop}}]\big)^2 .
\end{equation}
The lower bound in~\eqref{eq:A7} loses at most $Ce^{-c_3'K^2A}$ by exits. Combining~\eqref{eq:harnack-1} and~\eqref{eq:harnack-2}, this loss is absorbed if $c_3'K^2\ge \varsigma(2\Lambda\eta+\epsilon)+C\kappa^2+1$, and
\begin{equation}
w(z_2)\le C_4(\eta+\epsilon+\kappa^2)A+C_4
\end{equation}
with $C_4$ depending only on $\mu,\Lambda$ and the constants in~\eqref{eq:A7}.

\step{Choice of the constants.}Take successively
\begin{equation}
\eta=\epsilon=\kappa^2=\frac1{12(1+C_4)},\qquad
 c_3'K^2=\varsigma(2\Lambda\eta+\epsilon)+C\kappa^2+2,\qquad
 \rho=1-\eta,\qquad \gamma=\min\Big(\frac{\kappa^2}{K^2},\frac\rho2\Big).
 \label{eq:harnack-choice}
\end{equation}
If the first alternative fails, the maximum over the inner cylinder is below $S_0-\eta A$ and the oscillation there is at most $\rho A$. Otherwise it is at most $A/4+C_4\le\rho A$ once $A\ge2C_4$. The new cylinder has length $\gamma l$ and radius $K\sqrt{\rho A\gamma l}\le\kappa\sqrt{Al}$, so it is contained in the inner one. The constants in~\eqref{eq:A7} are independent of $A_f$, and so are all the constants chosen here. This proves (i).

For (ii), from~\eqref{eq:A9} at most $3|\log\beta|/|\log\rho|$ contractions suffice to reach $e|\log\beta|$ for any fixed $e>0$, using the arbitrary loss in \cref{lem:slab}(v). Reserve the final half of a sufficiently long slab for the targets, using~\eqref{eq:G3} to fit physical cylinders. For flat starts truncated at zero use~\eqref{eq:A8} directly. This gives the bound for $\log W$. For~\eqref{eq:A11s},~\eqref{eq:A5} and arbitrarily small $e$ suffice at equal times. The bound for $\log U$ over time differences uses~\eqref{eq:A11a}, which we prove next.

The power comparisons~\eqref{eq:S.0} with $h=0,h'=\lambda^{-1}\log U_a$ and Jensen bound this ratio below by $\mathbb E[U_a^{\mu/\lambda}]^{\lambda/\mu}$, at least a power of $\beta$ by interpolation with~\eqref{eq:A1}. Recall the envelope $M_x^*$ of~\eqref{eq:S.2}, which is unrelated to the time normalizer $M_v$. With $b=\Lambda/\lambda$, independence,~\eqref{eq:S.2} and~\eqref{eq:S.1} bound it above by $\mathbb E[M_x^*](q_v[(1+|\cdot|)^{4b}])^{1/b}\le C(1+v)^4$.

For (iii) we first continue the contraction to a fixed scale. To reach fixed length $l_*\ge4$ and oscillation $A_*=C_f\log(2+l_*)$, take $A_j=\rho^j C\beta^{-2}$ down to $A_*$ and $l_j=l_*(A_j/A_*)^m$, $m=\log\gamma/\log\rho$. By~\eqref{eq:A10}, $C\log(2+l_j)\le\epsilon A_j$ for large $C_f$. If truncated at zero, start at the first fitting length since the age is then at most $l_j/\gamma$, and~\eqref{eq:A8}--\eqref{eq:A10} bound $|Z|$ by $C\log(2+\text{age})$. This also covers ages below $l_*$. The maximal length $O(l_*\beta^{-2m})$ has exponent independent of $A_f$.

We next bound $d$ on interior units. For the actual drift operator $\mathcal L^i$, $g=|d|^2$ satisfies
\begin{equation}
\mathcal L^i Z\le q-\mu g/2,\qquad
 \mathcal L^i g\le-|\nabla d|^2+Cg+|\nabla q|^2
\end{equation}
by~\eqref{eq:A5}--\eqref{eq:A6}. On a unit cylinder set $E=\exp(\kappa(Z-c)-\kappa\int\|q\|_\infty)$ for a local value $c$ and $0<\kappa<\mu/4$. Then $E\asymp1$ and
\begin{equation}
\mathcal L^i(Eg)\le E[-|\nabla d|^2/2-c_1g^2+Cg+|\nabla q|^2].
\end{equation}
A squared cutoff $\psi^2$ adds at most $E[\psi^2|\nabla d|^2/4+c_1\psi^2g^2/2+Cg]$ since $|DF|\lesssim1+\sqrt g$. The negative quartic absorbs $Cg$ whenever $\psi^2Eg$ exceeds a fixed constant. Subtract $C\int\|\nabla q\|_\infty^2$ and apply the maximum principle using~\eqref{eq:A4}, with $d=0$ at a flat bottom. The spatial maximum is absolutely continuous by local integrability of the time derivative after noise cancellation.

To prove~\eqref{eq:A12}, start at length $H_0$ and oscillation $C_f\log(2+H_0)$. With $\int\|q\|_{C^2}\le C\sqrt{H_0}\zeta$, contraction to bounded oscillation leaves length $\gtrsim H_0/(1+\log(2+H_0))^m$. To reach a prescribed $a_*>0$, take radius $K_1\sqrt l$. A half-level set occupying half the central bottom ball of radius $\sqrt l$ has arrival probability $c_2>0$ from that ball in the last quarter by~\eqref{eq:A7}, subtracting exits for large $K_1$. By~\eqref{eq:A8} one extreme improves by at least
\begin{equation}
\min\{-\Lambda^{-1}\log(1-c_2(1-e^{-\Lambda a_*/2})),
 \mu^{-1}\log(1+c_2(e^{\mu a_*/2}-1))\}-C\sqrt{H_0}\zeta .
\end{equation}
Shorten by $4K_1^2$ and repeat finitely often. Choose $H_0$ large, then $\zeta$ small. For shorter flat ages use~\eqref{eq:A8} directly.

Subtract the forcing primitive on the last unit. The averaged drift in the difference equation is bounded by the unit estimate, so the new source is $O(\zeta)$. The local linear gradient bound gives $|d|\lesssim a_*+\zeta$, including truncated units with zero initial data. Choose $a_*$ small in terms of $d_*$ and use~\eqref{eq:A5}. One choice of $\widehat H$ covers the target cylinder, so Fubini bounds the duration of the exceptional times by $H_0 A_f^2/\zeta^2$. \hfill\(\square\)

The next lemma transfers the Gaussian bounds from the flow of $\widehat H$ to the true kernel. For the mixed powers $e^{aZ}V^b$ with $a,b$ close to one, completing a square absorbs the difference of the two drifts, except during a bounded total time when the slope is large.

\numresult{Lemma}{lem:kernel}{Kernel transfer}On the event of \cref{lem:slab} let $V$ be a positive solution of the linearized equation along $H^i$ and put $r=\nabla\log V$, $w=DF(\widehat p+d)-DF(\widehat p)$. For constants $a,b$,
\begin{equation}
\frac{\widehat{\mathcal L}(e^{aZ}V^b)}{e^{aZ}V^b}-a q
 =a(\mathsf b-a|d|^2/2)+b(w-ad)\cdot r-b(b-1)|r|^2/2 .
 \label{eq:A13}
\end{equation}
Let $a_\pm=1\pm\eta$, $b_\pm=1\pm4\eta$ with $0<\eta<1/20$. For $d_*$ small depending on $\eta$ let $E$ be the set of times at which the slope bound $d_*$ of~\eqref{eq:A12} fails. Then at any stop before exit
\begin{equation}
\begin{aligned}
 e^{a_+ Z}V^{b_+}
 &\le \widehat{\mathbb E}\left[e^{a_+ Z_{\rm stop}+\int(a_+ q+C'_\eta\mathbf1_E)}
 V_{\rm stop}^{b_+}\right],\\
 e^{a_- Z}V^{b_-}
 &\ge \widehat{\mathbb E}\left[e^{a_- Z_{\rm stop}+\int(a_- q-C'_\eta\mathbf1_E)}
 V_{\rm stop}^{b_-}\right].
 \end{aligned}
 \label{eq:A14}
\end{equation}
The factors from $E$ are bounded above and below, and the inequalities extend to bounded nonnegative data. After a polynomial delay $\operatorname{osc}\log Y\le CL_0$ on every cylinder of duration and radius at most $h$.

\noindent\textit{Proof.} The identity~\eqref{eq:A13} follows from~\eqref{eq:A6} by differentiation. Choose $d_*$ so that $\|D^2F-I\|\le\eta/10$ along the slope segment outside $E$. There $w=Gd$ for a symmetric matrix with $\|G-I\|\le\eta/10$, and $\mathsf b$ lies between $(1\pm\eta/10)|d|^2/2$. Hence
\begin{equation}
|w-a_\pm d|\le1.1\,\eta|d|,\qquad
 \pm\big(\mathsf b-a_\pm|d|^2/2\big)\le-0.45\,\eta|d|^2,\qquad
 \tfrac12|b_\pm-1|=2\eta .
\end{equation}
The right side $\mathcal S_\pm$ of~\eqref{eq:A13} therefore satisfies
\begin{equation}
\pm\mathcal S_\pm\le-0.45\,a_\pm\eta|d|^2+1.1\,b_\pm\eta|d||r|-2b_\pm\eta|r|^2\le0 .
\end{equation}
The quadratic form is negative definite because $(1.1b_\pm)^2<4(0.45a_\pm)(2b_\pm)$, that is $1.21b_\pm<3.6a_\pm$, for $0<\eta<1/20$. On $E$ completing the square gives an error bounded by $C_\eta|d|^2\le C'_\eta$. This gives~\eqref{eq:A14}.

By~\eqref{eq:A12} the factors from $E$ are bounded above and below. Approximation and absolute continuity extend the inequalities to bounded nonnegative data. Repeat the proof of \cref{lem:osc}(i) for $\log Y$ with powers $b_\pm$, using~\eqref{eq:A14} in place of~\eqref{eq:A8}. On a larger polynomial cylinder the new logarithmic costs are $O(L_0)$ by~\eqref{eq:A10} and the bound on $\operatorname{osc} Z$. Contract from $2C_*\beta^{-2}$ to $CL_0$, reserving this polynomial duration before choosing $P,Q$ and the delay. \hfill\(\square\)

\numresult{Proposition}{prop:cylinder}{Heat comparison on polynomial cylinders}With probability at least $1-e^{-J/\beta^2}$ the following estimates hold throughout $[0,n]\times B_{\exp(C_1/\beta^2)}$.

(i) On every cylinder of duration and radius at most $h$, slopes are bounded and their spatial supremum exceeds $d_*$ for at most $C(d_*)$ units of time.

(ii) For $v=t-s\in[h/2,3h]$ and measurable $0\le f\le1$,
\begin{equation}
\beta^\xi P_{(1-\delta)v}f-e^{-\beta^{-3}}
 \le K_{s,t}f\le\beta^{-\xi}P_{(1+\delta)v}f+e^{-\beta^{-3}}.
 \label{eq:A2}
\end{equation}

(iii) For $0<v\le h$, the spatial $L^2$ norms of $\check\chi*K_{s,t}(x,\cdot)$ and its $x$-gradient are at most $C\beta^{-\xi}(1+v)^{-1/2}$.

(iv) After a polynomial delay these estimates hold uniformly for $H^u,K^u$, and on these cylinders
\begin{equation}
\operatorname{osc}\log W+\operatorname{osc}\log Y\le CL_0 .
 \label{eq:A3}
\end{equation}
The delay exponent is independent of $J,C_*,C_1$. A finite list of exponents and deterministic restarts is allowed by increasing $J$.

\noindent\textit{Proof.} Part (i) is \cref{lem:osc}(iii), and~\eqref{eq:A3} combines~\eqref{eq:A11} with the last assertion of \cref{lem:kernel}. The remaining two parts follow from~\eqref{eq:A14}.

For the smoothing bound (iii) stop at coordinate radius $\beta^{-3}\sqrt{1+v}$. Apply the upper comparison with Hölder powers $2/b_+,2/(2-b_+)$ and~\eqref{eq:A7} on $f^2$, $\|f\|_2,\|f\|_\infty\le1$. Arbitrarily small oscillation and forcing losses give $C\beta^{-\xi}v^{-1/2}$ for $v\ge2$. Take dual tests $\chi*g$, $\|g\|_2\le1$, bounded with bounded first derivatives, and apply the last-unit gradient bound including initial data at short lags.

For~\eqref{eq:A2} stop at coordinate radius $\beta^{-3}\sqrt h$ or $s+1$. By~\eqref{eq:A7},~\eqref{eq:G3} and~\eqref{eq:A5} the probabilities $\widehat\pi$ that the path of $\widehat H$ ends in given unit squares have Gaussian bounds of variances $(1\pm\delta/10)v$, with exit error $\epsilon_0=Ce^{-c\beta^{-6}}$. For $\sigma_0>1$, Hölder in~\eqref{eq:A14} bounds actual probabilities above by $\beta^{-\xi/4}(\widehat\pi+\epsilon_0)^{1/(b_+\sigma_0)}$ and below by $\beta^{\xi/4}\widehat\pi^{\,\sigma_0/b_-}$. Indeed for the lower bound use
\begin{equation}
\widehat{\mathbb E}[\mathbf1_A e^{-a_-\int |q|}]
 \ge \widehat{\mathbb P}[A]^{\sigma_0}
 (\widehat{\mathbb E}[e^{a_-\int |q|/(\sigma_0-1)}])^{1-\sigma_0}.
\end{equation}
Choose $\sigma_0-1,\eta$ so both powers $u$ satisfy $|1-u|<\min(\delta/10,\xi/(8D))$, then the oscillation coefficient and forcing loss sufficiently small. Raising the Gaussian to $u$ introduces a factor of order $v^{1-u}$ and divides variance by $u$. Tails beyond $2\beta^{-2}\sqrt h$ contribute at most $Ce^{-c\beta^{-4}}$.

On the last unit extend the bounded drift from a $\beta^{-3}$ enlargement, at the cost of the exit error. Keep a fixed multiple of Lebesgue measure on each starting square below and sum $Cp_4$ from square centers above. Moving centers within squares and adding bounded variances fit the remaining variance margins. Polynomial counts are absorbed by the additive error. \hfill\(\square\)

\subsection{Delayed resampling and the linear response}\label{sec:delayed}

Let $\mathbb Q$ be the joint law of the noise tilted by $U_T(x)$ and of the backward path $X$ of the flat flow started from $(T,x)$. Set
\begin{equation}
w=\beta^{-1},\quad L_{\rm bl}=\beta^{-1/4},\quad d_0=\beta^{-P_0},\quad
 h=\beta^{-P_0-20},\quad R=h^2,\quad s_0=0.99 .
\end{equation}
Use a smooth nonnegative partition of unity of spacing $w$ with supports $[b-2w,b]$, derivatives $O(1/w)$ and bounded overlap. Restriction to an interval creates only boundedly many jumps. Shorten final right endpoints to $T$. Put $e=\min(b+h,T)$ and $z=X_e$, the \emph{center} of the block that ends at $b$. The event of \cref{prop:cylinder} controls all cylinders at once, and we call it the \emph{simultaneous} event. Work in the inner half of its ball, centered at $x$, after a polynomial delay covering all enlarged cylinders.

Time is thus cut into blocks near $b$ of length of order $w$, each viewed from the position $z$ of the path $h$ units later. Whether the local estimates hold on the block is decided by \emph{recent} events, which depend only on $z$ and the noise during the $d_0$ units before $b$. Since $h$ is much longer than $d_0$, the effect of that noise at time $e$ has been smoothed out, and $z$ is almost independent of it, as the next lemma shows.

\numresult{Lemma}{lem:delayed}{Delayed resampling}Let $b\ge d_0$, $e=b+h\le T\le n$ and $I=[b-d_0,b]$. Suppose $E(z)$ depends only on $z$ and the noise on $I$, with ordinary probability at most $\eta$ at each fixed center. For $0\le G\le1$ measurable in $z$ and the noise outside $I$, and any prescribed $A>0$,
\begin{equation}
\mathbb E_{\mathbb Q}[G\mathbf1_{E(z)}]
 \le 2\eta\mathbb E_{\mathbb Q}[G]+e^{-A/\beta^2}.
 \label{eq:R.1}
\end{equation}

\noindent\textit{Proof.} Resample the noise on $I$ at fixed outside noise and $z$. Let $\varrho,\widetilde\varrho$ be the joint densities of noise and $z$ before and after resampling, as in \cref{lem:resample}. With $g=D_I H_e$ the white noise derivative,~\eqref{eq:S.4} gives for $p\ge2$
\begin{equation}
\|\varrho^{1/p}-\widetilde\varrho^{1/p}\|_p\le Cp^2\|\,|g(z)|\,\|_{p,\mathbb Q},\qquad
 |g(y)|^2=\beta^2\int_I\|\check\chi*K_{v,e}(y,\cdot)\|_2^2dv .
 \label{eq:R.2}
\end{equation}

Deterministically $|g|\lesssim\beta\sqrt{d_0}$. Apply \cref{prop:cylinder}(iii) with $\xi=1$ and duration $\beta^{-P_0-21}\ge h+d_0$. Since $h\le e-v\le h+d_0$ for $v\in I$, the integral in~\eqref{eq:R.2} gives $|g|\lesssim\sqrt{d_0/h}=\beta^{10}$ on this event. With $C_1>C_0+2$ the complementary probability, including exits, is at most $e^{-J/(3\beta^2)}$ by~\eqref{eq:A1} and bounded drift up to exit.

Take $p=c/(\beta^2|\log\beta|)$ with $c$ large compared with $A$, then $J$ large compared with $c(P_0+20)$. Thus $\||g(z)|\|_{p,\mathbb Q}\lesssim\beta^{10}$. On $\varrho>2\widetilde\varrho$ the root difference is at least $c'\varrho^{1/p}/p$, giving probability at most $(Cp^3\beta^{10})^p=\exp\{-(4c+o(1))/\beta^2\}\le e^{-A/\beta^2}$. Let $d\pi$ be the reference product measure and $E_I$ integration over the noise on $I$. Then $\widetilde\varrho=E_I[\varrho]$, so
\begin{equation}
\int G\mathbf1_{E(z)}\widetilde\varrho\,d\pi
 =\int G E_I[\mathbf1_{E(z)}]\widetilde\varrho\,d\pi
 \le\eta\int G\varrho\,d\pi .
\end{equation}
On $\varrho\le2\widetilde\varrho$ use twice this bound. \hfill\(\square\)

When the lemma is applied to a positive upper bound, restrictions to the simultaneous event, which involve the noise on $I$, are dropped first.

On a typical block all slopes are small, continuations of the flow from different inputs have nearly the same gradients, and the fluctuating part of the Hessian averages out. The balance condition~\eqref{eq:M1a} enters here. Put
\begin{equation}
A=D^2F(p)-\lambda I,\quad B_2=A,\quad B_4=|A|^2,\quad
 \mathcal L=\partial_v-\Delta/2-DF(p)\cdot\nabla,\quad p=\nabla H .
\end{equation}
With $\zeta$ equal to one on $B_{2R}(z)$ and supported on $B_{3R}(z)$, define the correctors $C_j(v)=\int_0^{L_{\rm bl}} P_a(\zeta B_j(v-a))\,da$, $j=2,4$.

\numresult{Lemma}{lem:local}{Local gradients and correctors}Consider continuations as in~\eqref{eq:A3} on the event of \cref{prop:cylinder}. Outside events as in~\eqref{eq:R.1}, of probability $O_N(\beta^N)$ for every $N$ at fixed $z$, the following holds.

(i) Throughout $[b-2w-L_{\rm bl},b]\times B_{3R}(z)$,
\begin{equation}
\begin{aligned}
 |p|+|\nabla p|\le C\beta^{s_0},\quad |p-\beta X'|\le C\beta^{1.99},\\
 |\nabla(H^u-H)|+|\nabla\log Y|+|\nabla K_{r,v}f|\le C\beta^3 .
 \end{aligned}
 \label{eq:R.3}
\end{equation}
Here $X'$ is the free unit-amplitude slope since $b-d_0$, $|f|\le1$ and $r\le b-d_0$. The slope difference estimate holds also for two flat flows of different starting times, both before $b-d_0$.

(ii) On the \emph{core} $[b-2w,b]\times B_R(z)$ of the block,
\begin{equation}
\begin{gathered} |C_j|\lesssim m_j=L_{\rm bl}\beta^{js_0},\quad
 |\nabla C_j|\lesssim n_j=\sqrt{L_{\rm bl}}\,\beta^{js_0},\\
 |\mathcal LC_j-B_j|\lesssim a_j,\qquad
 (a_2,a_4)=(\beta^{2+1/12},\beta^4).\end{gathered}
 \label{eq:R.4}
\end{equation}
A block is called \emph{retained} if the simultaneous event and these estimates hold on it, and \emph{discarded} otherwise.

\noindent\textit{Proof.} \textbf{Local gradients.} Start $\widehat H$ flat at $b-d_0$ and impose~\eqref{eq:G2}--\eqref{eq:G3} on an enlargement containing all coordinate cylinders below with exit errors $O(e^{-c\beta^{-3}})$. Each height difference $V$ from this restart, after subtracting the earlier normalizing constant, is $O(\beta^{-2})$ by~\eqref{eq:D3},~\eqref{eq:A11a} and comparison. It satisfies~\eqref{eq:A6} with $q=0$. Apply both oscillation contractions in the proof of \cref{lem:osc}, to the fixed scale and then below it, to reach a small fixed oscillation $a_*$.

In restart coordinates the unit-cylinder interior gradient estimate for bounded drift and source $f_0$ is $C(\operatorname{osc} V+\|f_0\|_\infty)$. Indeed the heat $W^{2,1}_p$ estimate at fixed $p>4$ absorbs the $O(\beta^{1/2})$ coefficient perturbation. Localize on nested cylinders with gaps halving. Spatial interpolation absorbs less than $1/8$ of the next second-derivative norm, at inverse gap squared times the oscillation after subtraction of a constant. Sum and use parabolic Sobolev embedding.

For $|f_0|\le C|\nabla V|^2$, let $M$ maximize gradient magnitude times parabolic distance to sides and bottom. At a point realizing at least half this maximum, with distance $d$, apply the scaled linear estimate at radius $cd/(1+M)$. The gradient there is at most $2M/d$, so $M/2\le C(1+M)a_*/c+C'cM$. Choose $c$, then $a_*$ small.

Starting from length $d_0/2$, retain length $\beta^{-2m}$ by choosing $P_0>2m+6+3|\log\gamma|/|\log\rho|$. Indeed the large-oscillation phase needs at most $3|\log\beta|/|\log\rho|$ steps, and a fixed shortening lets the next initial cylinder fit. Scaling gives $|\nabla V|\lesssim\beta^m$ also on the preceding $2\beta^{-m}$ units on a suitable enlargement, since~\eqref{eq:G3} bounds the coordinate motion. The unit gradient estimate for the slope difference in the actual drift, with source $(DF(p)-DF(\widehat p))\cdot\nabla\widehat p$, gives~\eqref{eq:R.3} for $p$.

For $\log Y$ the restart-drift source lies between $|\nabla\log Y|^2/4-C\beta^{2m}$ and $|\nabla\log Y|^2+C\beta^{2m}$. Repeat the contraction from length $\beta^{-m}$ retaining $\beta^{-6}$, choosing $m>12+3|\log\gamma'|/|\log\rho'|$ before $P_0$ for this contraction pair. The stopped forcing cost $O(\beta^m)$ only halves the fixed improvements. On the final scaled cylinder the extra drift is $O(\beta^{m-3})$. The quadratic estimate gives the logarithmic gradient bound. The linear estimate there gives the same bound for $\nabla K_{r,v}f$ by boundedness of the response.

\step{Correctors.}By~\eqref{eq:R.3},
\begin{equation}
A=\beta^2 \mathsf A+O(\beta^{2.97}),\qquad
 \mathsf A=D^2P_4(X')-\kappa_* I .
\end{equation}
By~\eqref{eq:M1a}, $\mathbb E[\mathsf A]=O(d_0^{-1})$ and $\mathbb E[|\mathsf A|^2]=O(1)$. The spatial covariances of $\mathsf A$ and $|\mathsf A|^2$ have uniformly bounded $L^1$ norms. Indeed each connected Wick pairing crosses twice or more, and Plancherel applies since the slope covariance multiplier is bounded by $|\widehat\chi|^2$. Thus centered cutoff averages at lag $L_{\rm bl}$ cost $C_kL_{\rm bl}^{-1/2}$ in every fixed norm by hypercontractivity.

Unit-cell increments are bounded by $C_k(|\Delta x|+|\Delta v|^{1/2})$ by isometry and heat dissipation. Impose threshold $\beta^{1/12}$ using a $\beta^8$ mesh and quarter-Hölder control by high moments, since $L_{\rm bl}^{-1/2}=\beta^{1/8}$. Its failure is another recent event. On the core $\mathcal LC_j-B_j=-P_{L_{\rm bl}}(\zeta B_j(v-L_{\rm bl}))-DF(p)\cdot\nabla C_j$, proving~\eqref{eq:R.4} by the heat gradient bound. \hfill\(\square\)

The Hessian error $A$ has size $\beta^2$, and the integral of $|\nabla Y|^2$ along a path has mean of order one, so absolute values would give $O(\beta^2)$ below. Since $A$ has nearly zero mean, the corrector gains a further power of $\beta$.

\numresult{Lemma}{lem:response}{Signed linear response}Let $Y_v=K_{r,v}f$ with $|f|\le1$ measurable by $r$, and $g=\nabla Y$. On any deterministic interval $I_*$ after the delay from $r$,
\begin{equation}
\mathbb E\left[U_T(x)\left|\int_{I_*}K_{v,T}A[g,g](x)\,dv\right|\right]
 \lesssim\beta^{2+1/12}\mathbb E_{\mathbb Q}[f(X_r)^2]+C_N\beta^N.
 \label{eq:R.5}
\end{equation}

\noindent\textit{Proof.} We call the integral of $|g|^2$ along the path the energy. The martingale square identity bounds total expected energy by $\mathbb E_{\mathbb Q}[f(X_r)^2]$. From any point remaining energy has mean at most one and second moment at most two by ordering times.

For $e=b+h$, $u=b-h\ge r$, set $G=\inf_c P_{1.8h}|Y_u-c|^2(z)$. On the simultaneous event, for centers in the inner half of its ball and up to $O(e^{-c_0\beta^{-3}})$,
\begin{equation}
E_b=\int_{b-2w}^b K_{v,e}|g|^2(z)dv
 \le C\beta^{-C} G\le C'\beta^{-C'}\int_u^e K_{v,e}|g|^2(z)dv .
\end{equation}
Indeed $E_b\le K_{b-2w,e}|Y_{b-2w}-c|^2(z)$. Use~\eqref{eq:A2} with $\delta=.05$ from $u$, square via $(P_{1.07h}|f_0|)^2\lesssim P_{.65h}|f_0|^2$ for $f_0=Y_u-c$ by Gaussian Cauchy--Schwarz, then apply~\eqref{eq:A2} again. The variance is at most $(.65+1.07)h<1.8h$. Conversely take $c=Y_e(z)$ and use the lower variance $1.90h$ and the square identity.

Since $u=b-h<b-d_0$, $G\le1$ uses only $z$ and noise before the resampled interval. Apply~\eqref{eq:R.1} to $G$ between the two energy comparisons. In summing, the term multiplied by $\eta$ counts each unit of energy at most $C(1+h/w)$ times. The additive error is multiplied by the number of blocks, at most $C e^{C_0/\beta^2}$, so take the exponent $A$ of~\eqref{eq:R.1} larger than $C_0+1$. The polynomially many blocks with $e=T<b+h$ use fixed-center failures and~\eqref{eq:A1}.

Simultaneous failures and excursions beyond $R/2$ use the second energy moment and bounded drift up to exit, with exponential errors chosen small compared with the inverse number of blocks.

On retained cores let $\theta$ be the function of the time partition and $\psi$ a spatial cutoff from $R/2$ to $R$ with derivatives $O(R^{-i})$ of orders $i=1,2$. Integrate $\mathcal L(\theta\psi^2|g|^2)$ against $K_{v,e}$ from the vanishing bottom to any cut endpoint. Since $|\mathcal Lg|\lesssim\beta^{s_0}|g|$, both endpoint energy and integrated $\theta\psi^2|\nabla g|^2$ cost $C\beta^{s_0}E_b$. Absorb cutoff cross terms with half the derivative square and $CR^{-2}E_b$. Testing $\theta\psi^2 C_2:(g\otimes g)$ on the restricted interval now gives the bound
\begin{equation}
C(a_2+m_2\beta^{s_0}+n_2\beta^{s_0/2})E_b
\end{equation}
for the signed integral. Indeed $|\mathcal L(g\otimes g)|\le C(\beta^{s_0}|g|^2+|\nabla g|^2)$, and the $\nabla C_2$ cross term is bounded by $Cn_2\sqrt{E_b}\sqrt{\beta^{s_0}E_b}$ by Cauchy--Schwarz. The factors $w^{-1},R^{-1}$ from the cutoffs are smaller than $\beta^{s_0}$. The last two terms have exponents $3s_0-1/4=2.72$ and $5s_0/2-1/8=2.35$. Composition at $e$ and bounded core overlap prove~\eqref{eq:R.5}. \hfill\(\square\)

\subsection{Two estimates for the late derivative}\label{sec:late}

For the quadratic equation the product of the mass ratio $W$ and the response $Y$ solves the linear equation of the flat flow exactly. For a general growth law it does so up to a source that is $A{:}N$ to leading order, where $A$ is the Hessian error of \cref{sec:delayed} and $N$ is quadratic in the gradients of $\log W$ and $\log Y$. This subsection shows that the source is negligible after the delay. Positive powers of $W$ and $Y$ supply the energy that controls $N$, and the corrector of \cref{lem:local} supplies the extra power of $\beta$.

\textbf{Notation.} Start $H^0,H^u$ in the same fresh noise at heights $0,\lambda^{-1}\log u$ with transitions $K^0,K^u$. Fix deterministic smooth positive $u,\phi$ with logarithmic gradients of subpolynomial growth and $|\log u|+|\log\phi|\le D\beta^{-2}$. Set
\begin{equation}
\begin{gathered}
 p^0=\nabla H^0,\quad Z=H^u-H^0,\quad d=\nabla Z,\quad W=e^{\lambda Z},\\
 Y_v=K^u_{0,v}\phi,\quad r=\nabla\log Y,\quad \mathcal Y=WY,\\
 V_v=e^{\lambda H^0_v}/M_v,\qquad
 \langle f\rangle_v=\mathbb E_{\rm new}[V_T(x)K^0_{v,T}f_v(x)] .
 \end{gathered}
\end{equation}
Here $\mathcal Y$ is the product giving the derivative, and $\mathbb E_{\rm new},\mathbb P_{\rm new}$ average over the fresh noise only. The superscript in $p^0$ refers to the flat flow. For $1<a<q<2$ and $\ell>1$ put
\begin{equation}
p=(q-a)/(q-1),\qquad G=W^aY^q,\qquad J=W^p,\qquad \mathcal W=W^\ell .
\end{equation}
The exponents are either fixed or, for the relative estimate, $q=1+\beta^2$ and $a=1+\beta^2/2$. Write $\mathcal L=\partial_v-\Delta/2-DF(p^0)\cdot\nabla$, $Q=F(p^0+d)-F(p^0)-DF(p^0)\cdot d$, $w_1=DF(p^0+d)-DF(p^0)$ and $A=D^2F(p^0)-\lambda I$. Then $\mathcal LZ=Q$, $\mathcal LY=w_1\cdot\nabla Y$, and
\begin{equation}
\frac{\mathcal L G}{G}
 =a\lambda(Q-a\lambda|d|^2/2)
   +q(w_1-a\lambda d)\cdot r-q(q-1)|r|^2/2 .
 \label{eq:C.2}
\end{equation}
Use $a=q=1$ for $\mathcal Y$ and $q=0$ for pure powers of $W$. Let $\mathbb E^0$ be the expectation along the backward path $X$ of the flat flow at fixed noise, from any starting point. Then $Q\ge\mu|d|^2/2$ and $|\lambda Z|\le D\beta^{-2}$ yield
\begin{equation}
\mathbb E^0[I]\le C_D\beta^{-2},\qquad
 \mathbb E^0[I^2]\le C_D\beta^{-2}\mathbb E^0[I],\qquad I=\int |d_v(X_v)|^2\,dv
\end{equation}
on any remaining interval, by stopping and ordering times. For $G$, completing the square gives
\begin{equation}
\mathcal LG\le C(q-1)^{-1}G|d|^2-q(q-1)G|r|^2/4 .
 \label{eq:C.3}
\end{equation}
At fixed cutoff $G$ is bounded, so spatial stopping and~\eqref{eq:C.3} give finite $\int_l^T\langle G|r|^2\rangle_v\,dv$. Bounded convergence at endpoints and monotone convergence for energies justify
\begin{equation}
K^0_{v_2,T}f_{v_2}-K^0_{v_1,T}f_{v_1}
 =\int_{v_1}^{v_2}K^0_{v,T}\mathcal L f_v\,dv .
\end{equation}

\textbf{Blocks.} Let $l=\beta^{-P_*}$ and $l\le T\le n$. Use the partition of \cref{sec:delayed} on $[l,T]$, taking $P_*$ large enough for~\eqref{eq:A3} after $l-3h$ on cylinders of duration $5h$ and radius $10R$. By \cref{prop:cylinder}(iv) the exponent $P_*$ does not depend on $D$. Thus $\operatorname{osc} Z+\operatorname{osc}\log Y+\operatorname{osc}\log V\lesssim L_0$ by~\eqref{eq:A3},~\eqref{eq:A11}. On retained blocks~\eqref{eq:R.3} gives $|p^0|+|\nabla p^0|\lesssim\beta^{s_0}$ and $|d|+|r|\lesssim\beta^3$.

A block is discarded with negligible probability, but the weights $F_*$ below can be as large as $e^{K/\beta^2}$. We therefore replace the weight and the energy of a block by quantities determined before the recent noise. Delayed resampling gives the small factor, and the replacement is undone.

\numresult{Lemma}{lem:exceptions}{Energy on discarded blocks}For $F_*=G,J,\mathcal W$ put $m_*=\langle F_*\rangle_l$, $D_*=\int_l^T\langle F_*|d|^2\rangle_vdv$. Discard failures of the simultaneous event, exits from its ball, recent failures and positions outside $B_{R/2}(z)$. Under the fresh path with tilt $V_T$, the sum over cores of discarded $F_*|d|^2$ integrals is, for every $N$, at most
\begin{equation}
C_N\beta^N(m_*+D_*).
 \label{eq:C.4}
\end{equation}
This holds for fixed exponents and also for $q=1+\beta^2$, $a=1+\beta^2/2$.

\noindent\textit{Proof.} For a block with right end $b$ and $e=b+h\le T$, let $\mathcal E_b$ be the recent failures, $F^-$ the weight frozen at the earlier time $b-h$, and $g$ the variance of $Z$ at that time, all defined in Steps~2 and~3. The proof establishes, up to $O(\epsilon_*)$ at each step,
\begin{align}
\mathbb E_{\mathbb Q}[\mathbf1_{\mathcal E_b}I_*(J_b)]
 &\le C\beta^{-C}\,\mathbb E_{\mathbb Q_b}[\mathbf1_{\mathcal E_b}F^-g]
 &&\text{(freeze)},\label{eq:X1}\\
\mathbb E_{\mathbb Q_b}[\mathbf1_{\mathcal E_b}F^-g]
 &\le2\eta_\beta\,\mathbb E_{\mathbb Q_b}[F^-g]
 &&\text{(resample)},\label{eq:X2}\\
\mathbb E_{\mathbb Q_b}[F^-g]
 &\le C\beta^{-C}\,\mathbb E_{\mathbb Q}[I_*(J_b^+)]
 &&\text{(unfreeze)},\label{eq:X3}
\end{align}
where $J_b\subset J_b^+$ are time intervals of polynomial length and $\eta_\beta$ is smaller than every power of $\beta$. Summation over blocks with bounded overlap then gives~\eqref{eq:C.4}. Write $\mathbb Q$ for noise tilted by $V_T(x)$ together with the fresh flat path, $\mathbb Q_b$ for its marginal on noise and $z=X_e$. Conditional on both, the path below $e$ starts at $z$ and uses $K^0$. This follows from the backward Markov property since the tilt is measurable in the noise. In particular, conditional path estimates do not involve the density of the random center, and $\mathbf1_{\mathcal E_b}$ is fixed in them. Put
\begin{equation}
J_b=[b-2w,b]\cap[l,T],\qquad u_b=b-h,\qquad J_b^+=[u_b,e].
\end{equation}
For an interval $S$ write $I(S)=\int_S |d_v(X_v)|^2dv$ and $I_*(S)$ for the same integral with weight $F_*(v,X_v)$.

\step{Step 1. Exponentially rare events.}Fix $A_1>C_0+1$ and let $\epsilon_*=m_*e^{-A_1/\beta^2}$ be the error allowed per block. The weights and their reciprocals are at most $e^{K/\beta^2}$ with $K$ fixed by $D$ and the exponents. Let $\mathcal A_b$ be the event that the simultaneous event holds and the center lies in the inner half of its ball. By~\eqref{eq:A1} the tilt costs at most $B_*/\beta$ times the square root of the ordinary failure probability. Until exit the bounded drift moves the path by $O(T)$, so the outer radius with $C_1>C_0+2$ and Brownian maxima give arbitrary exponential accuracy for the center.

Choose the probability exponent of \cref{prop:cylinder} larger than $2A'+1$, with $A'$ specified below. On $\mathcal A_b$, leaving $B_{R/2}(z)$ during $J_b^+$ costs $Ce^{-ch^3}$ conditionally since $R=h^2$.

Indeed, a failure of $\mathbb Q$-probability at most $e^{-A'/\beta^2}$ contributes to weighted energy at most
\begin{equation}
C_D\beta^{-2}e^{(K-A'/2)/\beta^2}
\end{equation}
by Cauchy--Schwarz and the second moment of $I$. Choose $A'/2>A_1+2K+1$, using $m_*\ge e^{-K/\beta^2}$. This absorbs any fixed polynomial losses also for bounded weights times $O(\beta^{-4})$. We use $O(\epsilon_*)$ below with this margin, including for $V_{u_b}(x)$ in place of $V_T(x)$ by~\eqref{eq:A1}.

On $[l-2h,l]$ compare $F_*(v,X_v)$ to $F_*(l,X_l)$ by local oscillation while the path stays within radius $R/2$ of $X_l$. The same exit estimate applies. Conditioning on the noise and $X_l$ gives
\begin{equation}
\mathbb E_{\mathbb Q}[I_*([l-2h,l])]+\sup_{l-2h\le v\le l}\langle F_*\rangle_v
 \le C\beta^{-C}m_*
\end{equation}
by $\mathbb E^0[I]\lesssim_D\beta^{-2}$. After $l$,~\eqref{eq:C.3} and the pure power equations give $\langle F_*\rangle_v\le m_*+C\beta^{-2}D_*$.

\step{Step 2. Freezing before resampling.}The energy of $Z$ on the core is compared with the variance $g$ of $Z$ at the earlier time $u_b$, and $g$ with the energy on the longer interval $J_b^+$. For $e=b+h$ freeze $F^-=F_*(u_b,z)$ and set $m_z=P_{1.8h}Z_{u_b}(z)$, $g=P_{1.8h}|Z_{u_b}-m_z|^2(z)$. On $\mathcal A_b$, up to $O(e^{-c\beta^{-3}})$,
\begin{equation}
\int_{b-2w}^b K^0_{v,e}|d_v|^2(z)dv
 \le C\beta^{-C}g
 \le C'\beta^{-C'}\int_{u_b}^e K^0_{v,e}|d_v|^2(z)dv .
 \label{eq:X4}
\end{equation}

\textbf{The second inequality in~\eqref{eq:X4}.} Take $Z_e(z)$ as competitor. Apply~\eqref{eq:A2} with $\delta=.05$ from $u_b$ to $e$, using $P_{1.8h}\le (1.90/1.8)P_{1.90h}$ on nonnegative functions. Under the conditional path law,
\begin{equation}
Z_{u_b}(X_{u_b})-Z_e(z)=M-\int_{u_b}^e Q_v(X_v)\,dv,\qquad
 \mathbb E^0[M^2]=\mathbb E^0[I(J_b^+)].
\end{equation}
The drift is bounded in magnitude by $\Lambda I(J_b^+)/2$. Hence the mean square on the left costs at most $(2+C_D\beta^{-2})\mathbb E^0[I(J_b^+)]$ by the ordered second moment.

\textbf{The first inequality in~\eqref{eq:X4}.} Keep $m_z$ constant in space and time. In $\mathcal L(\cosh(\kappa(Z-m_z))-1)$ the drift term is bounded above by $\kappa\Lambda\cosh(\kappa(Z-m_z))|d|^2/2$ and the diffusion term is $-\kappa^2\cosh(\kappa(Z-m_z))|d|^2/2$. Choose $\kappa>\Lambda$. The expected test at $b-2w$ therefore bounds the energy from $b-2w$ to $e$ up to a constant. Gaussian tails and the global bound on $Z$ place $m_z$ within $O(L_0)$ of every local value by~\eqref{eq:A3}.

Thus the hyperbolic cosine minus one costs a polynomial times the squared deviation on the doubled ball. We have $\mathcal L Z\ge0$ and $\mathcal L e^{\Lambda(Z-m_z)}\le0$. Subtract the constant $m_z$ in the first comparison and one in the second. Use $e^s-1\ge s$ at the terminal point and the local Lipschitz bound on the exponential at $u_b$. The two signs of the deviation are then bounded using~\eqref{eq:A2} from $u_b$, giving
\begin{equation}
|Z_{b-2w}-m_z|\le C\beta^{-C}P_{1.07h}|Z_{u_b}-m_z|
\end{equation}
on $B_R(z)$ up to the same errors, using local oscillation on the doubled ball and exit probability $Ce^{-ch^3}$. Gaussian Cauchy--Schwarz after squaring reduces $1.07$ to $0.65$ since $1.07<2(0.65)$. The remaining upper transition adds $1.07$, giving less than $1.8$.

\step{Step 3. Resampling the recent noise.}Let $\mathcal E_b(z)$ be the event that one of the estimates on the restart, its free slope or the Wick averages used in~\eqref{eq:R.3}--\eqref{eq:R.4} fails. At fixed $z$ these involve only noise in $[b-d_0,b]$, with $\eta_\beta=\sup_{b,z}\mathbb P_{\rm new}[\mathcal E_b(z)]$ smaller than every power. Control of older histories is imposed separately through $\mathcal A_b$. While confined on $\mathcal A_b$, the ratio $F_*(v,X_v)/F^-$ and its inverse are polynomially bounded on $J_b^+$ by~\eqref{eq:A3}.

\emph{Freeze.} Condition on the noise and $X_e=z$. On $\mathcal A_b$ the weight comparison and the first inequality in~\eqref{eq:X4} give
\begin{equation}
\mathbb E^0[I_*(J_b)]\le C\beta^{-C}F^-\,\mathbb E^0[I(J_b)]
 \le C'\beta^{-C'}F^-g ,
\end{equation}
up to exits, which cost $O(\epsilon_*)$. Multiply by $\mathbf1_{\mathcal E_b}$, average, and drop $\mathbf1_{\mathcal A_b}$ from the right side by positivity. This is~\eqref{eq:X1}.

\emph{Resample.} At fixed $z$ the product $F^-g$ uses noise only up to $u_b<b-d_0$, while $\mathcal E_b(z)$ depends on the noise in $[b-d_0,b]$. Apply~\eqref{eq:R.1} with $G=F^-g/(C_D\beta^{-4}e^{K/\beta^2})\le1$ and $A>A_1+2K+1$. This is~\eqref{eq:X2}.

\emph{Unfreeze.} Reinstate $\mathcal A_b$ at the stated cost. By the second inequality in~\eqref{eq:X4} and the weight comparison,
\begin{equation}
F^-g\le C\beta^{-C}F^-\,\mathbb E^0[I(J_b^+)]
 \le C'\beta^{-C'}\,\mathbb E^0[I_*(J_b^+)]
\end{equation}
up to the exponential error and up to exits, which are discarded using the second moment of $I$. Averaging gives~\eqref{eq:X3}. The three inequalities together yield
\begin{equation}
\mathbb E_{\mathbb Q}[\mathbf1_{\mathcal E_b}I_*(J_b)]
 \le C\beta^{-C}\eta_\beta\mathbb E_{\mathbb Q}[I_*(J_b^+)]+O(\epsilon_*).
\end{equation}

\step{Step 4. Terminal blocks and summation.}For $e=T<b+h$ the center is $x$. On the simultaneous event~\eqref{eq:A11} compares $V_T(x)$ with $V_{u_b}(x)$ up to a polynomial factor. Freeze as before and use $\mathbb E^0[I]\lesssim_D\beta^{-2}$. Removing the restriction leaves, up to $O(\epsilon_*)$, a polynomial times
\begin{equation}
\begin{aligned}
 \mathbb E_{\rm new}[\mathbf1_{\mathcal E_b(x)}V_{u_b}(x)F^-]
 &\le\eta_\beta\mathbb E_{\rm new}[V_{u_b}(x)F^-]\\
 &\le C\eta_\beta\beta^{-C}\langle F_*\rangle_{u_b}+O(\epsilon_*).
 \end{aligned}
\end{equation}
The first inequality uses ordinary independence. For the second restore the simultaneous event and the terminal tilt. With conditional probability at least half the path stays close until $u_b$, where its weight is at least a polynomial fraction of $F^-$.

Since $u_b$ may precede $l$ by at most $h$, the pre-$l$ comparison and the post-$l$ bound together give $\langle F_*\rangle_{u_b}\le C\beta^{-C}(m_*+D_*)$. At most $C(1+h/w)$ terminal blocks occur and each time lies in at most that many $J_b^+$. Indeed, $v\in J_b^+$ forces $|v-b|\le h$ and shortening the final supports adds only bounded multiplicity. By Tonelli and the estimate before $l$, the discarded sum is therefore bounded by
\begin{equation}
C\beta^{-C}(1+h/w)\eta_\beta(m_*+D_*)+Ce^{C_0/\beta^2}\epsilon_*.
\end{equation}
This proves~\eqref{eq:C.4} for every $N$. \hfill\(\square\)

The estimate~\eqref{eq:C.1} is strong but involves powers of the input. The weaker~\eqref{eq:C.17} is linear in the input, which suits positive tests.

\numresult{Proposition}{prop:late}{Transport of the late derivative}Let $1<a<q<2$ and $\ell>1$ be fixed. With the delay $l=\beta^{-P_*}$, whose exponent is independent of $D$, for $l\le T\le n$,
\begin{equation}
\mathbb E_{\rm new}[V_T(x)|\mathcal Y_T(x)-K^0_{l,T}\mathcal Y_l(x)|]
 \le C_D\beta^{2+1/12}
   \langle G\rangle_l^{1/q}\langle \mathcal W\rangle_l^{(1-a/q)/\ell}.
 \label{eq:C.1}
\end{equation}
The same left side also satisfies the relative estimate
\begin{equation}
\mathbb E_{\rm new}[V_T(x)|\mathcal Y_T(x)-K^0_{l,T}\mathcal Y_l(x)|]
 \le C_D\beta^{1/12}\langle \mathcal Y\rangle_l .
 \label{eq:C.17}
\end{equation}
Both estimates hold conditionally on independent inputs.

\noindent\textit{Proof.} \textbf{Signed estimate.} For a function $f_v(y)\ge0$ let $\Sigma[f]$ be the integral of $f$ over the retained cores with $K^0_{v,e}$, averaged over centers and noise with the terminal tilt and summed over blocks. The indicator that a block is retained is fixed within each integral. Use the cutoffs $\theta,\psi$ from the proof of \cref{lem:response} and set $D_i=|\nabla^i d|$, $R_i=|\nabla^i r|$, $i=0,1$, and
\begin{equation}
E_G=\sup_{l\le v\le T}\langle G\rangle_v+
 \int_l^T\langle G(D_0^2+R_0^2)\rangle_vdv,\qquad
 E_J=\sup_{l\le v\le T}\langle J\rangle_v+D_J .
\end{equation}
Differentiating the equations for $Z,\log Y$ gives on the cutoff
\begin{equation}
|\mathcal Ld|\lesssim\beta^{s_0}D_0+\beta^3 D_1,\qquad
 |\mathcal Lr|\lesssim\beta^{s_0}R_0+\beta^3 R_1+R_0D_1 .
\end{equation}
For $F_*=G,J,\mathcal Y$ one has $|\nabla F_*|\lesssim\beta^3 F_*$, $|\mathcal L F_*|\lesssim\beta^6 F_*$. Consequently
\begin{equation}
\mathcal L[G(D_0^2+R_0^2)]\le
 -G(D_1^2+R_1^2)/2+C\beta^{s_0}G(D_0^2+R_0^2),
\end{equation}
and similarly with $J$ and no $R_i$. Indeed $R_0^2D_1$ is bounded by a small multiple of $D_1^2$ and $C R_0^4$. Multiply by $\theta\psi^2$ and integrate. The cutoff contributes $C(w^{-1}+R^{-1}+R^{-2})$ on lower energies after absorbing cross terms by $|\nabla\psi^2|\le C\psi/R$. Boundary terms are bounded by $C\beta^6 E_G$ or $C\beta^6 E_J$ by composition. Thus
\begin{equation}
\Sigma[\theta\psi^2 G(D_1^2+R_1^2)]\lesssim\beta^{s_0} E_G,\qquad
 \Sigma[\theta\psi^2 JD_1^2]\lesssim\beta^{s_0} E_J.
\end{equation}

For fixed exponents let $M=E_G^{1/q}E_J^{1-1/q}$. Then
\begin{equation}
\Sigma[\theta\psi^{i+j}\mathcal Y D_i(D_j+R_j)]
 \lesssim \beta^{s_0(i+j)/2}M .
\end{equation}
Use Cauchy--Schwarz, $\mathcal Y=G^{1/q}J^{1-1/q}$ and, for the mixed term with $D'=\psi^i D_i$, $R'=\psi^j R_j$,
\begin{equation}
\mathcal YD'R'=(G(R')^2)^{1/2}(G(D')^2)^{(2-q)/(2q)}
                       (J(D')^2)^{1-1/q}.
\end{equation}
For the varying exponents of~\eqref{eq:C.4}, $e^{-2D}\le G/\mathcal Y\le e^{2D}$, so Cauchy--Schwarz gives the same bounds for either $\mathcal Y$ or $G$ with $M=E_G$.

For $N=\mathcal Y(\lambda d\otimes d/2+d\otimes r)$, and also $N=G(a\lambda d\otimes d/2+q\,d\otimes r)$ in the varying case, these bounds imply
\begin{equation}
\Sigma[\theta(|N|+\beta^{-s_0/2}\psi|\nabla N|
       +\beta^{-s_0}\psi^2|\mathcal LN|)]\lesssim M .
\end{equation}
Indeed after removing the weight, $\mathcal LN$ is bounded by
\begin{equation}
C\big(\beta^{s_0} D_0(D_0+R_0)
 +\beta^3[D_1(D_0+R_0)+D_0R_1]+D_1(D_1+R_1)\big)
\end{equation}
by differentiation. Integrate $\mathcal L(\theta\psi^2 C_2:N)$ against $K^0_{v,e}$ and take absolute values separately at each center. By~\eqref{eq:R.4} the sum of averaged absolute values of the integrals of $\theta\psi^2 A:N$ is bounded by
\begin{equation}
C M\big(\beta^{2+1/12}
 +L_{\rm bl}\beta^{2s_0}(\beta^{s_0}+\beta^6)
 +\sqrt{L_{\rm bl}}\,\beta^{2s_0+s_0/2}\big)\lesssim\beta^{2+1/12}M .
\end{equation}
The three terms come from $\mathcal LC_2-A$, undifferentiated $C_2$ including cutoffs and endpoints, and the gradient cross term. At jumps $|N|$ is bounded by $\beta^6$ times a weight of mean $O_D(M)$ by Hölder or comparability.

Taylor expansion of $\mathcal L\mathcal Y$ leaves $O(\beta^3)\mathcal YD_0(D_0+R_0)$ beyond $A:N$ on retained cores. Globally $|\mathcal L\mathcal Y|\lesssim \mathcal YD_0(D_0+R_0)$. For discarded terms~\eqref{eq:C.4} supplies arbitrary powers through the $JD_0^2$ integral raised to $1-1/q$ at fixed exponents, or the $GD_0^2$ integral raised to $1/2$ at varying exponents. Composition at $e$ and summation bound the left side of~\eqref{eq:C.1} by $C_D\beta^{2+1/12}M$.

\step{Absorption.}At limiting Hessian $I$ and $\lambda=1$ one has $Q=|d|^2/2$ and $w_1=d$, and the negative of the form in~\eqref{eq:C.2} is
\begin{equation}
\frac{a(a-1)}2|d|^2+q(a-1)\,d\cdot r+\frac{q(q-1)}2|r|^2 .
\end{equation}
Its determinant is
\begin{equation}
\frac{a(a-1)q(q-1)}4-\frac{q^2(a-1)^2}4=\frac{q(a-1)(q-a)}4>0 .
\end{equation}
For fixed exponents the form therefore remains strictly negative definite on retained cores. There $\mathcal L\mathcal W\le-c\,\mathcal W|d|^2$ and $\mathcal LJ\ge cJ|d|^2$. Elsewhere use~\eqref{eq:C.3} and $|\mathcal LF_*|\lesssim F_*|d|^2$ for pure powers. With $E=\int_l^T\langle G(|d|^2+|r|^2)\rangle_v\,dv$ and \cref{lem:exceptions} for the discarded parts we obtain
\begin{align}
\langle G\rangle_T+cE&\le m_G+C_N\beta^N(m_G+D_G),\label{eq:abs-G}\\
\langle\mathcal W\rangle_T+cD_{\mathcal W}&\le m_{\mathcal W}+C_N\beta^N(m_{\mathcal W}+D_{\mathcal W}),\label{eq:abs-W}\\
cD_J&\le\langle J\rangle_T-m_J+C_N\beta^N(m_J+D_J).\label{eq:abs-J}
\end{align}
Since $D_G\le E$, the errors are absorbed for small $\beta$. Applied on subintervals,~\eqref{eq:abs-G} and~\eqref{eq:abs-W} give $E_G\lesssim m_G$ and $\sup_v\langle \mathcal W\rangle_v+D_{\mathcal W}\lesssim m_{\mathcal W}$. Jensen's inequality gives $\langle J\rangle_v\le\langle \mathcal W\rangle_v^{p/\ell}\lesssim m_{\mathcal W}^{p/\ell}$ for $l\le v\le T$, since $p<\ell$ and the weight has mean one. With~\eqref{eq:abs-J} this yields $E_J\lesssim m_{\mathcal W}^{p/\ell}$. As $p(1-1/q)=1-a/q$, we have
\begin{equation}
M=E_G^{1/q}E_J^{1-1/q}\lesssim\langle G\rangle_l^{1/q}\langle\mathcal W\rangle_l^{(1-a/q)/\ell},
\end{equation}
and the signed estimate proves~\eqref{eq:C.1}.

\step{Relative estimate.}Finally take $\eta=\beta^2$, $q=1+\eta$, $a=1+\eta/2$. The typical expansion is
\begin{equation}
\mathcal LG=-\eta G\left(\frac{a\lambda^2}4 |d|^2
 +\frac{q\lambda}2 d\cdot r+\frac q2 |r|^2\right)
 +A:N_G+O(\beta^3)G(|d|^2+|r|^2),
\end{equation}
where $N_G$ is the second tensor above. The parenthesized form has determinant $\lambda^2 q(2a-q)/16=\lambda^2 q/16$ and bounded trace. Globally $|\mathcal LG|\lesssim G(|d|^2+|r|^2)$, so $E_G\le m_G+CE$. Apply the signed estimate with $M=E_G$, retaining $-c\eta G|r|^2$ on discarded terms by~\eqref{eq:C.3}. Then~\eqref{eq:C.4} gives
\begin{equation}
\langle G\rangle_T+c\eta E
 \le m_G+C_D(\beta^{2+1/12}+\beta^3+C_N\eta^{-1}\beta^N)(m_G+E).
\end{equation}
Taking $N>5$ gives $E_G\lesssim_D\beta^{-2}m_G$. Substitution into the bound for $\mathcal Y$ proves~\eqref{eq:C.17}. \hfill\(\square\)

\subsection{The initial part of a cut}\label{sec:layer}

We now compare the conditional measure with the product of the earlier mass and the flat transition. The earlier height matters only on a short initial layer after the cut, where changes in a nearly constant height are small.

\begin{figure}[tbp]
\centering
\includegraphics{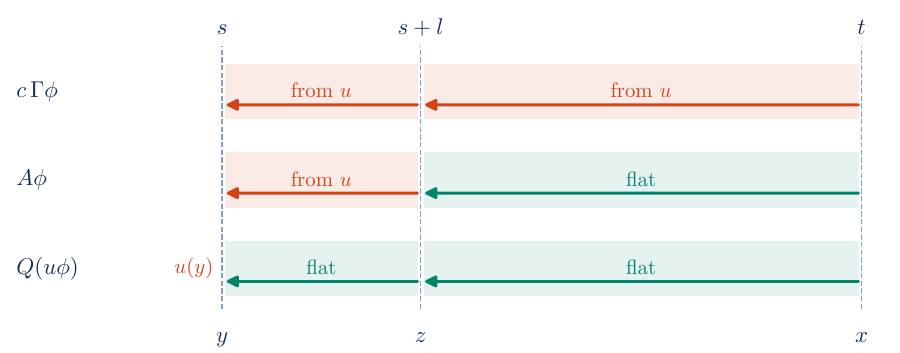}
\caption{The earlier mass $u=U_s$ is removed from the evolution in two steps. Backward paths run from right to left, from $x$ at time $t$ through $z$ to $y$ at time $s$. On red intervals the transition and the mass are those of the solution started from $u$, and on green intervals those of the flat solution. From the first row to the second the late evolution is replaced by the flat one, by \cref{prop:late}. From the second to the third the layer is replaced as well, and $u$ remains as the weight $u(y)$.}\label{fig:cut}
\end{figure}

Take $t=s+r\le n$, $u=U_s$, $Q=q_r^x$, $c=M_t/(M_sM_r)$ and $l=\min(r,\beta^{-P_*})$. In the notation of \cref{sec:late} with terminal time $r$, let $\rho$ be the law of the fresh noise and of a point $z$ with density $V_r(x)K^0_{l,r}(x,dz)$ relative to the noise. Then $P=K^0_{0,l}(z,dy)$ satisfies $\rho P=Q$. For bounded past-measurable $\phi$ put $Y=K^u_{0,l}\phi$ and
\begin{equation}
A\phi=\rho(W_lY),\qquad
 c\Gamma\phi=\mathbb E_{\rm new}[V_r(x) W_r(x) K^u_{0,r}\phi(x)].
\end{equation}
The first integrand is evaluated at $z$, and $\Gamma=\Gamma^x_{s,t}$. The intermediate functional $A\phi$ uses the fresh flat flow on the late part of the interval and the true input only on the initial layer of length $l$, as \cref{fig:cut} shows. \cref{prop:late} compares $c\Gamma\phi$ with $A\phi$. The layer is short enough for a direct expansion, which compares $A\phi$ with $Q(u\phi)$.

Let $a,q,\ell,p,k,m$ be the exponents of~\eqref{eq:margins}. Decrease $\mu$ and increase $\Lambda$ if necessary and write $\zeta=\mu/\lambda<a/q$, $b=\Lambda/\lambda>4$ and $\tau=\mu/\Lambda$. Put further $\omega=1-k/m$ and
\begin{equation}
D_k=(Qu^k)^{1/k},\qquad N_\phi=(Q[u^k|\phi|^m])^{1/m}.
\end{equation}

\textbf{Good and bad pairs.} Put $R_0=\beta^{-D_R}$ with $D_R>2P_*+6$, $C_z=B(z,R_0)$, $D_z=1+P(1+|y-z|)^{100b/\tau}$. All fixed moments of $D_z$ under $\rho$ are polynomial by~\eqref{eq:S.1}. Let $M_z^*$ be the envelope of $u$ in~\eqref{eq:S.2}. A pair consisting of the past and the fresh sample with its center $z$ is called \emph{good} if on $4C_z$ the fresh slope through $l$, the oscillation of $\log u$ and $|\nabla\log u|/\lambda$ are each bounded by $C\beta^{.95}$, and \emph{bad} otherwise.

\numresult{Lemma}{lem:layer}{Initial layer and normalizer}(i) For a single fresh transition $P$ and a positive profile $f$ let $W(f)$ and $K^f$ be the mass ratio and the transition for $u=f$, and write $w=W(f)$, $h=wK^f\phi$. Then
\begin{equation}
(Pf^\zeta)^{1/\zeta}\le w\le(Pf^b)^{1/b},\qquad
 |h|\le(Pf^b)^{1/b-\tau}(P[f^b|\phi|^{1/\tau}])^\tau .
 \label{eq:B1}
\end{equation}
Moreover $|K^f\phi|\le(P[f^b|\phi|^{1/\tau}])^\tau w^{-b\tau}$. For inputs $f,f'$ put $\mathsf V=P(f^b+f'^b)$ and $\mathsf D=P|f-f'|^b$. For $|\phi|\le1$,
\begin{equation}
|w-w'|+|h-h'|\le C \mathsf V^{(1-\zeta/2)/b}\mathsf D^{\zeta/(2b)} .
 \label{eq:B2}
\end{equation}

(ii) For each $J>0$ and bounded nonnegative past-measurable test $\phi$,
\begin{equation}
\begin{split}
 |c\Gamma\phi-A\phi|&\le C_J\beta^{2+1/12}
 [\rho W_l^aY^q]^{1/q}[\rho W_l^\ell]^{p(1-1/q)/\ell}
 +e^{-J/\beta^2} M_x^*\|\phi\|_\infty,\\
 c\Gamma\phi&\le(1+C_J\beta^{1/12})A\phi+e^{-J/\beta^2}M_x^*\|\phi\|_\infty .
 \end{split}\label{eq:B3}
\end{equation}
For signed tests the first bound holds with $Y$ on the right computed for $|\phi|$ and an extra factor two.

(iii) On good pairs
\begin{equation}
|W_lY-P(u\phi)|\le C\beta^{5/2}u(z)(P[|\phi|^m\mathbf1_{C_z}])^{1/m}
 +Ce^{-\beta^{-3}}M_z^*D_z\|\phi\|_\infty .\label{eq:B4}
\end{equation}
The contribution of good pairs to $|A\phi-Q(u\phi)|$ and to the main term in the first line of~\eqref{eq:B3} is at most $C\beta^{2+1/12}D_k^\omega N_\phi$, up to exponential errors. On bad pairs $W_l$ and $Pu$ have joint $L^j$ norm $O_H(\beta^H)S_j$, $j=2,3$, for every $H$, also when multiplied by a fixed power of $D_z$.

(iv) For $j=2,3$ and every $H$,
\begin{equation}
|c\Gamma1-Qu|\le C\beta^{2+1/12}D_k+\mathcal E,\quad
 \|\mathcal E\|_j\le C_H\beta^H S_j,\qquad
 |c-1|\le C\beta^{2+1/14}.
 \label{eq:Bc}
\end{equation}

\noindent\textit{Proof.} \textbf{Deterministic inputs.} The bounds~\eqref{eq:B1} follow from the power comparisons. Indeed $w^b(K^f|\phi|)^{1/\tau}$ is a subsolution by completing the square. With $p^0$ the fresh slope, the needed inequality follows from $|DF(p^0+d)-DF(p^0)-\Lambda d|^2\le2(\Lambda-\mu)(\Lambda|d|^2/2-Q_0)$ for the Taylor remainder $Q_0$, by the descent inequality for the convex function $\Lambda|v|^2/2-F(v)$.

For~\eqref{eq:B2}, $\mu^{-1}\log(e^{\mu H_1}+e^{\mu H_2})$ is a supersolution by convexity with curvature $\mu$. Pair each input with $|f^\zeta-f'^\zeta|^{1/\zeta}$, regularizing zeros from above. By~\eqref{eq:B1}, $|w^\zeta-w'^\zeta|\le \mathsf D^{\zeta/b}$, proving a stronger value estimate with $\zeta$ replacing $\zeta/2$.

The derivative of $W(fe^{v\phi})$ at zero is $h$. For $|v|\le1$ its second derivative is bounded by $C\mathsf V^{1/b}$ since the propagated first variation has integrated squared gradient bounded by its conditional variance $\le1/\lambda^2$. Take a first difference of step $(\mathsf D/\mathsf V)^{\zeta/(2b)}\wedge1$ and approximate Borel tests using transition densities. On $0\le h\le w\le \mathsf V^{1/b}$ the derivatives of $w^{a-q}h^q$ are bounded by $C\mathsf V^{(a-1)/b}$, and similarly for $w^\ell$ with exponent $\ell$.

\step{Removing input bounds.}\cref{prop:late} assumes inputs with $|\log u|+|\log\phi|\le D\beta^{-2}$. Normalize $u$ by $M_x^*=\sup_y u(y)/(1+|y-x|)^4$, then truncate its logarithm smoothly at $\pm D_0/\beta^2$ with unit margins. For the normalized inputs, $\rho \mathsf V\le C(1+r)^{4b}$ and
\begin{equation}
\rho \mathsf D\le C[e^{-bD_0/\beta^2}+e^{-D_0/(4\beta^2)}(1+r)^{4b+1}]
\end{equation}
by~\eqref{eq:S.1}. The same estimates hold over the full interval of length $r$ because the fresh, tilted endpoint law in both calculations is $Q=\rho P$. Average~\eqref{eq:B2} by Hölder, including the powers above. For $0\le\phi\le1$, replacing $\phi$ by $\max(\phi,e^{-D_0/\beta^2})$ costs at most $e^{-D_0/\beta^2}$ times $w$ for the derivative and times $Cw^a$ for the powered expression. At fixed past mollify this test in space. For $r>0$ the transitions over $r$ and $l$ have densities, so Lebesgue differentiation and dominated convergence remove the mollification. The bounds on the truncated input give the domination. Apply \cref{prop:late} before taking this limit, with zero error for $l=r$, and restore scale. This gives~\eqref{eq:B3}. Choose $D_0$ large enough for the roots and products using the bound on $\rho \mathsf V$. The delay exponent is independent of $D_0$. At $r=0$ both transitions are the identity. For signed tests split $\phi$ into its positive and negative parts.

\step{Good pairs: probability and truncation.}Failure of the bound on the fresh slope is negligible under $\rho$ by~\eqref{eq:G2},~\eqref{eq:S.4} and~\eqref{eq:S.7} with smoothing length at least $l$, which allow resampling $[0,l]$ at $z$. For past failure use~\eqref{eq:S.2} at fixed $z$.

On a good pair the fresh drift in $4C_z$ is at most $C\beta^{.95}$, so it moves a path by at most $C\beta^{.95}l\ll R_0$ in time $l$. The probability that the fresh path leaves $C_z$ is therefore at most $Ce^{-cR_0^2/(1+l)}$, which is smaller than every power of $e^{-\beta^{-3}}$ since $D_R>2P_*+6$. Let $\widetilde u=u$ on $2C_z$, and let $\log(\widetilde u/u(z))$ be cut off smoothly to zero outside $3C_z$. Then $|\log(\widetilde u/u(z))|$ and $|\nabla\log\widetilde u|$ are at most $C\beta^{.95}$ on the whole plane. The inputs $u$ and $\widetilde u$ differ only outside $2C_z$, so by Cauchy--Schwarz $\mathsf D$ contains the square root of the exit probability. By~\eqref{eq:B2} replacing $u$ by $\widetilde u$ changes $w$, $h$ and $P(u\phi)$ for unit tests by at most $e^{-\beta^{-3}}M_z^*D_z$.

\step{Good pairs: path representation.}Divide $\widetilde u$ by $u(z)$ and write $v_0=\widetilde u/u(z)$ for the new input. Let $Z$ be the difference of the two heights started from $\lambda^{-1}\log v_0$ and from zero, and let $d=\nabla Z$. With the fresh slope $p^0$ put
\begin{equation}
w_1=DF(p^0+d)-DF(p^0),\qquad Q_0=F(p^0+d)-F(p^0)-DF(p^0)\cdot d .
\end{equation}
The noise cancels in the equation for $Z$. Along the fresh backward path $X$ with Brownian motion $\mathcal B$, Itô's formula gives
\begin{equation}
\lambda Z_l(z)=\log v_0(X_0)+\lambda\int Q_0\,dv-\lambda\int d\cdot d\mathcal B .
\end{equation}
Multiply $e^{\lambda Z_l(z)}=W_l$ by the Girsanov density that changes the drift from $DF(p^0)$ to $DF(p^0+d)$. For the input $v_0$ this gives
\begin{equation}
W_l K^{v_0}\phi=\mathbb E_{\rm path}[v_0(X_0)\phi(X_0)e^I],\qquad
 I=\int(w_1-\lambda d)\cdot d\mathcal B+
 \int(\lambda Q_0-|w_1|^2/2)\,dv .
\end{equation}

It remains to justify this formula and to bound $I$. By comparison $|Z|\le C\beta^{.95}$. Since $0\le Q_0\le\Lambda|d|^2/2$, Itô's formula for $Z^2$ along the path gives, from every starting point,
\begin{equation}
\mathbb E_{\rm path}\Big[\int|d|^2dv\Big]\le\sup|Z|^2+\mathbb E_{\rm path}\Big[\int2|Z|Q_0\,dv\Big]
 \le C\beta^{1.9}+\tfrac12\mathbb E_{\rm path}\Big[\int|d|^2dv\Big].
\end{equation}
Ordering times, the $j$th moment of $\int|d|^2dv$ is at most $j!(C\beta^{1.9})^j$. This gives Novikov's condition, and the exponential martingale inequality bounds $e^{|I|}$ in every fixed norm.

\step{Good pairs: the gradient.}We show that $|d|\le C\beta^{.95}$ on $C_z$ through time $l$. On a unit ball in $2C_z$ let $\delta$ be the distance to the boundary and $M$ the maximum of $\delta|\nabla Z|$ over the ball and the times up to $l$. The equation $\partial_vZ=\frac12\Delta Z+F(p^0+d)-F(p^0)$ has a source of size at most $C\beta^{.95}|d|+C|d|^2$. Take a point where $\delta|\nabla Z|\ge M/2$ and apply the cutoff heat gradient formula on the parabolic cylinder of radius $r_1=c_1\delta/(1+M)$ there, shortened at time zero. On this cylinder $|d|\le2M/\delta$. After multiplication by $\delta$ the formula gives
\begin{equation}
\frac M2\le C\frac{\delta}{r_1}\beta^{.95}+C\delta r_1\Big(\frac{\beta^{.95}M}\delta+\frac{M^2}{\delta^2}\Big)+C\beta^{.95}
 \le\frac C{c_1}\beta^{.95}(1+M)+C'c_1M .
\end{equation}
The last term in the middle comes from the gradient of the input. With $c_1$ fixed small the claim follows for small $\beta$.

On good pairs $|D^2F-\lambda I|\le C\beta^{1.9}$ along the segment from $p^0$ to $p^0+d$ inside $C_z$, since $D^2F-I$ is quadratic at zero and $\lambda-1=O(\beta^2)$. Until exit the two integrands in $I$ are therefore at most $C\beta^{1.9}|d|$ and $C\beta^{1.9}|d|^2$. With the moments of $\int|d|^2dv$ the martingale part of $I$ is $O(\beta^{1.9+.95})$ in every fixed norm and the other part is $O(\beta^{3.8})$. On exit use Hölder's inequality with the exponential moments of $|I|$. Hence $\|e^I-1\|_j\le C_j\beta^{2.85}$ for every fixed $j$.

\step{Good pairs: the estimates.}For the input $\widetilde u$ the difference of $W_lY$ and $P(\widetilde u\phi)$ is $u(z)\mathbb E_{\rm path}[v_0(X_0)\phi(X_0)(e^I-1)]$. Hölder's inequality with exponents $m$ and $m/(m-1)$ and the exit bound for the part of the test outside $C_z$ give~\eqref{eq:B4}. The same argument without the factor $e^I-1$ gives, up to the same error,
\begin{equation}
W_l\asymp u(z),\qquad |W_lY|\le Cu(z)(P[|\phi|^m\mathbf1_{C_z}])^{1/m} .
\end{equation}
On good pairs $W_l^aY^q=W_l^{a-q}(W_lY)^q$ is thus at most $Cu(z)^a(P[|\phi|^m\mathbf1_{C_z}])^{q/m}$, and the additive errors pass through the powers by the derivative bounds in the proof of~\eqref{eq:B2}.

It remains to integrate under $\rho$. Put $\mathsf J_0=P[u^k]$ and $\mathsf J_1=P[u^k|\phi|^m]$, so that $\rho\mathsf J_0=D_k^k$ and $\rho\mathsf J_1=N_\phi^m$. Since $u(y)$ and $u(z)$ are comparable on $C_z$ and $P(C_z)\ge1/2$,
\begin{equation}
\begin{aligned}
 u(z)(P[|\phi|^m\mathbf1_{C_z}])^{1/m}&\le C\mathsf J_0^{1/k-1/m}\mathsf J_1^{1/m},\\
 u(z)^a(P[|\phi|^m\mathbf1_{C_z}])^{q/m}&\le C\mathsf J_0^{a/k-q/m}\mathsf J_1^{q/m}.
 \end{aligned}
\end{equation}
The exponents on the right are positive by~\eqref{eq:margins} and have sums $1/k<1$ and $a/k<1$. Hölder's inequality under $\rho$ bounds the integrals of the two lines by $CD_k^\omega N_\phi$ and $CD_k^{a-kq/m}N_\phi^q$. The first gives the contribution $C\beta^{5/2}D_k^\omega N_\phi$ of good pairs to $|A\phi-Q(u\phi)|$. Similarly $\rho W_l^\ell$ contributes at most $CD_k^\ell$. In~\eqref{eq:B3} these bounds combine to
\begin{equation}
\big[D_k^{a-kq/m}N_\phi^q\big]^{1/q}\big[D_k^\ell\big]^{p(1-1/q)/\ell}=D_k^{1-k/m}N_\phi=D_k^\omega N_\phi ,
\end{equation}
because $a+p(q-1)=q$.

\step{Bad pairs and the normalizer.}For $\phi=1$ each mass is bounded by $CM_z^* D_z$ by~\eqref{eq:B1}. On bad pairs its joint $L^j$ norm is $O_H(\beta^H)S_j$, $j=2,3$, for arbitrary $H$ by~\eqref{eq:S.2} and Hölder only in fresh variables on fresh failure. This holds with any fixed power of $D_z$. Take roots of powered integrals by Jensen and combine products by Hölder using homogeneity one. This proves the first part of~\eqref{eq:Bc}. Since $\mathbb E[\Gamma1]=\mathbb E[Qu]=1$, interpolation with~\eqref{eq:A1} gives
\begin{equation}
|c-1|\le C\beta^{2+1/12}S_2^{2(k-1)/k}+C_H\beta^HS_2
 \le C\beta^{2+1/14}. \qquad\square
\end{equation}

\subsection{Spatial and displacement tests}

We compare the two sides of the cut on two kinds of tests. The displacement comparison~\eqref{eq:E2b} averages over the past as well and uses no density bound. The spatial comparison~\eqref{eq:E2a} holds for a fixed past, up to a small random remainder, and requires a density bound, which \cref{sec:4} supplies in~\eqref{eq:E3}.

Keep the notation $D_k,N_\phi,\omega$ and the exponents $k,m$ of \cref{sec:layer}. Under $U_t(x)$ and its backward path let $\nu$ be the joint law of $(X_s-x,X_0-X_s)$ and $\pi=q_r\otimes q_s$.

\numresult{Proposition}{prop:cut}{Comparison across a cut}(i) Let $r\ge1$ and suppose that the law of $y/\sqrt r$ for $y\sim q_r$ has a density bounded in $L^6$ by a fixed constant. For every fixed $A>0$ there is a remainder $\mathcal R$ such that simultaneously for all tests with $\sum_i\sup_{Q_i}|\phi|^2\le1$, where $Q_i=i+[0,1)^2$, $i\in\mathbb Z^2$, are the unit lattice cells,
\begin{equation}
|(\Gamma-uQ)\phi|\le C\beta^{2+1/15} D_k^\omega N_\phi+
 (1+r)^{-1/2}\mathcal R,\qquad
 \|\mathcal R\|_3\le C_A\beta^A S_3 .\label{eq:E2a}
\end{equation}
For $0\le r<1$ the same estimate holds for every $|\phi|\le1$ without the density hypothesis. For $\phi=1$ it holds at every lag with the factor $(1+r)^{-1/2}$ omitted, again without the density hypothesis.

(ii) For every bounded $\Psi$ and $J>0$, without any density hypothesis,
\begin{equation}
|(\nu-\pi)\Psi|\le C_J\beta^{2+1/15}\|\Psi\|_{1.001,\pi}
 +C_J e^{-J/\beta^2}\|\Psi\|_\infty .\label{eq:E2b}
\end{equation}

\noindent\textit{Proof.} \textbf{Spatial comparison.} Take $\sum_i\sup_{Q_i}|\phi|^2\le1$, allowing arbitrary restrictions. The envelope $G(y)=\sum_i(1+|y-i|)^{-4}\sup_{Q_i}|\phi|$ has bounded second and supremum norms by discrete Young, and
\begin{equation}
|\phi(y')|\le C(1+|y'-z|)^4(1+|y-z|)^4 G(y).
\end{equation}
By~\eqref{eq:B1} both tested masses are bounded by $C M_z^*D_z(1+|y-z|)^4 G(y)$ for every $y$. The bound after~\eqref{eq:B1} gives $|Y|\le(P[u^b|\phi|^{1/\tau}])^\tau W_l^{-b\tau}$. Since $a-b\tau q>0$,
\begin{equation}
W_l^a|Y|^q\le C(M_z^*D_z)^a(1+|y-z|)^{4q}G(y)^q .
\end{equation}
Integrate $y$ against $P$ and apply Hölder under $\rho P$, placing $G$ in $L^{8/5}(Q)$. Its norm is bounded by $Cr^{-1/2}$ by $\|q_r\|_5\lesssim r^{-4/5}$ and $\|G\|_2\lesssim1$. The remaining factors involve orders $1/(1-5/8)$ and $a/(1-5q/8)$, both below three. Thus the bad-pair argument gives arbitrary powers of $\beta$ times $S_3$ in third norm after taking the root corresponding to each degree, uniformly over tests.

Likewise $D_k^{a/q-k/m}N_\phi$ has $L^{3q/a}$ norm $O(S_3^{a/q}r^{-1/2})$ even after the test supremum, by Hölder with $\phi$ in $L^{8/5}(Q)$ and $u$ at order $k/(1-5m/8)<3$. Combine the products in~\eqref{eq:B3} by Hölder, choosing the bad-pair power large enough for both roots. Division by $c$ uses $Q(u|\phi|)\le D_k^\omega N_\phi$. Since exponential errors absorb the lag, this gives~\eqref{eq:E2a} with a common remainder for every fixed $A>0$. For $0\le r<1$ and for $\phi=1$ use the bounds on bad pairs in \cref{lem:layer}(iii).

\step{Displacement comparison.}Put $\phi(y)=\int K_{0,s}(y,dw)\Psi(y-x,w-y)$. Then $\mathbb E[\Gamma\phi]=\nu\Psi$ and $\mathbb E[Q(u\phi)]=\pi\Psi$. Normalize $\|\Psi\|_\infty=1$. Impose the simultaneous bounds on both flat histories in an exponential ball containing $4C_z$. Under the past times $\rho$ law, losses have arbitrary exponential accuracy by~\eqref{eq:A1},~\eqref{eq:S.1},~\eqref{eq:B1} and the polynomial second norm of $M_z^*D_z$. On all remaining pairs, good or bad,
\begin{equation}
W_l^a |Y|^q\le C P(u^a|\phi|^q)+e^{-\beta^{-3}},
 \qquad W_l^\ell\le C P u^\ell+e^{-\beta^{-3}} .
 \label{eq:B5}
\end{equation}
Indeed stop the fresh path on leaving $C_z$. Outside times of bounded total duration both slopes are small enough for the fixed-exponent coercivity in~\eqref{eq:C.2}. During the remaining times absorb the gradient of $\log Y$ by its negative square, at the cost of a bounded integrating factor. The same applies to $W^\ell$. On the side $|\log W|\lesssim\beta^{-2}$ by~\eqref{eq:D3} and the normalization bound for shorter splits. The exit tail absorbs this. Tests with zeros follow by continuity.

For $1\le i\le k$, $1\le j\le m$, Jensen and Hölder give
\begin{equation}
\mathbb E[Q(u^i|\phi|^j)]\le S_2^{2(i-1)}
 \|\Psi\|_{j/(2-i),\pi}^{j}.
\end{equation}
In~\eqref{eq:B3} apply this with $(a,q)$ and, for $\phi=1$, with $(\ell,1)$, using $1/q+p(1-1/q)/\ell\le1$. By~\eqref{eq:A1} the loss is at most $C\beta^{-2\delta_0}$.

On bad pairs split $W_l|Y|=(W_l^a|Y|^q)^{1/q}(W_l^p)^{1-1/q}$. The second integral there is negligible since $p<1$ and bad mass is negligible. Split $u|\phi|$ identically under $\rho P$. For~\eqref{eq:B4} apply the same interpolation to $D_k^\omega N_\phi$, with loss at most $C\beta^{-8\delta_0}$. Since $m/(2-k)<1.001$ by~\eqref{eq:margins}, division by $c$ proves~\eqref{eq:E2b}. \hfill\(\square\)

\subsection{The eighth moment}\label{sec:eighth}

For $e\in\mathcal E=\{e_1,e_2,(e_1+e_2)/\sqrt2\}$ put $m_i(t)=\int |e\cdot y/\sqrt t|^i q_t(dy)$ and $D_t=m_2(t)$. The comparison~\eqref{eq:E2b} says that displacements over the two parts of a cut are nearly independent. For sums of independent displacements the normalized eighth moment stays bounded, since the mixed terms involve lower moments only. We show that this persists with the error in~\eqref{eq:E2b} through all the order $\beta^{-2}$ doublings.

\numresult{Proposition}{prop:eighth}{Uniform eighth moment}Under~\eqref{eq:A1} there is a constant $M$ such that for small $\beta$, uniformly in the three directions $e\in\mathcal E$,
\begin{equation}
\sup_{0<t\le n}m_8(t)\le M,\qquad
 \sup_{0<t\le n}|D_t-1|=o(1).
 \label{eq:B7}
\end{equation}

\noindent\textit{Proof.} By~\eqref{eq:S.1} normalized increments on each segment, including $(z-x)/\sqrt r$ under $\rho$, have fixed norms at most $C_i(1+\sqrt t)$. Thus truncate fixed polynomial tests at $e^{C/\beta^2}$ to arbitrary exponential accuracy by higher moments, choosing $J$ in~\eqref{eq:B3},~\eqref{eq:E2b} afterwards.

On polynomial intervals $m_8$ is bounded. Use~\eqref{eq:S.1} below unit time. Otherwise apply~\eqref{eq:G2}--\eqref{eq:G3} on a polynomial ball much larger than $t+1$. Until exit the martingale $\Phi$ along the path has bracket density bounded by four and starts within $C\beta L_0^C\sqrt{1+t}$ of the initial position. Its terminal value is the endpoint. Failure and exit probabilities are negligible by~\eqref{eq:A1}, bounded drift and Brownian maxima. Apply Hölder with~\eqref{eq:S.1} at a higher order there.

Suppose that $m_8\le M$ and $D_t\le2$ in all three directions up to some time. The equal split in~\eqref{eq:E2b} tested on the squared sum gives $|D_t-D_{t/2}|\le C_M\beta^{2+1/15}$ by symmetry. On the initial unit $D_t=1+O(\beta)$ by~\eqref{eq:S.1}, so $O(\beta^{-2})$ doublings give $D_t=1+o(1)$, including the polynomial starting interval by its independent eighth moment bound.

Take $h=\beta^{1/24}$, $s=ht$, $r=(1-h)t$ and $t\ge\beta^{-2D_R-6}$. For later and earlier projections $X,Y'$ normalized by their respective square roots,
\begin{equation}
\mathbb E_{\nu}[X^8]\le (1+C\beta^{1/12})m_8(r)+O(\beta),\qquad
 \mathbb E_{\nu}[(Y')^8]\le C\beta^{-0.02}m_8(s)+O(\beta).
 \label{eq:B6}
\end{equation}
Use the relative bound in~\eqref{eq:B3} on the simultaneous event of~\eqref{eq:B5}. For either transition of length $l=\beta^{-P_*}$, exit from $C_z$ has superexponentially small probability by bounded drift. Stopping the upper power comparison as in~\eqref{eq:B5} gives $W_l(z)\le\sup_{C_z}u+e^{-\beta^{-3}}$.

For the later test, replacement by $(e\cdot(z-x)/\sqrt r)^8$ inside $C_z$ incurs an error of at most $C(R_0/\sqrt r)(1+|z-x|^8/r^4)$. Drop the simultaneous restriction on this positive upper bound. At fixed $z$, $\mathbb E[\sup_{C_z}u]\le1+C\beta^{.95}$ by~\eqref{eq:S.2}, absorbing the polynomial loss on failure. Under $\rho P$, $\|(y-z)/\sqrt r\|_8=O(\beta^3)$ by~\eqref{eq:S.1}. Minkowski and the bound $M$ in both coordinate directions therefore bound the replacement error by $O_M(\beta^3)$ and give the first inequality.

For the earlier test take $\phi(y)=\int K_{0,s}(y,dw)|e\cdot(w-y)/\sqrt s|^8$, truncated inside the integral. By~\eqref{eq:A11s}, $\sup_{C_z}u\le\beta^{-.01}u(y)$ for every $y\in C_z$. Apply the upper bound~\eqref{eq:A2} for the actual transition of length $l$ to $\phi\mathbf1_{C_z}$ with loss $\beta^{-.01}$. The remaining integral is bounded by
\begin{equation}
\beta^{-.02}\rho\!\int p_{(1+\delta)l}(y-z)\,\mathbb E[u(y)\phi(y)]\,dy
 \le \beta^{-.02}m_8(s)
\end{equation}
by stationarity and independence. Truncations are absorbed by the superexponential errors. Both calculations use the second norm of $M_z^*D_z$ on complementary histories as in~\eqref{eq:B5}.

Expand $(\sqrt{1-h}\,X+\sqrt h\,Y')^8$. Each mixed degree is at most seven, so~\eqref{eq:E2b} replaces mixed expectations by products at cost $O_M(\beta^{2+1/15})$. Odd terms vanish. Interpolation between orders two and eight bounds the even mixed terms by $Ch M^{2/3}$, independently of $M$. Thus
\begin{equation}
m_8(t)\le (1-h)^4 M+ChM^{2/3}+o_M(h)
\end{equation}
since $\beta^{1/12}=o(h)$ and $h^4\beta^{-.02}=o(h)$. Choose $M$ large before decreasing $\beta$. Continuity in $t$, from the fixed-horizon construction and~\eqref{eq:S.1}, excludes a first time at which either assumed bound fails. This proves~\eqref{eq:B7}. \hfill\(\square\)

\section{Displacement variance and signed collisions}\label{sec:4}

We work under~\eqref{eq:A1} up to a deterministic $n\le N=T_0\varepsilon^{-2}$ and remove the bound $S_2(n)\le B_*/\beta$ at the end.

\crefrange{sec:likelihood}{sec:shear} determine the variance of the backward displacement. It is needed with relative error smaller than $\beta^2$, the order of the width of the critical window, while summing the error $\beta^{2+1/15}$ in~\eqref{eq:E2b} over the order $\beta^{-2}$ doublings gives only $\beta^{1/15}$. The proof of \cref{prop:variance} measures how far the drift $DF(p)$ is from the linear drift $\lambda p$ along the path, for which the displacement variance is exact. The later subsections use the resulting density estimate to control the conditional response in spatial $L^2$ and to replace a signed interaction by coincidence of two paths.

\subsection{The likelihood at a cut}\label{sec:likelihood}

Put $p=\nabla H$, $b=DF(p)$, $A=D^2F(p)-\lambda I$, $\delta=1/12$ and $\mathcal L=\partial_v-\Delta/2-b\cdot\nabla$. In this section $w$ denotes a drift difference, and the block spacing of \cref{sec:delayed} is written as $\beta^{-1}$. Under $Q_t$ tilt the noise by $U_t(0)$ and run the backward diffusion $X$ from $(t,0)$. For $e\in\mathcal E$ define
\begin{equation}
T_t=t^{-1/2}\int_0^t e\cdot(b-\lambda p)(v,X_v)\,dv,\qquad
 D_t=t^{-1}\mathbb E_{Q_t}[(e\cdot X_0)^2].
\end{equation}
For the quadratic equation $b=\lambda p$ and $T_t=0$. In general $T_t$ is the normalized nonlinear part of the drift. \cref{sec:shear} expresses $D_t-1$ by $\mathbb E_{Q_t}[T_t^2]$ up to a small error, so it suffices to show that $T_t$ is small in second norm. We argue by doubling. At a cut the two halves of $T_{2s}$ are nearly independent copies of $T_s$, and the change of law is controlled by the relative entropy.

Restart flat at $s<t$ in the same noise, denoting restarted quantities by a superscript zero. Write $Q=Q_t$, $V_v=e^{\lambda H^0_v}/M_{v-s}$ and
\begin{equation}
\begin{aligned}
 c_{s,v}&=M_v/(M_sM_{v-s}),\qquad c=c_{s,t},\\
 \lambda Z&=\lambda(H-H^0)-\log M_s=\log U-\log V+\log c_{s,v},\\
 d&=\nabla Z,\quad w=b-b^0,\quad l=w-\lambda d,\quad E=\int_s^t|d|^2\,dv,\\
 Q_0&=F(p)-F(p^0)-b^0\cdot d,\qquad Q_1=w\cdot d-Q_0 .
 \end{aligned}
\end{equation}
Path integrands are evaluated at $X_v$. Let $P_0$ use the weight $V_t(0)$ and restarted diffusion down to $s$. Set $dP=U_s(X_s)dP_0$ and append the original conditional diffusion before $s$ under each law. By stationarity and independent increments, the earlier history recentered at $X_s$ under $P$ has law $Q_s$ independently of the later piece. Thus $P$ is the product law to which $Q$ is compared.

\numresult{Lemma}{lem:likelihood}{Likelihood at a cut}Put $R_*=dQ/dP$, $J=\log R_*+\log c$ and $F_*=\lambda Q_0-\lambda^2|d|^2/2$. With $\mathcal B$ and $\mathcal B^0$ the Brownian motions driving the path under $Q$ and $P_0$,
\begin{equation}
J=\begin{cases}
 \int l\cdot d\mathcal B+\int(F_*+|l|^2/2)\,dv & (Q),\\
 \int l\cdot d\mathcal B^0+\int(\lambda Q_0-|w|^2/2)\,dv & (P_0).
 \end{cases}\label{eq:P2}
\end{equation}
For every fixed $k$, under either terminal tilt, $\log U_v$ and $\log V_v$ have $L^k$ norms $O_k(L_0)$ at deterministic points and $O_k(\beta^{-2})$ at points selected by the path. Moreover
\begin{equation}
M_k^*=1+\|E\|_{k,Q}\lesssim_k\beta^{-2}.
 \label{eq:P2a}
\end{equation}

\noindent\textit{Proof.} \textbf{The density quotient.} Fix the noise and integrate in decreasing physical time from $t$ to $s$. The increment $Z_s(X_s)-Z_t(0)$ equals $\int d\cdot d\mathcal B+\int Q_1\,dv$ under $Q$ and $\int d\cdot d\mathcal B^0-\int Q_0\,dv$ under $P_0$. Both remainders lie between $\mu|d|^2/2$ and $\Lambda|d|^2/2$. In the density quotient the two terminal weights and the factor $U_s(X_s)$ give
\begin{equation}
\log\frac{U_t(0)}{V_t(0)U_s(X_s)}
 =-\log c-\lambda\big(Z_s(X_s)-Z_t(0)\big).
\end{equation}
The drift change adds $\int w\cdot d\mathcal B^0-\frac12\int |w|^2\,dv$ under $P_0$. Stop on exit from expanding balls. Conditional on the noise, both diffusions are nonexplosive, so the stopped identities on paths staying inside pass to the full laws. This proves~\eqref{eq:P2}.

\step{Moment bounds.}The bound at deterministic points follows from~\eqref{eq:I1} and~\eqref{eq:A1}, applying Cauchy--Schwarz to tails. At selected points, for either log $g$ and $m=\lceil\beta^{-2}\rceil$,~\eqref{eq:D2},~\eqref{eq:I1} and summation over unit cells give $\|\sup_y(1+|y|)^{-3/m}|g(y)|\|_{m,\mathrm{noise}}\le Cm$. Use Hölder with~\eqref{eq:A1},~\eqref{eq:S.1} and $\log(2+N)=O(m)$. By~\eqref{eq:Bc}, $|c_{s,v}-1|\lesssim\beta^{2+1/14}$, so $Z$ obeys the same bounds. Since
\begin{equation}
\mu E/4\le Z_s(X_s)-Z_t(0)+(-\textstyle\int d\cdot d\mathcal B-\mu E/4)_+ ,
\end{equation}
the exponential martingale inequality for the last term yields~\eqref{eq:P2a}. \hfill\(\square\)

For the quadratic equation $l=F_*=0$ and $J=0$, so the two laws agree.

\subsection{Cancellation along a path}

We call $E$ the energy. It can be of order $\beta^{-2}$, and the Hessian error $A$ of order $\beta^2$ multiplies it in $\int F_*\,dv$. The signed drift in~\eqref{eq:P2} must therefore gain a power of $\beta$ through averaging. We follow \cref{lem:response}, now in all fixed norms. For an interval $I$ put $\mathsf E(I)=\mathbb E_{Q}[\int_I|d|^2\,dv]$.

\numresult{Lemma}{lem:cancel}{Cancellation along the path}(i) For every fixed $k$,
\begin{equation}
\left\|\int F_*\,dv\right\|_{k,Q}\lesssim_k\beta^{2+\delta}M_k^*,\qquad
 \left\|\int |l|^2\,dv\right\|_{k,Q}\lesssim_k\beta^4 M_k^* .
 \label{eq:P3}
\end{equation}

(ii) There is a fixed $P_{\rm dy}>2$ such that for $\beta^{-P_{\rm dy}}\le\ell\le t-s$, $I=[s+\ell/2,s+\ell]$, $I^+=[s+\ell/4,s+\ell]$ and every $N$,
\begin{equation}
\left\|\int_I l\,dv\right\|_{2,Q}
 \lesssim\sqrt\ell\big(\beta^{2+\delta}\sqrt{\mathsf E(I^+)}+O_N(\beta^N)\big).
 \label{eq:P4}
\end{equation}

\noindent\textit{Proof.} \textbf{Step 1. Early times.} Up to any fixed polynomial delay both slopes at $X_v$ are $O_k(\beta)$ by~\eqref{eq:S.1} and resampling. For $r_j=1/2+j/25$, $a_0=0$, $a_{j+1}=4\beta^{-2(r_j-1/3)}$, one has $\|d_v(X_v)\|_{k,Q}\lesssim_k\beta^{r_j}$ on $a_j\le v-s<a_{j+1}$. Compare both slopes with the restart of age $a_j$ by~\eqref{eq:S.6} and~\eqref{eq:G5}, resampling $[s,v]$ for the two fresh slopes by~\eqref{eq:S.4},~\eqref{eq:S.7}. Choose the length in~\eqref{eq:S.7} larger than the entire delay so that the derivative norm in~\eqref{eq:S.4} is $O_k(\beta\sqrt{L_0})$.

For $j\ge1$ the comparison with the original history costs $C_{k,j}\beta^{r_j}$ by~\eqref{eq:S.6} at step $j-1$. For the two fresh histories the cost at a fixed point is $C_k\beta L_0^C(1+a_j)^{-1/2}$, which is smaller since $1+r_{j-1}-1/3>r_j$. Resampling transfers this bound to $X_v$. At $j=0$ the two slope estimates suffice. The number of intervals depends only on the polynomial degree of the delay, and each contributes at most $C_{k,j}a_{j+1}\beta^{2r_j}=O_k(\beta^{2/3})$ to $E$ by Minkowski. Apply Hölder with
\begin{equation}
|l||d|+|F_*|\lesssim(\beta^2+|p|^2+|p^0|^2)|d|^2.
\end{equation}
Thus the contributions to the two left sides of~\eqref{eq:P3} are $O_k(\beta^{2+2/3})$ and $O_k(\beta^{4+2/3})$, respectively, using also $|l|\lesssim(\beta^2+|p|^2+|p^0|^2)|d|$.

\step{Step 2. Energy on discarded blocks.}We follow the proof of \cref{lem:exceptions}, now for the path with the drift $b$. Since $\mathcal LZ=-Q_1\le0$, $-Z$ takes the place of $Z$. There is no weight, and the bound is needed in all fixed norms. Fix a polynomial delay $d_{\rm in}>4h$ covering the enlarged cylinders. After the delay use the blocks of \cref{sec:delayed}, writing $b'$ for the right end, $a=\min(t,b'+h)$ and $z=X_a$. For $a=b'+h$ put $u=b'-h$ and let $\overline Z_u$ be $Z_u$ truncated at $\pm C\beta^{-2}$, beyond its bounds on the simultaneous event. Let $m$ and $G$ be the mean and the variance of $\overline Z_u$ under $P_{1.8h}(z,dy)$.

Write $E_{a,z}$ for the expectation along the path from $(a,z)$ at fixed noise and stop on exit from $B_{h^2}(z)$ on the way down to $u$. On the simultaneous event, up to $O(e^{-c_1\beta^{-3}})$,
\begin{equation}
E_{a,z}\left[\int_{\rm core}\mathbf1_{\{\text{no exit through }v\}}|d|^2\,dv\right]
 \le C\beta^{-C}G
 \le C'\beta^{-C'} E_{a,z}\left[\int_u^a|d|^2\,dv\right] .
\end{equation}
For the first inequality use the stopped backward drift of $\cosh(k(Z-m))-1$ with $k>\Lambda$. Since $\mathcal L Z=-Q_1$, the drift is bounded below by
\begin{equation}
\tfrac12 k(k-\Lambda)\cosh(k(Z-m))|d|^2 .
\end{equation}
It suffices to bound the expectation of the test at the bottom of the core, including the stopped boundary contribution. For points within $h^2/2$ of $z$ at that time, compare back to $u$. Points further away are reached from $z$ with exponentially small probability by the drift bound. Transport the positive deviation from $u$ by $(Z_u-m)_+$ and the negative by $(e^{-\Lambda(Z_u-m)}-1)_+/\Lambda$, using $\mathcal L e^{-\Lambda Z}\le0$.

Local oscillation $O(L_0)$ bounds these by polynomial multiples of absolute deviations on the cylinder, with negligible Gaussian tails. The lateral cost is $\exp(C\beta^{-2}-c_1h^3)$. On the interior the test costs at most a polynomial times $(P_{1.07h}|\overline Z_u-m|)^2$ up to the lateral error by~\eqref{eq:A2} and the local oscillation bound. Gaussian Cauchy--Schwarz replaces this square by $C P_{0.65h}|\overline Z_u-m|^2$, since $1.07<2(0.65)$. Transport to $(a,z)$ adds at most $1.07h$ in variance by~\eqref{eq:A2}, giving a density dominated by $C p_{1.8h}$.

The second inequality follows as in~\eqref{eq:X4}, from the squared deviation of $\overline Z_u$ from $Z_a(z)$ and with $Q_1$ in place of $Q$, losing $O(\beta^{-4})$ times the exit probability. The ordered second moment bound used there holds for the stopped energy, since before exit the mean remaining energy from any intermediate point is $O(\beta^{-2})$ by averaging the increment of $Z$. Since $G$ uses only $z$ and noise up to $u$, apply~\eqref{eq:R.1} to $G/(C\beta^{-4})$ after dropping the restriction to the simultaneous event. Restore it for the reverse inequality, bounding $G$ by $C\beta^{-4}$ off that event. If $\eta$ bounds the probability of recent failure at a fixed center, the mean energy on blocks with recent failure sums, up to negligible errors, to at most
\begin{equation}
C\beta^{-C}\big(\eta\,\mathbb E_{Q}[E]+(1+n)e^{-A_*/\beta^2}\big).
\end{equation}
The factor $\eta$ is smaller than every power of $\beta$. The overlap of the intervals $[u,a]$ is $O(1+h\beta)$, absorbed in the polynomial, and $A_*>C_0+1$ suffices for the additive errors. Exits and failures of the simultaneous event have exponentially small probability. The polynomially many terminal blocks use failures at the fixed center and~\eqref{eq:A1}. Interpolation with~\eqref{eq:P2a} gives negligible discarded energy in every fixed norm.

\step{Step 3. Stopped energy estimate.}On the interval after the delay write $\Theta_i=\theta_i\psi_i^2$ for a function of the time partition times a squared spatial cutoff from radius $h^2/2$ to $h^2$ about $z$, and put $\Theta_i=0$ on discarded blocks. Set $\Theta=\sum_i\Theta_i$. Given the noise, whether a block is retained is determined by the center at time $a$, before the path enters the core.

The generator in decreasing physical time is $-\mathcal L$. The common additive noise cancels from $Z$ and $d$. The heat integral in~\eqref{eq:R.4} has a time derivative obtained from its two endpoints and its Laplacian. Thus conditional Itô formulas for the localized products require no time derivative of the noise.

On retained supports~\eqref{eq:R.3} gives $|d|\lesssim\beta^3$ and
\begin{equation}
|\mathcal L d|\lesssim\beta^{s_0}|d|+\beta^3|\nabla d|,\qquad s_0=.99,
\end{equation}
since $\mathcal L d=(w\cdot\nabla)p^0=(w\cdot\nabla)(p-d)$ and $|w|\le\Lambda|d|$. For $\chi_i$ the indicator of the time core,
\begin{equation}
\mathcal L(\Theta_i|d|^2)
 \le -\tfrac12\Theta_i|\nabla d|^2+C\beta^{s_0}\chi_i|d|^2 .
\end{equation}
Here $|\partial_v\Theta_i|\lesssim\beta$, $|\nabla^2\Theta_i|\lesssim h^{-4}$ and $|\nabla\Theta_i|^2\lesssim h^{-4}\Theta_i$ allow absorption of the cross term. Take one-sided values at exterior cuts.

Put $H_1=\int\Theta|\nabla d|^2\,dv$. Stop all products together when the running integrals defining $E+H_1$ reach $m$, writing $H_1^{(m)}$ for the stopped integral. Apply Itô's formula separately on each core intersected with the traversed interval, and extend its stochastic integrand by zero off this intersection. The integrands are predictable, since $\Theta_i$ is determined at time $a$. Each $\Theta_i$ vanishes at the ends of its core, so only cores meeting an exterior endpoint or the stopping time give boundary values, totaling $O(\beta^6)$. The stochastic integrands are $\nabla(\Theta_i|d|^2)$, and at most a fixed number are nonzero at a time, so their sum has integrated square at most $C\beta^6(H_1^{(m)}+E)$. Consequently the Burkholder--Davis--Gundy inequality gives for $k\ge1$ (using Jensen on the bracket when $k<2$)
\begin{equation}
\|H_1^{(m)}\|_{k,Q}\lesssim_k
 \beta^6+\beta^{s_0}M_k^*+
 \beta^3(\|H_1^{(m)}\|_{k,Q}+M_k^*)^{1/2}.
\end{equation}
Apply Young's inequality to the square root and absorb half the left side. Nonexplosion and local regularity remove the stops by Fatou, giving $\|H_1\|_{k,Q}\lesssim_k\beta^{s_0}M_k^*$.

\step{Step 4. The two correctors.}Use~\eqref{eq:R.4} with $m_j=\beta^{js_0-1/4}$, $n_j=\beta^{js_0-1/8}$ and $(a'_2,a'_4)=(\beta^{2+\delta},\beta^4)$. Put $\mathcal D_2=d\otimes d$, $\mathcal D_4=|d|^2$. Test $\Theta_i C_{j,i}:\mathcal D_j$ using the block corrector, with ordinary multiplication for $j=4$. To isolate $\Theta_i B_j:\mathcal D_j$, expand
\begin{equation}
\begin{aligned}
 \mathcal L(\Theta_i C_{j,i}:\mathcal D_j)
 &=\Theta_i(\mathcal LC_{j,i}):\mathcal D_j
 +C_{j,i}:\mathcal L(\Theta_i\mathcal D_j)\\
 &\quad-\nabla C_{j,i}:\nabla(\Theta_i\mathcal D_j).
 \end{aligned}
\end{equation}
The middle term costs $Cm_j(\beta^{s_0}\chi_i|d|^2+\Theta_i|\nabla d|^2)$ in absolute value. In the last term a derivative on the cutoff costs $Cn_j h^{-2}\chi_i|d|^2$ and one on $\mathcal D_j$ costs $Cn_j\Theta_i|d||\nabla d|$. Thus the summed errors, including endpoints, are
\begin{equation}
O\big(a'_jE+m_j(\beta^{s_0}E+H_1+\beta^6)+n_j\sqrt{EH_1}\big).
\end{equation}
Differentiating the same products once gives bracket $O(\beta^6(n_j^2E+m_j^2H_1))$, since $m_j h^{-2}\le n_j$. With the same stops the martingale norm is at most $C_k\beta^3(n_j+m_j\beta^{s_0/2})\sqrt{M_k^*}$. By Hölder $\|\sqrt{EH_1}\|_{k,Q}\le\sqrt{\|E\|_{k,Q}\|H_1\|_{k,Q}}$. The stopped martingales converge in $L^2(Q)$ by the bracket bound and dominated convergence, and Fatou transfers the moment estimates. Both errors are $O_k(a'_j M_k^*)$ since $m_j\beta^{s_0}+n_j\beta^{s_0/2}$ has leading exponent $2.35$ or $4.33$. This proves~\eqref{eq:P3} by $F_*=\lambda A[d,d]/2+O(\beta^3|d|^2)$ and $|l|^2\lesssim(|A|^2+\beta^6)|d|^2$ there. Elsewhere both integrands are bounded by $C|d|^2$.

\step{Step 5. Accumulated drift on a dyadic interval.}Choose $P_{\rm dy}>2$ so that $\beta^{-P_{\rm dy}}/4>d_{\rm in}+4\beta^{-1}$. For each core meeting $I$, integrate from its lower end, where $\Theta_i=0$, to the earlier of its upper end and $\sup I$. This segment lies in $I^+$. Conditional on noise and $X_a=z$, apply $\partial_v(K_{v,a}f_v)=K_{v,a}\mathcal L f_v$ to $f_v=\Theta_i|d|^2$ using the bound for $\mathcal L(\Theta_i|d|^2)$ above. Integrating also to an endpoint of $I$ inside the core, averaging and summing gives
\begin{equation}
\mathbb E_{Q}\left[\int_I\Theta|\nabla d|^2\,dv+
 \sum_{v\in\partial I}\Theta(v,X_v)|d(v,X_v)|^2\right]
 \le C\beta^{s_0}\mathsf E(I^+).
\end{equation}
Each core is used at most three times. Test $\Theta_i C_{2,i}d$ on $I$ along the path, using $l=Ad+O(\beta^3|d|)$. The drift error in $L^2(Q\times dv)$ costs at most $C(a'_2+m_2\beta^{s_0}+n_2\beta^{s_0/2})\sqrt{\mathsf E(I^+)}$, including cutoff derivatives. Indeed, writing $\mathcal R_i=\mathcal L(\Theta_i C_{2,i}d)-\Theta_i Ad$, the same product rule now gives
\begin{equation}
\begin{aligned}
 |\mathcal R_i|&\lesssim (a'_2+m_2\beta^{s_0})\chi_i|d|\\
 &\quad +(n_2+m_2\beta^3)\sqrt{\Theta_i}|\nabla d| .
 \end{aligned}
\end{equation}
The square of the sum costs at most a constant times the sum of the squares by bounded overlap. The enlargement to $I^+$ controls the gradients in cores that meet the boundary of $I$. Integrating costs $\sqrt\ell$. The endpoint terms cost $Cm_2\beta^{s_0/2}\sqrt{\mathsf E(I^+)}$. The stochastic integrand is bounded by $C(n_2|d|+m_2\Theta|\nabla d|)$, so the isometry costs $C(n_2+m_2\beta^{s_0/2})\sqrt{\mathsf E(I^+)}$, absorbed since $\sqrt\ell\ge\beta^{-1}$. Discarded supports use Cauchy--Schwarz and the negligible energy estimate. This proves~\eqref{eq:P4}. \hfill\(\square\)

\subsection{Entropy and doubling}

The bound~\eqref{eq:P4} contains the energy $\mathsf E(I^+)$, which can be of logarithmic size at a single cut. It is controlled by an increment of the entropy $\mathcal H_v=\mathbb E[U_v\log U_v]$. Increments over successive scales telescope, so the sum of the energies over all doublings is a power of a logarithm.

\numresult{Lemma}{lem:entropy}{Nonlinear drift}Under~\eqref{eq:A1}, uniformly in the three directions,
\begin{equation}
\sup_{0<t\le n}\mathbb E_{Q_t}[T_t^2]\le C\beta^{2+1/10}.
 \label{eq:P5}
\end{equation}

\noindent\textit{Proof.} \textbf{Step 1. Logarithmic energy and likelihood.} By~\eqref{eq:P2} and \cref{lem:cancel}(i), $\|J\|_{k,Q}\lesssim_k\beta^2\sqrt{M_k^*}+\beta^{2+\delta}M_k^*=O_k(\beta^\delta)$. Thus $Q(|J|>1)$ is negligible. Elsewhere $dQ\le(e/c)dP$, so the bounds for $\log U_s(X_s)$ under $P$, and on $\{|J|>1\}$ the $O_k(\beta^{-2})$ bounds of \cref{lem:likelihood}, give $\|\log U_s(X_s)\|_{k,Q}\lesssim_k L_0$. Since $\lambda Z_s=\log U_s$ and $\lambda Z_t=\log U_t-\log V_t+\log c$, both endpoint terms now cost $O_k(L_0)$. The positive part in the increment inequality has uniformly bounded moments by its exponential tail.

This improves $M_k^*$ to $O_k(L_0)$. A second use of~\eqref{eq:P3} gives
\begin{equation}
\|J\|_{k,Q}\lesssim_k\beta^2\sqrt{L_0},\qquad
 |\mathbb E_{Q}[J]|\lesssim\beta^{2+\delta}L_0 .
\end{equation}
The likelihood must also be controlled in the opposite direction. Expanding $dP=c e^{-J}dQ$ on $|J|\le1$ and using the negligible $Q$-tail gives
\begin{equation}
P(|J|>1)=1-c+c\,\mathbb E_{Q}[J]+O(\beta^4L_0)
 \lesssim\beta^{2+1/14}.
\end{equation}
The logarithms $\log U_v(X_v),\log V_v(X_v)$ have $O_k(L_0)$ norms under $P$. On $\{|J|>1\}$ Hölder at order $100$ costs $O(L_0\beta^{(2+1/14)99/100})$ under $P$, and polynomial moments suffice under $Q$. Elsewhere $|1-ce^{-J}|\lesssim|1-c|+|J|$. By Cauchy--Schwarz, replacing $Q$ by $P$ in the means of these logarithms costs $O(\xi)$, $\xi=\beta^2L_0^{3/2}$.

\step{Step 2. Telescoping entropy.}Let $\mathcal H_v=\mathbb E[U_v\log U_v]\in[0,CL_0]$. For $s<v\le t$ cut at $v$ to replace $Q$ on $\log U_v(X_v),\log V_v(X_v)$ by deterministic-point $U_v$ weighting,
\begin{equation}
\mathbb E_Q[\log U_v(X_v)]=\mathcal H_v+O(\xi),\qquad
 \mathbb E_Q[\log V_v(X_v)]=\mathbb E[U_v\log V_v]+O(\xi).
\end{equation}
Then cut at $s$ with terminal time $v$. Under the product law $U_s(X_s)$ is averaged over the earlier noise to one, which leaves the restart tilt of age $v-s$. Hence
\begin{equation}
\mathbb E[U_v\log V_v]=\mathbb E[V_v\log V_v]+O(\xi)=\mathcal H_{v-s}+O(\xi).
 \label{eq:mixed-log}
\end{equation}
Since $\log c_{s,v}=O(\beta^{2+1/14})$, the definition of $Z$ gives
\begin{equation}
\lambda\mathbb E_{Q}[Z_v(X_v)]=\mathcal H_v-\mathcal H_{v-s}+O(\xi).
\end{equation}
The relative entropy $\mathbb E[U_v\log(U_v/V_v)]$ is nonnegative. By~\eqref{eq:mixed-log} with $v=b$ and $v-s=a$ this means
\begin{equation}
\mathcal H_a\le\mathcal H_b+C\xi\qquad(a\le b).
\end{equation}
The average increment of $Z$ from $s+b$ down to $s+a$ is the mean of $\int Q_1\,dv$, which is at least $\mu\,\mathsf E([s+a,s+b])/2$. Therefore
\begin{equation}
\begin{aligned}
 \tfrac12\lambda\mu\,\mathsf E([s+a,s+b])
 &\le(\mathcal H_{s+a}-\mathcal H_{s+b})+(\mathcal H_b-\mathcal H_a)+C\xi\\
 &\le\mathcal H_b-\mathcal H_a+C'\xi .
 \end{aligned}
\end{equation}

For $t=2s$, $\ell=2^{-j}s$, summing $\mathsf E(I^+)$ over doubling scales $s$ costs $O(L_0^{3/2})$ for each $j$, since the differences $\mathcal H_\ell-\mathcal H_{\ell/4}$ telescope separately over even and odd doublings. The $O(\beta^{-2})$ errors sum to $O(\beta^{-2}\xi)$.

\step{Step 3. The error at one doubling.}Write $Y=(T^-+T^+)/\sqrt2$ for the earlier and the restarted later integrals, each normalized by $\sqrt s$. Under $P$ they are independent centered copies of $T_s$ by reflection and stationarity. Under $Q_{2s}$,
\begin{equation}
T_{2s}-Y=(2s)^{-1/2}\int_s^{2s} e\cdot l\,dv .
\end{equation}
On a doubling sequence starting in $(1/2,1]$ let $a'_s=\|T_{2s}-Y\|_{2,Q_{2s}}$. For each $j$ retain first the terms with $2^{-j}s\ge\beta^{-P_{\rm dy}}$. By~\eqref{eq:P4} their contribution to $\sum_s a'_s$ is bounded by
\begin{equation}
C2^{-j/2}\left(\beta^{2+\delta}\sum_s\sqrt{\mathsf E(I^+)}
 +C_5\beta^5\sum_s1\right)
 \le C2^{-j/2}\left(\beta^{1+\delta}L_0^{3/4}+\beta^3\right).
\end{equation}
Indeed Cauchy--Schwarz uses the entropy sum and at most $C\beta^{-2}$ doublings. For each $s$ the remaining initial piece has length at most $\min(s,\beta^{-P_{\rm dy}})$. By Cauchy--Schwarz in time and~\eqref{eq:P3} it costs $C\beta^2\sqrt{L_0}\min(1,\sqrt{\beta^{-P_{\rm dy}}/s})$ after normalization. Summing $O(L_0)$ terms below threshold and a geometric tail above costs $O(\beta^2 L_0^{3/2})$. Hence $\sum_s a'_s\lesssim\beta^{1+1/16}$ and $\|T_{2s}-Y\|_{3,Q_{2s}}\lesssim\beta^2\sqrt{L_0}$ by~\eqref{eq:P3}.

\step{Step 4. Fourth moment.}The fourth displacement moment in~\eqref{eq:B7} bounds $t^{-1/2}\int b\,dv$ since the remaining increment is Brownian. To bound $\int p\,dv$, add the transport term $ae\cdot\nabla$ to the flat equation. The height difference $Z^a$ satisfies
\begin{equation}
\mathcal L Z^a\ge a e\cdot p-a^2/\mu+(\mu/4)|\nabla Z^a|^2 .
\end{equation}
Testing $e^{\sigma Z^a}$ for $\sigma=\mu/2$ gives $\mathbb E_{Q_t}[\exp(\sigma a\int e\cdot p\,dv)]\le e^{\sigma a^2t/\mu}$. Indeed the stopped boundary term is nonnegative and $\mathbb E[U_t e^{\sigma Z_t^a}]\le1$ by Hölder and translation invariance. Hence $\|T_t\|_4\le C$. For $t\le1$ this improves to $O(\beta^3)$ by~\eqref{eq:S.1} and $|b-\lambda p|\lesssim |p|^3+\beta^2|p|$.

\step{Step 5. Recurrence over doublings.}Put $u_s=\|T_s\|_{2,Q_s}$ and $v_s=\|T_s\|_{3,Q_s}$. On $G=\{|\log R_*|\le\log(1.1)\}$ we have $\|\mathbf1_G(R_*-1)\|_{3,P}\lesssim\beta^2\sqrt{L_0}$ by change of measure. Off $G$ the third norm under $Q_{2s}$ is $O(\beta^5)$ by the fourth norm and negligible probability. By independence $\mathbb E_{P}[Y^2]=u_s^2$ and $\mathbb E_{P}[|Y|^3]\le(2v_s^3+6u_s^3)/2^{3/2}$. Thus
\begin{equation}
\begin{aligned}
 u_{2s}&\le(u_s^2+C\beta^2\sqrt{L_0}\,v_s^2)^{1/2}+a'_s+C\beta^5,\\
 v_{2s}&\le[1.1(2v_s^3+6u_s^3)/2^{3/2}]^{1/3}+C\beta^2\sqrt{L_0} .
 \end{aligned}
\end{equation}
Start $b_{s_*}=\beta^{1+1/16}$ and set $b_{2s}=(1+C'\beta^2\sqrt{L_0})b_s+a'_s+C'\beta^5$ with a fixed large constant $C'$. Induction gives $u_s\le b_s$, $v_s\le3b_s$. Indeed the first recurrence costs at most $(1+C'\beta^2\sqrt{L_0})b_s$ before the additive errors. For the second, $1.1(2\cdot27+6)/2^{3/2}=66/2^{3/2}<27$, and $\beta^2\sqrt{L_0}=o(b_s)$ uniformly. Iterating the first recurrence for at most $C\beta^{-2}$ steps multiplies the starting value and the sum of all additive errors by at most $\exp(C\sqrt{L_0})$. Thus $b_s\lesssim\beta^{1+1/16}e^{C\sqrt{L_0}}\lesssim\beta^{1+1/20}$, which is~\eqref{eq:P5}. \hfill\(\square\)

\subsection{Shear and displacement densities}\label{sec:shear}

A solution started with slope $\theta e$ can also be described as a flat solution with a modified growth law, seen in a moving frame. Both descriptions give the same exponential moment. Comparing second derivatives at $\theta=0$ expresses $D_t-1$ by quadratic quantities and by averages of the Hessian error $A$.

\numresult{Proposition}{prop:variance}{Variance at critical precision}Under~\eqref{eq:A1}, uniformly in the three directions $e\in\mathcal E$,
\begin{equation}
\sup_{0<t\le n}\mathbb E_{Q_t}[T_t^2]\le C\beta^{2+1/10},
 \qquad \sup_{0<t\le n}|D_t-1|\le C\beta^{2+\delta}.
 \label{eq:P1}
\end{equation}

\noindent\textit{Proof.} The first bound is~\eqref{eq:P5}. For the second put $Y_v=K_{0,v}(e\cdot\mathrm{id})$, $S_v=\int_0^v K_{u,v}(e\cdot(b-\lambda p)(u,\cdot))\,du$ and $\langle f\rangle=\mathbb E_{Q_t}[\int_0^t f_v(X_v)\,dv]$.

\step{Step 1. Two descriptions of a tilted start.}Let $H^\theta$ be the solution from the plane $\theta e\cdot y$ and put $\mathfrak m(\theta)=\mathbb E[e^{\lambda H^\theta_t(0)}]$. The height $H^\theta_v(y)-\theta e\cdot y$ starts from zero and has the Hamiltonian $F(p+\theta e)$. Its translate
\begin{equation}
\widehat H^\theta_v(y)=H^\theta_v(y-\lambda\theta ve)-\theta e\cdot(y-\lambda\theta ve)
\end{equation}
starts from zero and has the Hamiltonian $F(p+\theta e)-\lambda\theta e\cdot p$, driven by translated noise of the same law. Both heights started from zero are stationary in space, so $\mathfrak m(\theta)=\mathbb E[e^{\lambda\widehat H^\theta_t(0)}]$ as well.

\step{Step 2. Differentiability.}The initial plane has linear growth. To justify the differentiation, solve for the height after subtracting the plane, with zero initial data. Before transport the shifted dual is $F^*(v)-\theta e\cdot v$, and after transport it is $F^*(v+\lambda\theta e)-\theta e\cdot(v+\lambda\theta e)$. Both are bounded below by $c|v|^2-C$ uniformly for $|\theta|\le1$. The proof of \cref{lem:wellposed} thus gives~\eqref{eq:D1} for the remainders uniformly in $\theta$. The first two difference quotients satisfy the linearized equations with polynomially bounded sources by~\eqref{eq:D1a} and the diffusion maximum bound. In the original coordinates one adds $e\cdot y$ to the first variation and zero to the second. The concentration argument of~\eqref{eq:D1c} is unchanged, so Hölder with the polynomial moment bounds permits both differentiations under the expectation at each fixed horizon.

For a family of heights $h^\theta$ with $h^0=H$, first variation $\dot h$ and second variation $\ddot h$ at $\theta=0$,
\begin{equation}
\frac{\mathfrak m''(0)}{\lambda^2M_t}
 =\mathbb E[U_t\dot h_t(0)^2]+\lambda^{-1}\mathbb E[U_t\ddot h_t(0)],\qquad
 \mathbb E[U_t\ddot h_t(0)]=\langle g\rangle ,
 \label{eq:sh0}
\end{equation}
if $\mathcal L\ddot h=g$ with zero initial value.

\step{Step 3. The initial plane.}For $h^\theta=H^\theta$ the first variation solves $\mathcal L\dot h=0$ with initial value $e\cdot y$, so $\dot h=Y$. The second has the source $g=D^2F(p)[\nabla Y,\nabla Y]=\lambda|\nabla Y|^2+A[\nabla Y,\nabla Y]$. Along the backward path $Y_v(X_v)$ is a martingale from $Y_t(0)$ to $e\cdot X_0$, so
\begin{equation}
\mathbb E[U_tY_t^2]+\langle|\nabla Y|^2\rangle
 =\mathbb E_{Q_t}[(e\cdot X_0)^2]=tD_t .
 \label{eq:shY}
\end{equation}
Insertion in~\eqref{eq:sh0} gives
\begin{equation}
\frac{\mathfrak m''(0)}{\lambda^2M_t}=tD_t+\lambda^{-1}\langle A[\nabla Y,\nabla Y]\rangle .
 \label{eq:sh1}
\end{equation}

\step{Step 4. The transported equation.}For $h^\theta=\widehat H^\theta$ the first variation starts from zero with source $e\cdot(b-\lambda p)$, so $\dot h=S$. The second has the source
\begin{equation}
\begin{aligned}
 g&=D^2F(p)[e+\nabla S,e+\nabla S]-2\lambda e\cdot\nabla S\\
 &=\lambda+A[e,e]+2A[e,\nabla S]+D^2F(p)[\nabla S,\nabla S],
 \end{aligned}
\end{equation}
since $D^2F(p)=\lambda I+A$ and $|e|=1$. Hence
\begin{equation}
\frac{\mathfrak m''(0)}{\lambda^2M_t}=\mathbb E[U_tS_t^2]+t
 +\lambda^{-1}\langle A[e,e]+2A[e,\nabla S]+D^2F[\nabla S,\nabla S]\rangle .
 \label{eq:sh2}
\end{equation}
Along the path $S_v(X_v)+\int_v^te\cdot(b-\lambda p)(u,X_u)\,du$ is a martingale from $S_t(0)$ to $\sqrt t\,T_t$.

\step{Step 5. The shear identity.}Equating~\eqref{eq:sh1} and~\eqref{eq:sh2} and taking second moments of the last martingale yields
\begin{equation}
\begin{aligned}
 t(D_t-1)&=\mathbb E[U_t S_t^2]+\lambda^{-1}\langle D^2F[\nabla S,\nabla S]\rangle\\
 &\quad+\lambda^{-1}\langle A[e,e]+2A[e,\nabla S]-A[\nabla Y,\nabla Y]\rangle,\\
 t\mathbb E_{Q_t}[T_t^2]&=\mathbb E[U_t S_t^2]+\langle|\nabla S|^2\rangle .
 \end{aligned}\label{eq:shear}
\end{equation}
Since $\mu I\le D^2F\le\Lambda I$, the first two terms on the right of the first line lie between $c_1t\mathbb E_{Q_t}[T_t^2]$ and $Ct\mathbb E_{Q_t}[T_t^2]$, also after $\mu\langle|\nabla S|^2\rangle/(2\lambda)$ is subtracted or added. It remains to bound the averages of $A$.

\step{Step 6. Averages of the Hessian error.}By~\eqref{eq:S.1}, $|\langle 2A[e,\nabla S]\rangle|\le\mu\langle|\nabla S|^2\rangle/2+C\beta^4t$. At polynomial times resample $[0,v]$ at $X_v$ by~\eqref{eq:S.4},~\eqref{eq:S.7}. Then~\eqref{eq:G2} and the polynomial moment bounds on the exceptional event give $\|\nabla Y_v(X_v)-e\|_{4,Q_t}\lesssim\beta^{3/4}$, so the two remaining $A$ terms cancel to the required accuracy.

For larger $t$, restart over $u=\min(v,4l_i)$ with $r_i>3$. By~\eqref{eq:S.6},~\eqref{eq:G1}--\eqref{eq:G2} the error in replacing $p(v,X_v)$ by $\beta$ times the restarted free slope is $O_k(\beta^2 L_0^C)$. In the leading Hessian polynomial $\mathsf A=D^2P_4(X')-\kappa_*I$ from the proof of \cref{lem:local}, switching to ordinary sampling costs $O(\beta\sqrt{L_0})$ by~\eqref{eq:S.4} at order two, Cauchy--Schwarz on the difference of square roots and~\eqref{eq:S.7} at a larger scale. The mean of that polynomial is $O((1+u)^{-1})$, giving $|\langle A[e,e]\rangle|\lesssim\beta^{2+1/4}t+\beta^2\log(2+t)$.

For $A[\nabla Y,\nabla Y]$ in~\eqref{eq:shear}, truncate $e\cdot y$ at $\beta^{-3}\sqrt t$ and apply~\eqref{eq:R.5} with $r=0$ to the function divided by this radius, taking remainder power nine. After rescaling, the omitted tail costs $O(\beta^3t)$ by Cauchy--Schwarz, the fourth displacement moment and the square identity. The initial polynomial delay $h_0$ costs $C\mathbb E_{Q_t}[|X_0-X_{h_0}|^2]\lesssim h_0+\beta^2h_0^2$ since $Y_{h_0}(X_{h_0})$ is the conditional mean of $e\cdot X_0$. Choose the polynomial threshold large enough to absorb this and the term $\beta^2\log(2+t)$. Thus
\begin{equation}
c_1\mathbb E_{Q_t}[T_t^2]-C\beta^{2+\delta}
 \le D_t-1\le C\mathbb E_{Q_t}[T_t^2]+C\beta^{2+\delta},
\end{equation}
which together with the first bound completes~\eqref{eq:P1}. \hfill\(\square\)

Write $\mathsf D_t=t^{-1}\int y\otimes y\,q_t(dy)$ for the covariance matrix of the rescaled displacement. In each direction $e\in\mathcal E$ the scalar $D_t$ in~\eqref{eq:P1} is $e^\top\mathsf D_t e$. Polarization on $\mathcal E$ gives $\|\mathsf D_t-I\|\lesssim\beta^{2+\delta}$. Let $p_D$ denote the Gaussian density with covariance $D$, and put $a=2+1/15$. By~\eqref{eq:M1} the logarithm $B=\log\varepsilon^{-2}$ satisfies $B=4\pi/\beta^2+O(1)$ and $\log N=B+\log T_0$. Constants below may depend on $T_0$.

The next proposition verifies the density hypothesis of \cref{prop:cut}(i). By~\eqref{eq:E2b} the rescaled density at each doubling is close to the rescaled convolution of two copies of the previous one. As in the central limit theorem, this operation contracts toward the Gaussian density of the same covariance, so the errors of size $\beta^a$ remain of that size after all doublings.

\numresult{Proposition}{prop:density}{Displacement density}Under~\eqref{eq:A1}, for $0<t\le\min(1,n)$ one has $|q_t-p_t|\le C\beta^4p_{2t}$. For $0<r\le n$,
\begin{equation}
\begin{gathered}
 \|q_r-p_{r\mathsf D_r}\|_p\le C\beta^a r^{-1+1/p}\qquad(1\le p\le6),\\
 \|q_r\|_2^2\le\frac{1+C_{B_*}\beta^a}{4\pi r}\qquad(1\le r\le n).
 \end{gathered}\label{eq:E3}
\end{equation}

\noindent\textit{Proof.} \textbf{Unit times.} For the quadratic equation of curvature $\lambda$, the normalized exponential times $K_{0,t}f$ solves the linear stochastic heat equation from $f$, so the averaged kernel is $p_t$. Couple the equations. By~\eqref{eq:D2} and the gradient mild formula the slopes are first $O_j(\sqrt\beta)$ and then $O_j(\beta)$ by quadratic growth and $\|\nabla p_v\|_1=O(v^{-1/2})$. Taylor expansion and Hölder improve a slope difference of order $O_j(\beta^l)$ at all fixed orders to $O_j(\beta^4+\beta^{l+1})$. Thus the height, drift and normalized weight differences are respectively $O_j(\beta^4),O_j(\beta^3),O_j(\beta^4)$, using Gaussian concentration for the weights.

To compare the kernels, iterate the mild equation for $K_{0,t}f$ around the heat semigroup. With ordered times $0<v_1<\cdots<v_l<t$ one obtains the composition
\begin{equation}
P_{t-v_l}(b_{v_l}\cdot\nabla)P_{v_l-v_{l-1}}\cdots
 (b_{v_1}\cdot\nabla)P_{v_1}.
\end{equation}
At order $l$ use $|\nabla p_v|\le Cv^{-1/2}p_{2v}$, the weight in $L^2$ and the drifts in $L^{2l}$ by~\eqref{eq:D2}. The simplex bound is
\begin{equation}
C p_{2t}\frac{(C\sqrt t)^l}{\Gamma(1+l/2)}
 (\beta^{1/2}l^{1/4}+\beta\sqrt l)^l .
\end{equation}
The sum from eight insertions on is $O(\beta^4)p_{2t}$. Telescope at orders two through seven. At order one inversion makes the drift difference mean zero, so the quadratic weight multiplying it can be centered, gaining $O_j(\beta)$. Zeroth terms agree. Summability and nonexplosion remove a common drift cutoff.

\step{A preliminary supremum bound.}Write $g_t$ for the density of $X_0/\sqrt t$ under $Q_t$. First $\|g_t\|_\infty\le Ct$ for $t>1$. For the marginal $\rho_v$ of $X_v$ and current $j_v=\mathbb E_{Q_t}[b_v(X_v)\delta_{X_v}]$, weak Itô gives
\begin{equation}
\rho_v=P_{b'-v}\rho_{b'}-\int_v^{b'}\nabla\cdot P_{l-v}j_l\,dl .
\end{equation}
By~\eqref{eq:S.1} the current has bounded variation. A bounded $L^q$ density gives a bounded $L^p$ current for $1/p=1/d+(1-1/d)/q$ by Hölder with the $d$th moment of the drift along the path. Use $d=8$ and take successively the triples of upper time, current exponent and target density exponent
\begin{equation}
(1,1,3/2),\qquad (3/4,4/3,3),\qquad (1/2,12/5,\infty).
\end{equation}
For $4/3$ interpolate with first norm. The gradient singularities $5/6,11/12,11/12$ are integrable by the planar $L^p$ to $L^{q'}$ bound $C\tau^{-1/2-1/p+1/q'}$. Each step controls $v\le b'-1/4$. Rescale at zero.

\step{One doubling.}Every $t>1$ is reached from a time in $(1/2,1]$ by doublings $t=2s$. We carry along the induction hypothesis $\|g_s\|_2\le2$, which holds for $s\le1$ by the unit-time estimate. Let $w_t=\mathcal S(g_s*g_s)$, where $(\mathcal S f)(z)=2f(\sqrt2 z)$ is the density after division of the displacement by $\sqrt2$. Then $\|w_t\|_\infty\le2\|g_s\|_2^2\le8$. The sum of the two displacements in~\eqref{eq:E2b} with $r=s$, divided by $\sqrt t$, has density $g_t$ under $\nu$ and $w_t$ under $\pi$. With $h_t=g_t-w_t$ we obtain for bounded $\psi$
\begin{equation}
\Big|\int\psi h_t\Big|\le C_J\beta^a\|\psi\|_{L^{1.001}(w_t)}+C_Je^{-J/\beta^2}\|\psi\|_\infty .
 \label{eq:double}
\end{equation}

First take $\psi=\operatorname{sgn}(h_t)(1+|z|^4)\mathbf1_{|z|\le e^{1/\beta^2}}$. The eighth moments in~\eqref{eq:B7} bound its $L^{1.001}(w_t)$ norm and, by Chebyshev's inequality, the integral of $(1+|z|^4)|h_t|$ over the omitted region. Next take $\psi=\operatorname{sgn}(h_t)|h_t|^5$. By Hölder's inequality and the bounds on $w_t$ in $L^1\cap L^\infty$, its $L^{1.001}(w_t)$ norm is at most $C\|h_t\|_6^5$, since $5(1.001)<6$. With $\|h_t\|_\infty\le Ct+8$ this gives
\begin{equation}
\|h_t\|_6^6\le C_J\beta^a\|h_t\|_6^5+C_J e^{-J/\beta^2}(Ct+8)^5 .
\end{equation}
For $J>5C_0+5$ the exponential terms are smaller than every power of $\beta$, since $t\le n\le e^{C_0/\beta^2}$. Hence
\begin{equation}
\int(1+|z|^4)|h_t|\,dz+\|h_t\|_6\le C\beta^a .
 \label{eq:double-h}
\end{equation}

\step{Contraction in a dual seminorm.}Set $G_v=p_{\mathsf D_v}$ and $E_v=g_v-G_v$. By~\eqref{eq:P1} all $\mathsf D_v$ are close to the identity. Both densities have mass one and covariance $\mathsf D_v$ and are even, so $E_v$ annihilates polynomials through degree three. For signed densities with this property put
\begin{equation}
\mathcal D(E)=\sup\Big\{\int fE:\ \|D^4f\|_\infty\le1\Big\}.
\end{equation}
If $\nu_0$ is a probability, testing $\mathcal S(E*\nu_0)$ against $f$ is testing $E$ against $y\mapsto\int f((y+y')/\sqrt2)\,\nu_0(dy')$. The fourth derivatives of this function are smaller by the factor $1/4$, so $\mathcal D(\mathcal S(E*\nu_0))\le\mathcal D(E)/4$.

Since $w_t$ has covariance $\mathsf D_s$,~\eqref{eq:double-h} gives $\|\mathsf D_t-\mathsf D_s\|\le C\beta^a$. Write $E_t=(w_t-G_s)+(h_t+G_s-G_t)$. Both brackets annihilate polynomials through degree three. In the second one subtract from $f$ its cubic Taylor polynomial at zero, which leaves at most $C|z|^4$. By~\eqref{eq:double-h} and differentiation of the Gaussian density in its covariance, $\mathcal D(h_t+G_s-G_t)\le C\beta^a$. For the first bracket $G_s=\mathcal S(G_s*G_s)$ gives
\begin{equation}
w_t-G_s=\mathcal S(E_s*g_s+G_s*E_s)=\mathcal S(2E_s*G_s+E_s*E_s).
 \label{eq:double-E}
\end{equation}
By the first expansion $\mathcal D(E_t)\le\frac12\mathcal D(E_s)+C\beta^a$. Iterating from unit times, $\mathcal D(E_t)\le C\beta^a$ for all $t\le n$.

\step{From the seminorm to densities.}Let $|f|\le1$. Testing $\mathcal S(E_s*G_s)$ against $f$ is testing $E_s$ against a Gaussian average of $f$ whose fourth derivatives are at most $C$, since $I/2\le\mathsf D_s\le2I$. So the total variation of $\mathcal S(E_s*G_s)$ is at most $C\mathcal D(E_s)$, and that of $\mathcal S(E_s*E_s)$ is at most $\|E_s\|_{\rm TV}^2$. With the second expansion in~\eqref{eq:double-E} and~\eqref{eq:double-h},
\begin{equation}
\|E_t\|_{\rm TV}\le C\beta^a+\|E_s\|_{\rm TV}^2 .
\end{equation}
For small $\beta$ the bound $\|E_s\|_{\rm TV}\le2C\beta^a$ is preserved, and it holds at unit times after increasing $C$.

The map $\mathcal S$ multiplies the $L^2$ norm by $\sqrt2$ and the supremum by two. Young's inequality in the first expansion gives
\begin{equation}
\begin{aligned}
 \|w_t-G_s\|_2&\le\sqrt2\,\|E_s\|_{\rm TV}(\|g_s\|_2+\|G_s\|_2)\le C\beta^a,\\
 \|w_t-G_s\|_\infty&\le2\|E_s\|_2(\|g_s\|_2+\|G_s\|_2).
 \end{aligned}
\end{equation}
By~\eqref{eq:double-h} and interpolation $\|h_t\|_2\le C\beta^a$. Hence $\|E_t\|_2\le C\beta^a$, and $\|g_t\|_2\le\|G_t\|_2+C\beta^a\le2$ continues the induction. The $L^2$ bound at time $s$ now gives $\|w_t-G_s\|_\infty\le C\beta^a$. Together with $\|h_t\|_1+\|h_t\|_6\le C\beta^a$ and the bound on $G_s-G_t$ we obtain $\|E_t\|_p\le C\beta^a$ for $1\le p\le6$. Since $q_r(y)=r^{-1}g_r(y/\sqrt r)$, this is the first line of~\eqref{eq:E3}. The second line follows from $\|p_{r\mathsf D_r}\|_2^2=1/(4\pi r\sqrt{\det\mathsf D_r})$ and~\eqref{eq:P1}. \hfill\(\square\)

\subsection{Spatial tests for the conditional measure}\label{sec:spatial}

The third moment of $U$ is governed by products of conditional measures $\Gamma^{x_i}_{s,t}$ with a common past. We compare each of them with $U_sq_r^{x_i}$. The comparison~\eqref{eq:E2a} holds for tests in a local supremum norm, while the collision kernel requires tests in $L^2$. The first lemma shows that the measures are regular on small scales, up to a polynomial factor. Tests can therefore be smoothed at a scale $\beta^K$, and the factor is absorbed by the arbitrary power in~\eqref{eq:E2a}.

Fix $s=t-r$, $u=U_s$, $Q_i=q_r^{x_i}$, $B_i=uQ_i$, $\Gamma_i=\Gamma^{x_i}_{s,t}$ and $\rho=(1+r)^{-1/2}$. We call $B_i$ the \emph{bare} measure. The argument uses only $j=3$, but the reduction holds for every fixed $j\ge3$ for which~\eqref{eq:S.1}--\eqref{eq:S.2} hold at tilt $j\lambda$ together with the following form of~\eqref{eq:E2a}. The letter $a$ keeps the value $a=2+1/15$ of \cref{sec:shear}. Put $S_j=S_j(n)$, $k=1+4\delta_0$, $m'=1+10\delta_0$ with the parameter $\delta_0$ of~\eqref{eq:margins}, decreased if necessary when $j>3$, and
\begin{equation}
\|f\|_{[q]}=\left(\sum_{z\in\mathbb Z^2}\|f\|_{L^q(z+[0,1)^2)}^2\right)^{1/2}.
\end{equation}
For $q=1$ allow measures, with total variation on cells. Outer norms $\|\cdot\|_j$ are taken in probability. For $r\ge1$ initially put $J_\phi=\rho\|\phi\|_{[\infty]}$, using cell suprema for tests. For $r<1$ take $J_\phi=\|\phi\|_\infty$ and always allow $J_1=1$. The required estimate for every fixed $A_0$ is
\begin{equation}
\begin{aligned}
 |(\Gamma_i-B_i)\phi|&\le C\beta^a D_k^{1-k/m'}N_\phi+J_\phi\mathcal R_i,\\
 D_k&=(Q_i u^k)^{1/k},\qquad N_\phi=(Q_i[u^k|\phi|^{m'}])^{1/m'},\\
 \|\mathcal R_i\|_j&\le C_{j,A_0}\beta^{A_0}S_j .
 \end{aligned}\label{eq:LP3}
\end{equation}
For $j=3$ this holds for every $\delta_0\le10^{-5}$. For $j>3$ it is a hypothesis. By~\eqref{eq:E3}, $\|\phi\|_{8/5,Q_i}\le CJ_\phi$, using the fifth density norm above unit lag. Thus $D_k^{1-k/m'}N_\phi+B_i|\phi|\le CJ_\phi\sigma_i$ for $\sigma_i=(Q_i u^j)^{1/j}$, since $k/(1-5m'/8)<3$. Duality on finite rational cell step tests yields $\|\|\Gamma_i\|_{[1]}\|_j+\|\|B_i\|_{[1]}\|_j\lesssim\rho S_j$. Write $\Delta_h f=f(\cdot+h)-f$.

\numresult{Lemma}{lem:smoothing}{Smoothing the measures}For $r\ge1$,
\begin{equation}
\big\|\|\Gamma_i\|_{[\infty]}\big\|_j+
 \big\|\|B_i\|_{[\infty]}\big\|_j
 \lesssim_j\beta^{-3}\rho S_j .\label{eq:LP8}
\end{equation}
For $r\ge1$ and $|h|\le1$,
\begin{equation}
\big\|\|\Delta_h\Gamma_i\|_2\big\|_j+
 \big\|\|\Delta_h B_i\|_2\big\|_j
 \lesssim_j\beta^{-3}\rho |h|^{1/2}S_j .\label{eq:LP9}
\end{equation}

\noindent\textit{Proof.} Condition on $\mathcal F_s$ and average the backward diffusion from $(t,x_i)$ with weight $U_t(x_i)$. For $s\le v\le s+3/4$ denote its marginal, current and measure with extra weight $|b_v(X_v)|^d$ by $m_v,J_v,A_v$, respectively, with $d=\lceil\beta^{-2}\rceil\ge8$. Thus $m_s=\Gamma_i$. Conditioning first through $v$ and using the cell estimate at that cut gives $\|\|m_v\|_{[1]}\|_j\lesssim\rho S_j$ by Jensen. By~\eqref{eq:S.1} and conditional Jensen,
\begin{equation}
\|A_v(\mathbb R^2)\|_j
 \le \|U_t(0)\|_j(\mathbb E_{v,t}^{j\lambda}[|b_v(X_v)|^{dj}])^{1/j}
 \le (C_j\sqrt d)^d S_j .
\end{equation}
For $1/p=1/d+(1-1/d)/q$, conditional and spatial Hölder on each cell $C$ give $\|J_v\|_{L^p(C)}\le\|m_v\|_{L^q(C)}^{1-1/d}A_v(C)^{1/d}$, including variation at $p=q=1$. Hölder on cells and in probability shows that a bound $C\beta^{-b'}\rho S_j$ for $m_v$ in $L^j(\Omega;[q])$ gives $C_j\beta^{-b'-1}\rho S_j$ for $J_v$ in $L^j(\Omega;[p])$, since $\rho^{-1/d}\lesssim1$. Smaller current exponents are allowed by unit cell volume.

For $v<w$ in this interval,
\begin{equation}
m_v=P_{w-v}m_w-\int_v^w\nabla\cdot P_{l-v}J_l\,dl .
\end{equation}
For $0<\tau\le1$ the heat gradient maps $[p]$ to $[q']$ with norm $C\tau^{-1/2-1/p+1/q'}$ for $p\le q'$. Use Young on pairs of cells, retaining Gaussian decay in their separation, and discrete Young. The heat operator omits the factor $\tau^{-1/2}$. Apply this three times, raising the density from $[1]$ to $[3/2]$, from $[3/2]$ to $[3]$ and from $[3]$ to $[\infty]$, with upper times $s+3/4,s+1/2,s+1/4$, using cell mass at the upper time and estimating through $w-1/4$ at each step. Since $d\ge8$ the currents lie in $[1]$, $[24/17]$ and $[12/5]$, and the singularities $\tau^{-5/6}$, $\tau^{-7/8}$ and $\tau^{-11/12}$ are integrable. This proves~\eqref{eq:LP8} for $\Gamma_i$.

For $q_r$ itself take $s=0,t=r$ with trivial conditioning. The initial cell estimate $\|m_v\|_{[1]}\lesssim\rho$ follows by~\eqref{eq:E2b} on tests of the later displacement alone. Indeed cell step tests of unit cell norm have $L^{1.001}(q_{r-v})$ norm $O(\rho)$ by~\eqref{eq:E3} or the supremum bound, and the exponential error can be made smaller than $\rho$. Use~\eqref{eq:S.1} at tilt $\lambda$ for $A_v$, with $\mathbb E[U_r]=1$. Hence $\|q_r\|_{[\infty]}\lesssim\beta^{-3}\rho$ independently of $S_j$. For $B_i$ apply Minkowski and the unit-cell supremum bound for $u$ in~\eqref{eq:S.2}.

For~\eqref{eq:LP9}, in the last mild formula the upper density in $[3]$ and current in $[12/5]$ are controlled in spatial second norm. Use $\|\Delta_h\nabla p_\tau\|_1\lesssim\min(\tau^{-1/2},|h|\tau^{-1})\lesssim |h|^{1/2}\tau^{-3/4}$. The same argument gives $\|\Delta_h q_r\|_2\lesssim\beta^{-3}\rho |h|^{1/2}$. For $B_i$ use~\eqref{eq:E3} and $\sup_y\|\nabla u(y)\|_j\lesssim_j S_j$ from~\eqref{eq:S.1}. \hfill\(\square\)

The error in the next lemma contains the bare pairing $B_i|\phi|$ with a power $1-\theta$ close to one. In products this keeps the dependence on the points $x_i$, which the weighted estimate of \cref{sec:collisions} requires.

Set $P=\binom j2$, $m=P-1$, $\theta=1/(200m)$. Let $T\nu=\check\chi*\nu$, $C_i=T\Gamma_i$, $C_i^0=TB_i$, $M_i=\Gamma_i1$, $M_i^0=B_i1$, and put $d_1=2/(2-m')$, $\kappa=kd_1$. Above unit lag with $Q_i=f_i\,dy$ let $\widetilde Q_i$ be proportional to $Q_i+r^{d_1-1}f_i^{d_1}dy$, with bounded normalizer by~\eqref{eq:E3}. Otherwise take $\widetilde Q_i=Q_i$. Put $T_b=(\widetilde Q_i u^b)^{1/b}$.

\numresult{Lemma}{lem:interp}{Spatial second norm tests}Let now $J_\phi=\rho\|\phi\|_2$ above unit lag, retaining the separate convention $J_1=1$.

(i) For every fixed $A_0$, simultaneously for all tests,
\begin{equation}
|(\Gamma_i-B_i)\phi|\le C\beta^a(B_i|\phi|)^{1-\theta}
 (J_\phi\sigma_i)^\theta+J_\phi\mathcal R'_i,
 \qquad \|\mathcal R'_i\|_j\lesssim_{j,A_0}\beta^{A_0}S_j .
 \label{eq:LP4}
\end{equation}

(ii) With remainder norms at most $C\beta^7S_j$ in $L^j$,
\begin{equation}
\begin{aligned}
 \rho^{-1}\|C_i-C_i^0\|_2&\le C\beta^a T_\kappa+\mathcal R,
 &\rho^{-1}\|C_i^0\|_2&\le CT_2,\\
 |M_i-M_i^0|&\le C\beta^a T_k+\mathcal R',
 &M_i^0&\le CT_1 .
 \end{aligned}\label{eq:E4}
\end{equation}

(iii) There is $c>0$ such that restricting either endpoint measure to $|y-x_i|>H_0\sqrt{1+r}$, $H_0\ge1$, before convolution gives a spatial second norm whose $L^j$ norm is at most $C\rho(H_0^{-c}+\beta^7)S_j$.

\noindent\textit{Proof.} \textbf{Interpolation at the original endpoints.} Put $d'=1-m'(1-\theta)$, $p'=m'\theta/d'$ and $b'=(k-m'(1-\theta))/d'$. Choose $\delta_0$ so $d'>0$, $p'<8/5$, $b'/(1-5p'/8)<3$. At $j=3$, where $\theta=1/400$, these hold for every $\delta_0\le10^{-5}$. Hölder gives
\begin{equation}
Q_i[u^k|\phi|^{m'}]\le(B_i|\phi|)^{m'(1-\theta)}
 (Q_i[u^{b'}|\phi|^{p'}])^{d'},\qquad
 Q_i[u^{b'}|\phi|^{p'}]\le\sigma_i^{b'}(CJ_\phi)^{p'}.
\end{equation}
The resulting exponent on $\sigma_i$ is $1-k/m'+b'd'/m'=\theta$.

For $r\ge1$ first apply this argument in~\eqref{eq:LP3} to $\phi_e=g_e*\phi$, where $g_e$ is an even smooth probability mollifier of radius $e=\beta^K$. Then $\|\phi_e\|_2\le\|\phi\|_2$ and $\|\phi_e\|_{[\infty]}\lesssim e^{-1}\|\phi\|_2$ by local Cauchy--Schwarz. In the first term of~\eqref{eq:LP3} the $8/5$ bound uses only the spatial second norm. Restoring $\phi$ on the left costs at most $\|\phi\|_2\sum_{\nu=\Gamma_i,B_i}\|g_e*\nu-\nu\|_2$. The same expression bounds the excess of $B_i|\phi_e|$ over $B_i|\phi|$ by positivity. By~\eqref{eq:LP9} its probability $j$-norm is $O(\beta^{-3}e^{1/2}J_\phi S_j)$. Use subadditivity and Hölder after taking the power $1-\theta$. Choose $K$ large and the remainder power in~\eqref{eq:LP3} greater than $K+A_0$. This proves~\eqref{eq:LP4} for every $A_0$, since the excess contributes at most $C\beta^a(\beta^{-3}e^{1/2})^{1-\theta}J_\phi S_j$ in $L^j$ after multiplication by $(J_\phi\sigma_i)^\theta$. The bounds are uniform over the unit ball of tests. Countable dense smooth tests and continuity give simultaneous bounds. Below unit lag use bounded tests directly, with continuous tests vanishing at infinity determined by a countable family.

\step{The smoothed measures.}The dual tests $\phi(y)=\langle\check\chi(\cdot-y),g\rangle$, $\|g\|_2\le1$, satisfy $\|\phi\|_\infty\le\sqrt S$ and $\|\phi\|_2\le\sqrt{K_R}$ by convolution duality. Hölder gives $N_{\phi_e}\lesssim\rho T_\kappa^{k/m'}$ since $(d_1-1)/(m'd_1)=1/2$. Thus~\eqref{eq:LP3} and the same mollification, using only the error on the left, give~\eqref{eq:E4}. For $C_i^0$ use $rf_i^2\,dy\lesssim\widetilde Q_i$ above unit lag. Below it use the supremum bound.

\step{Localization.}Restrict either endpoint measure as in (iii). The mollifier enlarges this set by at most $e<1/2$. On the enlarged set $A$,~\eqref{eq:E3} gives $r^{d_1-1}\int_A f_i^{d_1}\lesssim Q_i(A)^{(6-d_1)/5}$ above unit lag. Hence $\widetilde Q_i(A)$ decays as a power of $H_0$ by the eighth moment. Jensen gives $\|(\widetilde Q_i[\mathbf1_Au^b])^{1/b}\|_j\le S_j\widetilde Q_i(A)^{1/b}$ for $b\le j$. Keeping this restriction in $N_{\phi_e}$ and the bare term proves (iii). \hfill\(\square\)

\subsection{Signed collisions and reduction to coincidence}\label{sec:collisions}

The $j$-point function satisfies an equation in which pairs of points interact through the signed covariance $R$. When $R$ changes sign, estimating with $|R|$ gives a coefficient above the critical value, as shown at the end of this subsection. We first replace the conditional measures by the bare ones. Since the $j$-point function varies slowly, $R$ can then be replaced by a point mass of weight $\int R=1$, which gives a positive operator with the critical coefficient.

For $X=(x_1,\ldots,x_j)$ put $F_t(X)=\mathbb E[\prod_i U_t(x_i)]$. The martingale ending at $U_t(x_i)$ has value $M_i$ at $s=t-r$ and integrand $\alpha C_i$ by~\eqref{eq:M7}. Itô's product rule yields
\begin{equation}
F_t(X)=1+\alpha^2\sum_{i<k}\int_0^t
 \mathbb E\left[\langle C_i,C_k\rangle\prod_{l\ne i,k}M_l\right]\,dr .
 \label{eq:E5}
\end{equation}
The moments at fixed cutoff and $\|C_i\|_2\le\sqrt S M_i$ justify the identity. Replacing all factors by their bare versions gives $\mathbb E_X[R(y_i-y_k)F_s(Y)]$, where the $y_l$ are independent with laws $Q_l$.

Take $L_*=\ell N$ with fixed $0<\ell<1$. Let $D(X)$ be one plus the second smallest pair distance, counting multiplicities. Define
\begin{equation}
\begin{gathered}
 x=\log_+(L_*/D(X)^2),\qquad W(X)=(1+x)^m,\\
 l_r=1+\log_+(L_* /(1+r)),\qquad
 \mathcal M_j=\sup_{t\le n,X} e^{-t/L_*}F_t(X)/W(X).
 \end{gathered}
\end{equation}
At fixed cutoff $\mathcal M_j<\infty$ and taking all points equal gives $S_j^j\lesssim_{j,\ell}B^m \mathcal M_j$. With the second distance, the weight stays bounded when a single pair is close.

For $r\ge1$ impose $y_i=y$, $y_k=y+h$ in the product density $\prod_l q_r^{x_l}(y_l)$ and integrate against $dy$ and the remaining $j-2$ Lebesgue measures. Denote this measure by $\mu_h=\mu^{ik}_{h,r}$. For $|z|\le\sqrt r$ put $u_r(z)=C|z|/\sqrt r+C_{B_*}\beta^a$.

\numresult{Lemma}{lem:displacement}{Weighted displacement bounds}(i) For $r\ge1$, uniformly in $h$,
\begin{equation}
\int W(Y)\,d\mu_h\le C_j\rho^2 W(X).
 \label{eq:LP2}
\end{equation}
The weight may be evaluated after moving one constrained point by at most $\sqrt r$. If one density is replaced by an absolute difference of translates by $z$, $|z|\le\sqrt r$, the right side gains a factor $u_r(z)^{99/100}$.

(ii) For some $c>0$ and all $A\ge1$, the part of $\int W\,d\mu_h$ on which some increment $y_l-x_l$ exceeds $A\sqrt{1+r}$ in size is at most $C_jA^{-c}\rho^2l_r^m$.

(iii) For all $r\ge0$, $\mathbb E_X[|R(y_i-y_k)|W(Y)]\le C_{j,R}\,\rho^2W(X)$, where the $y_l$ are independent with laws $Q_l$.

\noindent\textit{Proof.} The estimate~\eqref{eq:E3} and Gaussian differentiation bound both rescaled first and sixth norms of that difference by $u_r(z)$. The constrained factors cost $C\rho^2$ by Cauchy--Schwarz independently of $h$, and the free factors cost their masses. The factor $u_r(z)$ is kept when a difference is present.

The mass on $D(Y)<\sqrt{1+r}\,e^{-w/2}$ gains a further factor $C_j e^{-5w/6}$ for $w>0$. A pair distinct from $(i,k)$ must be close. Fix all positions except one free member of that pair and use its sixth norm on the required ball. This works also for the moved weight. Tail integration permits $W(Y)^b$ at cost $C_j l_r^{mb}$ for $b=1,2$.

For (ii), if some increment exceeds $A\sqrt{1+r}$, dropping the difference gain gives an extra $CA^{-c}$ in mass by the eighth moment, interpolating the first-norm tail with the sixth norm for constrained coordinates. Cauchy--Schwarz and the $b=2$ estimate retain a power tail with $W(Y)$ inserted. Interpolation with the full bound retains $u_r(z)^{99/100}$ and some power of $A^{-1}$.

It remains to compare the weights at $Y$ and $X$. For $v=\sqrt{1+r}/D(X)$ small take $A=v^{-1/2}$. If no increment exceeds $A\sqrt{1+r}$, every pair distance changes by at most $3\sqrt vD(X)$, even with the allowed movement. Thus $W(Y)\le(1+C_j\sqrt v)W(X)$. Otherwise the remaining power of $v$ absorbs $l_r^m/W(X)\le(1+2\log_+(1/v))^m$, a bounded ratio also for $v$ bounded below. This proves~\eqref{eq:LP2}. Integrating with $|R(-h)|\,dh$ gives (iii) for $r\ge1$. For $r<1$ it follows by boundedness of $R$, $W\lesssim l_r^m$ and the same displacement argument on unit scale. \hfill\(\square\)

\numresult{Proposition}{prop:coincidence}{Reduction to coincidence}Let $j\ge3$ be such that~\eqref{eq:S.1}--\eqref{eq:S.2} at tilt $j\lambda$ and~\eqref{eq:LP3} hold, as is the case for $j=3$. Then for $t\le n$,
\begin{equation}
\begin{aligned}
 F_t(X)&=1+\alpha^2\sum_{i<k}\int_0^t
 \mathbb E_X[R(y_i-y_k)F_{t-r}(Y)]\,dr+\mathcal E_t(X),\\
 e^{-t/L_*}|\mathcal E_t(X)|&\le o_{j,\ell,B_*}(B^{-1}) \mathcal M_j W(X).
 \end{aligned}\label{eq:LP6}
\end{equation}
If $X'$ differs from $X$ by a shift $h$ in one coordinate, then
\begin{equation}
e^{-t/L_*}|F_t(X')-F_t(X)|
 \le C_j B^{-1} \mathcal M_j\log(2+|h|)\big(W(X)+W(X')\big).
 \label{eq:LP7}
\end{equation}
Let $\mu^{ik}_{0,r}$ be the coincidence measure of the pair $(i,k)$ at lag $r$. Restricting the integral to $1\le r\le t$, with value zero for $t<1$, we have
\begin{equation}
\left|F_t(X)-1-\alpha^2\sum_{i<k}\int_1^t\int
 F_{t-r}(Y)\,d\mu^{ik}_{0,r}(Y)\,dr\right|
 \le C_{j,R} B^{-1}e^{t/L_*} \mathcal M_j W(X).
 \label{eq:LP11}
\end{equation}
The constants in~\eqref{eq:LP7} and~\eqref{eq:LP11} are independent of $\ell,B_*$ once $\beta$ is small enough depending on them.

\noindent\textit{Proof.} \textbf{Conditional and bare interactions.} For positive measures write $[\nu,\nu']_S=\iint S(y-y')\,\nu(dy)\nu'(dy')$. Choose $T_i^*=C(\sigma_i+\beta^{-A_0}\mathcal R'_i)$ in~\eqref{eq:LP4}, so $\|T_i^*\|_j\lesssim_{j,A_0}S_j$. Both measures $\nu_i=\Gamma_i,B_i$ have mass at most $T_i^*$, and above unit lag their spatial second norms are at most $\rho T_i^*$ by~\eqref{eq:LP4} and duality. Therefore
\begin{equation}
J_{R*\nu_i}+J_{|R|*\nu_i}\le C_R\rho^2 T_i^* .
\end{equation}
Use Young with $\|R\|_1$ above unit lag and $\|R\|_\infty$ below. In the latter case the convolution tests are continuous and vanish at infinity since $R$ does. Set
\begin{equation}
I_0=[B_i,B_k]_{|R|},\quad I_1=[B_i,\Gamma_k]_{|R|},\qquad
 U_*=C_R'\rho^2 T_i^*T_k^*\ge\max(I_0,I_1).
\end{equation}
Apply~\eqref{eq:LP4} first at $k$ with $|R|*B_i,R*B_i$, then at $i$ with $R*\Gamma_k$. By positivity,
\begin{equation}
\begin{aligned}
 |I_1-I_0|+|[B_i,\Gamma_k-B_k]_R|
 &\le C\beta^a I_0^{1-\theta}U_*^\theta+C\beta^{A_0}U_*,\\
 |[\Gamma_i-B_i,\Gamma_k]_R|
 &\le C\beta^a I_1^{1-\theta}U_*^\theta+C\beta^{A_0}U_* .
 \end{aligned}
\end{equation}
Put $\zeta=1-(1-\theta)^2\le2\theta$. Substitute the first bound into the second and use subadditivity of the fractional power. Expand the other masses around $M_l^0$ by~\eqref{eq:LP4} with $\phi=1$, and set $V=I_0\prod_{l\ne i,k}M_l^0$, $V_*=U_*\prod_{l\ne i,k}T_l^*$. We obtain
\begin{equation}
\left|[\Gamma_i,\Gamma_k]_R\prod_{l\ne i,k}M_l
       -[B_i,B_k]_R\prod_{l\ne i,k}M_l^0\right|
 \le C_j\beta^a V^{1-\zeta} V_*^\zeta+
 C_j\beta^{A_0(1-\theta)} V_* . \label{eq:LP5}
\end{equation}
Indeed any remainder gives the last term. Every other error gains at least one $\beta^a$, and the interpolation exponent of each factor can be increased to $\zeta$ by its individual upper bound.

By \cref{lem:displacement}(iii), $\mathbb E[V]=\mathbb E_X[|R(y_i-y_k)|F_s(Y)]\lesssim\rho^2e^{s/L_*}\mathcal M_jW(X)$, while $\mathbb E[V_*]\lesssim_{j,A_0,\ell}\rho^2 B^m \mathcal M_j$ by Hölder. As $\alpha^2\int_0^N\rho^2\,dr=O(1)$,~\eqref{eq:E5} becomes~\eqref{eq:LP6}. The relative error is $O(\beta^a B^{m\zeta}+\beta^{A_0(1-\theta)} B^m)=o(B^{-1})$ since $m\zeta\le1/100$ and $A_0$ is arbitrary.

\step{Shifting a point.}Subtract~\eqref{eq:LP6} at the two centers. Up to lag $1\vee |h|^2$ use~\eqref{eq:LP2} at each center, integrating $(1+r)^{-1}$ at cost $O(\log(2+|h|))$. At larger lags apply the difference estimate in \cref{lem:displacement}(i), since
\begin{equation}
\int_{1\vee |h|^2}^N u_r(h)^{99/100}\frac{dr}{1+r}
 \le C+C_{B_*}\beta^{99a/100}B\le C'
\end{equation}
for small $\beta$, as $99a/100>2$. Empty integrals are zero. The errors of~\eqref{eq:LP6} carry their respective weights. Thus the constant in~\eqref{eq:LP7} is independent of $\ell,B_*$ once $\beta$ is small enough depending on them.

\step{Replacing the covariance by a point mass.}Discard $r<1$ in~\eqref{eq:LP6} at discounted cost $C_j \mathcal M_j W(X)/B$. Above unit lag write each signed integral with $R(-h)\,dh$ and $\mu_h$. For $|h|>\sqrt r$ bound this expression and the corresponding one at $\mu_0$ separately by~\eqref{eq:LP2}. The cost is at most
\begin{equation}
C_j\alpha^2 \mathcal M_j W(X)\int |R(-h)|\int_1^{N\wedge |h|^2}\frac{dr}{1+r}\,dh
 \le C_{j,R}\mathcal M_j W(X)/B .
\end{equation}
For $|h|\le\sqrt r$ first replace $y+h$ by $y$ in $F_s$ using~\eqref{eq:LP7}. Both weights there satisfy~\eqref{eq:LP2} under $\mu_h$. This costs $C_{j,R}\mathcal M_j W(X)/B$ by the absolute logarithmic moment and $\alpha^2\log(1+N)=O(1)$. Next replace $q_r^{x_k}(y+h)$ by $q_r^{x_k}(y)$ using the difference estimate at $\mu_0$ and the preceding uniform integral bound, at the same cost. After these replacements the inner integral is independent of $h$. Its multiplier is $\int R(-h)\,dh=1$. This proves~\eqref{eq:LP11}. \hfill\(\square\)

\begin{figure}[tbp]
\centering
\includegraphics{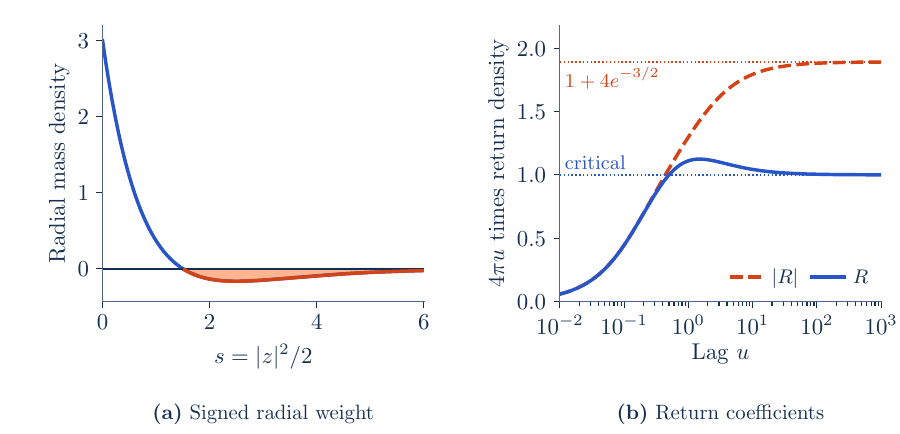}
\caption{The sign of the covariance is needed to reach the critical coefficient. Panel (a) shows the radial mass density of $R=p_1-\Delta p_1$, negative for $|z|^2>3$. In (b) the return coefficient of $R$ tends to the critical value $1$ at long lags, after a maximum of $9/8$ at $u=3/2$. The coefficient of $|R|$ tends to $1+4e^{-3/2}\simeq1.89$.}\label{fig:return}
\end{figure}

\textbf{The role of the sign.} \cref{fig:return} shows the effect of replacing the covariance by its absolute value. For the covariance $R=R^{[1]}=p_1-\Delta p_1$ of \cref{sec:examples} let $q=2u/(1+2u)$. Direct radial integration gives
\begin{equation}
\begin{aligned}
 4\pi u\int p_{2u}R&=q(3-2q),\\
 4\pi u\int p_{2u}|R|&=q(3-2q)+4q^2e^{-3/(2q)} .
 \end{aligned}
\end{equation}
Indeed the signed radial density at $s=|z|^2/2$ is $(3-2s)e^{-s}$. Reversing its sign above $s=3/2$ adds the second term. At large lag the two coefficients tend to $1$ and $1+4e^{-3/2}$ respectively. The critical tuning~\eqref{eq:M1} corresponds to the first.

\subsection{Closing the three-point estimate}\label{sec:return}

It remains to apply the positive operator in~\eqref{eq:LP11} to the weight $W$. There are three pairs, each with the critical coefficient, and the weight ensures that together they contribute it once. Until the lag reaches $D(X)^2$ only the nearest pair can meet, which gives this coefficient. At later lags all three pairs contribute, and the weight at the collision is $(1+w)^2$ with $w$ smaller than its value $x$ at the start. The integral $3\int_0^x(1+w)^2dw=(1+x)^3-1$ exceeds $x(1+x)^2$ by $O((1+x)^2)$, a bounded multiple of the weight. This determines the power $m=2$.

\numresult{Lemma}{lem:return}{Three-point return bound}Take $j=3$, so $m=2$. Then the positive operator satisfies
\begin{equation}
\begin{aligned}
 &\sum_{i<k}\int_1^n e^{-r/L_*}\iint
 q_r^{x_i}(y)q_r^{x_k}(y)q_r^{x_l}(z) W(y,y,z)\,dy\,dz\,dr\\
 &\hspace{30mm}\le\left(\frac{B+\log\ell}{4\pi}+C\right)W(X),
 \end{aligned}
 \label{eq:V4}
\end{equation}
where $l$ is the remaining index. The constant $C$ depends on $T_0$, since $\log L_*=B+\log T_0+\log\ell$, and is independent of $\ell,B_*$ for sufficiently small $\beta$.

\noindent\textit{Proof.} Each coincidence without the weight costs at most $J_*(r)=\|q_r\|_2^2\le(1+C_{B_*}\beta^a)/(4\pi r)$ by Cauchy--Schwarz and~\eqref{eq:E3}. For $r\le D(X)^2$ and $v=\sqrt{1+r}/D(X)$ small, restrict increments to $\sqrt vD(X)$. Only a nearest pair can meet there, since two distances below $2\sqrt vD(X)$ would contradict the definition of $D(X)$. The weight is at most $(1+C\sqrt v)W(X)$. Larger increments cost $CW(X)v^{c'}/(1+r)$ by \cref{lem:displacement}(ii). For $v$ bounded below in this range the same error bound holds with a larger constant. These power errors have bounded integral after division by $W(X)$. The discounted integral of $J_*$ up to $D(X)^2$ is at most $(\log L_*-x)/(4\pi)+C$ because $\beta^a B=o(1)$.

For $r>D(X)^2$ condition on the coincident position $y$. By~\eqref{eq:E3} the probability of $|z-y|\le u\sqrt{1+r}$ is at most $C u^{5/3}$ for $u\le1$. Thus the extra positive logarithm $\log_+((1+r)/(1+|y-z|)^2)$ has bounded first and second moments, uniformly in $y$. The conditional weight is at most $l_r^2+C l_r$ with coefficient one on $l_r^2$ by unit mass of the third density. Beyond $L_*$ the discount gives a bounded contribution. Through $L_*$ the three pairs cost at most
\begin{equation}
\frac3{4\pi}\int_0^x\big((1+w)^2+C(1+w)\big)\,dw+C W(X)
 \le\frac{x}{4\pi}W(X)+C'W(X).
\end{equation}
The relative density error costs at most $C_{B_*}\beta^a B W(X)$ here. The two time ranges together give~\eqref{eq:V4}. \hfill\(\square\)

\numresult{Corollary}{cor:third}{Third moment and mild equation}Under~\eqref{eq:A1}, $S_3(n)\le C_{B_*}\beta^{-2}$ and
\begin{equation}
\left(\mathbb E[\|C_i-C_i^0\|_2^2]\right)^{1/2}
 \le C_{B_*}\beta^{1+1/25}/\sqrt{1+r}.
 \label{eq:E7}
\end{equation}
On the same deterministic horizon
\begin{equation}
\sup_{t\le n,x}\left\|U_t(x)-1-
 \alpha\int_0^t P_{t-s}(U_s\,dW_s^\chi)(x)\right\|_2
 \le C_{B_*}\beta^{1+1/25}.
 \label{eq:V5}
\end{equation}

\noindent\textit{Proof.} Combining~\eqref{eq:LP11} and~\eqref{eq:V4} gives
\begin{equation}
\mathcal M_3\le1+\left[\frac{\alpha^2}{4\pi}(B+\log\ell+C)+C'/B
             +o_{\ell,B_*}(B^{-1})\right]\mathcal M_3 .
\end{equation}
Since $\alpha^2=4\pi/B+O(B^{-2})$, choose $\ell$ small and then $\beta$ small to make the bracket at most $1-c/B$. Hence $\mathcal M_3=O(B)$ and $S_3(n)\lesssim_{B_*}\beta^{-2}$ by full coincidence. For the exponent $\kappa$ of~\eqref{eq:E4}, interpolation between $S_2\le B_*/\beta$ and $S_3$ gives $S_\kappa(n)\le C_{B_*}\beta^{-1-\theta_0}$, where $\theta_0=3-6/\kappa<42\delta_0$ by~\eqref{eq:margins}. Jensen under $\widetilde Q_i$ bounds $\|T_\kappa\|_2$ by $S_\kappa$. This proves~\eqref{eq:E7}.

For~\eqref{eq:V5} insert~\eqref{eq:E7} into~\eqref{eq:M7}. To replace $q_r$ by $p_r$ for $r\ge1$, apply $\|Tf\|_2\le\sqrt{K_R}\|f\|_2$ to $f=U_s(q_r^x-p_r^x)$ before taking probability norms. By~\eqref{eq:E3},~\eqref{eq:P1} and $S_2\le B_*/\beta$, the result is $O_{B_*}(\beta^{a-1}r^{-1/2})$. For $r<1$ use the $O(\beta^4)$ total variation estimate and $\|\check\chi\|_2=\sqrt S$. Squaring and integrating uses $\alpha^2\log(1+N)=O(1)$. \hfill\(\square\)

\subsection{Stability for the signed isometry}\label{sec:stability}

By~\eqref{eq:V5}, $U$ solves a linear mild equation up to a small error that depends on the provisional constant $B_*$. At criticality the isometry contracts the second moment only by a factor $1-c/B$, so solving the equation costs a factor $\sqrt B$ for bounded data and $B$ for an error. After multiplication by $\beta$ the first is bounded, and the second is small by~\eqref{eq:V5}. This removes the provisional assumption.

Return to macroscopic time and put $b=\alpha^2=4\pi/B+O(B^{-2})$. Write $W^\varepsilon$ for noise with spatial covariance $R_\varepsilon(h)=\varepsilon^{-2}R(h/\varepsilon)$ and $\mathcal K Y=\sqrt b\int_0^\cdot P_{\cdot-s}(Y_s\,dW_s^\varepsilon)$.

\numresult{Lemma}{lem:stability}{Signed stability}On a deterministic interval $[0,T']\subset[0,T_0]$ suppose
\begin{equation}
Y_t=P_t f+\mathcal K Y(t)+\mathcal R_t,\qquad
 d=\sup_{s,x}\|\mathcal R_s(x)\|_2,\qquad M=\sup_{s,x}e^{-\omega s/2}\|Y_s(x)\|_2
\end{equation}
with deterministic bounded $f$ and finite norms. The predictable fields $Y,\mathcal R$ may depend on earlier independent randomness. Then for large fixed $\omega$
\begin{equation}
\sup_{t,x}e^{-\omega t}\|\mathcal K Y(t,x)\|_2^2
 \le(1-c/B)M^2+C(d^2+b\|f\|_\infty^2).
 \label{eq:V6}
\end{equation}
If $T'\le2e^{-k/2}$, $k_0\le k\le B$ for a fixed large $k_0$, take $\omega=0$ and replace $c$ by $ck$. Consequently
\begin{equation}
M\le C(\sqrt B\|f\|_\infty+Bd).
 \label{eq:V6a}
\end{equation}
For $f=0$ this reads $M\le CBd$, and $M\le C(B/k)d$ on the short intervals. The constants are independent of the provisional moment bound.

\noindent\textit{Proof.} \textbf{Increments.} For $z\in\mathbb R^2$ put $h=\varepsilon z$, $w(z)=1+\log(1+|z|)$. At time $s\ge0$, with the minimum taken to be one at $s=0$,
\begin{equation}
e^{-\omega s}\mathbb E[|Y_s(y+h)-Y_s(y)|^2]
 \le C\left[bM^2w(z)+d^2+
 \|f\|_\infty^2\min(1,|h|^2/s)\right].
 \label{eq:V7}
\end{equation}
In the increment isometry below lag $\varepsilon^2$ use $\|R_\varepsilon\|_\infty=S\varepsilon^{-2}$ and the first norm of the heat difference, at most two. At larger lags $r$ Young's inequality with $\|R\|_1$ costs $C r^{-1}\min(1,|h|^2/r)$ in squared norm, with integral at most $Cw(z)$. The initial term uses the first-norm heat gradient estimate.

\step{The undifferenced isometry.}Lags below $\varepsilon^2$ cost $CbM^2$. Above this lag set $s=t-r$ and use
\begin{equation}
2\mathbb E[Y_s(y)Y_s(y+h)]
 =\mathbb E[Y_s(y)^2]+\mathbb E[Y_s(y+h)^2]-
 \mathbb E[|Y_s(y+h)-Y_s(y)|^2] .
\end{equation}
The two direct terms have equal integrals by evenness. In the first replace the shifted heat density by the unshifted one. By Cauchy--Schwarz in space the discounted cost before integration against $b|R(z)|\,dz\,dr$ is at most $CM^2r^{-1}\min(1,|h|/\sqrt r)$, whose time integral is bounded by $CM^2w(z)$. The remaining integral of $R$ is one, giving the direct coefficient $\|p_r\|_2^2=(4\pi r)^{-1}$.

For the increment term with $t\ge\varepsilon^2$ apply~\eqref{eq:V7} and
\begin{equation}
\int_{\varepsilon^2}^t\min(1,|h|^2/(t-r))\,\frac{dr}{r}\le Cw(z).
\end{equation}
For $r\ge t/2$ bound the minimum by one. Below $t/2$ use $\min(1,2|h|^2/t)\log_+(t/\varepsilon^2)$ and maximize in $t$. Since $\int|R|w<\infty$ and $bB=O(1)$, the errors contribute at most $C(bM^2+d^2+b\|f\|_\infty^2)$. Thus the full coefficient of $M^2$ is at most
\begin{equation}
b\left(C+\frac1{4\pi}\int_{\varepsilon^2}^{T'\vee\varepsilon^2}e^{-\omega r}\frac{dr}{r}\right).
\end{equation}
For $T'\le\varepsilon^2$ only the short-lag cost $CbM^2$ occurs. Otherwise splitting the integral at $\omega^{-1}$ bounds it by $B-\log\omega+C$ for fixed $\omega\ge1$ and small $\varepsilon$. With zero discount on the short intervals the bound is $B-k/2+\log 2$. Since $bB/(4\pi)=1+O(B^{-1})$, choosing $\omega$ or $k_0$ large enough absorbs the $O(B^{-1})$ terms. This proves~\eqref{eq:V6}.

\step{Absorption.}For $f=0$ the triangle inequality gives $M\le CBd$ globally or $M\le C(B/k)d$ on the short intervals. For general $f$, orthogonality of the stochastic convolution to the deterministic term gives
\begin{equation}
M\le d+\sqrt{(1-c/B)M^2+C(\|f\|_\infty^2+d^2)}.
\end{equation}
If $M>d$, subtract $d$, square and absorb the mixed term. This gives~\eqref{eq:V6a} in all cases. \hfill\(\square\)

\numresult{Proposition}{prop:removal}{Removal of the provisional bound}Fix $T_0>0$. For small $\beta$ the bound~\eqref{eq:A1} holds for every deterministic $n\le N=T_0\varepsilon^{-2}$ with a constant $B_*$ that depends only on $T_0$ and the fixed laws. In particular $S_3(N)\le C_{T_0}\beta^{-2}$ and
\begin{equation}
\sup_{t\le N,x}\|\mathcal R(t,x)\|_2\le C_{T_0}\beta^{1+1/25} .
 \label{eq:M12}
\end{equation}

\noindent\textit{Proof.} Apply~\eqref{eq:V6a} with $f=1$ to~\eqref{eq:V5} after parabolic rescaling. Since $\beta\sqrt B\to\sqrt{4\pi}$, we obtain
\begin{equation}
\beta S_2(n)\le C_{T_0}+C_{B_*,T_0}\beta^{1/25}.
\end{equation}
The first constant is independent of $B_*$. Fix $B_*>2C_{T_0}+1$ and then take $\beta$ small. By continuity in $n$ at fixed cutoff there is no first $n$ at which~\eqref{eq:A1} fails. Thus \cref{cor:third} applies with $n=N$. Its bounds are the last two claims, in the microscopic notation of~\eqref{eq:M7}. \hfill\(\square\)

At a point,~\eqref{eq:V6a} with $f=0$ bounds the second norm of the difference between $U$ and the linear solution by $CB\beta^{1+1/25}$, which is small compared with $\beta^{-1}$. Averaged over a fixed macroscopic scale the difference tends to zero, by~\eqref{eq:F16}.

\section{The linear flow and logarithmic replacement}\label{sec:5}

For the linear equation we can allow much rougher spatial covariances than in~\eqref{eq:U0}. Summing the repeated interactions of a pair of particles identifies the kernel law and controls the response to an adapted error. We then compare logarithms at successive smoothing scales, separating a random factor common to all initial profiles.

\subsection{A linear limit theorem}

In this section we assume~\eqref{eq:F1}. The inner product of translates makes $R$ bounded, continuous, even and positive definite. Conversely, any continuous real integrable positive definite $R$ of mass one has such a realization. Indeed heat regularization and monotone convergence give $\int\widehat R=(2\pi)^2R(0)$, so take $\widehat\chi=\sqrt{\widehat R}$.

Write $L=\log(1/\varepsilon)$, $B=2L$ and $R_\varepsilon(x)=\varepsilon^{-2}R(x/\varepsilon)$, with the same scaling for $\chi$. Denote by $Z[f]$ the Itô solution with \textbf{initial mass} $f$, generator $\Delta/2$ and multiplicative noise $\sqrt b\,\chi_\varepsilon*\xi$. Thus $Z[e^{\lambda g}]=Z^g$ in \cref{sec:1} when $b=(\lambda\beta)^2$.

\numresult{Theorem}{thm:linear}{Linear identification under~\eqref{eq:F1}}Fix Tsai's parameter $\eta\in\mathbb R$ and put $\theta'=\eta+\gamma$ in the convention of Berger et al.~\cite[Remark~1.1]{BergerKPZ}. If $\int |R(x)|\log(2+|x|)\,dx<\infty$, take
\begin{equation}
\begin{aligned}
 b&=\frac{2\pi}{L}+\frac{\pi}{L^2}
  (\eta-2\log2+2\gamma+2I_R)+o(L^{-2}),\\
 I_R&=\iint R(x)R(y)\log|x-y|\,dx\,dy .
 \end{aligned}\label{eq:F2}
\end{equation}
Without the logarithmic moment, use~\eqref{eq:F4} below. For any finite list of deterministic intervals the kernel measures converge jointly in law, vaguely, to the critical stochastic heat flow $\mathscr Z^{\theta'}$. Jointly with these kernels, for finitely many $t>0$ and uniformly bounded deterministic Borel heights $g_\varepsilon\to g$ locally in measure,
\begin{equation}
\begin{aligned}
 &\left(Z_t[e^{g_\varepsilon}](x)\,dx,\,
 \log Z_t[e^{g_\varepsilon}]-\mathbb E[\log Z_t[1]]\right)\\
 &\hspace{2em}\Longrightarrow
 \left(\mathscr Z_t^{\theta'}(e^g,dx),\ \mathscr H_t^{\theta'}(g)\right)
 \end{aligned}\label{eq:F3}
\end{equation}
in the vague topology and $H^{-a}_{\rm loc}$ for each $a>0$. \cref{sec:logflow} defines the height on this same flow. If each logarithm is centered by its own expectation, the limit is centered by its own expectation. The result also holds for positive perturbations satisfying~\eqref{eq:F15},~\eqref{eq:F17}, of the flat field as well, when all fields and kernels use the same white noise.

\textbf{Tuning without a logarithmic moment.} For a pair of free particles, the generator in their difference coordinate is $\Delta$. Its Green function diverges logarithmically at zero. We separate the part of this divergence that is independent of the two scaled positions. Put
\begin{equation}
G_z(x)=\int_0^\infty e^{-zt}p_{2t}(x)\,dt,\qquad
 \ell_z=\frac1{2\pi}\log_+\frac1{\varepsilon\sqrt z},\qquad
 a_0=\sqrt{|R|},\quad d_0=\operatorname{sgn}(R)a_0 .
\end{equation}
On the auxiliary space $L^2(\mathbb R^2,dr)$ define
\begin{equation}
\begin{aligned}
 \mathcal E_z(r,r')&=d_0(r)\,[G_z(\varepsilon(r-r'))-\ell_z]\,a_0(r'),\\
 m_z(b)&=\langle a_0,(I-b\mathcal E_z)^{-1}d_0\rangle .
 \end{aligned}
\end{equation}
The tuning condition is
\begin{equation}
b\sim 2\pi/L,\qquad b^{-1}-\ell_1 m_1(b)=-\eta/(4\pi)+o(1).
 \label{eq:F4}
\end{equation}
With zero remainder this scalar equation has a unique root in $[\pi/L,3\pi/L]$ for large $L$. It is equivalent, up to $o(L^{-2})$ in $b$, to~\eqref{eq:F2} under the latter's moment hypothesis. For nonnegative $R$ of compact support the eigenvalue condition~\cite[(1.4)]{DHP} with $\varepsilon=N^{-1/2}$ gives the same expansion, with their parameter equal to $\theta'=\eta+\gamma$. In their normalization it reads $b/(4\pi)=1/\log N+(\theta'+\gamma-\log4+2I_R)/\log^2N+o(\log^{-2}N)$. The constant displayed in~\cite[(1.7)]{DHP} is different. We use the eigenvalue condition, which is the hypothesis of~\cite[Theorem~1.15]{DHP}, with the scaling of~\cite[Section~5.2]{DHP}.

\subsection{The two-particle denominator}\label{sec:denominator}

\textbf{Proof of \cref{thm:linear}.} We first prove the assertions about~\eqref{eq:F4}. The estimates through \cref{sec:resolvents} hold for every real, even, bounded, integrable $R$ of mass one.

Write $G_z(x)=g(\sqrt z|x|)$ for $x\ne0$. We have
\begin{equation}
\begin{aligned}
 4\pi g(u)&=\int_0^\infty e^{-t-u^2/(4t)}\frac{dt}{t}
 \\
 &=2(\log(1/u)+\log2-\gamma)+o(1)\quad (u\downarrow0),\\
 \partial_{\log z}G_z(x)&=-\frac1{4\pi}\int_0^\infty e^{-t-z|x|^2/(4t)}dt .
 \end{aligned}
\end{equation}
Indeed, replacing $e^{-t}$ in the first integral by $\mathbf1_{t<1}$ gives $\int_{u^2/4}^\infty e^{-w}dw/w=-\log(u^2/4)-\gamma+o(1)$. The integral of the difference tends to $-\gamma$ by the gamma integral at zero.

Thus $g(u)-(2\pi)^{-1}\log_+(1/u)$ is bounded. For $z\ge1$, writing $w=|r-r'|$, the bracket in $\mathcal E_z$ is bounded in absolute value by
\begin{equation}
C[1+\log_+(1/w)+\min(L,\log_+w)] .
\end{equation}
The local singularity is square integrable against $|R(r)R(r')|$ since $R\in L^1\cap L^\infty$. For $1\le z\le e^L$, $\varepsilon\sqrt z\le e^{-L/2}$, so the derivative of the bracket is bounded and tends uniformly to zero for fixed $w>0$. Dominated convergence gives
\begin{equation}
\sup_{z\ge1}\|\mathcal E_z\|_{\rm HS}=o(L),\qquad
 \sup_{1\le z\le e^L}\|\partial_{\log z}\mathcal E_z\|_{\rm HS}=o(1).
 \label{eq:F5}
\end{equation}
Under the logarithmic moment the first bound improves to $o(\sqrt L)$. Indeed $\min(L,s)^2/L$ tends to zero for fixed $s\ge0$ and is dominated by $s$. Here $s=\log_+|r-r'|$ is integrable against the product weight by $|r-r'|\le(1+|r|)(1+|r'|)$.

Uniformly for $\pi/L\le b\le4\pi/L$, $z\ge1$, we obtain $S_z=(I-b\mathcal E_z)^{-1}=I+o(1)$, $m_z=1+o(1)$ by $\langle a_0,d_0\rangle=1$, and $\partial_bm_z=o(L)$. Hence $F_z=b^{-1}-\ell_zm_z$ has derivative $-b^{-2}+o(L^2)$ in $b$. At $\pi/L$ and $3\pi/L$, $F_1$ diverges with opposite signs. This proves the root assertion and allows $o(L^{-2})$ perturbations. In particular $b\sim2\pi/L$ at the root since $b^{-1}=\ell_1 m_1-\eta/(4\pi)$ and $m_1\to1$. Replacing $b$ by $b+2\kappa b^2+o(b^2)$ changes $\eta$ to $\eta+8\pi\kappa$.

Under the logarithmic moment and $b\sim2\pi/L$,
\begin{equation}
\begin{aligned}
 \ell_1m_1&=\ell_1+b\ell_1\langle a_0,\mathcal E_1d_0\rangle+
 O(Lb^2\|\mathcal E_1\|^2)\\
 &=\frac{L+\log2-\gamma-I_R}{2\pi}+o(1)
 \end{aligned}
\end{equation}
by~\eqref{eq:F5} with its improvement. Indeed the first correction is the integral of $G_1(\varepsilon(r-r'))-\ell_1$ against $R(r)R(r')$, multiplied by $b\ell_1\to1$. The preceding majorant gives dominated convergence. Inserting this expansion in~\eqref{eq:F4} and inverting gives~\eqref{eq:F2} in both directions.

Under~\eqref{eq:F4}, for $1\le z\le e^L$,
\begin{equation}
\partial_{\log z}F_z=\frac{m_z}{4\pi}
 -b\ell_z\langle a_0,S_z(\partial_{\log z}\mathcal E_z)S_zd_0\rangle
 =\frac1{4\pi}+o(1).
\end{equation}
For $z\ge e^L$, $\ell_z\le L/(4\pi)$. Thus for some $z_*>1$,
\begin{equation}
\begin{aligned}
 F_z&\ge c\min(\log z,L) &&(z\ge z_*),\\
 F_z&\longrightarrow(\log z-\eta)/(4\pi) &&(z\ge1\text{ fixed}).
 \end{aligned}\label{eq:F6}
\end{equation}
The lower bound persists for $b'=b(1+c_1k/B)$ if $1\le k\le B$ and $\log z\ge k/2$, $z\ge z_*$. Indeed the derivative bound gives a loss at most $Cc_1k$, absorbed for small fixed $c_1>0$.

Write $u\otimes v$ for $f\mapsto u\langle v,f\rangle$. With $H_z=\ell_z d_0\otimes a_0+\mathcal E_z$, rank-one inversion gives for $z\ge z_*$
\begin{equation}
\begin{aligned}
 D_z&=(b^{-1}I-H_z)^{-1}
 =bS_z+\frac{b\ell_z}{F_z}S_z(d_0\otimes a_0)S_z,\\
 \|D_z\|&\le C/\min(\log z,L).
 \end{aligned}\label{eq:F7}
\end{equation}
This bound applies also at $b'$ in the preceding range. At fixed $z\ge z_*$ and coupling~\eqref{eq:F4}, the limit in~\eqref{eq:F6} gives $D_z\to4\pi(d_0\otimes a_0)/(\log z-\eta)$ in norm.

\subsection{Many-particle resolvents}\label{sec:resolvents}

On $L^2((\mathbb R^2)^j)$ for $j\ge2$ put
\begin{equation}
A_0=\tfrac12\sum_{i=1}^j\Delta_i,\qquad
 A_j=A_0+b\sum_{i<l}R_\varepsilon(x_i-x_l).
\end{equation}
For each pair $\alpha=il$ take the difference $y=x_i-x_l$, which we call the \emph{gap}, and remaining coordinates $w$ consisting of the center $(x_i+x_l)/2$ and all other positions. The absolute Jacobian is one. For $u=a_0,d_0$ stack the maps $T_{u,\alpha}f(w,r)=u(r)f(w,\varepsilon r)$ into a column $T_u$. These are bounded at fixed cutoff by change of variables. Indeed
\begin{equation}
(T_{u,\alpha}^*h)(w,y)
 =\varepsilon^{-2}u(y/\varepsilon)h(w,y/\varepsilon).
\end{equation}
Thus $T_{a_0,\alpha}^*T_{d_0,\alpha}$ multiplies by $R_\varepsilon(y)$, so $A_j=A_0+bT_{a_0}^*T_{d_0}$ is self-adjoint on the free domain.

Use $G=(\zeta-A_0)^{-1}$ for $\zeta\ge z_*$. After Fourier transformation in $w$ the diagonal blocks of $T_{d_0}GT_{a_0}^*$ are $H_z$, since the gap generator is $\Delta_y$ and
\begin{equation}
z=\zeta+|p_{\rm center}|^2/4+\sum_{h\notin\alpha}|p_h|^2/2.
\end{equation}
Write $D$ for the direct sum of~\eqref{eq:F7} and $O$ for the off-diagonal part of $T_{d_0}GT_{a_0}^*$.

For distinct pairs use both gaps $y,y'$ as coordinates, completing them with one root position per component of the two-edge forest, including isolated vertices. Deleting leaves gives absolute Jacobian one, also on either gap plane since its normal coordinate is unchanged. On scaled planes the tangential coordinate changes are fixed linear maps followed by translations linear in $\varepsilon r$. These unitaries and their inverses converge strongly by translation continuity and dominated convergence in $r$.

Take Fourier variables $q,p,\xi$ dual to $y,y'$ and the root positions. In these coordinates the off-diagonal block acts by
\begin{equation}
d_0(r)\int
 \frac{e^{i\varepsilon r\cdot q}}{\zeta+Q(q,p,\xi)}
 \left(\int a_0(r')e^{-i\varepsilon r'\cdot p}\widehat f(q,\xi,r')\,dr'\right)
 \frac{dq}{(2\pi)^2},
 \label{eq:F8}
\end{equation}
by Fourier inversion in the output gap and the adjoint trace in the input gap. Here $Q$ is the fixed positive definite quadratic form obtained from the free symbol. In particular the lower bound $Q\ge c(|p|^2+|q|^2+|\xi|^2)$ holds both for overlapping and for disjoint pairs.

Cauchy--Schwarz in $r'$ reduces boundedness to the kernel $C/(|p|^2+|q|^2)$ on planar momentum space. Schur's test with weight $|q|^{-1}$ applies since $\int_0^\infty (|p|^2+s^2)^{-1}ds=\pi/(2|p|)$. For simple inputs of bounded support the phases tend to one, with square-integrable output majorant by the same absolute bound. Density gives strong convergence of $O$. In the limit~\eqref{eq:F8} contracts the input variable against $a_0$, acts on tangential variables independently of $R$ and multiplies by $d_0$ in the output variable.

The factors $T_{d_0}G$, $GT_{a_0}^*$ converge in norm to the corresponding free resolvent traces at zero gap, multiplied by $d_0$ and $a_0$, and their adjoints. Indeed Cauchy--Schwarz in gap momentum bounds the squared error by
\begin{equation}
C\int |R(r)|\int |e^{i\varepsilon r\cdot q}-1|^2(\zeta+|q|^2)^{-2}\,dq\,dr=o(1).
\end{equation}
Choose $\zeta_0$ large depending on $j$ and then $L$ large. For every $\zeta\ge\zeta_0$, $\|DO\|\le1/2$ by~\eqref{eq:F7} and the uniform bound for~\eqref{eq:F8}. Inverting $b^{-1}I-T_{d_0}GT_{a_0}^*$ gives
\begin{equation}
(\zeta-A_j)^{-1}
 =G+GT_{a_0}^*\sum_{h\ge0}(DO)^hD T_{d_0}G .
 \label{eq:F9}
\end{equation}
since $b^{-1}I-T_{d_0}GT_{a_0}^*=D^{-1}(I-DO)$. In particular $\sup\operatorname{spec}(A_j)\le\zeta_0$. For fixed $\zeta>\zeta_0$, $D$ converges strongly by dominated convergence in tangential momentum. The series has uniformly geometric tails. In its limit every auxiliary contraction gives $\langle a_0,d_0\rangle=1$, so the strong resolvent limit is independent of $R$ at fixed $\eta$.

Choose a smooth compactly supported probability filter as reference. Its autocorrelation is smooth, compactly supported, nonnegative and of mass one. With this potential and~\eqref{eq:F2} with zero remainder, Surendranath and Tsai~\cite[(1.1)--(1.2), Theorem~1.1(2)]{STdelta} at weight zero give strong convergence of the semigroups to the delta Bose gas semigroup $Q_j^\eta$. Here their coupling is $b$, the square of the noise amplitude.

To transfer this conclusion, approximate $x\mapsto e^{t(\zeta-1/x)}$ for $t>0$, extended by zero at zero, by polynomials on $[0,(\zeta-\zeta_0)^{-1}]$. Apply them to both resolvents at the same $\zeta$ using~\eqref{eq:F9}. The polynomial images have the same strong limit and the approximation errors are uniform by the spectral bound. Thus $e^{tA_j}\to Q_j^\eta(t)$ strongly under~\eqref{eq:F1}, with norm bounded by $e^{\zeta_0 t}$. For $j=1$ use the free heat semigroup.

\subsection{The kernel law}

We use the dense-time characterization of Tsai~\cite[Definitions~1.1--1.2, Theorem~1.9]{Tsaiflow}. It requires composition by regularization, independence over consecutive time intervals and moment identities through order four. The smooth probability filter of \cref{sec:resolvents} supplies a reference realization at the same parameter $\eta$ by~\cite[(1.5)--(1.7), Proposition~1.5]{Tsaiflow}.

At each cutoff use two-sided white noise. Along an independent Brownian path $X$ on $[s,t]$ use the exponential
\begin{equation}
\exp\left\{\sqrt b\int_s^t\!\int\chi_\varepsilon(X_u-y)W(du,dy)
       -\tfrac12 b R_\varepsilon(0)(t-s)\right\}.
\end{equation}
Translation continuity in $L^2$ makes the integrand measurable, also for bridges. Conditionally on the path, the Gaussian integral including its coefficient has variance $bR_\varepsilon(0)(t-s)$. The kernel density is the free heat kernel times the bridge average of this exponential. For a fixed path the squared second norms of the ordered Gaussian terms of degree $j$ are $[b R_\varepsilon(0)(t-s)]^j/j!$. Thus the expansion may be integrated in $L^2$, and conditioning the Brownian path at the ordered insertion times gives the iterated mild equation.

In particular the kernel is positive, has heat-kernel mean, composes at deterministic cuts and is the identity at equal times. Disjoint time intervals give independent kernels.

For a single interval and compact continuous endpoint tests $f_i,h_i$, Gaussian integration cancels the diagonal variances against the compensators. The remaining pair interactions give, by Feynman--Kac,
\begin{equation}
\mathbb E[\prod_{i=1}^j K^\varepsilon_{s,t}(f_i\otimes h_i)]
 =\left\langle\bigotimes_i f_i,e^{(t-s)A_j}\bigotimes_i h_i\right\rangle ,
\end{equation}
where $K^\varepsilon$ denotes the linear kernel measure, with initial coordinate first. The right side converges by \cref{sec:resolvents}. Applying this identity also with absolute tests repeated twice gives uniform integrability.

Include all required endpoints in a countable dense set of real times. On all such pairs the laws are tight in the product of vague topologies by the means, using compact exhaustion and summable error probabilities. Every subsequential limit $K$ inherits independence and the preceding moments with $Q_j^\eta$. Since
\begin{equation}
\|K_{s,t}(f\otimes h)\|_4\le
 \|Q_4^\eta(t-s)\|^{1/4}\|f\|_2\|h\|_2,
\end{equation}
the first four moment identities extend to $L^2$ endpoint tests. The extension agrees with integration by the heat-kernel mean and $L^2$ contraction.

For $s<t<v$ insert a smooth even compact probability approximate identity $u_i$ between the kernels on the two intervals. The resulting test integral for the limit is
\begin{equation}
\int f(x) K_{s,t}(dx,dy)\, u_i(y-z)\, K_{t,v}(dz,dw)h(w).
\end{equation}
Denote convolution with $u_i$ by $C_i$. At the cutoff the squared $L^2(\Omega)$ distance of this product tested against $f\otimes h$ from the full transition is
\begin{equation}
\langle f^{\otimes2},e^{(t-s)A_2}
 (C_i-I)^{\otimes2}e^{(v-t)A_2}h^{\otimes2}\rangle
\end{equation}
by composition and independence. Here the tests are real and compactly supported continuous functions. For each fixed $i$ the insertion passes jointly to the subsequential limit. First truncate both intermediate coordinates for vague continuity, then remove the truncation using independence and the heat means to bound the tails uniformly.

Lower semicontinuity bounds the limiting squared distance by the last display with $Q_2^\eta$ in place of the cutoff semigroups. It tends to zero since $C_i\to I$ strongly with bounded norms. Positivity and a countable determining family of tensor tests give vague convergence in probability. This proves the composition hypothesis. Tsai's theorem now identifies all finite-dimensional laws.

By the heat-kernel means, spatial truncation followed by $L^1$ approximation on compacts extends convergence to bounded Borel initial weights and output heat tests. Uniformly bounded weights varying locally in measure give the same conclusion, since they converge in $L^1$ on each compact.

\subsection{Gap estimates down to the cutoff}

Let $Q_v^b=e^{v(\Delta+bR_\varepsilon)}$ be the gap semigroup, positivity preserving by Feynman--Kac. Put $V_h=\int_0^h p_{2u}\,du$.

\numresult{Lemma}{lem:gap}{Gap semigroup bounds}Assume~\eqref{eq:F1} and~\eqref{eq:F4}. For $k_0\le k\le B$, $0<v\le n=e^{-k/2}$ and $h>0$ we have
\begin{equation}
\begin{aligned}
 \sup_z Q_v^b1(z)&\le C B/k,\\
 \sup_z Q_v^b V_h(z)&\le C(B/k)[1+\log(1+h/v)],\\
 \sup_z\int_0^n Q_v^{b'}|R_\varepsilon|(z)\,dv&\le C B^2/k ,
 \end{aligned}\label{eq:F10}
\end{equation}
where $b'=b(1+c_1k/B)$ as in \cref{sec:denominator}. Both couplings satisfy all three bounds. For the first and third we also allow $k=1$, $n=T$ fixed with a constant depending on $T$.

\noindent\textit{Proof.} Write $H=\Delta+bR_\varepsilon$, $G=(\zeta-\Delta)^{-1}$ and $T_u f(r)=u(r)f(\varepsilon r)$. Take $e^{k_0/2}\ge z_*\ge e$. For $\zeta\ge e^{k/2}$, or $\zeta\ge z_*$ when $k=1$, the single-pair identity gives
\begin{equation}
(\zeta-H)^{-1}=G+GT_{a_0}^*D_\zeta T_{d_0}G,\qquad
 \|D_\zeta\|\le C/k .
 \label{eq:F11}
\end{equation}
It applies also at $b'$, placing both spectra below the corresponding threshold. Scaling gives $\|G_\zeta\|_2\le C/\sqrt\zeta$, hence $\|GT_{a_0}^*\|\le C/\sqrt\zeta$ by integration against $a_0$. Moreover $\sup_z\|T_uG\delta_z\|_2\le CB$ for $u=a_0,d_0$ by the bound
\begin{equation}
G_\zeta(\varepsilon r-z)\le C[1+L+\log_+(1/|r-z/\varepsilon|)]
\end{equation}
and local square integrability as in~\eqref{eq:F5}. Testing~\eqref{eq:F11} yields
\begin{equation}
(\zeta-H)^{-1}1\le CB/(k\zeta),\qquad
 (\zeta-H)^{-1}|R_\varepsilon|\le CB^2/k .
 \label{eq:F12}
\end{equation}
For the first truncate the constant and use $G1=1/\zeta$. For the second average the delta estimate against $|R_\varepsilon|$, observing that $|R_\varepsilon|=T_{a_0}^*a_0$ so the free term costs $CB$. The inequalities hold for the positive time-Laplace integrals, first almost everywhere by the spectral theorem and monotone convergence, then everywhere by lower semicontinuity. Indeed the bounded-potential Duhamel expansion gives continuous positive-time kernels. Taking $\zeta$ at the threshold proves the last line of~\eqref{eq:F10}.

The two-copy formula for flat masses at separation $z$ gives $Q_v^b1(z)\le Q_v^b1(0)$ by Cauchy--Schwarz. The latter is nondecreasing in $v$, being the second moment of total mass started from a point, a martingale by composition and the heat means. Thus
\begin{equation}
Q_v^b1(0)\le e^{\zeta v}\zeta[(\zeta-H)^{-1}1](0),
\end{equation}
which gives the first line of~\eqref{eq:F10}.

For the second line set $\zeta=2/v$. The spectrum lies below $\zeta/2$, and $\sup_{x\le\zeta/2}(\zeta-x)^2 e^{vx}\le C\zeta^2$. Integration of $e^{-\zeta t}/(4\pi(t+u))$ bounds $\|Gp_{2u}\|_\infty$ by $C[1+\log_+(v/u)]$. Thus
\begin{equation}
\begin{aligned}
 \|(\zeta-H)^{-1}\delta_z\|_2&\le C\zeta^{-1/2}B/k,\\
 \|(\zeta-H)^{-1}p_{2u}\|_2&\le C\zeta^{-1/2}
 [1+k^{-1}(1+\log_+(v/u))].
 \end{aligned}
\end{equation}
Apply the spectral inequality between these vectors, using heat approximations to $\delta_z$ before passing to point evaluation. For $u\le v$ this gives
\begin{equation}
Q_v^b p_{2u}(z)\le C(B/k)v^{-1}[1+k^{-1}(1+\log(v/u))].
\end{equation}
For $u>v$ the first line of~\eqref{eq:F10} gives $C(B/k)/u$. Integration proves the desired estimate with just one factor $B/k$. \hfill\(\square\)

\subsection{Stability under an adapted error}

Set
\begin{equation}
(\mathcal K Y)(t)=\sqrt b\int_0^t P_{t-s}(Y(s)\,dW_s^{\chi_\varepsilon}),\qquad
 \|Y\|_{*,n}=\sup_{t\le n,x}\|Y(t,x)\|_{L^2(\Omega)} .
\end{equation}

\numresult{Lemma}{lem:adapted}{Stability under predictable errors}Under the hypotheses of \cref{lem:gap}, take $n=e^{-k/2}$ for $k_0\le k\le B$, or $n=T$ fixed and $k=1$. For every predictable $\mathcal R$ of finite norm the equation has a unique predictable solution of finite norm, and
\begin{equation}
Y=\mathcal R+\mathcal K Y\quad\Longrightarrow\quad
 \|Y\|_{*,n}\le C(B/k)\|\mathcal R\|_{*,n}.
 \label{eq:F13}
\end{equation}
The filtration can include independent past information.

\noindent\textit{Proof.} At fixed cutoff
\begin{equation}
\|\mathcal K^j \mathcal R\|_{*,n}^2\le
 (bnR_\varepsilon(0))^j\|\mathcal R\|_{*,n}^2/j!
\end{equation}
by iterated isometry, giving Picard convergence and uniqueness among finite-norm solutions.

Put $r=1+c_1k/B$ and $C_s(y,z)=\mathbb E[\mathcal R(s,y)\mathcal R(s,z)]$. With $b'=rb$,
\begin{equation}
\begin{aligned}
 &\sum_{j\ge1}r^j\mathbb E[|\mathcal K^j\mathcal R(t,x)|^2]\\
 &\quad=b'\int_0^t
 [e^{(t-s)A_2(b')}(R_\varepsilon(y-z)C_s(y,z))](x,x)\,ds .
 \end{aligned}\label{eq:F14}
\end{equation}
Indeed, let $C^{(j)}_t$ be the second moment of $\mathcal K^j\mathcal R$ at two points. With $C^{(0)}_t=C_t$, the isometry gives
\begin{equation}
C^{(j+1)}_t=b\int_0^t (P_{t-s}\otimes P_{t-s})
       [R_\varepsilon(y-z)C^{(j)}_s(y,z)]\,ds .
\end{equation}
In the iteration fix the earliest insertion $s$. The later insertions form the Duhamel series of $A_2(b')$, absolutely integrable at fixed cutoff. Multiplication by $r^j$ replaces $b$ by $b'$ at each insertion, and summation over $j$ gives~\eqref{eq:F14}.

Since the semigroup is positive, we may take absolute values and bound $C_s$ by $\|\mathcal R\|_{*,n}^2$, and the center integrates to one. Thus~\eqref{eq:F10} bounds~\eqref{eq:F14} by $C(B/k)\|\mathcal R\|_{*,n}^2$. Cauchy--Schwarz with $\sum_{j\ge0}r^{-j}\le CB/k$ proves~\eqref{eq:F13}. \hfill\(\square\)

For a deterministic initial mass $0<c\le f\le C$ consider a predictable finite-norm solution
\begin{equation}
Y(t)=P_t f+\mathcal K Y(t)+\mathcal R(t),\qquad
 d_B=\|\mathcal R\|_{*,T}\le C B^{-1/2-\rho},\qquad 0<\rho\le1 .
 \label{eq:F15}
\end{equation}
With $Z=Z[f]$,~\eqref{eq:F10} and flat comparison give $\|Z\|_{*,T}\le C\sqrt B$. Hence $\|Y-Z\|_{*,T}\le CBd_B$ and $\|Y\|_{*,T}\le C\sqrt B$. For finite signed measures put
\begin{equation}
E_h(\sigma)=\int_0^h\|P_u\sigma\|_{L^2(dx)}^2du,\qquad E=E_\infty .
\end{equation}
Testing the last stochastic convolution and applying isometry and Young's inequality with $\|R_\varepsilon\|_1=\|R\|_1$ gives
\begin{equation}
\begin{aligned}
 \|\langle Y(t)-P_t f,\sigma\rangle\|_2
 &\le C\sqrt{E_t(\sigma)}+d_B\|\sigma\|_{\rm TV},\\
 \|\langle Y(t)-Z(t),\sigma\rangle\|_2
 &\le C\sqrt B\,d_B\sqrt{E_t(\sigma)}+d_B\|\sigma\|_{\rm TV}.
 \end{aligned}\label{eq:F16}
\end{equation}
These estimates apply conditionally to independent random tests. They transfer the mass convergence to positive $Y$ by smooth compact tests and tightness from bounded means. On restarting at $v=t-n$, the error becomes $\mathcal R(s)-P_{s-v}\mathcal R(v)$, of norm at most $2d_B$. The difference from the linear continuation of $Y(v)$ thus costs at most $C(B/k)d_B$ in the norm of~\eqref{eq:F13} on $[v,t]$.

\subsection{Removing the smoothing}

For positive $Y$ in~\eqref{eq:F15} put $Y_d(t)=P_dY(t-d)$. Suppose for $0<p\le1$ and $0\le d\le t\le T$ that
\begin{equation}
\mathbb E[Y_d(t,x)^{-p}]
 \le C_p\big(\mathbb E[Y_d(t,x)^2]\big)^{p(p+1)/2}.
 \label{eq:F17}
\end{equation}
The means are bounded above and away from zero by~\eqref{eq:F15} for small $\varepsilon$. Thus~\eqref{eq:I1} gives~\eqref{eq:F17} after normalization whenever the logarithms are convex on Gaussian slices. Averages preserve log convexity by Hölder.

For linear masses this argument works for all $p>0$. Indeed, condition on increasing finite-dimensional projections of the noise. Each conditional mass is a path integral of exponentials of affine functions of the retained coordinates. The projected evaluation vectors have norm at most $\sqrt{bTR_\varepsilon(0)}$, so the conditional log is finite, convex and has exponential moments of all positive orders. After mean normalization apply \cref{lem:inverse} and use conditional Jensen for second moments. Martingale convergence and Fatou remove the projection.

\numresult{Proposition}{prop:logs}{Logarithmic replacement}Under~\eqref{eq:F1} and~\eqref{eq:F4}, let $Y^g,Y^0$ be positive fields with initial masses $e^g,1$ on the same noise, both satisfying~\eqref{eq:F15},~\eqref{eq:F17} with possibly different errors. Here $g$ is a deterministic Borel height which may depend on $\varepsilon$, with a common amplitude bound. Write
\begin{equation}
H_d^\varepsilon(t,g)=\log Y_d^g(t)-\mathbb E[\log Y_d^0(t)]
\end{equation}
with pointwise centering. For $\psi\in C_c^\infty$, $a>0$ and fixed $0<t\le T$ we have
\begin{equation}
\|\psi(H_0^\varepsilon(t,g)-H_d^\varepsilon(t,g))\|_{L^2(\Omega;H^{-a})}
 \le C_{t,\psi,a}|\log d|^{-c_*},\qquad
 \varepsilon^2\le d\le d_0(t)
 \label{eq:F18}
\end{equation}
for some $c_*>0$. Constants may also depend on the bounds in~\eqref{eq:F15},~\eqref{eq:F17}.

\noindent\textit{Proof.} \textbf{Contraction of endpoint distributions.} Increase $k_0$ so that $e^{-k_0/32}\le1/2$. Fix $k_0\le k\le B$, $m=e^{-k}$, $n=\sqrt m$, $t\ge2n$ and set
\begin{equation}
d_1=m,\qquad d_2=
 \begin{cases}m^2,&2k\le B,\\ 0,&2k>B.\end{cases}
\end{equation}
In time reversed from $t$, write $\widehat K_{r,s}$ for the linear kernel on elapsed times $[r,s]$. Its path construction is the preceding one with the time-reversed white noise, by Brownian reversibility. For $s\ge d_i$ put
\begin{equation}
\begin{aligned}
 \nu_s^i&=p_{d_i}(\cdot-x)\widehat K_{d_i,s},&
 M_i(s)&=\nu_s^i(1),\\
 \mu_s^i&=\nu_s^i/M_i(s),&
 \eta_s&=\mu_s^1-\mu_s^2\quad(s\ge m).
 \end{aligned}
\end{equation}
We use $p_0(\cdot-x)=\delta_x$. The free segment of duration $d_i$ makes $\mathbb E[\nu_s^i]$ the heat law of duration $s$ from $x$.

For signed $\sigma$ write $A(\sigma)=\int |y-x||\sigma|(dy)$. When $\sigma(1)=0$, subtract the heat kernel at $x$ and use $\|\nabla p_h\|_2=C/h$ to obtain
\begin{equation}
\|P_h\sigma\|_2\le C A(\sigma)/h,\qquad
 \int_\ell^\infty\|P_h\sigma\|_2^2dh\le C A(\sigma)^2/\ell .
\end{equation}
For such input, $0\le r\le s/2$, $0<s\le n$, set $\omega=\sigma\widehat K_{r,s}$. Conditionally on the input, independent of this interval,
\begin{equation}
\begin{aligned}
 \mathbb E[|\omega(1)|^2]&\le C E(\sigma)/k,\\
 \mathbb E[E_\ell(\omega)]&\le C A(\sigma)^2/s+
 C k^{-1}(1+\log(1+\ell/s))E(\sigma).
 \end{aligned}\label{eq:F19}
\end{equation}
To prove this, use the two-copy formula with terminal test one or $V_\ell(y-z)$. Indeed $\|P_h\omega\|_2^2=\langle\omega^{\otimes2},p_{2h}(y-z)\rangle$. One may first integrate over $h$ bounded away from zero and then pass by monotone convergence of the integrated squared norms.

Let $\tau=s-r$. The free mass vanishes and the free energy is bounded by the tail from $\tau$. At the first potential insertion, after duration $u$, the two free factors contribute at most $\|R\|_1\|P_u\sigma\|_2^2$ against $|R_\varepsilon|$, by Young's inequality. The remaining semigroup acts on the gap test for $\tau-u$. By~\eqref{eq:F10} and $b\le C/B$, the interaction term in the energy costs at most
\begin{equation}
\frac Ck\int_0^\tau\|P_u\sigma\|_2^2
       [1+\log(1+\ell/(\tau-u))]\,du .
\end{equation}
On the second half use $\|P_u\sigma\|_2^2\le 2E(\sigma)/\tau$ by monotonicity and integrate the logarithm. For the mass omit the logarithm. This proves~\eqref{eq:F19}.

For $m\le s\le n$ the same argument gives
\begin{equation}
\mathbb E[M_i(s)^2]\le C,\qquad
 \mathbb E[E_{s k^{16}}(\nu_s^i)]\le C\log k .
 \label{eq:F20}
\end{equation}
Here the free energy equals $(4\pi)^{-1}\log(1+k^{16})$. The first insertion at absolute elapsed time $u\in[d_i,s]$ costs $C/(u+\varepsilon^2)$ before the coupling, using the first and supremum norms of $R$. Its integral is $O(k)$ since $d_i\ge e^{-2k}$ or $B<2k$. On $u>s/2$ the extra logarithm is integrable as above. In particular all fixed inverse moments of $M_i(s)$ are bounded uniformly by the linear version of~\eqref{eq:F17}, since these masses have mean one.

Set $s_j=m^{1-j/32}$ for $0\le j\le16$, $q=1/40$. Let $G_j$ require, for both inputs at each $s=s_0,\ldots,s_j$,
\begin{equation}
k^{-q}\le M_i(s)\le k^q,\qquad
 A(\nu_s^i)\le\sqrt s\,k^q,\qquad E_{sk^{16}}(\nu_s^i)\le k^q .
\end{equation}
By~\eqref{eq:F20}, the inverse first moments and the mean heat law, $\mathbb P[G_{16}^c]\le Ck^{-q}\log k$. On $G_j$ the normalized first moments are at most $\sqrt s\,k^{2q}$ and truncated energies at most $k^{3q}$.

Put $e_j=\mathbb E[\mathbf1_{G_j}E(\eta_{s_j})]$. The zero-mass tail estimate gives $e_0\le Ck^{3q}$. Take $r=s_j$ and $s=s_{j+1}$, so that $r/s=e^{-k/32}\le1/2$. For $\omega=\eta_r\widehat K_{r,s}$, composition yields
\begin{equation}
\eta_s=\frac{\omega-\omega(1)\mu_s^2}{M_1(s)/M_1(r)} .
\end{equation}
On $G_{j+1}$ the inverse divisor costs at most $k^{2q}$. Bound the truncated energy at $\ell=sk^{16}$ using $E_\ell(\mu_s^2)\le k^{3q}$, then enlarge the event to $G_j$ to apply~\eqref{eq:F19} conditionally. Since $r/s=e^{-k/32}$, adding the tail from $\ell$ gives
\begin{equation}
e_{j+1}\le C k^{8q}e^{-k/32}
       +C k^{4q-1}(1+\log k+k^{3q})e_j+C k^{4q-16}.
\end{equation}
The multiplier is at most $Ck^{-4/5}$. As $3q-16(4/5)<-12$ and $s_{16}=n$, we have $e_{16}\le Ck^{-12}$.

\textbf{A common logarithmic increment.} For either field $Y$ start its linear continuation $V$ at $v=t-n$ with input $Y(v)$. Writing $V_d=P_dV(t-d)$, we have
\begin{equation}
V_{d_i}(x)=M_i(n) A_i,\qquad A_i=\langle Y(v),\mu_n^i\rangle .
\end{equation}
This follows by truncation using independence and finite second moments at each cutoff. In the last stochastic convolution of the restarted difference the squared operator bound after smoothing is
\begin{equation}
Cb\int_{d_i}^n (u+\varepsilon^2)^{-1}du\le Ck/B
\end{equation}
from the same single-insertion estimate as in~\eqref{eq:F20}. The restart error costs at most $2d_B$. Thus~\eqref{eq:F13} gives
\begin{equation}
\|Y_{d_i}(t,x)-V_{d_i}(x)\|_2\le C\sqrt{B/k}\,d_B .
\end{equation}
Applying the outermost estimate instead on $[0,t-d_i]$ with $\|Y\|_{*,T}\le C\sqrt B$ yields $\mathbb E[Y_{d_i}^2]\le Ck$. By~\eqref{eq:F17}, integrating the two exponential tails gives $\|\log Y_{d_i}\|_4\le C(1+\log k)$.

Condition on the last interval. Since $\eta_n$ has mass zero and total variation at most two,~\eqref{eq:F16} and the bound on $e_{16}$ give
\begin{equation}
\mathbb E[\mathbf1_{G_{16}}|A_1-A_2|^2]\le C_t(k^{-12}+d_B^2).
\end{equation}
Indeed the deterministic term obeys $|\langle P_v f,\eta_n\rangle|\le C_t\sqrt n\,k^{2q}$ on $G_{16}$ by the heat gradient bound at $v\ge t/2$.

Let $h=\rho/8$. Intersect $G_{16}$ with $k^{-h}\le M_i(n)\le k^h$ and $Y_{d_i}\ge k^{-1/2-h}$ for both $i$. The complement has probability $O_h(k^{-h^2/2})$, using~\eqref{eq:F17} at $p=h$. On this event each $Y_{d_i}/M_i(n)$ is at least $k^{-1/2-2h}$. Thus the restricted second norm of the difference of their logarithms is at most
\begin{equation}
C_t k^{1/2+2h}\big(k^{-6}+d_B+k^h\sqrt{B/k}\,d_B\big).
\end{equation}
This decays by a power of $k$ since $k\le B$ and $3h<\rho$. On the complement use Hölder with the fourth norms of the logarithms. Writing $X_i(x)=\log M_i(n)$ we have proved, for some $c_*>0$,
\begin{equation}
\sup_x\|\log Y_{d_1}(t,x)-\log Y_{d_2}(t,x)-X_1(x)+X_2(x)\|_2
 \le C_t k^{-c_*}.
 \label{eq:F21}
\end{equation}
Both $X_i$ depend only on the last interval, so they agree for all initial profiles. For the linear solution we may take $\rho=1$ and $\mathcal R=0$. The variation of $f$ enters only through $\|\nabla P_vf\|_\infty\le C_t\|f\|_\infty$ for $v\ge t/2$, so~\eqref{eq:F21} is uniform over all deterministic Borel initial masses $1/2\le f\le3/2$, as needed in \cref{sec:7}.

\textbf{Averaging the common factors.} The fields $X_i$ are not small at a point, but $X_i(x)$ is determined up to a small error by the noise within distance of order $\sqrt n$ of $x$, so centered spatial averages are small. Let $0<a<1$. Denote the positive kernel of $(1-\Delta)^{-a/2}$ by $J_a$, so
\begin{equation}
J_a*J_a=J_{2a}=\frac1{\Gamma(a)}
     \int_0^\infty h^{a-1}e^{-h}p_{2h}\,dh .
\end{equation}
Take a smooth truncation $f_\delta$ of the logarithm, constant below $\delta$, equal to the logarithm above $2\delta$ and with $0\le f_\delta'\le C/\delta$, for $0<\delta<1/2$. By the inverse moments following~\eqref{eq:F20}, for each $N>0$ this truncation changes $X_i$ by $O_N(\delta^N)$ in second norm. Indeed on $M_i(n)\le2\delta$ the difference is at most $C(1+|\log(M_i(n)/\delta)|)$, bounded by $C_N(\delta/M_i(n))^N$.

Fix $i$, write $d=d_i$, $M_x=M_i(n)$, and indicate the starting point in $\nu_{u,x}^i$. For fixed $z$ apply the Clark--Ocone formula in the filtration of reversed white noise to
\begin{equation}
F_z=\int J_a(z-x)\psi(x)f_\delta(M_x)\,dx,\qquad
 W_z(x)=J_a(z-x)|\psi(x)|.
\end{equation}
At fixed cutoff the Gaussian derivative of $M_x$ is its unnormalized path integral with the noise evaluation vector inserted. That vector on a path $X$ is
\begin{equation}
\sqrt b\,\mathbf1_{(d,n)}(u)\chi_\varepsilon(X_u-y).
\end{equation}
Its space-time norm is bounded by $\sqrt{bnR_\varepsilon(0)}$. The path exponentials have uniformly bounded second moments at fixed cutoff, so differentiation under the path integral holds in the first Gaussian Sobolev space. In particular the norm of the derivative is bounded by $\sqrt{bnR_\varepsilon(0)}M_x$. Since $W_z$ is integrable, the chain rule and conditional Fubini apply to $F_z$.

At elapsed time $d<u<n$, the conditional derivative of $F_z$ is $\sqrt b$ times the convolution of $\check\chi_\varepsilon$ with a signed measure. Before convolution its variation is bounded by
\begin{equation}
C\delta^{-1}\int W_z(x)\nu_{u,x}^i\,dx .
\end{equation}
Indeed, take the bound on $f_\delta'$ inside the conditional path average. For each path the exponential over later times has conditional mean one, which leaves the path weight up to $u$.

The dominating measure has a density by Brownian disintegration. Martingale isometry and Plancherel with $|\widehat\chi_\varepsilon|^2\le\|\widehat R\|_\infty$ now give
\begin{equation}
\operatorname{Var}[F_z]\le C b\delta^{-2}
 \int_d^n\mathbb E[\left\|\int W_z(x)\nu_{u,x}^i\,dx\right\|_{L^2(dy)}^2]du .
\end{equation}
To prove the needed square integrability, first convolve the density with $p_\tau$. The expectation of the squared norm becomes
\begin{equation}
\iint W_z(x)W_z(x')\,
       [P_{2d}Q_{u-d}^b p_{2\tau}](x-x')\,dx\,dx'
\end{equation}
by the two-copy formula with a free segment first. The norms increase to the unsmoothed norm as $\tau\downarrow0$ by Plancherel, allowing infinity.

Integrate in $z$ to obtain $J_{2a}(x-x')|\psi(x)\psi(x')|$. Use $\int |\psi(x)\psi(x-w)|\,dx\le\|\psi\|_2^2$, positivity and self-adjointness of the gap semigroup. With $v=u-d$ the integrated expectation is at most
\begin{equation}
C_{a,\psi}\int_0^\infty h^{a-1}e^{-h}
 \langle p_{2\tau}, Q_v^b p_{2(h+d)}\rangle\,dh
 \le C_{a,\psi}(B/k)v^{a-1}.
\end{equation}
For $h<v$ the estimates after~\eqref{eq:F12} give $C(B/k)v^{-1}(1+\log(v/h))$ for the pairing, also when $h+d>v$. For $h\ge v$ use $C(B/k)/h$. The first integral converges since $a>0$, the second has the required power since $a<1$. The result is uniform in $\tau$ and integrable over $u\in(d,n)$, justifying the density bound almost everywhere.

Writing $X_i^\circ=X_i-\mathbb E[X_i]$, integrate the variance and remove the truncation using $\|\cdot\|_{H^{-a}}\le\|\cdot\|_2$. Since $bB$ is bounded,
\begin{equation}
\mathbb E[\|\psi X_i^\circ\|_{H^{-a}}^2]
 \le C_{a,\psi,N}(\delta^{-2} n^a/k+\delta^{2N})
 \le C_{a,\psi} n^{a/2}
 \label{eq:F22}
\end{equation}
by $\delta=n^{a/4}$ and $N=1$ if $k>8a^{-1}\log2$, so that $\delta<1/2$. For $k_0\le k\le8a^{-1}\log2$ the last bound follows from $\|X_i\|_2\le C$, with a larger $C_{a,\psi}$.

Apply~\eqref{eq:F21} to $Y^g$ and take the expectation of the corresponding increment for $Y^0$. The increment of $H^\varepsilon$ equals $X_1^\circ-X_2^\circ$ up to an error $O_t(k^{-c_*})$ in local spatial mean square norm. By~\eqref{eq:F22} the localized increment in $L^2(\Omega;H^{-a})$ is bounded by $Ck^{-c_*}$. Choose $0<d_0(t)<1$ so that $|\log d_0(t)|\ge k_0$ and $2\sqrt{d_0(t)}\le t$. Sum the increments for $k=2^i|\log d|$, $i=0,1,\ldots$, up to the first $k>B/2$, whose step ends at zero smoothing. The geometric sum proves~\eqref{eq:F18}. Larger Sobolev orders follow by inclusion. \hfill\(\square\)

\subsection{The logarithm on the limiting flow}\label{sec:logflow}

\noindent\textit{Conclusion of the proof of \cref{thm:linear}.} At fixed $0<d<t$ test~\eqref{eq:F16} against $p_d(x-\cdot)$. For any finite spatial mesh the smoothed masses $Y_d^{g_\varepsilon}$ have the same joint limit as their linear counterparts, namely $P_d\mathscr Z_{t-d}^{\theta'}(e^g,\cdot)$. This holds simultaneously for finitely many times, smoothings and profiles, jointly with the kernels and the unsmoothed mass tests.

The second moments at fixed $d$ are uniformly bounded by~\eqref{eq:F16} since $E_{t-d}(p_d)<\infty$. The inverse first moments are bounded by~\eqref{eq:F17}, and both bounds pass to the limit by lower semicontinuity. Thus truncating the logarithm to $[-H,H]$ costs an error in local mean square that vanishes uniformly as $H\to\infty$.

The truncated logarithm is a bounded Lipschitz function of the mass. For the positive fields at the cutoff and in the limit the expected absolute change in smoothed mass between $x,y$ is at most
\begin{equation}
C\|p_d(\cdot-x)-p_d(\cdot-y)\|_1\le C_d|x-y|
\end{equation}
by the uniform mean bounds. Hence piecewise constant mesh approximations to the truncated fields converge in local mean square, uniformly in the cutoff. This proves the joint convergence in law of smoothed logarithms in $L^2_{\rm loc}$ and convergence of their expectations there.

On the same limiting heat flow write
\begin{equation}
H_{t,d}(g)=\log P_d\mathscr Z_{t-d}^{\theta'}(e^g,\cdot)
           -\mathbb E[\log P_d\mathscr Z_{t-d}^{\theta'}(1,\cdot)].
\end{equation}
Apply~\eqref{eq:F18} to the linear fields at two fixed small $d,d'>0$. Joint convergence and lower semicontinuity give
\begin{equation}
\|\psi(H_{t,d}(g)-H_{t,d'}(g))\|_{L^2(\Omega;H^{-a})}
 \le C_{t,\psi,a}(|\log d|^{-c_*}+|\log d'|^{-c_*}).
\end{equation}
Define $\mathscr H_t^{\theta'}(g)$ by this local mean-square limit for bounded Borel $g$. A countable exhaustion of smooth spatial cutoffs and a sequence of positive $a$ decreasing to zero suffice. Changing $g$ on a null set does not change the limit, since the mean is a heat kernel. For bounded continuous $g$ the limit coincides by uniqueness in probability with the process in~\cite[(1.18)--(1.19), Theorem~1.2]{BergerKPZ}. For uniformly bounded $g_j\to g$ locally in measure, the heat mean and truncation give continuity in local mean square at fixed $d$. The displayed bound extends this continuity to the limit.

Finally~\eqref{eq:F18}, the fixed-$d$ convergence and the limiting estimate give~\eqref{eq:F3} by approximation. Taking expectations in the same comparison, with Jensen's inequality for the two error terms, gives the assertion about individual centering. This completes the proof of \cref{thm:linear}. \hfill\(\square\)

\textbf{Application to flat data.} Under~\eqref{eq:M1} take $b=(\lambda\beta)^2=\beta^2+2\kappa_*\beta^4+o(\beta^4)$. By~\eqref{eq:F2} the parameter is $\eta=\vartheta-\gamma+8\pi\kappa_*$. For the rescaled normalized field $U^0$,~\eqref{eq:M12} gives~\eqref{eq:F15} with $\rho=1/50$ and~\eqref{eq:I1} gives~\eqref{eq:F17} also for heat averages. Thus~\eqref{eq:F3} gives convergence of the normalized mass. Dividing the flat centered logarithm by $\lambda\to1$ gives~\eqref{eq:M2}.

\section{From smooth to measurable initial heights}\label{sec:6}

Keep the hypotheses and notation of \cref{thm:mass}. We first treat smooth profiles, all driven by the same noise, and then approximate measurable ones uniformly in the smoothing. Unbounded profiles are controlled by averages of the backward transition, weighted by the flat solution for the mass and unweighted for the height. Inverse moments of the flat solution control the change between the two averages.

\subsection{The error for a smooth input}

\numresult{Proposition}{prop:smooth}{Smooth input}Take a smooth bounded profile $f$ with bounded derivatives. If $\|f\|_\infty+\|\nabla f\|_\infty\le A$, then in macroscopic coordinates
\begin{equation}
\sup_{t\le T,x}\left\|U^f(t,x)-P_t e^{\lambda f}(x)-(\mathcal K U^f)(t,x)\right\|_2
 \le C_{T,A} B^{-1/2-1/50}.
 \label{eq:ID4}
\end{equation}
Here $\mathcal K$ includes the amplitude $\alpha$ and the norm is in probability.

\noindent\textit{Proof.} The input in microscopic variables is $f(\varepsilon y)$. For the proof up to rescaling use microscopic times $s+r=t\le T\varepsilon^{-2}$, with $M_s=m(\varepsilon^2s)$, and write $U^f_s$ also for the rescaled field. By order,
\begin{equation}
|H^f-H^0|\le A,\qquad e^{-\lambda A}U^0\le U^f\le e^{\lambda A}U^0 .
\end{equation}
Consequently the pointwise probability norms at orders two and three are at most $C_A\beta^{-1}$ and $C_A\beta^{-2}$. In the conditional variation calculation the deterministic ratio $c=M_t/(M_sM_r)$ is the flat one.

\textbf{Local comparison.} For each fixed polynomial radius $\beta^{-D_1}$ and each $J>0$, at a deterministic center $z$ and time $s$, except with probability $O_N(\beta^N)$ for every $N$,
\begin{equation}
\operatorname{osc}_{B(z,\beta^{-D_1})}(H_s^f-H_s^0)
 +\sup_{B(z,\beta^{-D_1})}|\nabla(H_s^f-H_s^0)|\le\beta^J .
 \label{eq:ID5}
\end{equation}
For $s\ge\beta^{-P}$ use the common flat restart at $s-\beta^{-P}$ on a polynomial enlargement. The differences from that restart after subtraction of the common initial normalizing constant are $O(\beta^{-2})$ by~\eqref{eq:D3},~\eqref{eq:A11a},~\eqref{eq:G2} and boundedness of $H^f-H^0$. In the restart drift each difference $V$ solves~\eqref{eq:A6} with $q=0$, so its source lies between $\mu|\nabla V|^2/2$ and $\Lambda|\nabla V|^2/2$.

Use its unforced oscillation contraction and interior gradient bound on a final cylinder of duration $\beta^{-2m_0}$ with $m_0>J+D_1+3$. As in that argument the contraction from size $O(\beta^{-2})$ to a small fixed oscillation shortens the cylinder by at most $3|\log\gamma|/|\log\rho|$ powers of $\beta^{-1}$, where $\gamma,\rho$ are the contraction factors for time and oscillation. Choose $P>2m_0+6+3|\log\gamma|/|\log\rho|$ and then the spatial enlargement. This gives gradients $O(\beta^{m_0})$ for both differences. Integrate on segments.

For $s<\beta^{-P}$, let $K$ be the flat backward transition. The difference $V=H^f-H^0$ satisfies
\begin{equation}
\mu^{-1}\log K_{0,v}e^{\mu f(\varepsilon\cdot)}
 \le V_v\le \Lambda^{-1}\log K_{0,v}e^{\Lambda f(\varepsilon\cdot)}
 \quad(0\le v\le s)
\end{equation}
by exponentiating its two drift inequalities and stopping. The flat drift is bounded on $B(z,\beta^{-P'})$ by~\eqref{eq:D3} with $P'>P+D_1+5$ off the indicated exceptional probability. The probability of exit from a point of the smaller ball enlarged by two is smaller than every power by the Brownian maximal bound. The initial oscillation in the larger ball is at most $2A\varepsilon\beta^{-P'}$. Thus $V-f(\varepsilon z)$ is smaller than every power locally throughout $[0,s]$.

The gradient follows from the local heat estimate in the proof of~\eqref{eq:B4}. On a unit ball let $M$ be the supremum of $|\nabla V|$ times the distance to the sides. The same argument gives $M\le C[(1+M)\operatorname{osc}V/c_1+\varepsilon A]+C' c_1 M$. Choose $c_1$ small, then absorb the oscillation term. This proves~\eqref{eq:ID5}.

\textbf{Bad pairs.} Put $Q=q_r^x$, $u=U_s^f$ and $\Gamma=\mathbb E[U_t^f(x)K^f_{s,t}(x,dy)\mid\mathcal F_s]$, where $K^f$ is the backward transition of $H^f$. The comparisons~\eqref{eq:B3}--\eqref{eq:B4}, in which $\rho P=Q$, hold for every earlier input $u$. A pair is now also bad if~\eqref{eq:ID5} fails in the ball of~\eqref{eq:B4}. This failure has probability smaller than every power of $\beta$.

Write $M_z^*=\sup_y u(y)/(1+|y-z|)^4$, with $D_z$ from \cref{sec:layer}. The first variable is bounded by $e^{\lambda A}$ times its flat counterpart. Thus for each fixed $l_0$ and $N$,
\begin{equation}
\left\|\mathbf1_{\rm bad}M_z^*D_z^{l_0}(1+|y-z|)^4\right\|_{L^{29/10}(\mathbb P_{\rm past}\rho P)}
 \le C_{l_0,N}\beta^N .
\end{equation}
Indeed~\eqref{eq:S.2} controls the failures considered in \cref{sec:layer} and gives the unrestricted third norm $O_A(\beta^{-2})$. For failure of~\eqref{eq:ID5} use Hölder at fixed $z$ with the positive gap $10/29-1/3$. For a failure of the fresh noise use Hölder in the fresh variables after integrating the past. All fixed powers of $D_z$ and $1+|y-z|$ have polynomial cost by~\eqref{eq:S.1}.

For a test of unit cell supremum norm let $G_1$ be the envelope used for~\eqref{eq:E2a}. Its second and supremum norms are bounded by discrete Young. Hence $\|G_1\|_{8/5,Q}\le C(1+r)^{-1/2}$ by the scaled fifth norm above unit lag. In~\eqref{eq:E2a} the single bad pair contributes at most $C M_z^*D_z(1+|y-z|)^4G_1(y)$ to either linear term. The term $W_l^a|Y|^q$ costs this majorant with the first two factors raised to $a$ and the spatial factors to $q$, by~\eqref{eq:B1} after decreasing $\mu$.

By~\eqref{eq:margins} both $1/(1-5/8)$ and $a/(1-5q/8)$ are below $29/10$. Thus integrating the fresh variables by Hölder against $G_1$ leaves arbitrary powers of $\beta$ in the second norm for the linear terms and the $2q/a$ norm after the $q$th root for the powered term. The other factor, of degree $1-a/q$, uses exponent $2/(1-a/q)$ and the same majorant with $\phi=1$. The bounds hold for the supremum over dual tests because the norm bound for $G_1$ is deterministic.

\subsection{From cell tests to spatial densities}

We adapt~\eqref{eq:LP8} to the transition $K^f$. The slope of $H^f$ is not stationary in space, so~\eqref{eq:D2} does not apply to it. The next lemma bounds it pathwise by the flat drift in a neighborhood.

\numresult{Lemma}{lem:gradient}{Gradient of the height difference}Let $\|f\|_\infty+\|\nabla f\|_\infty\le A$ and $\varepsilon\le1$. In microscopic coordinates put $V=H^f-H^0$, $b^a=DF(\nabla H^a)$ for $a=f,0$, and
\begin{equation}
D_v(y)=1+\sup_{w\in[(v-1)_+,v],\ |z-y|\le1}|b^0_w(z)|.
\end{equation}
For all $v\ge0$, $y\in\mathbb R^2$ and every realization of the noise,
\begin{equation}
|\nabla V_v(y)|+|b^f_v(y)|\le C_A D_v(y), \label{eq:LP10}
\end{equation}
where $C_A$ depends on $A,\mu,\Lambda$ only.

\noindent\textit{Proof.} \textbf{Step 1. Rescaling.} Rescale the backward cylinder about $(v,y)$ by spatial radius $D_v(y)^{-1}\le1$ and the corresponding parabolic time, truncating it at time zero. The rescaled drift is bounded by one, $|V|\le A$, the initial value has Lipschitz constant at most $A$, and
\begin{equation}
\tfrac\mu2|\nabla V|^2\le\partial_tV-\tfrac12\Delta V-b^0\cdot\nabla V\le\tfrac\Lambda2|\nabla V|^2
\end{equation}
in these units. Thus $e^{\mu V}$ is a supersolution and $e^{\Lambda V}$ a subsolution in the bounded drift. It suffices to bound $|\nabla V|$ at the top center by $C_A$, since $|b^f|\le|b^0|+\Lambda|\nabla V|$.

\step{Step 2. Oscillation away from the initial time.}In a full backward cylinder of radius $a\le1$ let $V$ range over $[m_0,m_1]$. At the bottom of the half-radius ball, at least half the area lies on one side of the midpoint $\bar m=(m_0+m_1)/2$. From each point in the top cylinder of radius $a/2$ the stopped diffusion has probability at least $c>0$ to hit this set at the bottom before exiting. Indeed, at unit radius this holds for Brownian motion by its Gaussian endpoint density and a fixed Brownian bridge confinement probability, since the elapsed time lies in $[3/4,1]$ and both ends lie in the half ball. For bounded drift use Cauchy--Schwarz with the inverse change of measure, whose second moment is bounded. Therefore one of the bounds
\begin{equation}
e^{\mu V}\ge c\,e^{\mu\bar m}+(1-c)e^{\mu m_0},\qquad
 e^{\Lambda V}\le c\,e^{\Lambda\bar m}+(1-c)e^{\Lambda m_1}
\end{equation}
holds throughout the top cylinder. Since the derivatives of the exponentials are bounded above and below on $[-A,A]$, the oscillation there is at most $(1-c_A)(m_1-m_0)$ with $c_A>0$.

\step{Step 3. Small oscillation at all ages.}For scaled age at least $a_0^2$ iterate from radius $a_0$ to get arbitrarily small fixed oscillation on a cylinder of fixed positive radius. For smaller age first choose a fixed radius $b<1$ with $2Ab$ sufficiently small, and then $a_0\ll b$. Use the two stopped exponential comparisons back to the initial face, where the scaled Lipschitz bound is at most $A$. From the half ball the probability of exiting the radius $b$ ball in time $a_0^2$ is arbitrarily small by bounded drift and the Brownian maximum bound. This gives the same small oscillation on the half ball.

\step{Step 4. The gradient.}On either resulting cylinder the local heat gradient argument of~\eqref{eq:B4} applies. Put $M=\sup\delta|\nabla V|$, with $\delta$ the distance to the sides and also the square root of time from the bottom if that face is interior, taking the smaller distance. At a half-maximizer use radius $c\delta/(1+M)$ in the cutoff gradient formula.

On that smaller cylinder $|\nabla V|\le 2M/\delta$. Derivatives of the cutoff acting on $V$ after subtracting a constant cost its oscillation divided by the radius in the gradient estimate (integrate one derivative by parts on the cutoff annulus). The source costs at most $C c M/\delta$. A face at time zero contributes at most $C A$ from its Lipschitz bound. Thus $M\le C(1+M)\operatorname{osc}(V)/c+C c M+C A$. Choose $c$ small and then the target oscillation small to absorb, proving~\eqref{eq:LP10} after rescaling. \hfill\(\square\)

\noindent\textit{End of the proof of \cref{prop:smooth}.} Use $m_v,J_v,A_v$ as for~\eqref{eq:LP8} with $U_t^f,K^f,b^f$, let $d=\lceil\beta^{-2}\rceil$ and write $\rho=(1+r)^{-1/2}$ as in \cref{sec:spatial}. All norms below are second norms in probability. The initial cell mass estimate
\begin{equation}
\big\|\|m_v\|_{[1]}\big\|_2\le C_A\beta^{-2}\rho,\qquad s\le v\le s+3/4,
\end{equation}
follows from the proof of~\eqref{eq:E2a} applied to cell step tests. The bounds on bad pairs above make the remainders smaller than any prescribed power of $\beta$ in second norm. The good terms use $\|U_v^f(y)\|_3\le C_A\beta^{-2}$ and $k/(1-5m'/8)<3$ as in~\eqref{eq:LP3}. For the bare measure use the same third norm.

To control the drift current define
\begin{equation}
D^*=\sup_y (1+|y-x_i|)^{-4/d}D_v(y).
\end{equation}
For each fixed $c\ge1$, $\|D^*\|_{cd}\le C_c$ by~\eqref{eq:D2} on unit cells, since $\beta\sqrt{cd}=O_c(1)$ and the cell sum of the weights to power $cd$ is bounded uniformly in $x_i$. The positive comparison~\eqref{eq:B1} at the cut $v$ gives for nonnegative $G$
\begin{equation}
K^f_{v,t}G\le C_A(K^0_{v,t}G^{1/\tau})^\tau,\qquad \tau=\mu/\Lambda ,
\end{equation}
because the ratio input $e^{\lambda V_v}$ and its output are bounded above and below. For every fixed $p$,~\eqref{eq:S.1} at tilt $2\lambda$ therefore gives
\begin{equation}
\mathbb E[(U_t^0(x_i))^2 K^f_{v,t}(1+|\cdot-x_i|)^p]
 \le C_{A,p} S_2^2(1+t)^p .
\end{equation}
Write $U=U_t^0(x_i)$. By~\eqref{eq:LP10}, conditional Jensen, and Cauchy--Schwarz,
\begin{equation}
\begin{aligned}
 \|A_v(\mathbb R^2)\|_2^2
 &\le C_A^{2d}\mathbb E[U^2(D^*)^{2d} K^f_{v,t}(1+|\cdot-x_i|)^8]\\
 &\le C_A^{2d}
 (\mathbb E[U^2(D^*)^{4d}])^{1/2}
 (\mathbb E[U^2 K^f_{v,t}(1+|\cdot-x_i|)^{16}])^{1/2}
 \le (C'_A)^{2d}\beta^{-4}.
 \end{aligned}
\end{equation}
For the last line use Hölder with $U$ in third norm and $D^*$ in order $12d$, then $S_3\le C\beta^{-2}$ and $(1+t)^8\le C^{2d}$. Hence the proof of~\eqref{eq:LP8} applies with $j=2$ and $S_j$ replaced by $C_A\beta^{-2}$. Even allowing the same factor $\beta^{-1}$ at each step gives
\begin{equation}
\big\|\|\Delta_h\Gamma_i\|_2\big\|_2
 \le C_A\beta^{-5}\rho |h|^{1/2}.
\end{equation}
For the bare term the same bound follows from the deterministic translation estimate for $q_r$, $\|U_s^f\|_3\le C_A\beta^{-2}$ pointwise and $\sup_y\|\nabla U_s^f(y)\|_2\le C_A\beta^{-2}$ by~\eqref{eq:LP10},~\eqref{eq:D2}, and Hölder.

For the spatial comparison in~\eqref{eq:ID4} take $\phi_e=g_e*f_g$, $e=\beta^K$, where $g_e$ is a smooth probability supported on a ball of radius $e$ obtained by dilation of a fixed bump, and $f_g=\chi*g$ with $\|g\|_2\le1$. Its envelope in the bad terms costs $C e^{-1}$ by the cell estimate, absorbed by choosing their accuracy last. Its second norm in the good terms is at most $\sqrt{\|R\|_1}$. Restoring the original test in the difference costs at most $C_A\beta^{-5} e^{1/2}\rho$ in probability second norm by the last translation estimates. Take for instance $K=20$. At lag below one use the bounded-test argument.

For the good terms in~\eqref{eq:E2a} let $k$ and $\kappa$ be as in~\eqref{eq:margins} and write $m_1$ for the exponent $m$ there, so that $\kappa=2k/(2-m_1)$. By~\eqref{eq:E4},
\begin{equation}
D_k^{1-k/m_1}N_\phi\le C(1+r)^{-1/2}(\widetilde Q u^\kappa)^{1/\kappa}.
\end{equation}
The probability second norm of the last factor is bounded by $C_A\beta^{-1-42\delta_0}$ by Jensen and interpolation of orders two and three, since the interpolation weight is $3-6/\kappa$. The factor $\beta^{2+1/15}$ absorbs this. For $\phi=1$ and $s=0$ the input is deterministic and bounded. Finally replace $Q$ by the heat law using~\eqref{eq:P1} and~\eqref{eq:E3}. Above lag one the density error costs $C\beta^{2+1/25}/\sqrt r$ in spatial second norm before the factor $C_A\beta^{-1}$, using convolution norm at most $\sqrt{\|R\|_1}$. Below lag one use the $O(\beta^4)$ total variation error and $\|\chi\|_2$. This gives
\begin{equation}
\begin{aligned}
 |\mathbb E[U_t^f(x)]-P_t e^{\lambda f(\varepsilon\cdot)}(x)|
   &\le C_A\beta^{2+1/25},\\
 \|\check\chi*(\Gamma-u p_r(x-\cdot)dy)\|_{L^2(\Omega\times dy)}
   &\le C_A\beta^{1+1/25}(1+r)^{-1/2}.
 \end{aligned}
\end{equation}
The predictable derivative of $U_t^f$ has the same representation as in~\eqref{eq:M7} by propagation of a forcing variation. Clark--Ocone, isometry and $\alpha^2\log(1+T\varepsilon^{-2})=O_T(1)$ now give~\eqref{eq:ID4}. \hfill\(\square\)

\subsection{Logarithms for smooth inputs}

Let $d_B=C_{T,A}B^{-1/2-1/50}$ and $k_d=1+\log_+(1/(d\vee\varepsilon^2))$. The following estimates hold for $0\le d\le t\le T$ and $Y=U,Z$ with constants independent of the spatial point,
\begin{equation}
\mathbb E[(Y_d^f)^2]\le C_A k_d,\qquad
 \mathbb E[(Y_d^f)^{-p}]\le C_{A,p} k_d^{p(p+1)/2}\quad(p>0).
 \label{eq:ID6}
\end{equation}
To see the first bound it suffices to treat flat input. At zero smoothing use $\sup\|Y^0\|_2\le C\sqrt B$ and $k_0=1+B$ in this formula. For $d>0$ test the mild equation before applying isometry. The stochastic term in squared norm costs
\begin{equation}
C\alpha^2 B\int_d^t\min\{R(0)\varepsilon^{-2},\|R\|_1/(4\pi u)\}\,du\le C_T k_d .
\end{equation}
The deterministic and residual terms are bounded.

For the inverse estimate apply~\eqref{eq:I1} to each flat average, which has mean one. The control representation and the Brownian formula for the linear equation give log convexity on Gaussian slices. The mass from $f$ is at least $e^{-\lambda A}$ times the flat mass. In particular the inverse bounds are uniform at fixed $d>0$ and may grow with $B$ at zero smoothing.

Apply \cref{lem:adapted} with the error in \cref{prop:smooth} to $U^f-Z^f$, giving $\sup_{s\le T,x}\|U^f(s,x)-Z^f(s,x)\|_2\le CB d_B$. For finite signed spatial tests $\sigma$ put $E_t(\sigma)=\int_0^t\|P_u\sigma\|_2^2du$ with spatial norm inside. Isometry with $\|R\|_1$ after testing gives
\begin{equation}
\begin{aligned}
 \|\langle Y^f(t)-P_t e^{\lambda f},\sigma\rangle\|_2
   &\le C_A E_t(\sigma)^{1/2}+d_B\|\sigma\|_{\rm TV},\\
 \|\langle U^f(t)-Z^f(t),\sigma\rangle\|_2
   &\le C_A\sqrt B\,d_B E_t(\sigma)^{1/2}+d_B\|\sigma\|_{\rm TV}.
 \end{aligned}\label{eq:ID7}
\end{equation}
Independent random tests can be conditioned upon.

For smooth inputs with $\|f\|_\infty+\|\nabla f\|_\infty\le A$, use~\eqref{eq:F15} with initial mass $e^{\lambda f}$, by~\eqref{eq:ID4}, and~\eqref{eq:F17} by~\eqref{eq:I1} after mean normalization. Thus \cref{prop:logs} gives~\eqref{eq:ID3} for these profiles. Define the \emph{relative height} $R_d^{\varepsilon,f}=\lambda^{-1}\log(U_d^f/U_d^0)$. Subtract~\eqref{eq:F21} for the inputs $f$ and $0$. The common factors $X_i$ cancel, so a pointwise estimate remains. Summing the remaining bounds over doubling $k$ as for~\eqref{eq:F18} gives
\begin{equation}
\sup_x\|R_0^{\varepsilon,f}(x)-R_d^{\varepsilon,f}(x)\|_2
 \le C_{t,A}|\log d|^{-c},\qquad
 \varepsilon^2\le d\le d_0(t)<\min(1,t/2).
 \label{eq:ID8}
\end{equation}

The second line of~\eqref{eq:ID7} compares masses on compact smooth tests and heat tests. In the linear solution $e^{\lambda f}$ differs from $e^f$ by a factor in $[e^{-A|\lambda-1|},e^{A|\lambda-1|}]$. By the fixed-smoothing mesh argument in \cref{sec:logflow} and~\eqref{eq:ID6}, the logarithms converge jointly in local $L^2$ in law at fixed $d>0$, including the flat expectations. The local first moments give tightness of the unsmoothed measures. Applying~\eqref{eq:ID3} proves~\eqref{eq:ID2} for smooth bounded inputs.

\subsection{Approximation of measurable data}\label{sec:approximation}

At fixed cutoff let $\mathcal T_v(z,dy)$ be the backward transition from $(v,z)$ to time zero in the flat drift, rescaled to macroscopic coordinates. For smooth bounded $f,h$, let $V^f=h^f-h^0$ and $p=\Lambda/\mu$. Then
\begin{equation}
\mathcal T_v f\le V^f_v\le\Lambda^{-1}\log\mathcal T_v e^{\Lambda f},\qquad
 |e^{\mu V^f_v}-e^{\mu V^h_v}|
 \le(\mathcal T_v |e^{\mu f}-e^{\mu h}|^p)^{1/p}.
 \label{eq:ID9}
\end{equation}
The first comparison follows by exponentiation as above and Jensen. For the second, the function $\mu^{-1}\log(e^{\mu h^1}+e^{\mu h^2})$ is a supersolution in the same noise. The difference between the weighted mean of the two growth terms and the growth term of the weighted mean of the slopes is at least $\mu/2$ times their weighted variance, which equals the additional Laplacian term. Compare the sum from $h$ and initial height $\mu^{-1}\log(|e^{\mu f}-e^{\mu h}|+\delta)$ to the solution from $f$, smoothing the absolute value from above. Use the upper bound for this additional solution and let the regularizations vanish. Interchange $f,h$.

On compact sets of starting points and $0<v\le T$ this kernel has a density bounded by $C_{\omega,\varepsilon,T} p_{4v}(x-y)$, allowing dependence on the compact. Indeed~\eqref{eq:D1} bounds the drift by $C_{\omega,\varepsilon,T}\langle y\rangle^{1/2}$. Truncate the drift on increasing balls. In the Duhamel expansion of the transition, bound each differentiated heat factor by $C s^{-1/2}p_{2s}$. The normalized product of Gaussian kernels is a Brownian bridge of diffusivity two. At each insertion its position has mean on the segment from $x$ to $y$ and variance at most $2T$ per coordinate. Hölder at order $j$ for the $j$ drift factors and integration of the time simplex bound the term by
\begin{equation}
C p_{2v}(x-y)\frac{(C_T\sqrt v)^j}{\Gamma(1+j/2)}
              (\langle y\rangle^{1/2}+j^{1/4})^j .
\end{equation}
Here constants absorb the drift coefficient. For bounded drift the series follows by iteration with vanishing remainder by the same simplex estimate. Separating the two powers, the sum of the multipliers is at most $C_T e^{C_T\langle y\rangle}$ by the gamma denominator. The increase of the variance to $4v$ absorbs this factor. Remove the drift truncation by stopping and the diffusion maximum bound in~\eqref{eq:D1}.

Truncate $g$ to $[-j,j]$, set it to zero outside the ball of radius $j$ and convolve with a smooth nonnegative probability supported at radius $1/j$ to form $g_j$. Then $g_j\to g$ locally in measure, and $J_{g_j}$ is dominated by the corresponding approximate identity applied to $J_g$, by convexity. It obeys~\eqref{eq:ID1} and is locally uniformly integrable. Thus $e^{\mu g_j}\to e^{\mu g}$ locally in $L^p$ since $\mu p=\Lambda$.

Kernel domination,~\eqref{eq:ID9} and the lower bound $V^{g_j}\ge-\mathcal T_v g_j^-$ give local uniform convergence of the heights on compact positive-time cylinders. This defines the solution from $g$, independently of the approximating sequence. It is adapted. On a small interior cylinder the differences from flat are equicontinuous with small oscillation. The cutoff gradient argument of~\eqref{eq:ID5} using distance also to the initial face of the cylinder gives a common interior gradient bound.

The localized equation for the difference now has bounded source. Heat kernel differences give local equicontinuity of its gradients, identifying their limit by distributional differentiation. A second interior heat estimate with the resulting Hölder source gives the classical positive-time equation after primitive subtraction.

The bounds in~\eqref{eq:ID9} pass to the limit and give the trace at common Lebesgue points of $g$ and $e^{\Lambda g}$ by Gaussian domination and the approximate identity property. Moreover $|V_v^g|^2\le C\mathcal T_v J_g$ by Jensen on the negative part and the bound $\log^2 u\le C u$ for $u\ge1$ on the positive part. Testing the Gaussian majorant on a compact gives a uniform local second-moment-in-space bound through zero by~\eqref{eq:ID1}, hence the trace in local first norm.

For the equation through zero integrate the primitive-subtracted equation against a nonnegative compact spatial test from time $\delta$ to a fixed positive time, moving the Laplacian onto the test. The height terms and primitive terms stay bounded as $\delta\downarrow0$. Since the drift reaction is at least $\mu|\nabla h^g|^2/2$ and bounded above by $\Lambda|\nabla h^g|^2/2$, this gives local integrability of the reaction and the distributional equation through zero. For unbounded data \cref{thm:mass} refers to this solution.

\subsection{Endpoint probabilities and control of the flat denominator}

At fixed $t>0$ put $W_d^{\varepsilon,f}=U_d^f(t)$ and define
\begin{equation}
\Pi_{d,x}^{\varepsilon}(dy)=
 \frac{\int p_d(x-z)U^0(t-d,z)\mathcal T_{t-d}(z,dy)\,dz}
      {W_d^{\varepsilon,0}(x)} .
\end{equation}
At $d=0$ use the point mass at $x$ in place of the spatial heat average. For $i=\infty$, $d>0$, set
\begin{equation}
W_d^{\infty,f}(x)=\int p_d(x-z)e^{f(y)}
                     \mathscr Z_{0,t-d}^{\theta'}(dy,dz),\qquad
 \Pi_{d,x}^{\infty}(dy)=
 \frac{\int p_d(x-z)\mathscr Z_{0,t-d}^{\theta'}(dy,dz)}
      {W_d^{\infty,0}(x)} .
\end{equation}
The flat denominator is positive almost surely for fixed $d,x$ by~\eqref{eq:ID6} and convergence of the heat tests. In spatial integrals the identities below hold almost everywhere by Fubini. Let $\lambda_\varepsilon=\lambda$, $\lambda_\infty=1$ and $R_d^{i,f}=\lambda_i^{-1}\log(W_d^{i,f}/W_d^{i,0})$. In either case, omitting the indices,
\begin{equation}
\Pi f\le R^f\le\Lambda^{-1}\log\Pi e^{\Lambda f},\qquad
 |e^{\mu R^f}-e^{\mu R^h}|\le(\Pi |e^{\mu f}-e^{\mu h}|^p)^{1/p},
 \qquad |R^f|^2\le C\Pi J_f .
 \label{eq:ID10}
\end{equation}
At finite cutoff $e^{\mu R^f}$ is the $L^{\lambda/\mu}$ norm of $e^{\mu V^f}$ under the probability proportional to $p_d U^0$. Use the reverse triangle inequality, $\lambda/\mu\le p$, and~\eqref{eq:ID9}. Jensen gives the two bounds on $R^f$. At the limit use $e^{R^f}=\Pi e^f$ and the same argument with $\mu\le1\le\Lambda$. First take bounded data. Truncations and the following integrability estimates extend these formulas to~\eqref{eq:ID1}.

At finite cutoff the pointwise bounds in~\eqref{eq:ID9} already hold for such data, and their upper exponential bound justifies averaging over all space. For the limiting mass the mean heat kernel directly integrates $e^f\le J_f$.

By translation invariance there are deterministic probabilities $\nu_d^i,\widetilde\nu_d^i$ on displacements such that the expectations of $\Pi_{d,x}^i$ and $W_d^{i,0}(x)\Pi_{d,x}^i$ are their translates by $x$. We need every fixed polynomial moment of these probabilities uniformly for $d\in\{0\}\cup[\varepsilon^2,d_0]$ at finite cutoff and $0<d\le d_0$ at the limit. Here and below the upper cutoff on $\varepsilon$ may depend on the moment.

At finite cutoff the weighted law $\widetilde\nu_d^\varepsilon$ is the convolution of $p_d$ with the pushforward of $q_{(t-d)/\varepsilon^2}$ by $y\mapsto\varepsilon y$. At the limit $\widetilde\nu_d^\infty$ has density $p_t$. Since the exponent $D$ in~\eqref{eq:ID1} may exceed eight, we need the following extension of \cref{prop:eighth}.

\numresult{Lemma}{lem:highmom}{Higher displacement moments}In microscopic units, for every even $j\ge8$,
\begin{equation}
\sup_{0<v\le T\varepsilon^{-2}}\int |y/\sqrt v|^j q_v(dy)\le C_{j,T}.
 \label{eq:ID11}
\end{equation}
\noindent\textit{Proof.} The proof of~\eqref{eq:E2b} permits the replacement of $1.001$ by $p_j=1+1/(2j)$. Indeed decrease $\delta_0$ in~\eqref{eq:margins} until $m_1/(2-k)<p_j$, where $m_1$ denotes the exponent $m$ there. The other relations in~\eqref{eq:margins} persist, and $(q-a)/(q-1)=1/2$. The coercivity in~\eqref{eq:C.1} and~\eqref{eq:B5} is invoked for these fixed $1<a<q$ and $\ell>1$ by lowering the bound imposed on the slopes. In the interpolation after~\eqref{eq:B5}, the losses from the two powered factors are powers $2(a-1)/q$ and $2(\ell-1)(1-a/q)/\ell$ of the second norm.

The contribution of good pairs loses the power $2(k-1)(1/m_1+(1-k/m_1)/k)$. The sum of the first two powers is at most $2\delta_0$, and the last power is below $8\delta_0$. The resulting bound is $C_{j,J}\beta^{2+1/15}\|\Psi\|_{p_j,\pi}+C_{j,J}e^{-J/\beta^2}\|\Psi\|_\infty$ in the split-law notation of~\eqref{eq:E2b}.

Suppose that the two directional $j$th moments are at most $M$ up to some time. They are bounded on each required polynomial starting interval by the bounded-bracket stopped martingale argument before~\eqref{eq:B6}, at order $j$, using~\eqref{eq:S.1} at higher fixed orders on the exceptional set. With $h=\beta^{1/24}$, $s=hv$, $r=(1-h)v$, let $X,Y$ be the normalized later and earlier directional increments. Write $m_j$ for this directional moment. The two pure terms satisfy
\begin{equation}
\mathbb E_{\nu}[X^j]\le(1+C_j\beta^{1/12})m_j(r)+O_{j,M}(\beta),
 \qquad \mathbb E_{\nu}[Y^j]\le C_j\beta^{-.02} m_j(s)+O_{j,M}(\beta).
\end{equation}
Both are proved as~\eqref{eq:B6}. In the first, the replacement by the center costs at most $C_j(R_0/\sqrt r)(1+|z-x|^j/r^{j/2})$ with $R_0/\sqrt r=O(\beta^3)$, and the displacement from the center to the fresh endpoint has $j$th norm $O_j(\sqrt l+\beta l)$ by~\eqref{eq:S.1}, which is $O_j(\beta^3)$ after division by $\sqrt r$. The tests are truncated at $e^{C_j/\beta^2}$ with exponentially small error by the higher moments in~\eqref{eq:S.1}, and then $J$ is chosen larger.

Every mixed power in the binomial expansion of $(\sqrt{1-h}\,X+\sqrt h\,Y)^j$ has each degree at most $j-1$, and $(j-1)p_j<j$. Its product replacement therefore costs $O_{j,M}(\beta^{2+1/15})$. Odd expectations under the product vanish by central inversion. The even mixed moments are at most $C_j M^{(j-4)/(j-2)}$ by interpolation between second and $j$th moments, and their coefficients sum to $O_j(h)$. Since $h^{j/2}\beta^{-.02}=o(h)$, this yields
\begin{equation}
m_j(v)\le (1-h)^{j/2}M+C_j h M^{(j-4)/(j-2)}+o_{j,M}(h).
\end{equation}
Choose $M$ large and then $\beta$ small. By continuity at fixed cutoff the bound $M$ never fails. This proves~\eqref{eq:ID11}. \hfill\(\square\)

For $\varrho\ge1$ take a smooth exterior test $0\le f_\varrho\le1$ vanishing on the radius-$\varrho$ ball and equal to one outside the radius-$2\varrho$ ball, with uniformly bounded derivatives. By~\eqref{eq:ID10}, Cauchy--Schwarz,~\eqref{eq:ID6} and \cref{lem:highmom},
\begin{equation}
\nu_d^\varepsilon f_\varrho\le\mathbb E[R_d^{\varepsilon,f_\varrho}(0)]
 \le C\big(\widetilde\nu_d^\varepsilon f_\varrho\big)^{1/2}
          \big(\mathbb E[(W_d^{\varepsilon,0}(0))^{-1}]\big)^{1/2}
 \le C_j \varrho^{-j/2}\sqrt{k_d}.
\end{equation}
Here $R_d^{\varepsilon,f_\varrho}\le C\Pi_{d,0}^{\varepsilon} f_\varrho$ at the origin and $0\le\Pi f_\varrho\le1$. Fix a desired tail exponent $s_0>0$. Choose $A_1>s_0/c$ with $c$ from~\eqref{eq:ID8}, then $j>A_1+2s_0$. If $B\le \varrho^{A_1}$ the estimate suffices. Otherwise $\delta_\varrho=e^{-\varrho^{A_1}}\ge\varepsilon^2$. For $\varrho$ sufficiently large $\delta_\varrho\le d_0$. Apply the direct estimate for $d\ge\delta_\varrho$ and compare the relative height for smaller $d$ through zero to $\delta_\varrho$ by~\eqref{eq:ID8} at cost $C_t \varrho^{-c A_1}$.

This bounds the expectation of the relative height by $C_{s_0}\varrho^{-s_0}$, uniformly in the specified $d$. The same bound passes to $\mathbb E[R_d^{\infty,f_\varrho}(0)]$ at each fixed $d>0$ by joint convergence of the two positive smoothed masses and boundedness of the ratio's logarithm. By~\eqref{eq:ID10} it controls $\nu_d^\infty f_\varrho$ as well. Taking $s_0$ strictly larger than the desired moment order proves the remaining moment assertions.

\subsection{Uniform approximation and identification}\label{sec:identification}

Let $g_j$ be the smooth approximations above and set $g_\infty=g$. For $i=\varepsilon,\infty$ put $f_{i,j}=|e^{\mu g_i}-e^{\mu g_j}|^p$. These functions have common polynomial unit-ball bounds and their integrals over any fixed compact vanish as $j\to\infty$ after the upper cutoff limit, by local uniform integrability. For a compact $K$, either displacement law $\nu$ just treated obeys
\begin{equation}
\int_K\!\int f_{i,j}(x+y)\nu(dy)dx
 \le\int_{K+B(0,\varrho)} f_{i,j}(z)dz+
 C_K\int_{|y|>\varrho}(1+|y|)^D\nu(dy).
\end{equation}
This tends uniformly to zero in the iterated limit by first fixing large $\varrho$. The same splitting for $(J_{g_i}-H)_+$ and $(J_{g_j}-H)_+$ gives a vanishing bound as $H\to\infty$. By $(\Pi J-H)_+\le\Pi(J-H)_+$ and~\eqref{eq:ID10}, the squares of all these relative heights are uniformly integrable over probability and $K$. The exponentiated differences at power $\mu$ vanish in measure by~\eqref{eq:ID10}. Their logarithms are tight, so truncation of the logarithms and uniform integrability give
\begin{equation}
\lim_{j\to\infty}\limsup_{\varepsilon\downarrow0}
 \sup_{d\in\{0\}\cup[\varepsilon^2,d_0]}
 \mathbb E[\int_K|R_d^{\varepsilon,g_\varepsilon}-R_d^{\varepsilon,g_j}|^2dx]=0 .
 \label{eq:ID12}
\end{equation}
For the limit the analogous assertion holds with $0<d\le d_0$.

To compare masses use the finite measure $W_d^{i,0}(x)d\mathbb P\,\mathbf1_K(x)dx$. For $r=\lambda_i/\mu\in[1,p]$ the inequality $|a^r-b^r|\le r|a-b|(a^{r-1}+b^{r-1})$ applies to the exponentials of the two relative heights at power $\mu$. Their $p$th powers are bounded by the respective $\Pi J$ by~\eqref{eq:ID10}. Hölder with total reciprocal exponent $r/p\le1$ bounds the integrated first norm of the mass difference by
\begin{equation}
C_K\left(\int_K\!\int f_{i,j}(x+y)\widetilde\nu_d^i(dy)dx\right)^{1/p}.
\end{equation}
This vanishes in the same limit. The limiting unsmoothed measures are compared directly by integrating $|e^{g_j}-e^g|$ against the mean heat kernel and using~\eqref{eq:ID1} to bound the spatial tails.

On the limiting flow define the target by the limit as $d\downarrow0$ of $\log W_d^{\infty,g}-\mathbb E[\log W_d^{\infty,0}(0)]$. At smooth input this is the mean-square limit in \cref{sec:logflow}. For the present profiles the difference from the smooth approximation is the difference of relative heights in the limiting version of~\eqref{eq:ID12}. For each smooth compact cutoff $\psi$, the bound $\|\psi u\|_{H^{-a}}\le\|\psi u\|_2$ therefore makes the localized family Cauchy in $L^2(\Omega;H^{-a})$. Completeness and the same bound show that the smooth target heights converge locally in mean square to this limit.

The finite-cutoff~\eqref{eq:ID12} at zero and fixed positive smoothing, with the smooth case, gives~\eqref{eq:ID3} by the triangle inequality. For~\eqref{eq:ID2} apply the corresponding bounded Lipschitz test argument to the finite product of times and profiles, using the mass approximation too. First localize to finitely many spatial cutoffs, then bound the remaining weights of a summable local metric. A sequence of positive Sobolev orders tending to zero suffices by inclusion.

Finally the mean increments relative to flat are bounded in local spatial $L^2$ by~\eqref{eq:ID10} and the displacement moments. The tested increments are uniformly integrable and converge jointly with the flat field, so their expectations converge distributionally. The centered flat limit has zero mean by the flat logarithm replacement and fixed-smoothing log integrability. Multiplication by a compact cutoff and compactness of bounded, compactly supported subsets of $L^2$ in $H^{-a}$ yield strong convergence of the deterministic mean increments in each local norm. This proves the individual-centering statement. Subtracting expectations in~\eqref{eq:ID3} follows by Jensen. This completes the proof of \cref{thm:mass}. \hfill\(\square\)

\section{The endpoint law and the response to the initial height}\label{sec:7}

In the limit the flat height is a distribution, while its response to an initial perturbation has values at points. For $|\phi|\le1$ use the initial height $\log(1+\phi/2)$. At positive smoothing the exponential of the limiting relative height is $1+\Pi_{d,x}^\infty\phi/2$, so the cancellation in~\eqref{eq:F21} applies to the probabilities $\Pi_{d,x}^\infty$. We use it to prove \cref{thm:endpoint,thm:response}.

\subsection{Recovering a probability at zero smoothing}

Fix $t>0$. Write $\Pi_{d,x}=\Pi_{d,x}^{\infty}$ and $\Pi\phi$ for the integral of $\phi$ against such a probability. The linear result under~\eqref{eq:F1} suffices for the construction. For $0<d'\le d\le d_0$ we have
\begin{equation}
\sup_{x,\,|\phi|\le1}
 \|\Pi_{d,x}\phi-\Pi_{d',x}\phi\|_{L^2(\Omega)}
 \le C|\log d|^{-c}.
 \label{eq:Q1}
\end{equation}
The supremum over deterministic Borel tests is outside the norm. Indeed, subtract~\eqref{eq:F21} for the linear solutions with inputs $1+\phi/2$ and $1$. Sum the dyadic bounds in logarithmic scale from each smoothing to zero at fixed cutoff, then compare the two smoothings. The exponential is Lipschitz on the common bounded range of the logarithms. Pass to the joint limit at the positive smoothings by the heat-test convergence in \cref{sec:5}. This proves~\eqref{eq:Q1} at each deterministic $x$.

\numresult{Lemma}{lem:endpoint}{Endpoint probability}There is a probability kernel $\Pi_x$ measurable in the flow and $x$ such that~\eqref{eq:Q1} holds also with $\Pi_x$ in place of $\Pi_{d',x}$. At each fixed $x$ the convergence is in probability for the weak topology on probability measures. For some $c_t>0$,
\begin{equation}
\sup_{x,\,0\le d\le d_0}
 \mathbb E\!\left[\int e^{c_t|y-x|^2}\Pi_{d,x}(dy)\right]<\infty ,
 \qquad \Pi_{0,x}=\Pi_x .
 \label{eq:Q2}
\end{equation}

\noindent\textit{Proof.} Let $A_\varrho=\{|y-x|>\varrho\}$. By the first moment heat kernel, the inverse bound~\eqref{eq:ID6} for the limiting flat mass and Cauchy--Schwarz,
\begin{equation}
\mathbb E[\Pi_{d,x}(A_\varrho)]\le
 C(1+|\log d|)^{1/2}e^{-\varrho^2/(4t)} .
\end{equation}
Here the square of a probability is at most the probability. For large $\varrho$ take $d_\varrho=\exp\{-\exp(\varrho^2/(4t))\}$. Use the displayed bound down to $d_\varrho$ and~\eqref{eq:Q1} below $d_\varrho$. This gives $C_t e^{-b_t \varrho^2}$ with $b_t>0$ uniformly in $d$.

Take $d_n=\exp(-2^n)$, discarding finitely many terms. By~\eqref{eq:Q1} successive differences on each test from a countable dense subset of the unit ball of $C_0(\mathbb R^2)$ are absolutely summable almost surely. The limits define a positive functional of norm at most one by uniform approximation. Increasing continuous cutoffs and the tail bound give expected mass one, so the representing measure has mass one almost surely.

Equivalently, take the weak limit of the sequence where it exists and a point mass at $x$ elsewhere. This gives joint measurability and the conclusion at every fixed $x$ up to its own null set. Lower semicontinuity gives~\eqref{eq:Q2} after decreasing the exponent.

It remains to identify the limit for a bounded Borel test. The deterministic measures $\mathbb E[\Pi_{d,x}]$ are Cauchy in total variation by~\eqref{eq:Q1}, with weak limit $\mathbb E[\Pi_x]$. Approximate the test by uniformly bounded continuous functions in $L^1(\mathbb E[\Pi_x])$. Jensen's inequality and total variation convergence give arbitrarily small limiting mean-square errors on both sides. This proves the extension, with the same constant by passage to the limit. \hfill\(\square\)

For bounded Borel $g$, \cref{lem:endpoint} identifies the limit of $R_d^{\infty,g}$ as $\log \Pi_x e^g$ in local mean square, since $\Pi_{d,x} e^g$ stays between $e^{-\|g\|_\infty}$ and $e^{\|g\|_\infty}$. For~\eqref{eq:ID1}, the mean of $\Pi_x$ is a translate of a fixed measure by stationarity, with the tails in~\eqref{eq:Q2}. Thus the compact-set splitting in~\eqref{eq:ID12} applies at $d=0$ to this kernel as well. In particular $0<\Pi_x e^g<\infty$ for $d\mathbb P\,dx$-almost every $(\omega,x)$. We obtain
\begin{equation}
\mathscr H_t^{\theta'}(g)-\mathscr H_t^{\theta'}(0)=\log \Pi_x e^g
 \quad\text{in }L^2_{\rm loc}\text{ almost surely}.
 \label{eq:Q3}
\end{equation}
This defines an equivalence class for deterministic data given up to null sets. For fixed smooth bounded data with bounded derivatives~\eqref{eq:ID8} and fixed-smoothing convergence imply convergence in law of the microscopic relative heights in strong local $L^2$, jointly with~\eqref{eq:ID2} and at any finite list of deterministic points. Estimate~\eqref{eq:ID12} transfers the spatial assertion to varying data.

\subsection{Differentiation before passage to the limit}

\numresult{Lemma}{lem:quotient}{Uniform difference quotient}Write $V_\varepsilon(f)=h^f(t,x)-h^0(t,x)$. At smooth bounded $f$ with bounded derivatives let $T^f$ be the backward transition to the initial time in the corresponding linearized drift. For smooth bounded $\phi$ with bounded derivatives and real $s$,
\begin{equation}
0\le V_\varepsilon(f+s\phi)-V_\varepsilon(f)-sT^f\phi
 \le \tfrac12\Lambda s^2\|\phi\|_\infty^2 .
 \label{eq:Q4}
\end{equation}

\noindent\textit{Proof.} Use~\eqref{eq:ID9} around $h^f$ in place of $h^0$. The lower tangent bound follows by Jensen. For the upper bound the second derivative of $\Lambda^{-1}\log T^f e^{\Lambda s\phi}$ is $\Lambda$ times a variance under an exponential tilt, hence at most $\Lambda\|\phi\|_\infty^2$. The drift comparison follows by the same stopping argument using~\eqref{eq:LP10} and the fixed-cutoff growth bound. \hfill\(\square\)

For fixed bounded Borel $\phi$ the same quadratic bound on the limiting log integral holds with curvature constant one. Consequently for smooth bounded $f,\phi$ with bounded derivatives,
\begin{equation}
T^f\phi\ \Longrightarrow\
 \frac{\Pi_x(\phi e^f)}{\Pi_x e^f}.
 \label{eq:Q5}
\end{equation}
First use relative heights at $f+s\phi,f$ for fixed $s\ne0$, then let $s$ tend to zero. By \cref{lem:quotient} the absolute error after division by $s$ is bounded by $\Lambda |s|\|\phi\|_\infty^2/2$, uniformly in the cutoff and the point. This works in local $L^2$ and at finitely many points, jointly for all the tests and with~\eqref{eq:ID2}. In particular $T^0=\mathcal T_t$. A countable convergence-determining family in $C_c^\infty$ gives convergence of the random measures at each finite list of points for the vague topology, since subprobabilities are vaguely compact.

The limiting measures in~\eqref{eq:Q5} have full mass, giving weak convergence. For flat data \cref{sec:6} bounds every fixed moment of the displacement under the averaged law uniformly for small cutoff. For each finite $p\ge1$, a higher moment thus gives tightness in the $p$-Wasserstein topology by Markov's inequality and relative compactness of higher-moment balls. The same holds for bounded smooth $f$ with bounded derivatives. Put $q=\Lambda/\mu$.

In~\eqref{eq:ID9} compare $f+s\phi$ and $f$, divide by $\mu|s|$ and let $s\to0$ using~\eqref{eq:Q4}. This gives
\begin{equation}
e^{\mu V_\varepsilon(f)}|T^f\phi|\le (T^0[e^{\Lambda f}|\phi|^q])^{1/q}.
\end{equation}
Since $|V_\varepsilon(f)|\le\|f\|_\infty$, smooth compact truncations of $\langle y-x\rangle^m$, Fatou and Jensen bound the mean moment of order $m$ by the flat moment of order $mq$ raised to $1/q$, times $e^{2\mu\|f\|_\infty}$. Take $m>p$. The mixed second derivative of~\eqref{eq:Q3} in bounded directions is their covariance under $e^f \Pi_x/\Pi_x e^f$. With \cref{lem:endpoint},~\eqref{eq:Q3} and the convergence after~\eqref{eq:Q3}, this completes the proof of \cref{thm:endpoint,thm:response}. \hfill\(\square\)

\medskip
\noindent\textbf{Data availability.} No data sets were generated or analysed. The scripts that draw the figures are contained in the ancillary files, and no numerical computation enters the proofs.

\bibliography{references}
\end{document}